\documentclass[12pt,leqno]{amsart}
\usepackage{ amsmath, amsthm, amsfonts, amssymb, color}
\usepackage{mathrsfs}
\usepackage{amsfonts, amsmath}
\usepackage{amsmath,amstext,amsthm,amssymb,amsxtra}
\usepackage{txfonts} 
\usepackage{amscd}
\usepackage[hidelinks,hypertexnames=false]{hyperref}
\allowdisplaybreaks
\usepackage{pgf,tikz}
\usepackage{multirow}
\usepackage{diagbox} 

\usepackage{tikz}
\usepackage{cite}

\usetikzlibrary{decorations.pathreplacing}

\makeatletter
\let\amsart@submission@settitle\@settitle
\def\@settitle{%
  \begingroup
    \let\uppercasenonmath\@gobble
    \amsart@submission@settitle
  \endgroup
}
\makeatother

\begin{document}
	
	\baselineskip 16.6pt
	\hfuzz=6pt
	
	\widowpenalty=10000
	\newcommand{\B}{{\mathbb{B}}}
	\newcommand{\Bn}{{\mathbb{B}_n}}
	\newcommand{\C}{{\mathbb{C}}}
	
	\theoremstyle{plain}
	\newtheorem{cl}{Claim}
	\newtheorem{theorem}{Theorem}[section]
	\newtheorem{proposition}[theorem]{Proposition}
	\newtheorem{corollary}[theorem]{Corollary}
	\newtheorem{lemma}[theorem]{Lemma}
	\theoremstyle{definition}
	\newtheorem{definition}[theorem]{Definition}
	\newtheorem{assumption}{Assumption}[section]
	\newtheorem{example}[theorem]{Example}
	\newtheorem{remark}[theorem]{Remark}
	\renewcommand{\theequation}
	{\thesection.\arabic{equation}}
	
	\def\SL{\sqrt H}
	
	\newcommand{\mar}[1]{{\marginpar{\sffamily{\scriptsize
					#1}}}}
	
	\newcommand{\as}[1]{{\mar{AS:#1}}}
	
	\newcommand{\fr}{\frac}
	\newcommand{\CITE}{{\color{red}[citation]}}
	\newcommand\R{\mathbb{R}}
	\newcommand\RR{\mathbb{R}}
	\newcommand\CC{\mathbb{C}}
	\newcommand{\Cn}{\mathbb{C}^d}
	\newcommand\NN{\mathbb{N}}
	\newcommand\HH{\mathbb{H}}
	\newcommand\Z{\mathbb{Z}}
	\def\RN {\mathbb{R}^n}
	\renewcommand\Re{\operatorname{Re}}
	\renewcommand\Im{\operatorname{Im}}
	\newcommand\ddbar{\partial \bar{\partial}}
	\newcommand{\mc}{\mathcal}
	\newcommand\DD{\mathbb{D}}
	\def\hs{\hspace{0.33cm}}
	\newcommand{\la}{\alpha}
	\def \l {\alpha}
	\newcommand{\eps}{\tau}
	\newcommand{\pl}{\partial}
	\newcommand{\supp}{{\rm supp}{\hspace{.05cm}}}
	\newcommand{\x}{\times}
	\newcommand{\lag}{\langle}
	\newcommand{\rag}{\rangle}
	
	\newcommand\wrt{\,{\rm d}}
	
	\newcommand{\norm}[2]{|#1|_{#2}}
	\newcommand{\Norm}[2]{\|#1\|_{#2}}
	\newcommand{\oplusr}[2]{\mathop{\bigoplus}\limits_{#1}{}_{\! #2}}
	\numberwithin{equation}{section}
	
	\title[Nonradial exponential Bergman spaces]
	{Bergman kernel estimates and boundary densities for nonradial exponential
		Bergman spaces on the unit ball}
	\author[Z. Hu]{Zhangjian Hu}
	\address[Zhangjian Hu]{Department of Mathematics, Huzhou Normal University, Huzhou, Zhejiang, China}
	\curraddr{}
	\email{huzj@zjhu.edu.cn}

	\author[X. Wang]{Xiaofeng Wang}
	\address[Xiaofeng Wang, corresponding author]{School of Mathematics and Information Science, Guangzhou University, Guangzhou, China}
	\curraddr{}
	\email{wxf@gzhu.edu.cn}
	
	\author[Z. Zeng]{Zhicheng Zeng}
	\address[Zhicheng Zeng, corresponding author]{School of Mathematics and Information Science, Guangzhou University, Guangzhou, China}
	\curraddr{}
	\email{zengzc@gzhu.edu.cn}
	
	\subjclass[2010]{Primary 32A36; Secondary 32A25, 47B38.}
	
	\date{}
	
	\dedicatory{}
	
	\keywords{weighted Bergman spaces, Bergman kernel, exponential weights,
		nonisotropic metric, sampling and interpolation, boundary densities}
	
	\begin{abstract}
		We establish Bergman kernel estimates and sharp necessary density
		conditions for weighted Bergman spaces on the unit ball
		\(\mathbb B_n\), allowing nonradial potentials with only
		\(C^2\) regularity.
		For any fixed \(\beta>0\), let \(\phi_\beta(z)=(1-|z|^2)^{-\beta}\).
		We assume \(mH_{\phi_\beta}\leq H_\psi\leq MH_{\phi_\beta}\)
		with \(0<m\leq M<\infty\).
		Here \(H_\varphi\) denotes the complex Hessian of \(\varphi\). This framework covers the full family of radial exponential
		weights
		\(\exp\{-\gamma(1-|z|^2)^{-\beta}\}\),
		\(\beta,\gamma>0\).
		The spaces \(A_\psi^p\) consist of holomorphic functions
		on \(\mathbb B_n\) satisfying
		\(\|f\|_{p,\psi}:=\|fe^{-\psi}\|_{L^p(\mathbb B_n,dV)}
		<\infty\).
		
		Using nonisotropic Hessian geometry and weighted
		\(\bar\partial\)-estimates, we prove matching near-diagonal
		bounds and exponential off-diagonal decay for the Bergman
		kernel $K_\psi(\cdot,\cdot)$. We also obtain the sharp norm estimates
		\[
		\|K_\psi(\,\cdot\,,z)\|_{p,\psi}
		\asymp
		e^{\psi(z)}(1-|z|^2)^{N_\beta(1/p-1)},
		\]
		where \(N_\beta=n(\beta+1)+1\) and \(0<p<\infty\).
		
		For a locally finite set \(\Lambda\), we define boundary densities \(D_{\psi,\partial}^{\pm}(\Lambda)\) using model metric balls and
		the diagonal kernel measure.
		For every \(1\leq p\leq\infty\), sampling for \(A_\psi^p\)
		requires \(D_{\psi,\partial}^-(\Lambda)>1\), whereas
		interpolation requires \(D_{\psi,\partial}^+(\Lambda)<1\).
		The threshold \(1\) is sharp in both inequalities.
		For every \(0<\varepsilon<1\), we construct sampling and
		interpolating sets with boundary densities in
		\((1,1+\varepsilon)\) and \((1-\varepsilon,1)\), respectively.
		The same sets work simultaneously for all
		\(1\leq p\leq\infty\).
		In dimensions \(n\geq2\), the strict density conditions
		fail to be sufficient even for separated, relatively dense
		sets and the radial model \(\psi=\phi_\beta\).
	\end{abstract}

	\maketitle
	\tableofcontents
	
	\section{Introduction}\label{sec:introduction}
	
	\subsection{Background and motivation}
	
	Let
	\(\mathbb B_n:=\{z\in\mathbb C^n:|z|<1\}\)
	be the unit ball in \(\mathbb C^n\), and let \(dV\) denote
	Lebesgue measure. Given a positive locally integrable weight
	\(\omega\) on \(\mathbb B_n\), the weighted Bergman space
	\(A^2(\omega)\) consists of all holomorphic functions \(f\)
	on \(\mathbb B_n\) satisfying
	\[
	\int_{\mathbb B_n}|f(z)|^2\omega(z)\,dV(z)<\infty.
	\]
	For the theory of standard weighted Bergman spaces associated
	with the power weights
	\(\omega_\alpha(z)=(1-|z|^2)^\alpha\), \(\alpha>-1\),
	and their applications, see
	\cite{MR2033762,MR2115155,MR2311536,MR2040080,MR2537698}.
	
	Rapidly decreasing radial weights decay faster than every
	power of \(1-|z|^2\). A typical family is
	\begin{equation}\label{typicalexample}
		\omega_{\beta,\gamma}(z)
		=
		\exp\left\{-\frac{\gamma}{(1-|z|^2)^\beta}\right\},
		\qquad \beta,\gamma>0.
	\end{equation}
	The resulting kernel estimates and operator theory differ
	substantially from those for power weights
	\cite{MR4916275}.
	On the unit disk, pointwise estimates for the reproducing
	kernels were obtained in
	\cite{MR3427125,MR3150760,MR3912780},
	and density characterizations for sampling and interpolation
	were established in \cite{MR2274822}.
	For operator-theoretic developments, we refer to
	\cite{MR1321696,MR1387794,MR4516170,MR4372927,MR4413302,
		MR4514504,MR2371433,MR2679024,MR4535415,MR5088306}
	and the references therein.
	
	In several complex variables, earlier work focused on
	radial weights equivalent to the products
	\(\omega_\alpha\omega_{1,\gamma}\), with
	\(\alpha\in\mathbb R\) and \(\gamma>0\)
	\cite{MR3632468,cho2024,MR4773599}.
	Their exponential factors belong to the subfamily
	\(\beta=1\) of \eqref{typicalexample}.
	Diagonal kernel estimates are available for these weights
	\cite{MR3632468}, and Cho and Park \cite{cho2024} obtained
	a global off-diagonal upper bound for the specific weight
	\(\omega_{1,1}\).
	In a separate manuscript \cite{RadialExponentialBergman}, we
	obtain pointwise kernel estimates for a class of radial \(C^3\)
	potentials that includes the full family in \eqref{typicalexample}.
	Under stronger derivative growth conditions, we also obtain
	two-sided bounds on small Bergman balls and \(L^p\) kernel norm
	estimates for \(1\leq p<\infty\).
	For \(n\geq2\), the preceding results leave open the problem of
	obtaining two-sided near-diagonal bounds and sharp \(L^p\) kernel
	estimates for nonradial potentials satisfying
	\eqref{eq:intro-Hessian-comparison} below.
	Strict necessary boundary density conditions for sampling and interpolation in these exponential Bergman spaces have not yet been established in higher dimensions,
	even for the radial family in \eqref{typicalexample}.

	Progress for nonradial weights has highlighted the role of
	Hessian comparison in weighted Bergman spaces.
	A major advance in this direction was made by Schuster
	and Varolin \cite{MR3213550}, who established weighted
	\(\bar\partial\)-estimates and exponential off-diagonal
	kernel bounds on the unit ball for potentials whose
	complex Hessians are comparable to that of
	\(-\log(1-|z|^2)\).
	On the unit disk, Hu, Lv and Schuster \cite{MR3912780}
	developed kernel estimates for a class of nonradial exponential
	weights using a local scale determined by the Laplacian
	of the potential.
	The framework developed in \cite{MR3912780}  covers potentials satisfying
	the one-dimensional version of
	\eqref{eq:intro-Hessian-comparison}
	for every \(\beta>0\).
	These developments motivate a unified kernel and density theorem
	for nonradial exponential weights in several variables.
	
	We establish a unified kernel and density theory under the Hessian comparison 
	\eqref{eq:intro-Hessian-comparison} allowing arbitrary \(\beta>0\) and nonradial \(C^2\) potentials. In particular, the framework covers the full family of
	radial exponential weights \(\omega_{\beta,\gamma}\), defined in \eqref{typicalexample}.
	The main results are sharp kernel estimates and strict
	necessary boundary density inequalities.
	We also construct near-critical sampling and interpolating
	sets that work simultaneously for all
	\(1\leq p\leq\infty\).
	In higher dimensions, explicit counterexamples show that
	neither density inequality is sufficient, even for the
	radial model.
	
	\subsection{Reproducing kernel estimates}
	
	Fix \(\beta>0\), and set
	\[
	\delta(z):=1-|z|^2,\qquad
	\phi_\beta(z):=\delta(z)^{-\beta},\qquad
	N_\beta:=n(\beta+1)+1.
	\]
	Throughout the paper, let
	\(\psi\in C^2(\mathbb B_n;\mathbb R)\) satisfy
	\begin{equation}\label{eq:intro-Hessian-comparison}
		mH_{\phi_\beta}(z)
		\leq H_\psi(z)
		\leq MH_{\phi_\beta}(z),
		\qquad z\in\mathbb B_n,
	\end{equation}
	for some \(0<m\leq M<\infty\).
	Here \(H_\varphi\) denotes the complex Hessian of \(\varphi\).
	The associated geometry is developed in Section~\ref{sec2}.
	Condition \eqref{eq:intro-Hessian-comparison} allows
	nonradial perturbations that change the complex Hessian.
	For example,
	\[
	\psi(z)=\phi_\beta(z)+\epsilon|z_1+1|^2,
	\qquad \epsilon>0,
	\]
	is nonradial and satisfies
	\(H_{\phi_\beta}
	\leq H_\psi
	\leq
	(1+\epsilon/\beta)H_{\phi_\beta},\)
	because \(H_{\phi_\beta}\geq\beta \mathrm I_n\).
	
	For \(0<p\leq\infty\), let \(A_\psi^p\) consist of the
	holomorphic functions \(f\) on \(\mathbb B_n\) for which
	\[
	\|f\|_{p,\psi}
	:=
	\|fe^{-\psi}\|_{L^p(\mathbb B_n,dV)}
	<\infty.
	\]
	Let \(K_\psi\) denote the reproducing kernel of \(A_\psi^2\),
	and write \(K_z:=K_\psi(\,\cdot\,,z)\).
	Let \(d_{\phi_\beta}\) denote the distance induced by
	\(H_{\phi_\beta}\), as defined in \eqref{dmertic}.
	
	\begin{theorem}\label{thm:intro-main-kernel}
		Under \eqref{eq:intro-Hessian-comparison}, there exist
		\(r_0,\sigma>0\), depending only on \(\beta,m,M\), and \(n\),
		such that the following estimates hold.
		\begin{enumerate}
			\item[\textup{(i)}]
			If \(d_{\phi_\beta}(z,w)\leq r_0\), then
			\[
			|K_\psi(z,w)|
			\asymp
			\frac{e^{\psi(z)+\psi(w)}}
			{\bigl(\delta(z)\delta(w)\bigr)^{N_\beta/2}}.
			\]
			
			\item[\textup{(ii)}]
			For all \(z,w\in\mathbb B_n\),
			\[
			|K_\psi(z,w)|
			\lesssim
			\frac{e^{\psi(z)+\psi(w)}}
			{\bigl(\delta(z)\delta(w)\bigr)^{N_\beta/2}}
			e^{-\sigma d_{\phi_\beta}(z,w)}.
			\]
		\end{enumerate}
		The implicit constants depend only on \(\beta,m,M\), and \(n\).
	\end{theorem}
	
	For smooth \(\psi\), the off-diagonal bound in Theorem~\ref{thm:intro-main-kernel}\textup{(ii)} also follows from
	\cite[Corollary~1.2]{MR4170198}. To keep the argument
	self-contained, we give a direct proof under the stated
	\(C^2\) hypothesis.
	
	\begin{theorem}\label{thm:intro-kernel-Lp}
		Under \eqref{eq:intro-Hessian-comparison}, for every
		\(0<p<\infty\),
		\[
		\|K_z\|_{p,\psi}
		\asymp
		e^{\psi(z)}
		\delta(z)^{N_\beta(1/p-1)},
		\qquad z\in\mathbb B_n.
		\]
		The implicit constants depend only on \(p,\beta,m,M\), and \(n\).
	\end{theorem}
	
	These estimates also imply boundedness of the Bergman projection
	for \(1\leq p\leq\infty\)
	(Theorem~\ref{thm:Bergman-projection-Lp}),
	the reproducing formula for \(0<p\leq\infty\)
	(Proposition~\ref{pf=f}), and density of finite linear
	combinations of kernel functions in \(A_\psi^p\)
	for \(0<p<\infty\)
	(Proposition~\ref{prop:kernel-span-density}).
	
	\begin{remark}[Products with power weights]
		\label{rem:power-exponential-boundary}
		For the product weights
		\(\omega_\alpha\omega_{\beta,\gamma}\), with
		\(\alpha\in\mathbb R\) and \(\beta,\gamma>0\), the corresponding
		potential is
		\[
		\Psi_{\alpha,\beta,\gamma}
		=
		\frac{\gamma}{2}\phi_\beta
		-\frac{\alpha}{2}\log\delta.
		\]
		Its normal and tangential Hessian eigenvalues differ from
		those of \((\gamma/2)H_{\phi_\beta}\) by relative errors
		\(O(\delta^\beta)\) near the boundary.
		Our results apply directly when \(\alpha>-\beta\gamma\).
		For arbitrary real \(\alpha\), the same boundary geometry
		persists. We expect a compact perturbation argument to
		extend the kernel and density conclusions to all real
		\(\alpha\).
	\end{remark}
	
	\subsection{Sampling and interpolation}
	
	Sampling and interpolation connect spaces of holomorphic
	functions with stable reconstruction from discrete data
	and the theory of frames and Riesz sequences.
	In his seminal work, Seip \cite{Seip1993Disk} characterized
	sampling and interpolation in the classical weighted
	Bergman spaces on the unit disk through density and
	separation conditions.
	For a class of rapidly decreasing radial weights on the disk,
	Borichev, Dhuez and Kellay \cite{MR2274822} established
	sampling and interpolation theorems using densities and
	separation conditions adapted to the local scale of the weight.
	In several complex variables, a complete characterization
	remains open even for power weights.
	Seip \cite{Seip1991DoubleOrthogonality} derived necessary
	density conditions for Bergman spaces on the unit ball,
	while Marco and Massaneda \cite{MarcoMassaneda2003Ball}
	obtained a sufficient condition for interpolation.
	F\"uhr, Gr\"ochenig, Haimi, Klotz and Romero
	\cite{MR3742438} established necessary density inequalities
	in the abstract setting of reproducing kernel Hilbert spaces. For a systematic treatment of sampling and interpolation
	in spaces of analytic functions, see Seip's monograph
	\cite{MR2040080}.
	
	In one complex dimension, the pioneering work of Seip
	and Seip--Wallst\'en
	\cite{Seip1992FockI,SeipWallsten1992FockII}
	established density characterizations of sampling and
	interpolation in the classical Fock space.
	Extensions to generalized Fock spaces were obtained in
	\cite{MR1655834}, and to doubling Fock spaces in \cite{MarcoMassanedaOrtegaCerda2003}.
	In higher dimensions, Lindholm \cite{MR1828799} established
	necessary density conditions under suitable homogeneity
	assumptions. Gr\"ochenig, Haimi, Ortega-Cerd\`a and Romero
	\cite{MR4019089} subsequently proved strict necessary density
	inequalities for potentials whose complex Hessians are uniformly
	comparable to the Euclidean metric.
	
	For the exponential weights considered here, nonisotropic
	boundary rescalings lead to generalized Fock spaces.
	We prove that sampling and interpolation pass to
	these limits and identify the boundary density extrema
	through the limiting counting and kernel measures.
	This allows us to transfer the strict Fock density
	inequalities to the ball under Hessian comparison alone.
	
	To state our density theorem, define the intrinsic kernel
	measure and the local volume factor by
	\[
	d\lambda_\psi(z)
	:=
	K_\psi(z,z)e^{-2\psi(z)}\,dV(z),
	\qquad
	v_\psi(z)
	:=
	\frac{e^{2\psi(z)}}{K_\psi(z,z)}.
	\]
	For a locally finite set of distinct points
	\(\Lambda\subset\mathbb B_n\) and \(1\leq p\leq\infty\),
	define the restriction operator
	\[
	\mathcal T_{\Lambda,p}f
	=
	\bigl(
	f(\xi)e^{-\psi(\xi)}v_\psi(\xi)^{1/p}
	\bigr)_{\xi\in\Lambda},
	\]
	where \(1/\infty=0\).
	We call \(\Lambda\) sampling for \(A_\psi^p\) if
	\(\mathcal T_{\Lambda,p}\) is bounded into \(\ell^p(\Lambda)\)
	and bounded below, and interpolating for \(A_\psi^p\) if
	it is bounded and onto \(\ell^p(\Lambda)\).
	For \(p=2\), the entries are exactly
	\(f(\xi)/\sqrt{K_\psi(\xi,\xi)}\).
	
	Let \(B(a,R):=B_{\phi_\beta}(a,R)\) denote the open
	\(d_{\phi_\beta}\)-ball centered at \(a\) with radius \(R\).
	Define
	\begin{align*}
		D_{\psi,\partial}^-(\Lambda)
		&:=
		\liminf_{R\to\infty}\liminf_{|a|\to1^-}
		\frac{\#(\Lambda\cap B(a,R))}{\lambda_\psi(B(a,R))},\\
		D_{\psi,\partial}^+(\Lambda)
		&:=
		\limsup_{R\to\infty}\limsup_{|a|\to1^-}
		\frac{\#(\Lambda\cap B(a,R))}{\lambda_\psi(B(a,R))}.
	\end{align*}
	The center first approaches the boundary at fixed \(R\),
	and then \(R\) tends to infinity.
	
	The following theorem gives strict necessary density
	conditions throughout the full Banach range.
	
	\begin{theorem}\label{thm:intro-strict-density}
		Under \eqref{eq:intro-Hessian-comparison}, let
		\(1\leq p\leq\infty\). Then
		\[
		\Lambda\text{ sampling for }A_\psi^p
		\quad\Longrightarrow\quad
		D_{\psi,\partial}^-(\Lambda)>1,
		\]
		whereas
		\[
		\Lambda\text{ interpolating for }A_\psi^p
		\quad\Longrightarrow\quad
		D_{\psi,\partial}^+(\Lambda)<1.
		\]
	\end{theorem}
	
	The threshold \(1\) is sharp in both inequalities.
	For every \(0<\varepsilon<1\),
	Theorem~\ref{thm:near-critical-density} constructs a sampling
	set with upper boundary density below \(1+\varepsilon\)
	and an interpolating set with lower boundary density above
	\(1-\varepsilon\).
	Both sets work simultaneously for every
	\(1\leq p\leq\infty\).
	
	Gr\"ochenig \cite{MR2806481} exhibited product
	lattices of arbitrarily large density for which sampling fails
	in the classical Fock space on \(\mathbb C^2\). In dimensions \(n\geq2\), neither strict density inequality
	is sufficient, even for the model potential
	\(\psi=\phi_\beta\) and separated, relatively dense sets;
	see Theorem~\ref{thm:model-density-insufficiency}.
	Interpolation can fail at any prescribed density in
	\((0,1)\), and sampling can fail at arbitrarily large
	lower boundary density.
	
	\subsection{Difficulties and strategies}
	
	The main difficulties arise from nonradial potentials and
	boundary geometry with distinct complex normal and tangential
	scales. For radial weights, monomial orthogonality reduces
	kernel computations to estimates of radial moments.
	These explicit tools are generally unavailable for potentials
	satisfying only \eqref{eq:intro-Hessian-comparison}.
	Our approach starts from the geometry of the complex Hessian
	and combines it with weighted \(\bar\partial\)-estimates.
	
	The geometric tools depend on the reference metric.
	In one complex dimension, the complex Hessian reduces to
	a scalar multiple of the Laplacian, and the local geometry
	is described by a single scale; see, for example,
	\cite{MR3912780,MR1655834}.
	For generalized Fock spaces with
	\(m\mathrm I_n\leq H_\Phi\leq M\mathrm I_n\), the reference
	geometry is Euclidean, and the ratios between directional
	scales remain uniformly bounded
	\cite{MR1828799,MR2891634,MR4019089}.
	More general radial Fock spaces can exhibit different normal
	and tangential scales, as illustrated by the metric estimates
	of Seip and Youssfi \cite{MR3010276}.
	
	On the unit ball, the Hessian of
	\(-\log(1-|z|^2)\) induces the classical Bergman metric
	up to a constant factor.
	This metric is nonisotropic near the boundary, and its
	invariance under the transitive automorphism group of the
	ball permits uniform normalization of the reference geometry
	at different points.
	Schuster and Varolin \cite{MR3213550} and Thuc
	\cite{MR4390471} use this geometry in their study of weighted
	\(\bar\partial\)-estimates and Bergman kernels.
	
	For the model potential \(\phi_\beta\), the complex normal
	and tangential scales near the boundary are
	\(\delta(z)^{(\beta+2)/2}\) and
	\(\delta(z)^{(\beta+1)/2}\), respectively, when \(n\geq2\).
	The induced metric lacks the full automorphism invariance
	of the classical Bergman metric.
	We construct coordinates adapted to these scales, compare
	metric balls with nonisotropic neighborhoods, and establish
	uniform estimates for their Euclidean volumes.
	These provide the geometric control needed for both the
	\(\bar\partial\)-estimates and the passage to boundary limits.
	\begin{itemize}
		\item[\(\bullet\)]
		\textbf{Two-sided near-diagonal estimates.}
		The Hessian comparison does not control pluriharmonic
		perturbations of \(\psi\).
		Local holomorphic normalization yields weighted submean-value
		and gradient estimates.
		The submean-value inequality gives the diagonal upper bound.
		For the lower bound, we solve a one-point interpolation
		problem using a weighted \(\bar\partial\)-estimate with
		a logarithmic pole.
		The gradient estimate then propagates the diagonal lower
		bound to a neighborhood of the diagonal with fixed radius
		in the model metric.
		
		\item[\(\bullet\)]
		\textbf{Exponential off-diagonal decay.}
		Decay at large intrinsic distance requires estimates for
		the minimal \(\bar\partial\)-solution with an additional
		exponential weight in intrinsic distance.
		We adapt Delin's weighted minimal-solution method
		\cite{MR1656004}.
		A smooth approximation of \(d_{\phi_\beta}(z,\cdot)\),
		whose differential has uniformly bounded dual Hessian norm,
		supplies the required weight.
		Combined with local kernel estimates and suitable cutoff
		functions, this yields exponential off-diagonal decay.
		
		\item[\(\bullet\)]
		\textbf{Sharp \(L^p\) kernel norm estimates.}
		The pointwise upper bound is expressed in intrinsic distance,
		whereas the norm involves Euclidean volume and the singular
		factor \(\delta(w)^{-pN_\beta/2}\).
		Recovering the correct boundary order requires quantitative
		distance estimates in the normal and tangential directions.
		The radial variable \(x(z)=\delta(z)^{-\beta/2}\) satisfies
		\(|x(z)-x(w)|\leq d_{\phi_\beta}(z,w).\)
		This controls boundary-scale variation along paths and extends
		the comparison with adapted polycylinders to metric radii
		up to a fixed multiple of \(x(z)\).
		Lemma~\ref{lem:nonisotropic-expdecay} then converts exponential
		metric decay into polynomial decay of arbitrarily high order
		in the normalized directional separations.
		The weighted integral estimate in
		Lemma~\ref{lem:exponential-weighted-integral} gives the upper
		norm bound.
		Integrating the near-diagonal lower bound over a small
		metric ball gives the reverse inequality.
		
		\item[\(\bullet\)]
		\textbf{Strict density inequalities and optimality.}
		Nonisotropic rescaling and holomorphic normalization yield
		generalized Fock limits whose potentials may have nonconstant
		complex Hessians.
		The main difficulty is to preserve sampling and interpolation
		inequalities under these boundary limits.
		We preserve sampling through localization and local counting
		estimates, supplemented by a cutoff commutator argument
		at \(p=\infty\).
		Uniform interpolation bounds, compactness, and finite
		truncation yield limiting interpolants for arbitrary data.
		
		Strict inequalities for individual limits do not
		automatically give a strict extremal boundary inequality.
		We retain the limiting counting measures and diagonal
		kernel densities in a compact translation-invariant hull.
		Translation averaging allows us to extract states
		attaining the density extrema.
		The strict Fock density theorem \cite{MR4019089},
		together with independence of sampling and interpolation
		from \(p\), then gives the desired boundary inequalities.
		
		Following the Fekete-point method for positive line bundles
		\cite{MR3459956} and its adaptation to weighted Fock
		spaces \cite{MR4019089}, we use balanced perturbations of the
		potential and continuity of the boundary kernel measure to
		construct near-critical sets that work simultaneously for all
		\(1\leq p\leq\infty\).
	\end{itemize}
	
	\subsection{Organization of the paper}
	
	Sections~\ref{sec2}--\ref{sec:nonisotropic-polynomial-decay}
	develop the geometric framework and establish the kernel estimates.
	Sections~\ref{sec:bergman-projection} and
	\ref{sec:reproducing-density} establish boundedness
	of the Bergman projection, reproducing formulas,
	and approximation by finite linear combinations
	of kernel functions.
	Sections~\ref{sec:sampling-interpolation-density}--
	\ref{sec:sampling-interpolation-Lp} establish the strict
	necessary boundary density conditions.
	The final two sections prove optimality of the critical
	density and construct model counterexamples to sufficiency.
	
	\bigskip
	
	\noindent\textbf{AI Statement.}
	The authors used artificial intelligence tools for language editing,
	\LaTeX{} formatting, and limited assistance with individual mathematical
	arguments. The overall proof strategy and mathematical development
	are the authors' own. All mathematical content was independently
	reviewed and verified by the authors, who take full responsibility
	for the final manuscript.

	\section{Preliminaries on the geometry induced by \texorpdfstring{\(H_{\phi_\beta}\)}{the model Hessian}}\label{sec2}
	
	Fix \(\beta>0\). This section develops the local geometry associated with the model potential
	\[
	\phi_\beta(z):=\frac{1}{(1-|z|^2)^\beta}.
	\]
	We first record the unitary invariance and the normal--tangential decomposition of \(H_{\phi_\beta}\). We then introduce nonisotropic neighborhoods adapted to this decomposition and establish their basic local properties, including volume and norm comparisons. Finally, we define the path metric induced by \(H_{\phi_\beta}\) and establish its local comparison with these nonisotropic neighborhoods.
	
	\subsection{Notation and conventions}
	We use the Hermitian inner product
	\(\langle z,w\rangle := \sum_{j=1}^n z_j\overline{w_j},\)
	and write
	\( |z|:=\langle z,z\rangle^{1/2}. \)
	Let \(\mathrm{I}_n\) denote the identity on \(\mathbb C^n\), and
	\(U^*:=\overline U^{\,T}\) the conjugate transpose. 
	
	We shall also use the following notation.
	\begin{itemize}
		\item Let \(dA\) denote Lebesgue area measure on \(\mathbb C\).
		
		\item For \(a\in\mathbb C^n\) and \(t>0\), let
		\(\mathbb{B}(a,t)
		:=
		\{\xi\in\mathbb C^n:|\xi-a|<t\}.\)
		
		\item For \(a\in\mathbb C\) and \(t>0\), write
		\(\mathbb D(a,t):=\{\zeta\in\mathbb C:|\zeta-a|<t\}.\)
		
		\item For a measurable set \(E\subset\mathbb C^n\), write
		\(|E|:=\int_E dV.\)
		
		\item Let \(\mathrm e_j\) denote the \(j\)-th standard basis vector of
		\(\mathbb C^n\).
		
		\item Set
		\[
		\delta(z):=1-|z|^2,
		\qquad
		s_1(z):=\delta(z)^{(\beta+2)/2},
		\qquad
		s_j(z):=\delta(z)^{(\beta+1)/2},
		\quad 2\leq j\leq n.
		\]
		
		\item Write
		\(\partial_j:=\partial/\partial z_j\) and
		\(\bar\partial_j:=\partial/\partial\overline z_j\).
		
		\item For a domain \(\Omega\subset\mathbb C^n\), let
		\(H(\Omega)\) denote the space of holomorphic functions on \(\Omega\).
	\end{itemize}
	
	\subsection{The complex Hessian and unitary invariance}
	
	For a real-valued function \(\psi\in C^2(\mathbb B_n)\), define
	\[
	H_\psi(z)
	:=
	\left(
	\frac{\partial^2\psi}
	{\partial z_j\partial\overline z_k}(z)
	\right)_{j,k=1}^n.
	\]
	For real-valued \(\psi_1,\psi_2\in C^2(\mathbb B_n)\), we write
	\(H_{\psi_1}(z)\leq H_{\psi_2}(z)\) if
	\(H_{\psi_2}(z)-H_{\psi_1}(z)\) is positive semidefinite, and write
	\(H_{\psi_1}\leq H_{\psi_2}\) if this inequality holds throughout
	\(\mathbb B_n\). Throughout the paper, our model potential is
	\[
	\phi_\beta(z)
	:=
	\frac1{(1-|z|^2)^\beta}
	=
	\frac1{\delta(z)^\beta}.
	\]
	
	We begin with the unitary invariance of the Hessian inequalities. This will allow us to reduce several later arguments to points of the form
	\(z=(z_1,0,\ldots,0).\)
	\begin{lemma}\label{uni1}
		Let \(U\) be a unitary matrix, let
		\(\psi\in C^2(\mathbb B_n)\) be real-valued, and let \(m,M>0\).
		\begin{enumerate}
			\item[(i)] If \(H_\psi\leq MH_{\phi_\beta}\), then
			\(H_{\psi\circ U}\leq MH_{\phi_\beta}.\)
			\item[(ii)] If \(mH_{\phi_\beta}\leq H_\psi\), then
			\(mH_{\phi_\beta}\leq H_{\psi\circ U}.\)
		\end{enumerate}
	\end{lemma}
	
	\begin{proof}
		By the chain rule,
		\[
		H_{\psi\circ U}(z)
		=
		U^T H_\psi(Uz)\overline U,
		\qquad z\in\mathbb B_n.
		\]
		Since \(\phi_\beta\circ U=\phi_\beta\), the same formula gives
		\[
		H_{\phi_\beta}(z)
		=
		U^T H_{\phi_\beta}(Uz)\overline U,
		\qquad z\in\mathbb B_n.
		\]
		If \(H_\psi\leq MH_{\phi_\beta}\), then
		\[
		\begin{aligned}
			MH_{\phi_\beta}(z)-H_{\psi\circ U}(z)
			&=
			U^T
			\bigl(
			MH_{\phi_\beta}(Uz)-H_\psi(Uz)
			\bigr)
			\overline U
			\geq0.
		\end{aligned}
		\]
		Hence \(H_{\psi\circ U}\leq MH_{\phi_\beta}\).
		Similarly, if \(mH_{\phi_\beta}\leq H_\psi\), then
		\[
		\begin{aligned}
			H_{\psi\circ U}(z)-mH_{\phi_\beta}(z)
			&=
			U^T
			\bigl(
			H_\psi(Uz)-mH_{\phi_\beta}(Uz)
			\bigr)
			\overline U
			\geq0.
		\end{aligned}
		\]
		Therefore, \(mH_{\phi_\beta}\leq H_{\psi\circ U}\).
	\end{proof}
	
	To describe the geometry of \(H_{\phi_\beta}\), we separate the normal direction from its orthogonal complement. The following projections will be used throughout.
	
	For \(z\neq0\), let \(\mathrm{P}_z\) be the orthogonal projection onto
	\([z]:=\{\lambda z:\lambda\in\mathbb C\},\)
	that is,
	\[
	\mathrm{P}_zw
	=
	\frac{\langle w,z\rangle}{|z|^2}z,
	\qquad
	w\in\mathbb C^n.
	\]
	We use the convention \(\mathrm{P}_0:=\mathrm{I}_n\), and set
	\(\mathrm{Q}_z:=\mathrm{I}_n-\mathrm{P}_z,\)
	so that \(\mathrm{Q}_0=0\).
	
	When \(\xi\in\mathbb C^n\) is regarded as a row vector, we define
	\(\mathrm{P}_z\xi
	:=
	\bigl(\mathrm{P}_z(\xi^T)\bigr)^T,
	\)
	and
	\(
	\mathrm{Q}_z\xi
	:=
	\bigl(\mathrm{Q}_z(\xi^T)\bigr)^T.
	\)
	
	Define
	\(A(z)
	:=
	\bigl(z_j\overline z_k\bigr)_{j,k=1}^n,\)
	\[
	P(z)
	:=
	\begin{cases}
		A(z)/|z|^2,&z\neq0,\\[1ex]
		\mathrm{I}_n,&z=0,
	\end{cases}
	\qquad
	Q(z):=\mathrm{I}_n-P(z).
	\]
	For every \(z\in\mathbb B_n\), \(P(z)\) and \(Q(z)\) are
	complementary orthogonal projections. In particular,
	\[
	P(z)^2=P(z),
	\qquad
	Q(z)^2=Q(z),
	\qquad
	P(z)Q(z)=Q(z)P(z)=0,
	\]
	and
	\[
	\overline{P(z)}=P(z)^T,
	\qquad
	\overline{Q(z)}=Q(z)^T.
	\]
	With the row-vector convention above, we have
	\(\mathrm{P}_z\xi
	=
	\xi\overline{P(z)},
	\)
	and
	\(
	\mathrm{Q}_z\xi
	=
	\xi\overline{Q(z)}.
	\)
	
	The following formulas give the normal--tangential decomposition of
	\(H_{\phi_\beta}\) and its inverse.
	\begin{lemma}
		For every \(z\in\mathbb B_n\), the matrix \(H_{\phi_\beta}(z)\) is positive
		definite and
		\begin{equation}\label{hphi}
			H_{\phi_\beta}(z)
			=
			\frac{\beta(1+\beta|z|^2)}{\delta(z)^{\beta+2}}
			\overline{P(z)}
			+
			\frac{\beta}{\delta(z)^{\beta+1}}
			\overline{Q(z)}.
		\end{equation}
		Moreover,
		\begin{equation}\label{h-inv-phi}
			H_{\phi_\beta}(z)^{-1}
			=
			\frac{\delta(z)^{\beta+2}}
			{\beta(1+\beta|z|^2)}
			\overline{P(z)}
			+
			\frac{\delta(z)^{\beta+1}}{\beta}
			\overline{Q(z)}.
		\end{equation}
	\end{lemma}
	
	\begin{proof}
		A direct calculation gives
		\begin{equation}\label{hphia}
			H_{\phi_\beta}(z)
			=
			\frac{\beta}{\delta(z)^{\beta+1}}\mathrm{I}_n
			+
			\frac{\beta(\beta+1)}{\delta(z)^{\beta+2}}
			\overline{A(z)}.
		\end{equation}
		Since
		\(\overline{A(z)}=|z|^2\overline{P(z)}\)
		and
		\(\mathrm{I}_n=\overline{P(z)}+\overline{Q(z)},\)
		we obtain
		\[
		\begin{aligned}
			H_{\phi_\beta}(z)
			&=
			\left(
			\frac{\beta}{\delta(z)^{\beta+1}}
			+
			\frac{\beta(\beta+1)|z|^2}{\delta(z)^{\beta+2}}
			\right)
			\overline{P(z)}
			+
			\frac{\beta}{\delta(z)^{\beta+1}}
			\overline{Q(z)}\\
			&=
			\frac{\beta(1+\beta|z|^2)}{\delta(z)^{\beta+2}}
			\overline{P(z)}
			+
			\frac{\beta}{\delta(z)^{\beta+1}}
			\overline{Q(z)}.
		\end{aligned}
		\]
		This proves \eqref{hphi}. Since the two coefficients are strictly
		positive and \(\overline{P(z)}\) and \(\overline{Q(z)}\) are
		complementary orthogonal projections, \(H_{\phi_\beta}(z)\) is positive
		definite.
		
		More generally, if \(P\) and \(Q\) are complementary projections and
		\(a,b>0\), then
		\[
		(aP+bQ)^{-1}
		=
		a^{-1}P+b^{-1}Q.
		\]
		Applying this identity to \eqref{hphi} gives \eqref{h-inv-phi}.
	\end{proof}
	
	For \(z\in\mathbb B_n\) and \(\xi\in\mathbb C^n\), define
	\[
	|\xi|_{\phi_\beta,z}^2
	:=
	\xi H_{\phi_\beta}(z)\overline{\xi}^{\,T}.
	\]
	Since \(\overline{P(z)}\) and \(\overline{Q(z)}\) are orthogonal
	projections, \eqref{hphi} gives
	\begin{equation}\label{eq628a}
		|\xi|_{\phi_\beta,z}^2
		=
		\frac{\beta(1+\beta|z|^2)}{\delta(z)^{\beta+2}}
		|\mathrm{P}_z\xi|^2
		+
		\frac{\beta}{\delta(z)^{\beta+1}}
		|\mathrm{Q}_z\xi|^2.
	\end{equation}
	
	\subsection{Nonisotropic neighborhoods}
	The decomposition of \(H_{\phi_\beta}\) suggests different Euclidean scales in the normal and tangential directions. This motivates the following family of nonisotropic neighborhoods. For \(z\in\mathbb B_n\) and \(r>0\), define
	\[
	D_{\phi_\beta}(z,r)
	:=
	\left\{
	w\in\mathbb C^n:
	|\mathrm{P}_z(w-z)|<r\delta(z)^{(\beta+2)/2},
	\quad
	|\mathrm{Q}_z(w-z)|<r\delta(z)^{(\beta+1)/2}
	\right\}.
	\]
	
	These neighborhoods inherit the unitary invariance of the model potential.
	\begin{lemma}\label{uni2}
		If \(U\) is unitary, then
		\[
		UD_{\phi_\beta}(z,r)
		=
		D_{\phi_\beta}(Uz,r)
		\]
		for every \(z\in\mathbb B_n\) and \(r>0\).
	\end{lemma}
	
	\begin{proof}
		For every \(z,w\in\mathbb C^n\), we have
		\(\mathrm{P}_{Uz}=U\mathrm{P}_zU^*,\)
		and
		\(\mathrm{Q}_{Uz}=U\mathrm{Q}_zU^*.\)
		Consequently,
		\[
		\mathrm{P}_{Uz}(Uw-Uz)
		=
		U\mathrm{P}_z(w-z),
		\qquad
		\mathrm{Q}_{Uz}(Uw-Uz)
		=
		U\mathrm{Q}_z(w-z).
		\]
		Since \(U\) preserves the Euclidean norm and
		\(\delta(Uz)=\delta(z),\)
		we have \(w\in D_{\phi_\beta}(z,r)\) if and only if
		\(Uw\in D_{\phi_\beta}(Uz,r)\). Hence
		\(UD_{\phi_\beta}(z,r)=D_{\phi_\beta}(Uz,r).\)
	\end{proof}
	
	\begin{lemma}\label{lem:delta-comparison}
		Let \(0<\rho_0\leq1/5\). Then, for every
		\(z\in\mathbb B_n\),
		\(D_{\phi_\beta}(z,\rho_0)\Subset\mathbb B_n.\)
		Moreover,
		\begin{equation}\label{eq:local-delta-comparison}
			\frac12\delta(z)
			\leq
			\delta(u)
			\leq
			\frac32\delta(z)
		\end{equation}
		for every
		\(u\in\overline{D_{\phi_\beta}(z,\rho_0)}\).
	\end{lemma}
	
	\begin{proof}
		Set \(v:=u-z\). Since
		\(u\in\overline{D_{\phi_\beta}(z,\rho_0)}\), we have
		\[
		|\mathrm{P}_zv|
		\leq
		\rho_0\delta(z)^{(\beta+2)/2},
		\qquad
		|\mathrm{Q}_zv|
		\leq
		\rho_0\delta(z)^{(\beta+1)/2}.
		\]
		Since \(z\in[z]\) and \(\mathrm{Q}_zv\perp z\),
		\(\langle z,v\rangle
		=
		\langle z,\mathrm{P}_zv\rangle,\)
		and therefore
		\(|\langle z,v\rangle|
		\leq
		|z|\,|\mathrm{P}_zv|
		\leq
		|\mathrm{P}_zv|.\)
		Moreover,
		\[
		|v|^2
		=
		|\mathrm{P}_zv|^2+|\mathrm{Q}_zv|^2.
		\]
		It follows that
		\[
		\begin{aligned}
			|\delta(u)-\delta(z)|
			&=
			\left|
			2\operatorname{Re}\langle z,v\rangle+|v|^2
			\right|\\
			&\leq
			2|\mathrm{P}_zv|+|\mathrm{P}_zv|^2+|\mathrm{Q}_zv|^2\\
			&\leq
			2\rho_0\delta(z)^{(\beta+2)/2}
			+
			\rho_0^2\delta(z)^{\beta+2}
			+
			\rho_0^2\delta(z)^{\beta+1}\\
			&\leq
			\bigl(2\rho_0+2\rho_0^2\bigr)\delta(z)\\
			&\leq
			\frac{12}{25}\delta(z)
			<
			\frac12\delta(z),
		\end{aligned}
		\]
		where we used \(\beta>0\), \(0<\delta(z)\leq1\), and
		\(\rho_0\leq1/5\). Hence
		\[
		\frac12\delta(z)
		<
		\delta(u)
		<
		\frac32\delta(z).
		\]
		In particular,
		\[
		\overline{D_{\phi_\beta}(z,\rho_0)}
		\subset
		\left\{
		u\in\mathbb C^n:
		\delta(u)\geq\frac12\delta(z)
		\right\}
		\Subset
		\mathbb B_n.
		\]
		Thus
		\(D_{\phi_\beta}(z,\rho_0)\Subset\mathbb B_n\).
	\end{proof}
	
	\begin{lemma}\label{lem:Dphi-volume}
		Let \(0<\rho_0\leq1/5\). Then
		\[
		|D_{\phi_\beta}(z,t)|
		\asymp
		t^{2n}\delta(z)^{n(\beta+1)+1},
		\qquad
		z\in\mathbb B_n,
		\quad 0<t\leq\rho_0,
		\]
		where the implicit constants depend only on \(n\).
	\end{lemma}
	
	\begin{proof}
		By Lemma \ref{uni2} and the unitary invariance of Lebesgue measure,
		it suffices to consider
		\(z=(z_1,0,\ldots,0).\)
		Suppose first that \(z\neq0\). Writing
		\(w=(w_1,w')\), \(w'\in\mathbb C^{n-1}\),
		we have
		\[
		\mathrm{P}_z(w-z)
		=
		(w_1-z_1,0,\ldots,0),
		\qquad
		\mathrm{Q}_z(w-z)
		=
		(0,w').
		\]
		It follows that
		\[
		D_{\phi_\beta}(z,t)
		=
		\left\{
		(w_1,w')\in\mathbb C\times\mathbb C^{n-1}:
		|w_1-z_1|<t\delta(z)^{(\beta+2)/2},
		\quad
		|w'|<t\delta(z)^{(\beta+1)/2}
		\right\}.
		\]
		When \(n=1\), the variable \(w'\) and the second condition are
		understood to be absent.
		Consequently, \(D_{\phi_\beta}(z,t)\) is the Cartesian product of a disc in
		\(\mathbb C\) of radius \(t\delta(z)^{(\beta+2)/2}\) and a Euclidean ball in
		\(\mathbb C^{n-1}\) of radius \(t\delta(z)^{(\beta+1)/2}\). Therefore
		\[
		\begin{aligned}
			|D_{\phi_\beta}(z,t)|
			=
			c_n
			\bigl(t\delta(z)^{(\beta+2)/2}\bigr)^2
			\bigl(t\delta(z)^{(\beta+1)/2}\bigr)^{2n-2}
			=
			c_n t^{2n}\delta(z)^{n(\beta+1)+1},
		\end{aligned}
		\]
		where \(c_n>0\) depends only on \(n\).
		
		If \(z=0\), then \(\mathrm{P}_0=\mathrm{I}_n\), \(\mathrm{Q}_0=0\), and \(\delta(0)=1\).
		Since 
		\(D_{\phi_\beta}(0,t)=\{w\in\mathbb C^n:|w|<t\}\),
		\[
		|D_{\phi_\beta}(0,t)|
		=
		c_n't^{2n}
		=
		c_n't^{2n}\delta(0)^{n(\beta+1)+1},
		\]
		where \(c_n'>0\) depends only on \(n\). Combining the two cases completes the proof.
	\end{proof}
	
	\subsection{Local comparison of the Hessian norms}
	
	\begin{lemma}\label{lem:H-norm-comparison}
		Fix \(0<\rho_0\leq1/5\). There exists \(C_0\geq1\), depending only
		on \(\beta\) and \(\rho_0\), such that
		\[
		C_0^{-1}|\xi|_{\phi_\beta,z}
		\leq
		|\xi|_{\phi_\beta,u}
		\leq
		C_0|\xi|_{\phi_\beta,z}
		\]
		whenever
		\(z\in\mathbb B_n\),
		\(u\in D_{\phi_\beta}(z,\rho_0)\) and 
		\(\xi\in\mathbb C^n.\)
	\end{lemma}
	
	\begin{proof}
		By unitary invariance, it suffices to assume \(z=(z_1,0,\ldots,0)\). Write
		\(u=(u_1,u')\)
		and
		\(\xi=(\xi_1,\xi')\),
		where \(u',\xi'\in\mathbb C^{n-1}\). Since
		\(u\in D_{\phi_\beta}(z,\rho_0)\), we have
		\[
		|u_1-z_1|
		<
		\rho_0\delta(z)^{(\beta+2)/2},
		\qquad
		|u'|
		<
		\rho_0\delta(z)^{(\beta+1)/2}.
		\]
		Lemma \ref{lem:delta-comparison} also gives
		\begin{equation}\label{eq:H-comparison-delta}
			\delta(u)\asymp\delta(z),
		\end{equation}
		where the implicit constants depend only on \(\rho_0\).
		By \eqref{hphia},
		\[
		|\xi|_{\phi_\beta,u}^2
		=
		\frac{\beta|\xi|^2}{\delta(u)^{\beta+1}}
		+
		\frac{\beta(\beta+1)}{\delta(u)^{\beta+2}}
		\left|
		\xi_1\overline{u_1}
		+
		\sum_{j=2}^n\xi_j\overline{u_j}
		\right|^2.
		\]
		
		We first prove the upper estimate. By the Cauchy--Schwarz inequality,
		\[
		\begin{aligned}
			\left|
			\xi_1\overline{u_1}
			+
			\sum_{j=2}^n\xi_j\overline{u_j}
			\right|^2
			\leq
			2|\xi_1|^2|u_1|^2
			+
			2|\xi'|^2|u'|^2
			\leq
			2|\xi_1|^2
			+
			2\rho_0^2\delta(z)^{\beta+1}|\xi'|^2.
		\end{aligned}
		\]
		Using \eqref{eq:H-comparison-delta}, we obtain
		\[
		\begin{aligned}
			|\xi|_{\phi_\beta,u}^2
			\lesssim
			\frac{|\xi|^2}{\delta(z)^{\beta+1}}
			+
			\frac{|\xi_1|^2}{\delta(z)^{\beta+2}}
			+
			\frac{|\xi'|^2}{\delta(z)}
			\lesssim
			\frac{|\xi_1|^2}{\delta(z)^{\beta+2}}
			+
			\frac{|\xi'|^2}{\delta(z)^{\beta+1}},
		\end{aligned}
		\]
		where the implicit constants depend only on \(\beta\) and \(\rho_0\),
		and the last inequality follows from \(\beta>0\) and
		\(0<\delta(z)\leq1\).
		
		We next prove the reverse estimate. Suppose first that
		\(\delta(z)\geq1/2\). Then
		by \eqref{eq:H-comparison-delta},
		\[
		\begin{aligned}
			|\xi|_{\phi_\beta,u}^2
			\geq
			\frac{\beta|\xi|^2}{\delta(u)^{\beta+1}}
			\gtrsim
			\frac{|\xi_1|^2}{\delta(z)^{\beta+2}}
			+
			\frac{|\xi'|^2}{\delta(z)^{\beta+1}}.
		\end{aligned}
		\]
		Now suppose that \(\delta(z)<1/2\). Since
		\(|z_1|=\sqrt{1-\delta(z)}>1/\sqrt2\),
		we have
		\[
		\begin{aligned}
			|u_1|
			\geq
			|z_1|-|u_1-z_1|
			>
			\frac1{\sqrt2}
			-
			\rho_0\delta(z)^{(\beta+2)/2}
			\geq
			\frac1{\sqrt2}-\rho_0
			>
			\frac12.
		\end{aligned}
		\]
		Set
		\(a:=\xi_1\overline{u_1}\)
		and
		\(b:=\sum_{j=2}^n\xi_j\overline{u_j}.\)
		Using
		\(|a+b|^2\geq \frac12|a|^2-|b|^2\)
		and
		\(|b|^2\leq |\xi'|^2|u'|^2\),
		we obtain
		\[
		\begin{aligned}
			|\xi|_{\phi_\beta,u}^2
			&\geq
			\frac{\beta(|\xi_1|^2+|\xi'|^2)}
			{\delta(u)^{\beta+1}}
			+
			\frac{\beta(\beta+1)|u_1|^2|\xi_1|^2}
			{2\delta(u)^{\beta+2}}
			-
			\frac{\beta(\beta+1)|u'|^2|\xi'|^2}
			{\delta(u)^{\beta+2}}\\
			&=
			\frac{\beta|\xi_1|^2}{\delta(u)^{\beta+1}}
			+
			\frac{\beta(\beta+1)|u_1|^2|\xi_1|^2}
			{2\delta(u)^{\beta+2}}\\
			&\qquad
			+
			\frac{\beta}{\delta(u)^{\beta+1}}
			\left(
			1-(\beta+1)\frac{|u'|^2}{\delta(u)}
			\right)|\xi'|^2.
		\end{aligned}
		\]
		By Lemma \ref{lem:delta-comparison},
		\[
		\frac{|u'|^2}{\delta(u)}
		\leq
		\frac{\rho_0^2\delta(z)^{\beta+1}}
		{\frac12\delta(z)}
		=
		2\rho_0^2\delta(z)^\beta
		<
		2\rho_0^2 2^{-\beta}.
		\]
		Since
		\[
		(\beta+1)2^{-\beta}
		\leq
		\frac32,
		\qquad \beta>0,
		\]
		we obtain
		\[
		1-(\beta+1)\frac{|u'|^2}{\delta(u)}
		>
		1-3\rho_0^2
		\geq
		\frac{22}{25}.
		\]
		Since \(|u_1|>1/2\) and \(\delta(u)\asymp\delta(z)\), it follows that
		\[
		|\xi|_{\phi_\beta,u}^2
		\gtrsim
		\frac{|\xi_1|^2}{\delta(z)^{\beta+2}}
		+
		\frac{|\xi'|^2}{\delta(z)^{\beta+1}}.
		\]
		
		Finally, since \(z=(z_1,0,\ldots,0)\), formula \eqref{eq628a} gives
		\[
		|\xi|_{\phi_\beta,z}^2
		\asymp
		\frac{|\xi_1|^2}{\delta(z)^{\beta+2}}
		+
		\frac{|\xi'|^2}{\delta(z)^{\beta+1}},
		\]
		where the implicit constants depend only on \(\beta\). Here the case
		\(z=0\) follows from the convention \(\mathrm{P}_0=\mathrm{I}_n\) and \(\mathrm{Q}_0=0\).
		Combining the preceding estimates proves the result.
	\end{proof}
	
	We shall also use the dual norm associated with
	\(H_{\phi_\beta}\), which is defined through
	\(H_{\phi_\beta}^{-1}\), particularly in the weighted
	\(\overline\partial\)-estimates below. For a positive-definite Hermitian
	matrix \(H\) and a row vector \(\alpha\in\mathbb C^n\), define
	\[
	|\alpha|_{H,*}^2
	:=
	\alpha H^{-1}\overline{\alpha}^{\,T}.
	\]
	For \(z\in\mathbb B_n\), set
	\[
	|\alpha|_{\phi_\beta,z,*}
	:=
	|\alpha|_{H_{\phi_\beta}(z),*}.
	\]
	If
	\(\omega=\sum_{j=1}^n\omega_j\,d\overline z_j\)
	is a \((0,1)\)-form on \(\mathbb B_n\), define its pointwise dual norm by
	\[
	|\omega|_{\phi_\beta,z,*}
	:=
	\left|
	\bigl(\omega_1(z),\ldots,\omega_n(z)\bigr)
	\right|_{\phi_\beta,z,*}.
	\]
	
	\begin{lemma}\label{lem:dual-norm-comparison}
		Fix \(0<\rho_0\leq1/5\). There exists a constant \(C_1\geq1\),
		depending only on \(\beta\) and \(\rho_0\), such that
		\[
		C_1^{-1}|\alpha|_{\phi_\beta,z,*}
		\leq
		|\alpha|_{\phi_\beta,u,*}
		\leq
		C_1|\alpha|_{\phi_\beta,z,*}
		\]
		whenever
		\(z\in\mathbb B_n,
		u\in D_{\phi_\beta}(z,\rho_0),\)
		and
		\(\alpha\in\mathbb C^n.\)
		In particular, if \(z=(z_1,0,\ldots,0)\), writing
		\(\alpha=(\alpha_1,\alpha')\) with
		\(\alpha'=(\alpha_2,\ldots,\alpha_n)\in\mathbb C^{n-1}\),
		then we have
		\[
		|\alpha|_{\phi_\beta,u,*}^2
		\asymp
		\delta(z)^{\beta+2}|\alpha_1|^2
		+
		\delta(z)^{\beta+1}|\alpha'|^2,
		\]
		where the implicit constants depend only on \(\beta\) and \(\rho_0\).
	\end{lemma}
	
	\begin{proof}
		By unitary invariance, it suffices to assume \(z=(z_1,0,\ldots,0)\). Let \(C_0\geq1\) be the constant in Lemma
		\ref{lem:H-norm-comparison}. Since
		\(u\in D_{\phi_\beta}(z,\rho_0)\),
		that lemma gives
		\[
		C_0^{-1}|\eta|_{\phi_\beta,z}
		\leq
		|\eta|_{\phi_\beta,u}
		\leq
		C_0|\eta|_{\phi_\beta,z},
		\qquad
		\eta\in\mathbb C^n.
		\]
		Squaring these inequalities, we obtain
		\[
		C_0^{-2}
		\eta H_{\phi_\beta}(z)\overline{\eta}^{\,T}
		\leq
		\eta H_{\phi_\beta}(u)\overline{\eta}^{\,T}
		\leq
		C_0^2
		\eta H_{\phi_\beta}(z)\overline{\eta}^{\,T}
		\]
		for every \(\eta\in\mathbb C^n\). Hence, in the sense of
		positive-definite Hermitian matrices,
		\[
		C_0^{-2}H_{\phi_\beta}(z)
		\leq
		H_{\phi_\beta}(u)
		\leq
		C_0^2H_{\phi_\beta}(z).
		\]
		Since inversion reverses the order of positive-definite Hermitian
		matrices, it follows that
		\[
		C_0^{-2}H_{\phi_\beta}(z)^{-1}
		\leq
		H_{\phi_\beta}(u)^{-1}
		\leq
		C_0^2H_{\phi_\beta}(z)^{-1}.
		\]
		Therefore, for every \(\alpha\in\mathbb C^n\),
		\[
		C_0^{-1}|\alpha|_{\phi_\beta,z,*}
		\leq
		|\alpha|_{\phi_\beta,u,*}
		\leq
		C_0|\alpha|_{\phi_\beta,z,*}.
		\]
		
		It remains to describe the dual norm at \(z\). Suppose first that
		\(z\neq0\). Since
		\(z=(z_1,0,\ldots,0)\),
		we have
		\(\mathrm{P}_z\alpha=(\alpha_1,0,\ldots,0)\)
		and
		\(\mathrm{Q}_z\alpha=(0,\alpha').\)
		Thus, by \eqref{h-inv-phi},
		\[
		\begin{aligned}
			|\alpha|_{\phi_\beta,z,*}^2
			&=
			\frac{\delta(z)^{\beta+2}}
			{\beta(1+\beta|z|^2)}|\alpha_1|^2
			+
			\frac{\delta(z)^{\beta+1}}{\beta}|\alpha'|^2\\
			&\asymp
			\delta(z)^{\beta+2}|\alpha_1|^2
			+
			\delta(z)^{\beta+1}|\alpha'|^2.
		\end{aligned}
		\]
		If \(z=0\), then
		\(H_{\phi_\beta}(0)=\beta \mathrm{I}_n\)
		and
		\(\delta(0)=1\). Hence
		\[
		|\alpha|_{\phi_\beta,0,*}^2
		=
		\frac1\beta|\alpha|^2
		\asymp
		\delta(0)^{\beta+2}|\alpha_1|^2
		+
		\delta(0)^{\beta+1}|\alpha'|^2.
		\]
		This completes the proof.
	\end{proof}
	
	The Hessian assumption on \(\psi\) immediately gives corresponding
	comparisons of the model norms and the norms associated with \(H_\psi\).
	
	\begin{lemma}\label{lem:psi-model-norm-comparison}
		Suppose that \(\psi\in C^2(\mathbb B_n)\) is real-valued and
		\(mH_{\phi_\beta}
		\leq
		H_\psi
		\leq
		MH_{\phi_\beta}\)
		for some constants \(m,M>0\). For \(z\in\mathbb B_n\), set
		\[
		|\xi|_{\psi,z}^2
		:=
		\xi H_\psi(z)\overline\xi^{\,T},
		\qquad
		|\alpha|_{\psi,z,*}^2
		:=
		\alpha H_\psi(z)^{-1}\overline\alpha^{\,T}.
		\]
		Then
		\[
		\sqrt m\,|\xi|_{\phi_\beta,z}
		\leq
		|\xi|_{\psi,z}
		\leq
		\sqrt M\,|\xi|_{\phi_\beta,z}
		\]
		and
		\[
		\frac1{\sqrt M}|\alpha|_{\phi_\beta,z,*}
		\leq
		|\alpha|_{\psi,z,*}
		\leq
		\frac1{\sqrt m}|\alpha|_{\phi_\beta,z,*}
		\]
		for every \(z\in\mathbb B_n\) and
		\(\xi,\alpha\in\mathbb C^n\).
	\end{lemma}
	
	\begin{proof}
		The first pair of inequalities follows from
		\(mH_{\phi_\beta}
		\leq
		H_\psi
		\leq
		MH_{\phi_\beta}.\)
		Since inversion reverses the order of positive-definite Hermitian
		matrices, the second pair of inequalities follows.
	\end{proof}
	
	\begin{lemma}\label{ball_size_triangle}
		Let \(0<\rho_0\leq1/5\). There exists a constant \(c_0>0\),
		depending only on \(\beta\) and \(\rho_0\), such that
		\(D_{\phi_\beta}(w,r)
		\subset
		D_{\phi_\beta}(z,c_0r)\)
		whenever
		\(z\in\mathbb B_n,
		0<r\leq\rho_0\)
		and
		\(w\in D_{\phi_\beta}(z,r).\)
	\end{lemma}
	
	\begin{proof}
		By Lemma \ref{uni2}, it suffices to prove the assertion when
		\(z=(z_1,0,\ldots,0).\)
		Indeed, for arbitrary \(z\in\mathbb B_n\), choose a unitary matrix
		\(U\) such that
		\(Uz=(|z|,0,\ldots,0).\)
		Then
		\(Uw\in D_{\phi_\beta}(Uz,r)\),
		and any inclusion
		\(D_{\phi_\beta}(Uw,r)
		\subset
		D_{\phi_\beta}(Uz,c_0r)\)
		implies, after applying \(U^{-1}\) and using Lemma \ref{uni2} again,
		that
		\(D_{\phi_\beta}(w,r)
		\subset
		D_{\phi_\beta}(z,c_0r).\)
		We may therefore assume that
		\(z=(z_1,0,\ldots,0).\)
		
		Let \(y\in D_{\phi_\beta}(w,r)\). By the definition of
		\(D_{\phi_\beta}(w,r)\),
		\[
		|\mathrm{P}_w(y-w)|<r\delta(w)^{(\beta+2)/2},
		\qquad
		|\mathrm{Q}_w(y-w)|<r\delta(w)^{(\beta+1)/2}.
		\]
		Hence, by \eqref{eq628a},
		\[
		\begin{aligned}
			|y-w|_{\phi_\beta,w}^2
			&=
			\frac{\beta(1+\beta|w|^2)}{\delta(w)^{\beta+2}}
			|\mathrm{P}_w(y-w)|^2
			+
			\frac{\beta}{\delta(w)^{\beta+1}}
			|\mathrm{Q}_w(y-w)|^2\\
			&<
			\beta(1+\beta|w|^2)r^2+\beta r^2\\
			&\leq
			\beta(\beta+2)r^2.
		\end{aligned}
		\]
		Similarly, since \(w\in D_{\phi_\beta}(z,r)\),
		\[
		|w-z|_{\phi_\beta,z}^2
		<
		\beta(\beta+2)r^2.
		\]
		Since
		\(w\in D_{\phi_\beta}(z,r)\subset D_{\phi_\beta}(z,\rho_0)\),
		Lemma \ref{lem:H-norm-comparison}, applied with
		\(\xi=y-w\), gives
		\[
		|y-w|_{\phi_\beta,z}
		\leq
		C_0|y-w|_{\phi_\beta,w},
		\]
		where \(C_0\geq1\) depends only on \(\beta\) and \(\rho_0\). Since
		\(H_{\phi_\beta}(z)\) is positive definite,
		\(|\cdot|_{\phi_\beta,z}\) is a norm. Therefore
		\[
		\begin{aligned}
			|y-z|_{\phi_\beta,z}
			&\leq
			|y-w|_{\phi_\beta,z}+|w-z|_{\phi_\beta,z}\\
			&\leq
			C_0|y-w|_{\phi_\beta,w}+|w-z|_{\phi_\beta,z}\\
			&<
			(C_0+1)\sqrt{\beta(\beta+2)}\,r.
		\end{aligned}
		\]
		Set
		\(c_0:=(C_0+1)\sqrt{\beta+2}.\)
		By \eqref{eq628a},
		\[
		\frac{\beta(1+\beta|z|^2)}{\delta(z)^{\beta+2}}
		|\mathrm{P}_z(y-z)|^2
		\leq
		|y-z|_{\phi_\beta,z}^2
		<
		\beta c_0^2r^2.
		\]
		Since \(1+\beta|z|^2\geq1\), it follows that
		\[
		|\mathrm{P}_z(y-z)|
		<
		c_0r\delta(z)^{(\beta+2)/2}.
		\]
		Similarly,
		\[
		\frac{\beta}{\delta(z)^{\beta+1}}
		|\mathrm{Q}_z(y-z)|^2
		\leq
		|y-z|_{\phi_\beta,z}^2
		<
		\beta c_0^2r^2,
		\]
		and hence
		\[
		|\mathrm{Q}_z(y-z)|
		<
		c_0r\delta(z)^{(\beta+1)/2}.
		\]
		Thus
		\(y\in D_{\phi_\beta}(z,c_0r).\)
		Since \(y\in D_{\phi_\beta}(w,r)\) is arbitrary, we conclude that
		\(D_{\phi_\beta}(w,r)
		\subset
		D_{\phi_\beta}(z,c_0r).\)
	\end{proof}
	
	\subsection{Distance induced by the complex Hessian}
	
	For a piecewise \(C^1\) curve
	\(\gamma:[0,1]\to\mathbb B_n\),
	define
	\[
	\ell_{\phi_\beta}(\gamma)
	:=
	\int_0^1
	|\gamma'(t)|_{\phi_\beta,\gamma(t)}\,dt,
	\]
	where \(\gamma'(t)\) is regarded as a row vector. For
	\(z,w\in\mathbb B_n\), let
	\begin{equation}\label{dmertic}
	d_{\phi_\beta}(z,w)
	:=
	\inf_\gamma\ell_{\phi_\beta}(\gamma),
	\end{equation}
	where the infimum is taken over all piecewise \(C^1\) curves joining
	\(z\) to \(w\). For \(z\in\mathbb B_n\) and \(r>0\), set
	\[
	B_{\phi_\beta}(z,r)
	:=
	\{w\in\mathbb B_n:d_{\phi_\beta}(z,w)<r\}.
	\]
	
	The metric inherits the unitary invariance of the model potential.
	Indeed, if \(U\) is unitary and \(\gamma\) is a piecewise \(C^1\) curve,
	then
	\(\ell_{\phi_\beta}(U\circ\gamma)
	=
	\ell_{\phi_\beta}(\gamma).\)
	Consequently,
	\begin{equation}\label{eq:metric-unitary-invariance}
		d_{\phi_\beta}(Uz,Uw)
		=
		d_{\phi_\beta}(z,w),
		\qquad
		UB_{\phi_\beta}(z,r)
		=
		B_{\phi_\beta}(Uz,r).
	\end{equation}
	If
	\(mH_{\phi_\beta}
	\leq
	H_\psi
	\leq
	MH_{\phi_\beta},\)
	we define \(\ell_\psi\), \(d_\psi\), and \(B_\psi(z,r)\) in the same
	way, with \(H_{\phi_\beta}\) replaced by \(H_\psi\). Lemma
	\ref{lem:psi-model-norm-comparison} gives
	\[
	\sqrt m\,\ell_{\phi_\beta}(\gamma)
	\leq
	\ell_\psi(\gamma)
	\leq
	\sqrt M\,\ell_{\phi_\beta}(\gamma)
	\]
	for every piecewise \(C^1\) curve \(\gamma\). Therefore
	\begin{equation}\label{eq:model-psi-distance-comparison}
		\sqrt m\,d_{\phi_\beta}(z,w)
		\leq
		d_\psi(z,w)
		\leq
		\sqrt M\,d_{\phi_\beta}(z,w),
		\qquad
		z,w\in\mathbb B_n,
	\end{equation}
	and hence
	\begin{equation}\label{eq:model-psi-ball-comparison}
		B_{\phi_\beta}\left(z,\frac r{\sqrt M}\right)
		\subset
		B_\psi(z,r)
		\subset
		B_{\phi_\beta}\left(z,\frac r{\sqrt m}\right),
		\qquad
		z\in\mathbb B_n,
		\quad r>0.
	\end{equation}
	
	\begin{lemma}\label{lem:local-ball-cylinder-comparison}
		There exist constants \(r_0>0\) and \(C\geq1\), depending only on
		\(\beta\), such that
		\[
		D_{\phi_\beta}\left(z,\frac rC\right)
		\subset
		B_{\phi_\beta}(z,r)
		\subset
		D_{\phi_\beta}(z,Cr),
		\qquad
		z\in\mathbb B_n,
		\quad 0<r\leq r_0.
		\]
	\end{lemma}
	
	\begin{proof}
		Fix \(\rho_0=1/5\), and let \(C_0\geq1\) be the constant in Lemma
		\ref{lem:H-norm-comparison}. Choose \(C\geq1\) so large that
		\begin{equation}\label{eq:choice-local-ball-C}
			C
			\geq
			2C_0\sqrt{\beta(\beta+2)}
			\qquad\text{and}\qquad
			C
			\geq
			\frac{C_0}{\sqrt\beta}.
		\end{equation}
		Set
		\[
		r_0
		:=
		\min\left\{
		\rho_0,
		\frac{\sqrt\beta\,\rho_0}{2C_0}
		\right\}.
		\]
		By \eqref{eq:metric-unitary-invariance} and Lemma \ref{uni2}, it
		suffices to prove both inclusions when
		\(z=(z_1,0,\ldots,0).\)
		Let
		\(w\in D_{\phi_\beta}(z,r/C)\),
		and consider the line segment
		\[
		\gamma(t):=z+t(w-z),
		\qquad 0\leq t\leq1.
		\]
		Since \(\mathbb B_n\) is convex and
		\[
		\mathrm{P}_z(\gamma(t)-z)=t\mathrm{P}_z(w-z),
		\qquad
		\mathrm{Q}_z(\gamma(t)-z)=t\mathrm{Q}_z(w-z),
		\]
		we have
		\[
		\gamma(t)
		\in
		D_{\phi_\beta}(z,r/C)
		\subset
		D_{\phi_\beta}(z,\rho_0),
		\qquad 0\leq t\leq1.
		\]
		Lemma \ref{lem:H-norm-comparison} gives
		\[
		|w-z|_{\phi_\beta,\gamma(t)}
		\leq
		C_0|w-z|_{\phi_\beta,z},
		\qquad 0\leq t\leq1.
		\]
		Moreover, by \eqref{eq628a},
		\[
		|w-z|_{\phi_\beta,z}
		<
		\sqrt{\beta(\beta+2)}\,\frac rC.
		\]
		Therefore, by \eqref{eq:choice-local-ball-C},
		\[
		\begin{aligned}
			\ell_{\phi_\beta}(\gamma)
			=
			\int_0^1
			|w-z|_{\phi_\beta,\gamma(t)}\,dt
			\leq
			C_0|w-z|_{\phi_\beta,z}
			<
			C_0\sqrt{\beta(\beta+2)}\,\frac rC
			\leq
			\frac r2.
		\end{aligned}
		\]
		Thus
		\(w\in B_{\phi_\beta}(z,r)\),
		and hence
		\[
		D_{\phi_\beta}\left(z,\frac rC\right)
		\subset
		B_{\phi_\beta}(z,r).
		\]
		
		We next prove the reverse inclusion. Let
		\(w\in B_{\phi_\beta}(z,r)\). Choose a piecewise \(C^1\) curve
		\(\gamma:[0,1]\to\mathbb B_n\) joining \(z\) to \(w\) such that
		\(\ell_{\phi_\beta}(\gamma)<r.\)
		We claim that
		\[
		\gamma([0,1])
		\subset
		D_{\phi_\beta}(z,\rho_0).
		\]
		Suppose otherwise. Since \(\gamma(0)=z\), there exists a first
		\(t_0\in(0,1]\) such that
		\(\gamma(t_0)\in\partial D_{\phi_\beta}(z,\rho_0)\). For
		\(0\leq t<t_0\), Lemma \ref{lem:H-norm-comparison} gives
		\[
		|\gamma'(t)|_{\phi_\beta,z}
		\leq
		C_0|\gamma'(t)|_{\phi_\beta,\gamma(t)}.
		\]
		Since \(|\cdot|_{\phi_\beta,z}\) is a norm,
		\[
		\begin{aligned}
			|\gamma(t_0)-z|_{\phi_\beta,z}
			\leq
			\int_0^{t_0}|\gamma'(t)|_{\phi_\beta,z}\,dt
			\leq
			C_0\ell_{\phi_\beta}(\gamma)
			<
			C_0r
			\leq
			\frac{\sqrt\beta\,\rho_0}{2}.
		\end{aligned}
		\]
		On the other hand, since
		\(\gamma(t_0)\in\partial D_{\phi_\beta}(z,\rho_0)\), either
		\[
		|\mathrm{P}_z(\gamma(t_0)-z)|
		=
		\rho_0\delta(z)^{(\beta+2)/2}
		\]
		or
		\[
		|\mathrm{Q}_z(\gamma(t_0)-z)|
		=
		\rho_0\delta(z)^{(\beta+1)/2}.
		\]
		Formula \eqref{eq628a} then gives
		\[
		|\gamma(t_0)-z|_{\phi_\beta,z}
		\geq
		\sqrt\beta\,\rho_0,
		\]
		a contradiction. Thus
		\(\gamma([0,1])\subset D_{\phi_\beta}(z,\rho_0)\).
		Applying Lemma \ref{lem:H-norm-comparison} along the whole curve, we
		obtain
		\[
		\begin{aligned}
			|w-z|_{\phi_\beta,z}
			\leq
			\int_0^1|\gamma'(t)|_{\phi_\beta,z}\,dt
			\leq
			C_0\ell_{\phi_\beta}(\gamma)
			<
			C_0r.
		\end{aligned}
		\]
		By \eqref{eq628a},
		\[
		|\mathrm{P}_z(w-z)|
		<
		\frac{C_0}{\sqrt\beta}
		r\delta(z)^{(\beta+2)/2}
		\leq
		Cr\delta(z)^{(\beta+2)/2},
		\]
		and similarly
		\[
		|\mathrm{Q}_z(w-z)|
		<
		\frac{C_0}{\sqrt\beta}
		r\delta(z)^{(\beta+1)/2}
		\leq
		Cr\delta(z)^{(\beta+1)/2}.
		\]
		Therefore
		\(w\in D_{\phi_\beta}(z,Cr)\),
		and hence
		\(B_{\phi_\beta}(z,r)
		\subset
		D_{\phi_\beta}(z,Cr).\)
	\end{proof}
	
	Set
	\[
	x(z):=\delta(z)^{-\beta/2},
	\qquad
	z\in\mathbb B_n.
	\]
	
	\begin{lemma}\label{lem:radial-x-control}
		For all \(z,w\in\mathbb B_n\),
		\[
		|x(z)-x(w)|
		\leq
		d_{\phi_\beta}(z,w).
		\]
	\end{lemma}
	
	\begin{proof}
		Let \(\gamma:[0,1]\to\mathbb B_n\) be piecewise \(C^1\). Since
		\(x(\gamma(t))=\delta(\gamma(t))^{-\beta/2}\),
		\[
		\frac d{dt}x(\gamma(t))
		=
		\beta
		\delta(\gamma(t))^{-(\beta+2)/2}
		\operatorname{Re}
		\langle\gamma'(t),\gamma(t)\rangle.
		\]
		Moreover,
		\[
		\operatorname{Re}
		\langle\gamma'(t),\gamma(t)\rangle
		=
		\operatorname{Re}
		\langle \mathrm{P}_{\gamma(t)}\gamma'(t),\gamma(t)\rangle.
		\]
		Thus, by \eqref{eq628a},
		\[
		\begin{aligned}
			\left|\frac d{dt}x(\gamma(t))\right|
			&\leq
			\beta
			\frac{|\gamma(t)|}
			{\delta(\gamma(t))^{(\beta+2)/2}}
			|\mathrm{P}_{\gamma(t)}\gamma'(t)|\\
			&\leq
			|\gamma'(t)|_{\phi_\beta,\gamma(t)},
		\end{aligned}
		\]
		where we used
		\[
		\beta|\gamma(t)|
		\leq
		\sqrt{\beta(1+\beta|\gamma(t)|^2)}.
		\]
		Integration along \(\gamma\), followed by taking the infimum over all
		curves joining \(z\) and \(w\), proves the result.
	\end{proof}
	
	\begin{lemma}\label{lem:medium-ball-polycylinder}
		There exist constants \(c_1>0\) and \(C_1>0\), depending only on
		\(\beta\), such that, for every \(z\in\mathbb B_n\) and every
		\(0<R\leq c_1x(z)\), one has
		\[
		B_{\phi_\beta}(z,R)
		\subset
		D_{\phi_\beta}(z,C_1R).
		\]
		Moreover,
		\[
		\delta(w)\asymp\delta(z),
		\qquad
		w\in B_{\phi_\beta}(z,R),
		\]
		where the implicit constants depend only on \(\beta\).
	\end{lemma}
	
	\begin{proof}
		Fix
		\(\rho_0:=1/5.\)
		Let \(r_{\mathrm{loc}}>0\) and \(C_{\mathrm{loc}}\geq1\) be the
		constants in Lemma \ref{lem:local-ball-cylinder-comparison}. Thus
		\[
		B_{\phi_\beta}(z,r)
		\subset
		D_{\phi_\beta}(z,C_{\mathrm{loc}}r),
		\qquad
		z\in\mathbb B_n,\quad
		0<r\leq r_{\mathrm{loc}}.
		\]
		Choose \(X_1>1\), depending only on \(\beta\), sufficiently large
		that
		\[
		\left(\frac2{X_1}\right)^{2/\beta}
		\leq
		\frac34.
		\]
		We first establish the required estimates in the boundary region
		\(x(z)\geq X_1\).
		Choose
		\(0<c_{\mathrm b}\leq 1/4.\)
		Fix \(z\in\mathbb B_n\) with \(x(z)\geq X_1\), let
		\(0<R\leq c_{\mathrm b}x(z)\), and fix
		\(w\in B_{\phi_\beta}(z,R)\). Since
		\(d_{\phi_\beta}(z,w)<R,\)
		there exists a piecewise \(C^1\) curve
		\(\gamma:[0,1]\to\mathbb B_n\) joining \(z\) to \(w\) such that
		\(L:=\ell_{\phi_\beta}(\gamma)<2R.\)
		For every \(t\in[0,1]\), Lemma \ref{lem:radial-x-control}, applied
		to the restriction of \(\gamma\) to \([0,t]\), gives
		\[
		\begin{aligned}
			|x(\gamma(t))-x(z)|
			&\leq
			d_{\phi_\beta}(z,\gamma(t))\\
			&\leq
			\ell_{\phi_\beta}\bigl(\gamma|_{[0,t]}\bigr)\\
			&\leq
			L
			<
			2R
			\leq
			2c_{\mathrm b}x(z).
		\end{aligned}
		\]
		Since \(c_{\mathrm b}\leq1/4\),
		\[
		\frac12x(z)
		\leq
		x(\gamma(t))
		\leq
		\frac32x(z),
		\qquad
		0\leq t\leq1.
		\]
		Recalling that
		\[
		x(\xi)=\delta(\xi)^{-\beta/2},
		\]
		we obtain
		\begin{equation}\label{eq:medium-delta-comparison}
			\left(\frac23\right)^{2/\beta}\delta(z)
			\leq
			\delta(\gamma(t))
			\leq
			2^{2/\beta}\delta(z),
			\qquad
			0\leq t\leq1.
		\end{equation}
		In particular,
		\[
		\delta(\gamma(t))
		=
		x(\gamma(t))^{-2/\beta}
		\leq
		\left(\frac2{x(z)}\right)^{2/\beta}
		\leq
		\left(\frac2{X_1}\right)^{2/\beta}
		\leq
		\frac34.
		\]
		Hence
		\[
		|\gamma(t)|\geq\frac12,
		\qquad
		0\leq t\leq1.
		\]
		Write
		\[
		\gamma(t)=\rho(t)\zeta(t),
		\qquad
		\rho(t):=|\gamma(t)|\geq\frac12,
		\qquad
		|\zeta(t)|=1.
		\]
		The functions \(\rho\) and \(\zeta\) are piecewise \(C^1\).
		At every point where they are differentiable, set
		\[
		\lambda(t)
		:=
		\langle\zeta'(t),\zeta(t)\rangle,
		\qquad
		h(t)
		:=
		\mathrm{Q}_{\zeta(t)}\zeta'(t).
		\]
		Then
		\[
		\zeta'(t)
		=
		\lambda(t)\zeta(t)+h(t),
		\qquad
		h(t)\perp\zeta(t).
		\]
		Since \(|\zeta(t)|=1\),
		\[
		\operatorname{Re}\lambda(t)
		=
		\frac12\frac d{dt}|\zeta(t)|^2
		=
		0.
		\]
		Thus \(\lambda(t)\) is purely imaginary. Moreover,
		\[
		\mathrm{P}_{\gamma(t)}\gamma'(t)
		=
		\bigl(\rho'(t)+\rho(t)\lambda(t)\bigr)\zeta(t),
		\qquad
		\mathrm{Q}_{\gamma(t)}\gamma'(t)
		=
		\rho(t)h(t).
		\]
		Consequently,
		\[
		|\mathrm{P}_{\gamma(t)}\gamma'(t)|^2
		=
		|\rho'(t)|^2+\rho(t)^2|\lambda(t)|^2.
		\]
		By \eqref{eq628a},
		\[
		|\mathrm{P}_{\gamma(t)}\gamma'(t)|
		\leq
		\frac1{\sqrt\beta}
		\delta(\gamma(t))^{(\beta+2)/2}
		|\gamma'(t)|_{\phi_\beta,\gamma(t)}
		\]
		and
		\[
		|\mathrm{Q}_{\gamma(t)}\gamma'(t)|
		\leq
		\frac1{\sqrt\beta}
		\delta(\gamma(t))^{(\beta+1)/2}
		|\gamma'(t)|_{\phi_\beta,\gamma(t)}.
		\]
		Since \(\rho(t)\geq1/2\), we also have
		\[
		|\rho'(t)|
		\leq
		|\mathrm{P}_{\gamma(t)}\gamma'(t)|,
		\]
		\[
		|\lambda(t)|
		\leq
		2|\mathrm{P}_{\gamma(t)}\gamma'(t)|,
		\]
		and
		\[
		|h(t)|
		\leq
		2|\mathrm{Q}_{\gamma(t)}\gamma'(t)|.
		\]
		Using \eqref{eq:medium-delta-comparison} and integrating along
		\(\gamma\), we obtain
		\[
		\begin{aligned}
			S
			:=
			\int_0^1|\rho'(t)|\,dt
			&\lesssim
			L\delta(z)^{(\beta+2)/2},\\
			\Lambda
			:=
			\int_0^1|\lambda(t)|\,dt
			&\lesssim
			L\delta(z)^{(\beta+2)/2},\\
			T
			:=
			\int_0^1|h(t)|\,dt
			&\lesssim
			L\delta(z)^{(\beta+1)/2},
		\end{aligned}
		\]
		where the implicit constants depend only on \(\beta\). In
		particular,
		\[
		\begin{aligned}
			\sup_{0\leq t\leq1}
			|\zeta(t)-\zeta(0)|
			&\leq
			\int_0^1|\zeta'(t)|\,dt\\
			&\leq
			\Lambda+T\\
			&\lesssim
			L\delta(z)^{(\beta+1)/2}.
		\end{aligned}
		\]
		Set
		\(\zeta_0:=\zeta(0).\)
		Since
		\(z=\rho(0)\zeta_0,\)
		we have
		\(\mathrm{P}_z=\mathrm{P}_{\zeta_0}\)
		and
		\(\mathrm{Q}_z=\mathrm{Q}_{\zeta_0}.\)
		Therefore,
		\[
		\begin{aligned}
			|\mathrm{Q}_zw|
			&=
			\rho(1)
			|\mathrm{Q}_{\zeta_0}\zeta(1)|\\
			&=
			\rho(1)
			|\mathrm{Q}_{\zeta_0}
			(\zeta(1)-\zeta_0)|\\
			&\leq
			|\zeta(1)-\zeta_0|\\
			&\lesssim
			L\delta(z)^{(\beta+1)/2}\\
			&\lesssim
			R\delta(z)^{(\beta+1)/2}.
		\end{aligned}
		\]
		
		It remains to estimate the component along the complex line
		\(\mathbb Cz\). Set
		\(b(t):=\langle\zeta(t),\zeta_0\rangle.\)
		Then \(b(0)=1\), and
		\[
		b'(t)
		=
		\lambda(t)b(t)
		+
		\langle h(t),\zeta_0\rangle.
		\]
		Since \(h(t)\perp\zeta(t)\),
		\[
		\langle h(t),\zeta_0\rangle
		=
		\langle h(t),\zeta_0-\zeta(t)\rangle,
		\]
		and hence
		\[
		|\langle h(t),\zeta_0\rangle|
		\leq
		|h(t)|\,|\zeta(t)-\zeta_0|.
		\]
		Since \(|b(t)|\leq1\),
		\[
		\begin{aligned}
			|b(1)-1|
			&\leq
			\int_0^1|\lambda(t)|\,dt
			+
			\int_0^1
			|h(t)|\,|\zeta(t)-\zeta_0|\,dt\\
			&\leq
			\Lambda
			+
			T
			\sup_{0\leq t\leq1}
			|\zeta(t)-\zeta_0|\\
			&\lesssim
			L\delta(z)^{(\beta+2)/2}
			+
			L^2\delta(z)^{\beta+1}.
		\end{aligned}
		\]
		Furthermore,
		\[
		L\delta(z)^{\beta/2}
		<
		2R\delta(z)^{\beta/2}
		\leq
		2c_{\mathrm b},
		\]
		because
		\[
		R\leq c_{\mathrm b}x(z)
		=
		c_{\mathrm b}\delta(z)^{-\beta/2}.
		\]
		Thus
		\[
		L^2\delta(z)^{\beta+1}
		\lesssim
		L\delta(z)^{(\beta+2)/2},
		\]
		and therefore
		\[
		|b(1)-1|
		\lesssim
		L\delta(z)^{(\beta+2)/2}.
		\]
		Since
		\(\mathrm{P}_zw
		=
		\rho(1)b(1)\zeta_0\)
		and
		\(z=\rho(0)\zeta_0,\)
		we obtain
		\[
		\begin{aligned}
			|z-\mathrm{P}_zw|
			&\leq
			|\rho(0)-\rho(1)|
			+
			\rho(1)|1-b(1)|\\
			&\leq
			S+|1-b(1)|\\
			&\lesssim
			L\delta(z)^{(\beta+2)/2}\\
			&\lesssim
			R\delta(z)^{(\beta+2)/2}.
		\end{aligned}
		\]
		Together with the estimate for \(\mathrm{Q}_zw\), this shows that
		there exists a constant \(C_{\mathrm b}>0\), depending only on
		\(\beta\), such that
		\(B_{\phi_\beta}(z,R)
		\subset
		D_{\phi_\beta}(z,C_{\mathrm b}R)\)
		whenever
		\(x(z)\geq X_1\)
		and
		\(0<R\leq c_{\mathrm b}x(z).\)
		Moreover, taking \(t=1\) in
		\eqref{eq:medium-delta-comparison} gives
		\(\delta(w)\asymp\delta(z)\)
		in this case.
		
		We now incorporate the remaining compact region. Choose
		\[
		c_1
		\leq
		\min\left\{
		c_{\mathrm b},
		\frac{r_{\mathrm{loc}}}{X_1},
		\frac{\rho_0}{C_{\mathrm{loc}}X_1}
		\right\},
		\]
		and set
		\(C_1:=\max\{C_{\mathrm b},C_{\mathrm{loc}}\}.\)
		Fix \(z\in\mathbb B_n\) and
		\(0<R\leq c_1x(z).\)
		If \(x(z)\geq X_1\), the boundary-region argument above gives
		\[
		B_{\phi_\beta}(z,R)
		\subset
		D_{\phi_\beta}(z,C_{\mathrm b}R)
		\subset
		D_{\phi_\beta}(z,C_1R),
		\]
		together with
		\(\delta(w)\asymp\delta(z).\)
		If \(x(z)<X_1\), then
		\(R
		\leq
		c_1x(z)
		<
		c_1X_1
		\leq
		r_{\mathrm{loc}}.\)
		Hence Lemma \ref{lem:local-ball-cylinder-comparison} gives
		\[
		B_{\phi_\beta}(z,R)
		\subset
		D_{\phi_\beta}(z,C_{\mathrm{loc}}R)
		\subset
		D_{\phi_\beta}(z,C_1R).
		\]
		Moreover,
		\(C_{\mathrm{loc}}R
		<
		C_{\mathrm{loc}}c_1X_1
		\leq
		\rho_0.\)
		Thus, for
		\(w\in B_{\phi_\beta}(z,R)\), we have
		\(w\in D_{\phi_\beta}(z,\rho_0),\)
		and Lemma \ref{lem:delta-comparison} yields
		\(\frac12\delta(z)
		\leq
		\delta(w)
		\leq
		\frac32\delta(z).\)
		This completes the proof.
	\end{proof}
	
	\subsection{Lattices and the finite multiplicity property}
	
	We say that $\{a_j\}\subset \mathbb B_n$ is an $r$-lattice if
	\begin{enumerate}
		\item[(1)]
		\(
		\mathbb B_n
		=
		\displaystyle\bigcup_j B_{\phi_\beta}(a_j,r);
		\)
		\item[(2)]
		\(
		B_{\phi_\beta}(a_j,r/4)
		\cap
		B_{\phi_\beta}(a_k,r/4)
		=
		\emptyset
		\)
		whenever \(j\neq k\).
	\end{enumerate}
	
	By a standard argument, such a lattice exists for every $r>0$; see, for example, \cite[Lemma 7.3]{MR3010276}
	and \cite[Theorem 2.23]{MR2115155}.
	
	We first record two consequences of the local geometry. There exists
	\(r_0>0\) such that, for every \(z\in\mathbb B_n\) and
	\(0<s\leq r_0\),
	\begin{equation}\label{eq:metric-ball-volume-atomic}
		|B_{\phi_\beta}(z,s)|
		\asymp
		s^{2n}\delta(z)^{n(\beta+1)+1}.
	\end{equation}
	Moreover, if \(d_{\phi_\beta}(z,w)\leq r_0\), then
	\begin{equation}\label{eq:delta-comparison-atomic}
		\delta(z)\asymp\delta(w).
	\end{equation}
	Indeed, both statements follow from Lemma
	\ref{lem:local-ball-cylinder-comparison}, Lemma
	\ref{lem:Dphi-volume}, and Lemma \ref{lem:delta-comparison}.
	
	\begin{lemma}\label{lem:lattice-finite-overlap}
		There exists \(R_0>0\) with the following property. Let
		\(0<r<R_0/4\), and let \(\{a_j\}\) be an \(r\)-lattice. For every
		fixed \(0<R\leq R_0\),
		\[
		\sum_j\chi_{B_{\phi_\beta}(a_j,R)}(z)
		\lesssim
		r^{-2n},
		\qquad
		z\in\mathbb B_n.
		\]
		The implicit constant may depend on \(R\), but is independent of
		\(z\) and of the lattice.
	\end{lemma}
	
	\begin{proof}
		Choose \(R_0>0\) sufficiently small that the local metric-ball
		volume estimate and the local \(\delta\)-comparison are valid for
		all radii not exceeding \(2R_0\).
		Fix \(z\in\mathbb B_n\), and let
		\[
		J_z:=\{j:z\in B_{\phi_\beta}(a_j,R)\}.
		\]
		If \(j\in J_z\), then
		\(B_{\phi_\beta}(a_j,r/4)
		\subset
		B_{\phi_\beta}(z,R+r/4).\)
		The balls \(B_{\phi_\beta}(a_j,r/4)\), \(j\in J_z\), are pairwise
		disjoint. Also, by \eqref{eq:delta-comparison-atomic},
		\(\delta(a_j)\asymp\delta(z)\)
		for
		\(j\in J_z.\)
		Using \eqref{eq:metric-ball-volume-atomic}, we obtain
		\[
		\begin{aligned}
			|J_z|r^{2n}\delta(z)^{n(\beta+1)+1}
			\lesssim
			\sum_{j\in J_z}
			|B_{\phi_\beta}(a_j,r/4)|
			\leq
			|B_{\phi_\beta}(z,R+r/4)|
			\lesssim
			\delta(z)^{n(\beta+1)+1}.
		\end{aligned}
		\]
		Therefore
		\(|J_z|\lesssim r^{-2n}.\)
	\end{proof}

	\section{Weighted submean-value and gradient estimates}\label{sec:weighted-submean-gradient}
	
	This section proves two local estimates for holomorphic functions.
	
	\subsection{A weighted submean-value inequality}
	
	\begin{lemma}\label{lem:A}
		Let \(\psi\in C^2(\mathbb B_n)\) be real-valued and
		plurisubharmonic, and assume that
		\(H_\psi\leq MH_{\phi_\beta}\)
		for some \(M>0\). Fix \(0<\rho_0\leq1/5\), and let
		\(0<r\leq \rho_0/n.\)
		Then there exists a constant \(C>0\), depending only on
		\(\beta,M,r,n\), and \(\rho_0\), such that, for every
		\(z\in\mathbb B_n\), there exists
		\(\mathcal F_z\in H(D_{\phi_\beta}(z,r))\)
		satisfying \(\mathcal F_z(z)=0\) and
		\begin{equation}\label{eq:lemA}
			\left\|
			\psi-\psi(z)-\operatorname{Re}\mathcal F_z
			\right\|_{L^\infty(D_{\phi_\beta}(z,r))}
			\leq C.
		\end{equation}
	\end{lemma}
	
	\begin{proof}
		We first assume that
		\(z=(z_1,0,\ldots,0).\)
		For \(t>0\), define
		\[
		\mathcal P_{\phi_\beta}(z,t)
		:=
		\left\{
		w=(w_1,\ldots,w_n)\in\mathbb B_n:
		|w_1-z_1|<ts_1(z),
		\quad
		|w_j|<ts_j(z),\quad 2\leq j\leq n
		\right\}.
		\]
		When \(n=1\), the conditions involving \(w_j\), \(2\leq j\leq n\),
		are understood to be absent.
		Since
		\(D_{\phi_\beta}(z,r)\subset\mathcal P_{\phi_\beta}(z,r),\)
		it is enough to construct \(\mathcal F_z\) on
		\(\mathcal P_{\phi_\beta}(z,r)\).
		Set
		\(R:=r\sqrt n.\)
		We claim that
		\begin{equation}\label{eq:Pphi-in-Dphi}
			\mathcal P_{\phi_\beta}(z,R)
			\subset
			D_{\phi_\beta}(z,rn).
		\end{equation}
		Suppose first that \(z\neq0\). If
		\(w\in\mathcal P_{\phi_\beta}(z,R)\), then
		\[
		|\mathrm{P}_z(w-z)|
		=
		|w_1-z_1|
		<
		R\delta(z)^{(\beta+2)/2}
		\leq
		rn\delta(z)^{(\beta+2)/2}.
		\]
		Moreover,
		\[
		\begin{aligned}
			|\mathrm{Q}_z(w-z)|
			<
			\sqrt{n-1}\,R\delta(z)^{(\beta+1)/2}
			\leq
			rn\delta(z)^{(\beta+1)/2}.
		\end{aligned}
		\]
		Thus \(w\in D_{\phi_\beta}(z,rn)\).
		If \(z=0\), then \(\mathrm{P}_0=\mathrm{I}_n\), \(\mathrm{Q}_0=0\), and
		\(s_j(0)=1\) for every \(j\). Hence
		\(|w|<\sqrt n\,R=rn,\)
		so again \(w\in D_{\phi_\beta}(0,rn)\). This proves
		\eqref{eq:Pphi-in-Dphi}.
		
		Since
		\(rn\leq\rho_0,\)
		we have
		\[
		\mathcal P_{\phi_\beta}(z,R)
		\subset
		D_{\phi_\beta}(z,rn)
		\subset
		D_{\phi_\beta}(z,\rho_0).
		\]
		Lemma \ref{lem:delta-comparison} therefore gives
		\begin{equation}\label{eq:lemA-delta}
			\delta(w)\asymp\delta(z),
			\qquad
			w\in\mathcal P_{\phi_\beta}(z,R),
		\end{equation}
		where the implicit constants depend only on \(\rho_0\).
		For \(w\in\mathcal P_{\phi_\beta}(z,R)\), set
		\[
		g_{jk}(w)
		:=
		\frac{\partial^2\psi}
		{\partial z_j\partial\overline z_k}(w)
		s_j(z)s_k(z),
		\qquad
		1\leq j,k\leq n.
		\]
		Since
		\(0\leq H_\psi\leq MH_{\phi_\beta},\)
		we have
		\[
		0
		\leq
		\frac{\partial^2\psi}
		{\partial z_j\partial\overline z_j}(w)
		\leq
		M\frac{\partial^2\phi_\beta}
		{\partial z_j\partial\overline z_j}(w)=
		M\beta
		\left(
		\frac1{\delta(w)^{\beta+1}}
		+
		\frac{(\beta+1)|w_j|^2}{\delta(w)^{\beta+2}}
		\right).
		\]
		Using
		\(s_1(z)^2=\delta(z)^{\beta+2},\)
		\(|w_1|\leq1,\)
		and \eqref{eq:lemA-delta}, we obtain
		\[
		\begin{aligned}
			0\leq g_{11}(w)
			&\leq
			M\beta\delta(z)^{\beta+2}
			\left(
			\frac1{\delta(w)^{\beta+1}}
			+
			\frac{(\beta+1)|w_1|^2}{\delta(w)^{\beta+2}}
			\right)\\
			&\lesssim
			M\beta\bigl(\delta(z)+\beta+1\bigr)
			\lesssim M.
		\end{aligned}
		\]
		For \(2\leq j\leq n\), using
		\(s_j(z)^2=\delta(z)^{\beta+1},\)
		and
		\(|w_j|<R\delta(z)^{(\beta+1)/2},\)
		we similarly obtain
		\[
		\begin{aligned}
			0\leq g_{jj}(w)
			&\leq
			M\beta\delta(z)^{\beta+1}
			\left(
			\frac1{\delta(w)^{\beta+1}}
			+
			\frac{(\beta+1)|w_j|^2}{\delta(w)^{\beta+2}}
			\right)\\
			&\lesssim
			M\beta
			\bigl(1+(\beta+1)R^2\delta(z)^\beta\bigr)
			\lesssim M.
		\end{aligned}
		\]
		Consequently,
		\begin{equation}\label{eq:lemA-diagonal}
			0\leq g_{jj}(w)\leq C,
			\qquad
			w\in\mathcal P_{\phi_\beta}(z,R),
			\quad
			1\leq j\leq n.
		\end{equation}
		Let
		\(S_z:=\operatorname{diag}\bigl(s_1(z),\ldots,s_n(z)\bigr).\)
		Then
		\((g_{jk}(w))=S_zH_\psi(w)S_z.\)
		Since \(H_\psi(w)\) is positive semidefinite, so is
		\((g_{jk}(w))\). Therefore
		\[
		|g_{jk}(w)|^2
		\leq
		g_{jj}(w)g_{kk}(w).
		\]
		Together with \eqref{eq:lemA-diagonal}, this gives
		\begin{equation}\label{eq:lemA-scaled-Hessian}
			\left|
			\frac{\partial^2\psi}
			{\partial z_j\partial\overline z_k}(w)
			s_j(z)s_k(z)
			\right|
			\leq C,
			\qquad
			w\in\mathcal P_{\phi_\beta}(z,R),
			\quad
			1\leq j,k\leq n.
		\end{equation}
		
		Define the affine map
		\[
		T_z(\xi)
		:=
		z+\bigl(
		s_1(z)\xi_1,\ldots,s_n(z)\xi_n
		\bigr),
		\qquad
		\xi\in\mathbb C^n.
		\]
		Since \(s_j(z)>0\) for every \(j\), the map \(T_z\) is an affine
		bijection of \(\mathbb C^n\). If
		\(T_z(\xi)\in\mathcal P_{\phi_\beta}(z,r),\)
		then
		\(|\xi_j|<r,\)
		for
		\(1\leq j\leq n.\)
		Hence
		\(|\xi|<r\sqrt n=R,\)
		and therefore
		\begin{equation}\label{eq:lemA-preimage-small}
			T_z^{-1}\bigl(\mathcal P_{\phi_\beta}(z,r)\bigr)
			\subset
			\mathbb B(0,R).
		\end{equation}
		We next show that \(T_z\) maps a neighborhood of
		\(\overline{\mathbb B(0,R)}\) into \(\mathbb B_n\).
		Let \(|\xi|\leq R\) and set
		\(v:=T_z(\xi)-z.\)
		Writing
		\(\xi'=(\xi_2,\ldots,\xi_n)\), we have
		\(|v_1|
		\leq
		R\delta(z)^{(\beta+2)/2}\)
		and
		\(|v'|^2
		=
		\delta(z)^{\beta+1}|\xi'|^2
		\leq
		R^2\delta(z)^{\beta+1}.\)
		Consequently,
		\(T_z\bigl(\overline{\mathbb B(0,R)}\bigr)
		\subset
		\overline{D_{\phi_\beta}(z,R)}.\)
		Since
		\[
		R=r\sqrt n
		\leq
		\frac{\rho_0}{\sqrt n}
		\leq
		\rho_0,
		\]
		Lemma~\ref{lem:delta-comparison}, applied to
		\(\overline{D_{\phi_\beta}(z,\rho_0)}\), gives
		\[
		\delta\bigl(T_z(\xi)\bigr)
		\geq
		\frac12\delta(z),
		\qquad
		|\xi|\leq R.
		\]
		Hence
		\(T_z\bigl(\overline{\mathbb B(0,R)}\bigr)
		\Subset
		\mathbb B_n,\)
		or equivalently,
		\(\overline{\mathbb B(0,R)}
		\Subset
		T_z^{-1}(\mathbb B_n).\)
		In addition, if \(|\xi|<R\), then \(|\xi_j|<R\) for every \(j\);
		hence
		\(T_z(\xi)\in\mathcal P_{\phi_\beta}(z,R).\)
		Thus
		\begin{equation}\label{eq:lemA-ball-in-preimage}
			\mathbb B(0,R)
			\subset
			T_z^{-1}\bigl(\mathcal P_{\phi_\beta}(z,R)\bigr).
		\end{equation}
		
		Set
		\(\psi_z:=\psi\circ T_z.\)
		The chain rule gives
		\[
		\frac{\partial^2\psi_z}
		{\partial\xi_j\partial\overline\xi_k}(\xi)
		=
		s_j(z)s_k(z)
		\frac{\partial^2\psi}
		{\partial z_j\partial\overline z_k}
		\bigl(T_z(\xi)\bigr).
		\]
		Hence, by \eqref{eq:lemA-scaled-Hessian} and
		\eqref{eq:lemA-ball-in-preimage},
		\[
		\max_{1\leq j,k\leq n}
		\left\|
		\frac{\partial^2\psi_z}
		{\partial\xi_j\partial\overline\xi_k}
		\right\|_{L^\infty(\mathbb B(0,R))}
		\leq C.
		\]
		Let
		\(\omega_z:=\mathrm i\partial\bar\partial\psi_z.\)
		The form \(\omega_z\) is positive and has continuous coefficients
		on a neighborhood of \(\overline{\mathbb B(0,R)}\). Then
		\[
		\|\omega_z\|_{L^\infty(\mathbb B(0,R))}
		:=
		\max_{1\leq j,k\leq n}
		\left\|
		\frac{\partial^2\psi_z}
		{\partial\xi_j\partial\overline\xi_k}
		\right\|_{L^\infty(\mathbb B(0,R))}
		\leq C.
		\]
		Moreover,
		\(d\omega_z=0\)
		in the sense of distributions. Since \(\mathbb B(0,R)\) is smooth, strictly pseudoconvex, and
		star-shaped, \cite[Lemma~3]{MR1656004} gives a bounded
		plurisubharmonic function \(\Psi_z\) on \(\mathbb B(0,R)\) such
		that
		\[
		\mathrm i\partial\bar\partial\Psi_z
		=
		\omega_z
		=
		\mathrm i\partial\bar\partial\psi_z
		\]
		in the sense of distributions, and
		\[
		\|\Psi_z\|_{L^\infty(\mathbb B(0,R))}
		\leq
		C_{n,R}
		\|\omega_z\|_{L^\infty(\mathbb B(0,R))}
		\leq C.
		\]
		Standard local elliptic regularity shows that \(\Psi_z\) has a
		continuous representative. We always choose this representative below. Since
		\(R=r\sqrt n\)
		depends only on \(r\) and \(n\), the preceding constant is
		independent of \(z\).
		For \(w\in\mathcal P_{\phi_\beta}(z,r)\), define
		\[
		\eta_z(w)
		:=
		\Psi_z\bigl(T_z^{-1}(w)\bigr)-\Psi_z(0).
		\]
		By \eqref{eq:lemA-preimage-small},
		\(\eta_z\) is well defined on \(\mathcal P_{\phi_\beta}(z,r)\), and
		\[
		\|\eta_z\|_{L^\infty(\mathcal P_{\phi_\beta}(z,r))}
		\leq
		2\|\Psi_z\|_{L^\infty(\mathbb B(0,R))}
		\leq C.
		\]
		Furthermore,
		\(\mathrm i\partial\bar\partial\eta_z
		=\mathrm i\partial\bar\partial\psi\)
		in the sense of distributions on
		\(\mathcal P_{\phi_\beta}(z,r)\).
		
		Set
		\(h_z:=\psi-\psi(z)-\eta_z.\)
		Then
		\(\partial\bar\partial h_z=0\)
		in the sense of distributions. In particular, \(h_z\) is
		distributionally harmonic. By Weyl's lemma, \(h_z\) is smooth and
		pluriharmonic on \(\mathcal P_{\phi_\beta}(z,r)\).
		The domain \(\mathcal P_{\phi_\beta}(z,r)\) is convex, being the
		intersection of \(\mathbb B_n\) with a product of discs, and hence
		it is simply connected. Therefore there exists
		\(\mathcal F_z\in H(\mathcal P_{\phi_\beta}(z,r))\)
		such that
		\(h_z=\operatorname{Re}\mathcal F_z.\)
		Since
		\(\eta_z(z)=0,\)
		we have \(h_z(z)=0\), and hence \(\mathcal F_z(z)\) is purely imaginary.
		Replacing \(\mathcal F_z\) by
		\(\mathcal F_z-\mathcal F_z(z),\)
		we may assume that
		\(\mathcal F_z(z)=0\)
		without changing its real part. It follows that
		\[
		\begin{aligned}
			\left\|
			\psi-\psi(z)-\operatorname{Re}\mathcal F_z
			\right\|_{L^\infty(\mathcal P_{\phi_\beta}(z,r))}
			=
			\|\eta_z\|_{L^\infty(\mathcal P_{\phi_\beta}(z,r))}
			\leq C.
		\end{aligned}
		\]
		Restricting \(\mathcal F_z\) to \(D_{\phi_\beta}(z,r)\) proves the result
		when \(z\) lies on the first coordinate axis.
		
		Now let \(z\in\mathbb B_n\) be arbitrary. Choose a unitary matrix
		\(U\) such that
		\(Uz=(|z|,0,\ldots,0),\)
		and set
		\(\widetilde\psi:=\psi\circ U^{-1}.\)
		By Lemma \ref{uni1},
		\(0\leq H_{\widetilde\psi}\leq MH_{\phi_\beta}.\)
		Applying the first-coordinate-axis case to \(\widetilde\psi\) at
		\(Uz\), we obtain
		\(\widetilde{\mathcal F}_{Uz}\in H(D_{\phi_\beta}(Uz,r))\)
		such that
		\(\widetilde{\mathcal F}_{Uz}(Uz)=0\)
		and
		\[
		\left\|
		\widetilde\psi-\widetilde\psi(Uz)
		-\operatorname{Re}\widetilde{\mathcal F}_{Uz}
		\right\|_{L^\infty(D_{\phi_\beta}(Uz,r))}
		\leq C.
		\]
		Define
		\(\mathcal F_z:=\widetilde{\mathcal F}_{Uz}\circ U.\)
		By Lemma \ref{uni2},
		\(U(D_{\phi_\beta}(z,r))=D_{\phi_\beta}(Uz,r),\)
		so
		\(\mathcal F_z\in H(D_{\phi_\beta}(z,r))\)
		and
		\(\mathcal F_z(z)=\widetilde{\mathcal F}_{Uz}(Uz)=0.\)
		Finally, for \(w\in D_{\phi_\beta}(z,r)\),
		\[
		\begin{aligned}
			\psi(w)-\psi(z)-\operatorname{Re}\mathcal F_z(w)
			&=
			\widetilde\psi(Uw)-\widetilde\psi(Uz)
			-\operatorname{Re}\widetilde{\mathcal F}_{Uz}(Uw).
		\end{aligned}
		\]
		Since \(Uw\in D_{\phi_\beta}(Uz,r)\), the desired estimate
		\eqref{eq:lemA} follows.
	\end{proof}
	
	\begin{proposition}\label{bi}
		Let \(0<p<\infty\), and let
		\(\psi\in C^2(\mathbb B_n)\) be real-valued and plurisubharmonic.
		Assume that
		\(H_\psi\leq MH_{\phi_\beta}\)
		for some \(M>0\). Fix \(0<\rho_0\leq1/5\), and let
		\(0<r\leq \rho_0/n.\)
		Then there exists a constant \(C>0\), depending only on
		\(\beta,M,p,r,n\), and \(\rho_0\), such that
		\begin{equation}\label{eq:weighted-submean}
			|f(z)e^{-\psi(z)}|^p
			\leq
			\frac{C}{|D_{\phi_\beta}(z,r)|}
			\int_{D_{\phi_\beta}(z,r)}
			|f(\zeta)e^{-\psi(\zeta)}|^p\,dV(\zeta)
		\end{equation}
		for every \(f\in H(\mathbb B_n)\) and every
		\(z\in\mathbb B_n\).
	\end{proposition}
	
	\begin{proof}
		We first prove the result when
		\(z=(z_1,0,\ldots,0).\)
		Suppose first that \(z\neq0\). Writing
		\(w=(w_1,w'),\)
		with
		\(w'=(w_2,\ldots,w_n)\in\mathbb C^{n-1},\)
		as in the proof of Lemma \ref{lem:Dphi-volume}, we have
		\begin{equation}\label{eq:Dphi-product}
			D_{\phi_\beta}(z,r)
			=
			\left\{
			(w_1,w')\in\mathbb C\times\mathbb C^{n-1}:
			|w_1-z_1|<r\delta(z)^{(\beta+2)/2},
			\quad
			|w'|<r\delta(z)^{(\beta+1)/2}
			\right\}.
		\end{equation}
		When \(n=1\), the variable \(w'\) and the second condition are
		understood to be absent.
		Let \(\mathcal F_z\) be the function given by Lemma \ref{lem:A}, and let
		\(C_A>0\) be the corresponding constant. Set
		\(g:=fe^{-\mathcal F_z}.\)
		Then \(g\in H(D_{\phi_\beta}(z,r))\), and, since \(\mathcal F_z(z)=0\),
		\(g(z)=f(z).\)
		For every \(p>0\), the function \(|g|^p\) is
		plurisubharmonic. Applying the sub-mean value inequality first in
		the \(w'\)-variable and then in the \(w_1\)-variable gives
		\[
		\begin{aligned}
			|f(z)|^p
			=
			|g(z)|^p
			&\leq
			\frac1{|D_{\phi_\beta}(z,r)|}
			\int_{D_{\phi_\beta}(z,r)}
			|g(\zeta)|^p\,dV(\zeta)\\
			&=
			\frac1{|D_{\phi_\beta}(z,r)|}
			\int_{D_{\phi_\beta}(z,r)}
			|f(\zeta)|^p
			e^{-p\operatorname{Re}\mathcal F_z(\zeta)}
			\,dV(\zeta).
		\end{aligned}
		\]
		By \eqref{eq:lemA},
		\(\operatorname{Re}\mathcal F_z(\zeta)
		\geq
		\psi(\zeta)-\psi(z)-C_A,\)
		for
		\(\zeta\in D_{\phi_\beta}(z,r).\)
		Consequently,
		\[
		|f(z)e^{-\psi(z)}|^p
		\leq
		\frac{e^{pC_A}}{|D_{\phi_\beta}(z,r)|}
		\int_{D_{\phi_\beta}(z,r)}
		|f(\zeta)e^{-\psi(\zeta)}|^p\,dV(\zeta).
		\]
		
		We next consider \(z=0\). In this case,
		\(D_{\phi_\beta}(0,r)=\mathbb B(0,r).\)
		Let \(\mathcal F_0\) be the function supplied by Lemma \ref{lem:A}, and set
		\(g:=fe^{-\mathcal F_0}.\)
		Then \(g\in H(\mathbb B(0,r))\) and \(g(0)=f(0)\). Since
		\(|g|^p\) is plurisubharmonic, the sub-mean value inequality on the
		Euclidean ball gives
		\[
		\begin{aligned}
			|f(0)|^p
			=
			|g(0)|^p
			&\leq
			\frac1{|D_{\phi_\beta}(0,r)|}
			\int_{D_{\phi_\beta}(0,r)}
			|g(\zeta)|^p\,dV(\zeta)\\
			&=
			\frac1{|D_{\phi_\beta}(0,r)|}
			\int_{D_{\phi_\beta}(0,r)}
			|f(\zeta)|^p
			e^{-p\operatorname{Re}\mathcal F_0(\zeta)}
			\,dV(\zeta).
		\end{aligned}
		\]
		Using \eqref{eq:lemA} as above yields
		\[
		|f(0)e^{-\psi(0)}|^p
		\leq
		\frac{e^{pC_A}}{|D_{\phi_\beta}(0,r)|}
		\int_{D_{\phi_\beta}(0,r)}
		|f(\zeta)e^{-\psi(\zeta)}|^p\,dV(\zeta).
		\]
		This proves \eqref{eq:weighted-submean} for points on the first
		coordinate axis.
		
		Now let \(z\in\mathbb B_n\) be arbitrary. Choose a unitary matrix
		\(U\) such that
		\(Uz=(|z|,0,\ldots,0),\)
		and set
		\[
		\widetilde f
		:=
		f\circ U^{-1},
		\qquad
		\widetilde\psi
		:=
		\psi\circ U^{-1}.
		\]
		Then \(\widetilde f\in H(\mathbb B_n)\). By Lemma \ref{uni1},
		\(0\leq H_{\widetilde\psi}\leq MH_{\phi_\beta}.\)
		Applying the first-coordinate-axis case to
		\(\widetilde f\) and \(\widetilde\psi\) at \(Uz\), we obtain
		\[
		\begin{aligned}
			|f(z)e^{-\psi(z)}|^p
			=
			|\widetilde f(Uz)e^{-\widetilde\psi(Uz)}|^p
			\leq
			\frac{C}{|D_{\phi_\beta}(Uz,r)|}
			\int_{D_{\phi_\beta}(Uz,r)}
			|\widetilde f(\eta)e^{-\widetilde\psi(\eta)}|^p
			\,dV(\eta).
		\end{aligned}
		\]
		Lemma \ref{uni2} gives
		\(D_{\phi_\beta}(Uz,r)=U(D_{\phi_\beta}(z,r)).\)
		In particular, the unitary invariance of Lebesgue measure implies
		\(|D_{\phi_\beta}(Uz,r)|=|D_{\phi_\beta}(z,r)|.\)
		Making the change of variables
		\(\eta=U\zeta\)
		in the preceding integral, we obtain
		\[
		\begin{aligned}
			\int_{D_{\phi_\beta}(Uz,r)}
			|\widetilde f(\eta)e^{-\widetilde\psi(\eta)}|^p
			\,dV(\eta)
			=
			\int_{D_{\phi_\beta}(z,r)}
			|f(\zeta)e^{-\psi(\zeta)}|^p
			\,dV(\zeta).
		\end{aligned}
		\]
		Therefore \eqref{eq:weighted-submean} holds for every
		\(z\in\mathbb B_n\).
	\end{proof}
	The estimate in Proposition~\ref{bi} is local: for each
	\(z\in\mathbb B_n\), it remains valid, with the same constant,
	for every \(f\in H(D_{\phi_\beta}(z,r))\).
	Indeed, the proof uses only the holomorphicity of \(f\) on
	\(D_{\phi_\beta}(z,r)\), together with the local holomorphic
	function \(\mathcal F_z\) supplied by Lemma~\ref{lem:A}.
	
	\subsection{A weighted gradient estimate}
	
	For \(\zeta=x+\mathrm iy\), define
	\[
	\partial_\zeta
	:=
	\frac12
	\left(
	\frac{\partial}{\partial x}
	-\mathrm i\frac{\partial}{\partial y}
	\right),
	\qquad
	\bar\partial_\zeta
	:=
	\frac12
	\left(
	\frac{\partial}{\partial x}
	+\mathrm i\frac{\partial}{\partial y}
	\right).
	\]
	Then
	\[
	\Delta_\zeta
	:=
	\frac{\partial^2}{\partial x^2}
	+
	\frac{\partial^2}{\partial y^2}
	=
	4\partial_\zeta\bar\partial_\zeta.
	\]
	We shall use the standard logarithmic-potential identity
	\[
	\Delta p_\mu
	=
	2\pi\mu
	\]
	in the sense of distributions, where
	\[
	p_\mu(\zeta)
	:=
	\int_{\mathbb C}
	\log|\zeta-\eta|\,d\mu(\eta)
	\]
	and \(\mu\) is a finite compactly supported positive Borel measure
	on \(\mathbb C\); see
	\cite[Theorem~3.7.4]{MR1334766}.
	
	\begin{lemma}\label{lem:slice-harmonic-approximation}
		Fix \(0<\rho_0\leq1/5\). Let
		\(w=(w_1,0,\ldots,0)\in\mathbb B_n, 0<r\leq\rho_0,\)
		and let \(1\leq j\leq n\). Define
		\[
		c_j
		:=
		\begin{cases}
			w_1,&j=1,\\
			0,&2\leq j\leq n,
		\end{cases}
		\qquad
		\iota_j(\zeta)
		:=
		\begin{cases}
			\zeta\mathrm e_1,&j=1,\\
			w+\zeta\mathrm e_j,&2\leq j\leq n.
		\end{cases}
		\]
		Suppose that \(\psi\in C^2(\mathbb B_n)\) is real-valued and
		plurisubharmonic and satisfies
		\(H_\psi\leq MH_{\phi_\beta}\)
		for some \(M>0\). Then there exist real-valued harmonic functions
		\(u_j:\mathbb D(c_j,rs_j(w))\rightarrow\mathbb R\), \(j=1,\ldots,n\)
		such that \(u_j(c_j)=0\),
		\[
		\left|
		\psi(\iota_j(\zeta))
		-\psi(w)-u_j(\zeta)
		\right|
		\leq C,
		\]
		and
		\[
		\left|
		\partial_j\psi(\iota_j(\zeta))
		-\partial_\zeta u_j(\zeta)
		\right|
		\leq
		\frac{C}{s_j(w)},
		\qquad
		\zeta\in\mathbb D(c_j,rs_j(w)).
		\]
		Here \(C>0\) depends only on \(\beta,M\), and \(\rho_0\).
	\end{lemma}
	
	\begin{proof}
		Set
		\(s:=s_j(w),
		R:=rs,
		\mathbb D_j:=\mathbb D(c_j,R).\)
		We first verify that
		\(\iota_j(\overline{\mathbb D_j})
		\Subset
		\mathbb B_n.\)
		Suppose first that \(j=1\). For
		\(\zeta\in\overline{\mathbb D_j}\), set
		\(a:=\zeta-w_1.\)
		Then
		\(|a|\leq r\delta(w)^{(\beta+2)/2}.\)
		Since \(w=(w_1,0,\ldots,0)\),
		\[
		\begin{aligned}
			\left|
			\delta(\zeta\mathrm e_1)-\delta(w)
			\right|
			&=
			\left|
			|w_1|^2-|\zeta|^2
			\right|
			=
			\left|
			2\operatorname{Re}(\overline{w_1}a)+|a|^2
			\right|\\
			&\leq
			2|a|+|a|^2\\
			&\leq
			2r\delta(w)^{(\beta+2)/2}
			+
			r^2\delta(w)^{\beta+2}\\
			&\leq
			(2\rho_0+\rho_0^2)\delta(w)\\
			&<
			\frac12\delta(w).
		\end{aligned}
		\]
		Consequently,
		\begin{equation}\label{eq:slice-delta-j1}
			\frac12\delta(w)
			\leq
			\delta(\zeta\mathrm e_1)
			\leq
			\frac32\delta(w),
			\qquad
			\zeta\in\overline{\mathbb D_j}.
		\end{equation}
		If \(j\geq2\), then \(c_j=0\) and
		\(|\zeta|\leq r\delta(w)^{(\beta+1)/2},\)
		for
		\(\zeta\in\overline{\mathbb D_j}.\)
		Since \(w\perp\mathrm e_j\), we have
		\(\delta(w+\zeta\mathrm e_j)
		=
		\delta(w)-|\zeta|^2.\)
		It follows that
		\begin{equation}\label{eq:slice-delta-jge2}
			(1-\rho_0^2)\delta(w)
			\leq
			\delta(w+\zeta\mathrm e_j)
			\leq
			\delta(w),
			\qquad
			\zeta\in\overline{\mathbb D_j}.
		\end{equation}
		Thus
		\(\iota_j(\overline{\mathbb D_j})
		\Subset
		\mathbb B_n.\)
		
		For \(\eta\in\mathbb D_j\), define
		\(q_j(\eta)
		:=
		\Delta_\eta(\psi\circ\iota_j)(\eta).\)
		Since \(\iota_j\) varies only in the \(j\)-th coordinate,
		\[
		q_j(\eta)
		=
		4
		\frac{\partial^2\psi}
		{\partial z_j\partial\overline z_j}
		\bigl(\iota_j(\eta)\bigr).
		\]
		Because \(\psi\) is plurisubharmonic and
		\(H_\psi\leq MH_{\phi_\beta}\), we have
		\[
		\begin{aligned}
			0
			\leq
			q_j(\eta)
			&\leq
			4M\beta
			\left(
			\frac1{\delta(\iota_j(\eta))^{\beta+1}}
			+
			\frac{(\beta+1)|(\iota_j(\eta))_j|^2}
			{\delta(\iota_j(\eta))^{\beta+2}}
			\right).
		\end{aligned}
		\]
		If \(j=1\), then
		\((\iota_1(\eta))_1=\eta\)
		and
		\(|\eta|<1.\)
		Using \eqref{eq:slice-delta-j1}, we obtain
		\[
		q_1(\eta)
		\leq
		\frac{C}{\delta(w)^{\beta+2}}
		=
		\frac{C}{s_1(w)^2}.
		\]
		If \(j\geq2\), then
		\((\iota_j(\eta))_j=\eta\)
		and
		\(|\eta|<r\delta(w)^{(\beta+1)/2}.\)
		Using \eqref{eq:slice-delta-jge2}, we obtain
		\[
		\begin{aligned}
			q_j(\eta)
			\leq
			C
			\left(
			\frac1{\delta(w)^{\beta+1}}
			+
			\frac{|\eta|^2}{\delta(w)^{\beta+2}}
			\right)
			\leq
			C
			\left(
			\frac1{\delta(w)^{\beta+1}}
			+
			\frac1{\delta(w)}
			\right)
			\leq
			\frac{C}{\delta(w)^{\beta+1}}
			=
			\frac{C}{s_j(w)^2}.
		\end{aligned}
		\]
		Thus, in all cases,
		\begin{equation}\label{eq:qj-bound}
			0
			\leq
			q_j(\eta)
			\leq
			\frac{C}{s_j(w)^2},
			\qquad
			\eta\in\mathbb D_j,
		\end{equation}
		where \(C\) depends only on \(\beta,M\), and \(\rho_0\).
		
		For \(\zeta\in\mathbb D_j\), define
		\[
		u_j(\zeta)
		:=
		\psi(\iota_j(\zeta))-\psi(w)
		+
		\frac1{2\pi}
		\int_{\mathbb D_j}
		\log\left|
		\frac{c_j-\eta}{\zeta-\eta}
		\right|
		q_j(\eta)\,dA(\eta).
		\]
		The logarithmic kernel is locally integrable in \(\eta\), so the
		integral is well defined for every \(\zeta\in\mathbb D_j\).
		Extend \(q_j\) by zero outside \(\mathbb D_j\), and define the
		positive Borel measure \(\mu_j\) on \(\mathbb C\) by
		\[
		d\mu_j(\eta)
		:=
		q_j(\eta)\mathbf 1_{\mathbb D_j}(\eta)\,dA(\eta),
		\]
		where \(\mathbf 1_{\mathbb{D}_j}\) is the characteristic function of $\mathbb{D}_j$. By \eqref{eq:qj-bound}, \(\mu_j\) is finite and has compact support
		contained in \(\overline{\mathbb D_j}\).
		The logarithmic-potential identity gives
		\(\Delta_\zeta u_j
		=
		q_j-q_j
		=
		0\)
		in the sense of distributions on \(\mathbb D_j\). Hence \(u_j\)
		is harmonic by Weyl's lemma. The function \(u_j\) is real-valued,
		and, since \(\iota_j(c_j)=w\), we have
		\(u_j(c_j)=0.\) To estimate \(u_j\), write
		\(\zeta=c_j+R\omega\)
		and
		\(\eta=c_j+R\tau.\)
		Then \(|\omega|<1\), \(|\tau|<1\), and
		\[
		\log\left|
		\frac{c_j-\eta}{\zeta-\eta}
		\right|
		=
		\log\left|
		\frac{\tau}{\omega-\tau}
		\right|.
		\]
		Moreover,
		\[
		\left|
		\log\left|
		\frac{\tau}{\omega-\tau}
		\right|
		\right|
		\leq
		|\log|\tau||
		+
		|\log|\omega-\tau||.
		\]
		We have
		\[
		\int_{|\tau|<1}
		|\log|\tau||\,dA(\tau)
		<
		\infty,
		\]
		and, since
		\(\{\omega-\tau:|\tau|<1\}
		\subset
		\{\lambda\in\mathbb C:|\lambda|<2\},\)
		\[
		\begin{aligned}
			\sup_{|\omega|<1}
			\int_{|\tau|<1}
			|\log|\omega-\tau||\,dA(\tau)
			&\leq
			\int_{|\lambda|<2}
			|\log|\lambda||\,dA(\lambda)
			<
			\infty.
		\end{aligned}
		\]
		Consequently,
		\[
		\sup_{|\omega|<1}
		\int_{|\tau|<1}
		\left|
		\log\left|
		\frac{\tau}{\omega-\tau}
		\right|
		\right|\,dA(\tau)
		\leq C.
		\]
		Using \eqref{eq:qj-bound} and the change of variables
		\(\eta=c_j+R\tau\), we obtain
		\[
		\begin{aligned}
			\left|
			\psi(\iota_j(\zeta))
			-\psi(w)-u_j(\zeta)
			\right|
			&\lesssim
			\frac1{s_j(w)^2}
			\int_{\mathbb D_j}
			\left|
			\log\left|
			\frac{c_j-\eta}{\zeta-\eta}
			\right|
			\right|\,dA(\eta)\\
			&\lesssim
			\frac{R^2}{s_j(w)^2}
			=
			r^2
			\lesssim
			1.
		\end{aligned}
		\]
		Since \(q_j\in L^\infty(\mathbb D_j)\) and
		\(\eta\mapsto|\zeta-\eta|^{-1}\) is locally integrable on
		\(\mathbb C\), the integral
		\[
		\int_{\mathbb D_j}
		\frac{q_j(\eta)}{\zeta-\eta}\,dA(\eta)
		\]
		is absolutely convergent for every \(\zeta\in\mathbb D_j\).
		Since the zero extension of \(q_j\) is bounded and compactly
		supported, its logarithmic potential is continuously
		differentiable. Differentiating first in the sense of
		distributions and then using continuity gives
		\[
		\partial_\zeta u_j(\zeta)
		=
		\partial_j\psi(\iota_j(\zeta))
		-
		\frac1{4\pi}
		\int_{\mathbb D_j}
		\frac{q_j(\eta)}{\zeta-\eta}\,dA(\eta).
		\]
		For \(|\omega|<1\),
		\[
		\begin{aligned}
			\int_{|\tau|<1}
			\frac{dA(\tau)}{|\omega-\tau|}
			&\leq
			\int_{|\lambda|<2}
			\frac{dA(\lambda)}{|\lambda|}
			=
			4\pi.
		\end{aligned}
		\]
		Therefore,
		\[
		\begin{aligned}
			\left|
			\partial_j\psi(\iota_j(\zeta))
			-\partial_\zeta u_j(\zeta)
			\right|
			\lesssim
			\frac1{s_j(w)^2}
			\int_{\mathbb D_j}
			\frac{dA(\eta)}{|\zeta-\eta|}
			\lesssim
			\frac{R}{s_j(w)^2}
			\lesssim
			\frac1{s_j(w)}.
		\end{aligned}
		\]
		All implicit constants depend only on \(\beta,M\), and \(\rho_0\).
	\end{proof}
	
	For \(f\in C^1(\mathbb B_n;\mathbb C)\), let
	\[
	Df(z)
	:=
	\bigl(
	\partial_1f(z),\ldots,\partial_nf(z)
	\bigr)
	\]
	be regarded as a row vector, and define
	\[
	Q_f(z)
	:=
	\left|\overline{Df(z)}\right|_{\phi_\beta,z,*}^2
	=
	\overline{Df(z)}
	H_{\phi_\beta}(z)^{-1}
	Df(z)^T.
	\]
	In particular, if \(f\) is real-valued, then
	\[
	Q_f(z)
	=
	|\bar\partial f(z)|_{\phi_\beta,z,*}^2.
	\]
	
	\begin{proposition}\label{qf}
		Suppose that \(\psi\in C^2(\mathbb B_n)\) is real-valued and
		plurisubharmonic and satisfies
		\(H_\psi\leq MH_{\phi_\beta}\)
		for some \(M>0\). Fix \(0<\rho_0\leq1/5\), and let
		\(p>0,
		\gamma>1,
		0<a\leq\rho_0.\)
		If \(f\in H(\mathbb B_n)\) and
		\(\mathcal F
		:=
		|f|^\gamma e^{-\gamma\psi},\)
		then
		\begin{equation}\label{eq:qf-estimate}
			Q_{\mathcal F}(w)
			\leq
			C
			\left(
			\frac1{|D_{\phi_\beta}(w,a)|}
			\int_{D_{\phi_\beta}(w,a)}
			|f(z)e^{-\psi(z)}|^p\,dV(z)
			\right)^{2\gamma/p},
			\qquad
			w\in\mathbb B_n.
		\end{equation}
		The constant \(C>0\) depends only on
		\(\beta,M,n,p,\gamma,a\), and \(\rho_0\).
	\end{proposition}
	
	\begin{proof}
		Let \(c_0\) be the constant in Lemma
		\ref{ball_size_triangle}, and set
		\[
		\kappa
		:=
		\max\{c_0,n\},
		\qquad
		b
		:=
		\frac a\kappa.
		\]
		Since \(a\leq\rho_0\), we have
		\[
		b\leq\frac{\rho_0}{n},
		\qquad
		c_0b\leq a.
		\]
		Define
		\[
		\mathcal A(w)
		:=
		\left(
		\frac1{|D_{\phi_\beta}(w,a)|}
		\int_{D_{\phi_\beta}(w,a)}
		|f(z)e^{-\psi(z)}|^p\,dV(z)
		\right)^{1/p}.
		\]
		We claim that
		\begin{equation}\label{eq:qf-local-pointwise-new}
			|f(x)e^{-\psi(x)}|
			\lesssim
			\mathcal A(w),
			\qquad
			x\in D_{\phi_\beta}(w,b).
		\end{equation}
		Indeed, since \(x\in D_{\phi_\beta}(w,b)\), Lemma
		\ref{ball_size_triangle} gives
		\[
		D_{\phi_\beta}(x,b)
		\subset
		D_{\phi_\beta}(w,c_0b)
		\subset
		D_{\phi_\beta}(w,a).
		\]
		Moreover,
		\(x\in D_{\phi_\beta}(w,b)
		\subset
		D_{\phi_\beta}(w,\rho_0),\)
		so Lemma \ref{lem:delta-comparison} gives
		\(\delta(x)\asymp\delta(w).\)
		Using Lemma \ref{lem:Dphi-volume} and
		\(b=a/\kappa\), we obtain
		\[
		\begin{aligned}
			|D_{\phi_\beta}(x,b)|
			\asymp
			b^{2n}\delta(x)^{n(\beta+1)+1}
			\asymp
			b^{2n}\delta(w)^{n(\beta+1)+1}
			\asymp
			|D_{\phi_\beta}(w,a)|.
		\end{aligned}
		\]
		Proposition \ref{bi}, applied at \(x\) with radius \(b\), now gives
		\[
		\begin{aligned}
			|f(x)e^{-\psi(x)}|^p
			&\lesssim
			\frac1{|D_{\phi_\beta}(x,b)|}
			\int_{D_{\phi_\beta}(x,b)}
			|f(z)e^{-\psi(z)}|^p\,dV(z)\\
			&\lesssim
			\frac1{|D_{\phi_\beta}(w,a)|}
			\int_{D_{\phi_\beta}(w,a)}
			|f(z)e^{-\psi(z)}|^p\,dV(z).
		\end{aligned}
		\]
		Taking \(p\)-th roots proves
		\eqref{eq:qf-local-pointwise-new}.
		
		To prove \eqref{eq:qf-estimate}, we suppose first that
		\(w=(w_1,0,\ldots,0).\)
		Formula \eqref{h-inv-phi} gives
		\begin{equation}\label{eq:qf-coordinate-form-new}
			Q_{\mathcal F}(w)
			=
			\frac{\delta(w)^{\beta+2}}
			{\beta(1+\beta|w|^2)}
			|\partial_1\mathcal F(w)|^2
			+
			\frac{\delta(w)^{\beta+1}}{\beta}
			\sum_{j=2}^n
			|\partial_j\mathcal F(w)|^2.
		\end{equation}
		When \(n=1\), the sum on the right-hand side is understood to be
		zero.
		Fix \(1\leq j\leq n\), and use the notation of Lemma
		\ref{lem:slice-harmonic-approximation} with \(r=b\). Let \(u_j\)
		be the corresponding harmonic function on
		\(\mathbb D(c_j,bs_j(w)).\)
		Since this disc is simply connected and \(u_j(c_j)=0\), there
		exists a holomorphic function
		\(h_j\in H\bigl(\mathbb D(c_j,bs_j(w))\bigr)\)
		such that
		\[
		h_j(c_j)=0,
		\qquad
		\operatorname{Re}h_j=u_j,
		\qquad
		h_j'=2\partial_\zeta u_j.
		\]
		Define
		\[
		g_j(\zeta)
		:=
		f(\iota_j(\zeta))e^{-h_j(\zeta)},
		\qquad
		\zeta\in\mathbb D(c_j,bs_j(w)).
		\]
		The function \(g_j\) is holomorphic on this disc. Moreover, directly
		from the definitions of \(c_j\), \(\iota_j\), and \(s_j(w)\), we have
		\[
		\iota_j(\zeta)
		\in
		D_{\phi_\beta}(w,b),
		\qquad
		\zeta\in\mathbb D(c_j,bs_j(w)).
		\]
		This also holds when \(w=0\), in view of the convention
		\(\mathrm{P}_0=\mathrm{I}_n\) and \(\mathrm{Q}_0=0\).
		By \eqref{eq:qf-local-pointwise-new} and Lemma
		\ref{lem:slice-harmonic-approximation},
		\[
		\begin{aligned}
			|g_j(\zeta)|
			&=
			|f(\iota_j(\zeta))|e^{-u_j(\zeta)}\\
			&=
			e^{\psi(w)}
			|f(\iota_j(\zeta))e^{-\psi(\iota_j(\zeta))}|
			e^{\psi(\iota_j(\zeta))-\psi(w)-u_j(\zeta)}\\
			&\lesssim
			e^{\psi(w)}\mathcal A(w).
		\end{aligned}
		\]
		Cauchy's estimate on the concentric disc of radius
		\(bs_j(w)/2\) therefore gives
		\[
		|g_j'(c_j)|
		\lesssim
		\frac{e^{\psi(w)}\mathcal A(w)}
		{bs_j(w)}.
		\]
		Since \(b\) is fixed, depending only on
		\(\beta,a,n\), and \(\rho_0\), this may be written as
		\begin{equation}\label{eq:gj-prime}
			s_j(w)|g_j'(c_j)|
			\lesssim
			e^{\psi(w)}\mathcal A(w).
		\end{equation}
		Since \(\gamma>1\), the function
		\(\mathcal F
		=
		|f|^\gamma e^{-\gamma\psi}\)
		belongs to \(C^1(\mathbb B_n)\). At points where \(f\neq0\),
		\[
		\partial_j\mathcal F
		=
		\frac{\gamma}{2}
		|f|^{\gamma-2}\overline f\,
		e^{-\gamma\psi}
		\bigl(
		\partial_jf-2f\partial_j\psi
		\bigr).
		\]
		Consequently,
		\begin{equation}\label{eq:partial-F}
			|\partial_j\mathcal F|
			=
			\frac{\gamma}{2}
			|f|^{\gamma-1}e^{-\gamma\psi}
			\left|
			\partial_jf-2f\partial_j\psi
			\right|.
		\end{equation}
		The equality in \eqref{eq:partial-F} also holds at the zeros of
		\(f\), by continuity.
		Since
		\(\iota_j(c_j)=w,\)
		differentiating \(g_j\) at \(c_j\) gives
		\[
		\begin{aligned}
			g_j'(c_j)
			&=
			\partial_jf(w)-f(w)h_j'(c_j)\\
			&=
			\partial_jf(w)
			-
			2f(w)\partial_\zeta u_j(c_j).
		\end{aligned}
		\]
		Therefore
		\[
		\begin{aligned}
			\partial_jf(w)-2f(w)\partial_j\psi(w)
			&=
			g_j'(c_j)
			+
			2f(w)
			\left(
			\partial_\zeta u_j(c_j)-\partial_j\psi(w)
			\right).
		\end{aligned}
		\]
		Using \eqref{eq:partial-F} and the derivative estimate in Lemma
		\ref{lem:slice-harmonic-approximation}, we obtain
		\[
		\begin{aligned}
			s_j(w)|\partial_j\mathcal F(w)|
			&\lesssim
			|f(w)|^{\gamma-1}e^{-\gamma\psi(w)}
			s_j(w)|g_j'(c_j)|
			+
			|f(w)|^\gamma e^{-\gamma\psi(w)}\\
			&=
			\bigl(
			|f(w)|e^{-\psi(w)}
			\bigr)^{\gamma-1}
			e^{-\psi(w)}
			s_j(w)|g_j'(c_j)|
			+
			\bigl(
			|f(w)|e^{-\psi(w)}
			\bigr)^\gamma.
		\end{aligned}
		\]
		By \eqref{eq:gj-prime} and
		\eqref{eq:qf-local-pointwise-new}, applied at \(x=w\),
		\[
		s_j(w)|\partial_j\mathcal F(w)|
		\lesssim
		\mathcal A(w)^\gamma.
		\]
		Since
		\[
		s_1(w)=\delta(w)^{(\beta+2)/2},
		\qquad
		s_j(w)=\delta(w)^{(\beta+1)/2},
		\quad 2\leq j\leq n,
		\]
		substituting these estimates into
		\eqref{eq:qf-coordinate-form-new} yields
		\(Q_{\mathcal F}(w)
		\lesssim
		\mathcal A(w)^{2\gamma}.\)
		This proves the result when \(w\) lies on the first coordinate
		axis.
		
		Now let \(w\in\mathbb B_n\) be arbitrary. Choose a unitary matrix
		\(U\) such that
		\(Uw=(|w|,0,\ldots,0),\)
		and set
		\[
		\widetilde f
		:=
		f\circ U^{-1},
		\qquad
		\widetilde\psi
		:=
		\psi\circ U^{-1},
		\qquad
		\widetilde{\mathcal F}
		:=
		\mathcal F\circ U^{-1}.
		\]
		Then
		\(\widetilde{\mathcal F}
		=
		|\widetilde f|^\gamma e^{-\gamma\widetilde\psi}.\)
		By Lemma \ref{uni1},
		\(0\leq
		H_{\widetilde\psi}
		\leq
		MH_{\phi_\beta}.\)
		We verify the unitary invariance of \(Q_{\mathcal F}\). The
		chain rule gives
		\[
		D\widetilde{\mathcal F}(Uw)
		=
		D\mathcal F(w)U^*.
		\]
		Since \(\phi_\beta\circ U^{-1}=\phi_\beta\), we have
		\(H_{\phi_\beta}(Uw)
		=
		\overline U H_{\phi_\beta}(w)U^T,\)
		and hence
		\[
		H_{\phi_\beta}(Uw)^{-1}
		=
		\overline U H_{\phi_\beta}(w)^{-1}U^T.
		\]
		Therefore
		\[
		\begin{aligned}
			Q_{\widetilde{\mathcal F}}(Uw)
			&=
			\overline{D\widetilde{\mathcal F}(Uw)}
			H_{\phi_\beta}(Uw)^{-1}
			D\widetilde{\mathcal F}(Uw)^T\\
			&=
			\overline{D\mathcal F(w)}U^T
			\overline U H_{\phi_\beta}(w)^{-1}U^T
			\overline U D\mathcal F(w)^T\\
			&=
			\overline{D\mathcal F(w)}
			H_{\phi_\beta}(w)^{-1}
			D\mathcal F(w)^T\\
			&=
			Q_{\mathcal F}(w),
		\end{aligned}
		\]
		where we used \(U^T\overline U=\mathrm{I}_n\). Applying the first-coordinate-axis case to
		\(\widetilde f\) and \(\widetilde\psi\) at \(Uw\), we obtain
		\[
		Q_{\mathcal F}(w)
		=
		Q_{\widetilde{\mathcal F}}(Uw)
		\leq
		C
		\left(
		\frac1{|D_{\phi_\beta}(Uw,a)|}
		\int_{D_{\phi_\beta}(Uw,a)}
		|\widetilde f(\eta)e^{-\widetilde\psi(\eta)}|^p
		\,dV(\eta)
		\right)^{2\gamma/p}.
		\]
		By Lemma \ref{uni2},
		\(D_{\phi_\beta}(Uw,a)
		=
		U(D_{\phi_\beta}(w,a)).\)
		The unitary invariance of Lebesgue measure and the change of variables
		\(\eta=Uz\)
		give
		\(|D_{\phi_\beta}(Uw,a)|
		=
		|D_{\phi_\beta}(w,a)|\)
		and
		\[
		\int_{D_{\phi_\beta}(Uw,a)}
		|\widetilde f(\eta)e^{-\widetilde\psi(\eta)}|^p
		\,dV(\eta)
		=
		\int_{D_{\phi_\beta}(w,a)}
		|f(z)e^{-\psi(z)}|^p\,dV(z).
		\]
		This proves \eqref{eq:qf-estimate}.
	\end{proof}
	
	\section{Bergman kernel estimates}\label{sec:bergman-kernel-estimates}
	This section establishes pointwise estimates for the weighted Bergman kernel. We first prove matching upper and lower bounds near the diagonal. The upper bound follows from the weighted submean-value inequality, while the lower bound is obtained by constructing a one-point interpolating function and then propagating the resulting diagonal estimate through the gradient bound established in the preceding section. We finally prove exponential off-diagonal decay with respect to
	the metric \(d_{\phi_\beta}\).
	
	For \(0<p\leq\infty\), let \(L_\psi^p\) denote the space
	of measurable functions \(f\) on \(\mathbb B_n\) satisfying
	\[
	\|f\|_{p,\psi}
	:=
	\|fe^{-\psi}\|_{L^p(\mathbb B_n,dV)}
	<\infty.
	\]
	For \(0<p<1\), this expression is understood as a quasi-norm.
	Thus \(A_\psi^p=H(\mathbb B_n)\cap L_\psi^p\).
	On \(L_\psi^2\), we use the inner product
	\[
	\langle f,g\rangle_\psi
	:=
	\int_{\mathbb B_n}
	f(z)\overline{g(z)}e^{-2\psi(z)}\,dV(z).
	\]
	
	\subsection{Near-diagonal estimate}
	\subsubsection{A near-diagonal upper bound}
	
	\begin{lemma}\label{lem:kernel-near-diagonal-upper}
		Fix \(0<\rho_0\leq1/5\). Let
		\(\psi\in C^2(\mathbb B_n)\) be real-valued and
		plurisubharmonic, and assume that
		\(H_\psi\leq MH_{\phi_\beta}\)
		for some \(M>0\). Then
		\[
		K_\psi(z,z)
		\lesssim
		e^{2\psi(z)}
		\delta(z)^{-\left(n(\beta+1)+1\right)},
		\qquad
		z\in\mathbb B_n.
		\]
		Moreover, if
		\(0<r\leq\rho_0\)
		and
		\(w\in D_{\phi_\beta}(z,r),\)
		then
		\[
		|K_\psi(z,w)|
		\lesssim
		e^{\psi(z)+\psi(w)}
		\delta(z)^{-\left(n(\beta+1)+1\right)}.
		\]
		The implicit constants depend only on
		\(\beta,M,n\), and \(\rho_0\);
		in particular, the constant in the second estimate is independent
		of \(r\).
	\end{lemma}
	
	\begin{proof}
		Set
		\(r_*:=\rho_0/n.\)
		By the extremal characterization of the reproducing kernel,
		\[
		K_\psi(z,z)
		=
		\sup_{\|f\|_{2,\psi}\leq1}|f(z)|^2.
		\]
		Hence Proposition \ref{bi}, applied with \(p=2\) and radius \(r_*\),
		gives
		\[
		\begin{aligned}
			K_\psi(z,z)e^{-2\psi(z)}
			&=
			\sup_{\|f\|_{2,\psi}\leq1}
			|f(z)e^{-\psi(z)}|^2\\
			&\lesssim
			\frac1{|D_{\phi_\beta}(z,r_*)|}
			\sup_{\|f\|_{2,\psi}\leq1}
			\int_{D_{\phi_\beta}(z,r_*)}
			|f(\zeta)e^{-\psi(\zeta)}|^2\,dV(\zeta)\\
			&\leq
			\frac1{|D_{\phi_\beta}(z,r_*)|}.
		\end{aligned}
		\]
		By Lemma \ref{lem:Dphi-volume},
		\[
		|D_{\phi_\beta}(z,r_*)|
		\asymp
		r_*^{2n}\delta(z)^{n(\beta+1)+1}.
		\]
		Since \(r_*=\rho_0/n\) is fixed, it follows that
		\[
		K_\psi(z,z)
		\lesssim
		e^{2\psi(z)}
		\delta(z)^{-\left(n(\beta+1)+1\right)}.
		\]
		
		Now suppose that
		\(0<r\leq\rho_0\)
		and
		\(w\in D_{\phi_\beta}(z,r).\)
		The Cauchy--Schwarz inequality in the reproducing kernel Hilbert
		space \(A_\psi^2\) gives
		\[
		|K_\psi(z,w)|^2
		\leq
		K_\psi(z,z)K_\psi(w,w).
		\]
		Applying the diagonal estimate at \(z\) and \(w\), we obtain
		\[
		\begin{aligned}
			|K_\psi(z,w)|^2
			\lesssim
			e^{2\psi(z)+2\psi(w)}
			\delta(z)^{-\left(n(\beta+1)+1\right)}
			\delta(w)^{-\left(n(\beta+1)+1\right)}.
		\end{aligned}
		\]
		Since
		\[
		w\in D_{\phi_\beta}(z,r)
		\subset
		D_{\phi_\beta}(z,\rho_0),
		\]
		Lemma \ref{lem:delta-comparison} gives
		\(\delta(w)\asymp\delta(z).\)
		Consequently,
		\[
		|K_\psi(z,w)|^2
		\lesssim
		e^{2\psi(z)+2\psi(w)}
		\delta(z)^{-2\left(n(\beta+1)+1\right)}.
		\]
		Taking square roots completes the proof.
	\end{proof}
	
	\subsubsection{Near-diagonal lower bounds}
	For
	\(z=(z_1,0,\ldots,0)\in\mathbb B_n,\)
	we define
	\begin{equation}\label{eq428}
		q_z(\xi)
		:=
		\frac{|\xi_1-z_1|^2}{\delta(z)^{\beta+2}}
		+
		\frac{|\xi'|^2}{\delta(z)^{\beta+1}},
		\qquad
		\xi=(\xi_1,\xi')\in\mathbb B_n,
	\end{equation}
	where
	\(\xi'=(\xi_2,\ldots,\xi_n)\in\mathbb C^{n-1}.\)
	When \(n=1\), the term involving \(\xi'\) is understood to be
	absent. 
	\begin{lemma}\label{lem:nonisotropic-log-pole}
		Fix \(a>0\). Let \(z=(z_1,0,\ldots,0)\in\mathbb B_n\). There exists a constant \(C_{a,\beta,n}>0\), independent of
		\(z\), such that
		\begin{equation}\label{eq:log-q-gradient}
			|\bar\partial\log q_z(\xi)|_{\phi_\beta,\xi,*}^2
			\leq
			C_{a,\beta,n},
			\qquad \text{whenever }
			q_z(\xi)\geq a^2.
		\end{equation}
		Consequently, for every \(\varepsilon>0\), there exists
		\(\Theta_z\in L_{\mathrm{loc}}^1(\mathbb B_n),\)
		smooth on \(\mathbb B_n\setminus\{z\}\), such that:
		\begin{enumerate}
			\item[(a)]
			\(\Theta_z(\xi)
			=
			n\log (q_z(\xi)/a^2)\)
			whenever
			\(0<q_z(\xi)\leq a^2;\)
			\item[(b)]
			\(\Theta_z
			\leq
			C_{a,\varepsilon,\beta,n}\)
			on
			\(\mathbb B_n;\)
			\item[(c)]
			\(\mathrm i\partial\bar\partial\Theta_z
			\geq
			-\varepsilon\,
			\mathrm i\partial\bar\partial\phi_\beta\)
			classically on \(\mathbb B_n\setminus\{z\}\) and in the sense of
			currents on \(\mathbb B_n\).
		\end{enumerate}
	\end{lemma}
	
	\begin{proof}
		We first prove \eqref{eq:log-q-gradient}. Write
		\[
		\alpha
		:=
		\left(
		\frac{\xi_1-z_1}{\delta(z)^{\beta+2}},
		\frac{\xi'}{\delta(z)^{\beta+1}}
		\right).
		\]
		Then \(\alpha\) is the coefficient row vector of
		\(\bar\partial q_z(\xi)\). Moreover, since \(0<\delta(z)\leq1\),
		\begin{equation}\label{eq:alpha-size}
			\begin{aligned}
				|\alpha|^2
				=
				\frac{|\xi_1-z_1|^2}{\delta(z)^{2\beta+4}}
				+
				\frac{|\xi'|^2}{\delta(z)^{2\beta+2}}
				\leq
				\frac{q_z(\xi)}{\delta(z)^{\beta+2}}.
			\end{aligned}
		\end{equation}
		
		We claim that
		\begin{equation}\label{eq:alpha-dual-bound}
			|\alpha|_{\phi_\beta,\xi,*}^2
			\leq
			C_{a,\beta,n}q_z(\xi)^2
		\end{equation}
		whenever \(q_z(\xi)\geq a^2\). Since
		\(\bar\partial\log q_z
		=
		\bar\partial q_z/q_z,\)
		estimate \eqref{eq:alpha-dual-bound} immediately implies
		\eqref{eq:log-q-gradient}.
		
		We shall repeatedly use
		\begin{equation}\label{eq:delta-xi-upper}
			\begin{aligned}
				\delta(\xi)
				&=
				\delta(z)
				-
				2\operatorname{Re}
				\bigl(
				\overline{z_1}(\xi_1-z_1)
				\bigr)
				-
				|\xi_1-z_1|^2
				-
				|\xi'|^2\\
				&\leq
				\delta(z)+2|\xi_1-z_1|.
			\end{aligned}
		\end{equation}
		
		Suppose first that
		\(|\xi|\leq1/2.\)
		Formula \eqref{h-inv-phi} gives
		\(H_{\phi_\beta}(\xi)^{-1}\leq \beta^{-1}\mathrm{I}_n,\)
		and hence
		\[
		|\alpha|_{\phi_\beta,\xi,*}^2
		\leq
		\frac1\beta|\alpha|^2.
		\]
		
		If \(\delta(z)\geq1/4\), then
		\(\delta(z)^{-\beta-2}\leq4^{\beta+2},\)
		so \eqref{eq:alpha-size} and \(q_z(\xi)\geq a^2\) give
		\[
		|\alpha|_{\phi_\beta,\xi,*}^2
		\lesssim
		q_z(\xi)
		\leq
		a^{-2}q_z(\xi)^2.
		\]
		
		If \(\delta(z)<1/4\), then
		\(|z_1|
		=
		\sqrt{1-\delta(z)}
		>
		\sqrt3/2.\)
		Therefore
		\[
		|\xi_1-z_1|
		\geq
		|z_1|-|\xi_1|
		>
		\frac{\sqrt3}{2}-\frac12
		=:c_*>0.
		\]
		Consequently,
		\[
		q_z(\xi)
		\geq
		\frac{c_*^2}{\delta(z)^{\beta+2}}.
		\]
		Together with \eqref{eq:alpha-size}, this gives
		\[
		|\alpha|_{\phi_\beta,\xi,*}^2
		\leq
		\frac1\beta\delta(z)^{-\beta-2}q_z(\xi)
		\leq
		\frac1{\beta c_*^2}q_z(\xi)^2.
		\]
		Thus \eqref{eq:alpha-dual-bound} holds when
		\(|\xi|\leq1/2\).
		
		We now assume that
		\(|\xi|>1/2.\)
		By \eqref{h-inv-phi},
		\begin{equation}\label{eq:alpha-dual-decomposition}
			|\alpha|_{\phi_\beta,\xi,*}^2
			=
			\frac{\delta(\xi)^{\beta+2}}
			{\beta(1+\beta|\xi|^2)}
			|\alpha\overline{P(\xi)}|^2
			+
			\frac{\delta(\xi)^{\beta+1}}\beta
			|\alpha\overline{Q(\xi)}|^2.
		\end{equation}
		For the first term, \eqref{eq:alpha-size} gives
		\[
		\begin{aligned}
			\frac{\delta(\xi)^{\beta+2}}
			{\beta(1+\beta|\xi|^2)}
			|\alpha\overline{P(\xi)}|^2
			\leq
			\frac1\beta\delta(\xi)^{\beta+2}|\alpha|^2
			\leq
			\frac1\beta
			\frac{\delta(\xi)^{\beta+2}}
			{\delta(z)^{\beta+2}}q_z(\xi).
		\end{aligned}
		\]
		If
		\(\delta(\xi)<2\delta(z),\)
		then
		\[
		\frac{\delta(\xi)^{\beta+2}}
		{\delta(z)^{\beta+2}}q_z(\xi)
		<
		2^{\beta+2}q_z(\xi)
		\leq
		2^{\beta+2}a^{-2}q_z(\xi)^2.
		\]
		If
		\(\delta(\xi)\geq2\delta(z),\)
		then \eqref{eq:delta-xi-upper} gives
		\[
		|\xi_1-z_1|
		\geq
		\frac{\delta(\xi)-\delta(z)}2
		\geq
		\frac{\delta(\xi)}4.
		\]
		Therefore
		\[
		q_z(\xi)
		\geq
		\frac{\delta(\xi)^2}
		{16\delta(z)^{\beta+2}}.
		\]
		It follows that
		\[
		\begin{aligned}
			\frac{\delta(\xi)^{\beta+2}}
			{\delta(z)^{\beta+2}}q_z(\xi)
			=
			\delta(\xi)^\beta
			\frac{\delta(\xi)^2}
			{\delta(z)^{\beta+2}}q_z(\xi)
			\leq
			16\delta(\xi)^\beta q_z(\xi)^2
			\leq
			16q_z(\xi)^2.
		\end{aligned}
		\]
		We next estimate the second term in
		\eqref{eq:alpha-dual-decomposition}. The complex Lagrange identity
		gives
		\[
		|\alpha\overline{Q(\xi)}|^2
		=
		\frac1{|\xi|^2}
		\sum_{1\leq j<k\leq n}
		|\alpha_j\xi_k-\alpha_k\xi_j|^2.
		\]
		Since \(|\xi|>1/2\),
		\[
		|\alpha\overline{Q(\xi)}|^2
		\leq
		4
		\sum_{1\leq j<k\leq n}
		|\alpha_j\xi_k-\alpha_k\xi_j|^2.
		\]
		When \(n=1\), the sum is empty and the second term vanishes.
		
		For \(2\leq j<k\leq n\), we have
		\(\alpha_j\xi_k-\alpha_k\xi_j=0.\)
		For \(k\geq2\),
		\[
		\begin{aligned}
			\alpha_1\xi_k-\alpha_k\xi_1
			&=
			\frac{\xi_k}{\delta(z)^{\beta+2}}
			\left(
			\xi_1-z_1-\delta(z)\xi_1
			\right),
		\end{aligned}
		\]
		and hence
		\[
		|\alpha_1\xi_k-\alpha_k\xi_1|
		\leq
		\frac{
			|\xi_k|
			\bigl(
			|\xi_1-z_1|+\delta(z)
			\bigr)
		}{\delta(z)^{\beta+2}}.
		\]
		Consequently,
		\begin{equation}\label{eq:Q-alpha}
			|\alpha\overline{Q(\xi)}|^2
			\lesssim
			\frac{
				|\xi'|^2
				\bigl(
				|\xi_1-z_1|+\delta(z)
				\bigr)^2
			}{\delta(z)^{2\beta+4}}.
		\end{equation}
		Suppose first that
		\(\delta(\xi)<2\delta(z).\)
		Using
		\(|\xi'|^2
		\leq
		\delta(z)^{\beta+1}q_z(\xi)\)
		and
		\(|\xi_1-z_1|^2
		\leq
		\delta(z)^{\beta+2}q_z(\xi),\)
		we obtain
		\[
		\begin{aligned}
			\delta(\xi)^{\beta+1}
			|\alpha\overline{Q(\xi)}|^2
			&\lesssim
			\frac{
				|\xi'|^2
				\bigl(
				|\xi_1-z_1|+\delta(z)
				\bigr)^2
			}{\delta(z)^{\beta+3}}\\
			&\lesssim
			q_z(\xi)
			\left(
			1+\delta(z)^\beta q_z(\xi)
			\right)\\
			&\leq
			\bigl(a^{-2}+1\bigr)q_z(\xi)^2.
		\end{aligned}
		\]
		Suppose next that
		\(\delta(\xi)\geq2\delta(z).\)
		As above,
		\[
		|\xi_1-z_1|
		\geq
		\frac{\delta(\xi)}4,
		\]
		and hence
		\[
		\delta(\xi)
		\leq
		4|\xi_1-z_1|,
		\qquad
		\delta(z)
		\leq
		2|\xi_1-z_1|.
		\]
		Furthermore, the identity defining \(\delta(\xi)\) gives
		\[
		\begin{aligned}
			|\xi'|^2
			&=
			\delta(z)-\delta(\xi)
			-
			2\operatorname{Re}
			\bigl(
			\overline{z_1}(\xi_1-z_1)
			\bigr)
			-
			|\xi_1-z_1|^2\\
			&\leq
			\delta(z)-\delta(\xi)
			+
			2|\xi_1-z_1|\\
			&\leq
			2|\xi_1-z_1|.
		\end{aligned}
		\]
		Therefore \eqref{eq:Q-alpha} gives
		\[
		\begin{aligned}
			\delta(\xi)^{\beta+1}
			|\alpha\overline{Q(\xi)}|^2
			\lesssim
			\frac{
				\delta(\xi)^{\beta+1}
				|\xi_1-z_1|^3
			}{\delta(z)^{2\beta+4}}
			\lesssim
			\frac{
				|\xi_1-z_1|^{\beta+4}
			}{\delta(z)^{2\beta+4}}.
		\end{aligned}
		\]
		Since
		\(|\xi_1-z_1|<2\)
		and
		\[
		q_z(\xi)^2
		\geq
		\frac{|\xi_1-z_1|^4}
		{\delta(z)^{2\beta+4}},
		\]
		it follows that
		\[
		\delta(\xi)^{\beta+1}
		|\alpha\overline{Q(\xi)}|^2
		\lesssim
		q_z(\xi)^2.
		\]
		This proves \eqref{eq:alpha-dual-bound}, and hence
		\eqref{eq:log-q-gradient}. 
		
		We next construct \(\Theta_z\). Choose a nonincreasing function
		\(\vartheta\in C^\infty(\mathbb R)\)
		such that
		\[
		0\leq\vartheta\leq1,
		\qquad
		\vartheta(t)=1
		\quad\text{for }t\leq0,
		\qquad
		\vartheta(t)=0
		\quad\text{for }t\geq1.
		\]
		For \(L>1\), set
		\[
		\gamma_L(t)
		:=
		\int_0^t\vartheta(s/L)\,ds.
		\]
		Then
		\(\gamma_L(t)=t\)
		for \(t\leq0,\)
		and
		\(\gamma_L(t)=\gamma_L(L)\)
		for
		\(t\geq L.\)
		Moreover,
		\[
		0\leq\gamma_L'\leq1,
		\qquad
		-\frac{\|\vartheta'\|_\infty}{L}
		\leq
		\gamma_L''
		\leq0.
		\]
		
		For \(\xi\neq z\), define
		\[
		\Theta_z(\xi)
		:=
		n\gamma_L
		\left(
		\log\frac{q_z(\xi)}{a^2}
		\right),
		\]
		and set
		\(\Theta_z(z):=-\infty.\)
		Since \(\gamma_L(t)=t\) for \(t\leq0\),
		\[
		\Theta_z(\xi)
		=
		n\log\frac{q_z(\xi)}{a^2},
		\qquad
		\text{whenever }
		0<q_z(\xi)\leq a^2.
		\]
		Also,
		\(\gamma_L(t)\leq L,\)
		for
		\(t\in\mathbb R,\)
		so
		\(\Theta_z\leq nL\)
		on \(\mathbb B_n.\)
		Since \(q_z\) is a positive-definite quadratic form in
		\(\xi-z\), \(\log q_z\) is locally integrable near \(z\).
		Consequently,
		\(\Theta_z\in L_{\mathrm{loc}}^1(\mathbb B_n),\)
		and \(\Theta_z\) is smooth on
		\(\mathbb B_n\setminus\{z\}\).
		
		Set
		\(u_z
		:=
		\log(q_z/a^2).\)
		Since \(q_z\) is the squared norm of a holomorphic affine map,
		\(\log q_z\) is plurisubharmonic on
		\(\mathbb B_n\setminus\{z\}\). Away from \(z\), the chain rule gives
		\[
		H_{\Theta_z}
		=
		n\gamma_L'(u_z)H_{u_z}
		+
		n\gamma_L''(u_z)
		(\partial u_z)^T\overline{\partial u_z}.
		\]
		The first term is positive semidefinite because
		\(\gamma_L'\geq0\)
		and \(u_z\) is plurisubharmonic. The second term is supported where
		\(q_z\geq a^2.\)
		
		For every row vector \(\eta\in\mathbb C^n\), the
		Cauchy--Schwarz inequality associated with \(H_{\phi_\beta}(\xi)\)
		gives
		\[
		\left|
		\eta(\partial u_z(\xi))^T
		\right|^2
		\leq
		\left(
		\eta H_{\phi_\beta}(\xi)\overline{\eta}^{\,T}
		\right)
		|\bar\partial u_z(\xi)|_{\phi_\beta,\xi,*}^2.
		\]
		Therefore, by \eqref{eq:log-q-gradient},
		\[
		\begin{aligned}
			\eta H_{\Theta_z}(\xi)\overline{\eta}^{\,T}
			&\geq
			-
			\frac{
				n\|\vartheta'\|_\infty C_{a,\beta,n}
			}{L}
			\eta H_{\phi_\beta}(\xi)\overline{\eta}^{\,T}.
		\end{aligned}
		\]
		
		For the regularization argument below, choose \(L>1\) so large that
		\begin{equation}\label{eq:choice-L}
			\frac{
				n\|\vartheta'\|_\infty
				\max\{C_{a,\beta,n},C_{a/\sqrt2,\beta,n}\}
			}{L}
			\leq
			\varepsilon.
		\end{equation}
		Then
		\(\mathrm i\partial\bar\partial\Theta_z
		\geq
		-\varepsilon\,
		\mathrm i\partial\bar\partial\phi_\beta\)
		classically on \(\mathbb B_n\setminus\{z\}\).
		
		To prove the inequality in the sense of currents, set
		\[
		q_{z,\nu}
		:=
		q_z+\nu,
		\qquad
		\Theta_{z,\nu}
		:=
		n\gamma_L
		\left(
		\log\frac{q_{z,\nu}}{a^2}
		\right),
		\qquad
		0<\nu<\frac{a^2}{2}.
		\]
		The function
		\(\log(q_z+\nu)\)
		is smooth and plurisubharmonic on \(\mathbb B_n\). Moreover, the
		support of
		\[
		\gamma_L''
		\left(
		\log\frac{q_z+\nu}{a^2}
		\right)
		\]
		is contained in
		\[
		\{q_z+\nu\geq a^2\}
		\subset
		\left\{
		q_z\geq\frac{a^2}{2}
		\right\}.
		\]
		On this set,
		\[
		\bar\partial\log(q_z+\nu)
		=
		\frac{q_z}{q_z+\nu}
		\bar\partial\log q_z,
		\]
		and hence
		\[
		|\bar\partial\log(q_z+\nu)|_{\phi_\beta,\xi,*}^2
		\leq
		|\bar\partial\log q_z|_{\phi_\beta,\xi,*}^2
		\leq
		C_{a/\sqrt2,\beta,n}.
		\]
		Repeating the preceding Hessian estimate and using
		\eqref{eq:choice-L}, we obtain
		\(\mathrm i\partial\bar\partial\Theta_{z,\nu}
		\geq
		-\varepsilon\,
		\mathrm i\partial\bar\partial\phi_\beta\)
		uniformly for
		\(0<\nu<a^2/2.\)
		
		Finally,
		\(\log(q_z+\nu)
		\rightarrow
		\log q_z\)
		in
		\(L_{\mathrm{loc}}^1(\mathbb B_n)\)
		as \(\nu\to0^+\). Since \(\gamma_L\) is Lipschitz continuous, it
		follows that
		\(\Theta_{z,\nu}
		\rightarrow
		\Theta_z\)
		in
		\(L_{\mathrm{loc}}^1(\mathbb B_n).\)
		Passing to the limit in the sense of distributions gives
		\(\mathrm i\partial\bar\partial\Theta_z
		\geq
		-\varepsilon\,
		\mathrm i\partial\bar\partial\phi_\beta\)
		on all of \(\mathbb B_n\).
	\end{proof}
	
	\begin{theorem}\label{thm:one-point-interpolation}
		Fix \(0<\rho_0\leq1/5\). Let
		\(\psi\in C^2(\mathbb B_n)\) be real-valued and satisfy
		\(mH_{\phi_\beta}
		\leq
		H_\psi
		\leq
		MH_{\phi_\beta}\)
		for some \(m,M>0\). Then, for every \(z\in\mathbb B_n\), there
		exists \(f_z\in A_\psi^2\) such that
		\(\|f_z\|_{2,\psi}
		\leq C\)
		and
		\[
		|f_z(z)|
		=
		e^{\psi(z)}
		\delta(z)^{-\left(n(\beta+1)+1\right)/2},
		\]
		where \(C>0\) depends only on
		\(\beta,m,M,n\), and \(\rho_0\).
	\end{theorem}
	
	\begin{proof}
		Set
		\(r:=\rho_0/(4n).\)
		We first assume that
		\(z=(z_1,0,\ldots,0).\)
		Let \(q_z(\xi)\) be the function defined by \eqref{eq428}.
		Choose
		\(\vartheta\in C^\infty([0,\infty))\)
		such that
		\[
		0\leq\vartheta\leq1,
		\qquad
		\vartheta(t)=1
		\quad\text{for }0\leq t\leq1,
		\qquad
		\vartheta(t)=0
		\quad\text{for }t\geq2.
		\]
		Set
		\[
		\chi_z(\xi)
		:=
		\vartheta\left(\frac{q_z(\xi)}{r^2}\right).
		\]
		Then
		\[
		\chi_z=1
		\quad\text{on }\{q_z\leq r^2\},
		\qquad
		\operatorname{supp}\chi_z
		\subset
		\{q_z\leq2r^2\}.
		\]
		If \(q_z(\xi)\leq2r^2\), then
		\[
		|\xi_1-z_1|
		\leq
		\sqrt2\,r\delta(z)^{(\beta+2)/2}
		<
		2r\delta(z)^{(\beta+2)/2}
		\]
		and
		\[
		|\xi'|
		\leq
		\sqrt2\,r\delta(z)^{(\beta+1)/2}
		<
		2r\delta(z)^{(\beta+1)/2}.
		\]
		Consequently,
		\[
		\operatorname{supp}\chi_z
		\Subset
		D_{\phi_\beta}(z,2r),
		\qquad
		\operatorname{supp}\bar\partial\chi_z
		\subset
		\{r^2\leq q_z\leq2r^2\}.
		\]
		
		A direct calculation gives
		\[
		\bar\partial_1\chi_z(\xi)
		=
		\vartheta'\left(\frac{q_z(\xi)}{r^2}\right)
		\frac{\xi_1-z_1}{r^2\delta(z)^{\beta+2}},
		\]
		and, for \(2\leq j\leq n\),
		\[
		\bar\partial_j\chi_z(\xi)
		=
		\vartheta'\left(\frac{q_z(\xi)}{r^2}\right)
		\frac{\xi_j}{r^2\delta(z)^{\beta+1}}.
		\]
		Since \(q_z\leq2r^2\) on
		\(\operatorname{supp}\bar\partial\chi_z\), we obtain
		\[
		|\bar\partial_1\chi_z|
		\lesssim
		\delta(z)^{-(\beta+2)/2},
		\qquad
		|\bar\partial_j\chi_z|
		\lesssim
		\delta(z)^{-(\beta+1)/2},
		\quad
		2\leq j\leq n,
		\]
		where the implicit constants are allowed to depend on
		\(r\), and hence only on \(n\) and \(\rho_0\).
		
		Since
		\(\operatorname{supp}\bar\partial\chi_z
		\subset
		D_{\phi_\beta}(z,2r)
		\subset
		D_{\phi_\beta}(z,\rho_0),\)
		Lemma \ref{lem:dual-norm-comparison} gives
		\[
		\begin{aligned}
			|\bar\partial\chi_z(\xi)|_{\phi_\beta,\xi,*}^2
			\lesssim
			\delta(z)^{\beta+2}
			|\bar\partial_1\chi_z(\xi)|^2
			+
			\delta(z)^{\beta+1}
			\sum_{j=2}^n
			|\bar\partial_j\chi_z(\xi)|^2
			\lesssim1,
		\end{aligned}
		\]
		for
		\(\xi\in\operatorname{supp}\bar\partial\chi_z.\)
		Since
		\(2r\leq\rho_0/n,\)
		Lemma \ref{lem:A} gives a function
		\(\mathcal F_z\in H(D_{\phi_\beta}(z,2r))\)
		such that \(\mathcal F_z(z)=0\) and
		\begin{equation}\label{eq:interpolation-local-weight}
			\left|
			\psi(\xi)-\psi(z)-\operatorname{Re}\mathcal F_z(\xi)
			\right|
			\leq C,
			\qquad
			\xi\in D_{\phi_\beta}(z,2r).
		\end{equation}
		
		Applying Lemma \ref{lem:nonisotropic-log-pole} with
		\(a=2r\)
		and
		\(\varepsilon=m/2,\)
		we obtain a function \(\Theta_z\) such that
		\[
		\Theta_z(\xi)
		=
		n\log\frac{q_z(\xi)}{4r^2}
		\qquad
		\text{whenever }
		0<q_z(\xi)\leq4r^2,
		\]
		and
		\(\Theta_z\leq C\)
		on \(\mathbb B_n.\)
		Furthermore,
		\[
		\mathrm i\partial\bar\partial\Theta_z
		\geq
		-\frac m2\,
		\mathrm i\partial\bar\partial\phi_\beta.
		\]
		Since \(H_\psi\geq mH_{\phi_\beta}\), it follows that
		\[
		\mathrm i\partial\bar\partial
		(\psi+\Theta_z)
		\geq
		\frac m2\,
		\mathrm i\partial\bar\partial\phi_\beta.
		\]
		
		Set
		\(\Psi_z:=\psi+\Theta_z.\)
		Define
		\[
		G_z(\xi)
		:=
		\frac{
			e^{\mathcal F_z(\xi)+\psi(z)}
		}{
			\delta(z)^{\left(n(\beta+1)+1\right)/2}
		}
		\chi_z(\xi)
		\]
		on \(D_{\phi_\beta}(z,2r)\), and extend \(G_z\) by zero outside
		\(D_{\phi_\beta}(z,2r)\). Since
		\(\operatorname{supp}\chi_z
		\Subset
		D_{\phi_\beta}(z,2r),\)
		this extension is smooth on \(\mathbb B_n\).
		
		Moreover,
		\[
		\omega_z
		:=
		\bar\partial G_z
		=
		\frac{
			e^{\mathcal F_z+\psi(z)}
		}{
			\delta(z)^{\left(n(\beta+1)+1\right)/2}
		}
		\bar\partial\chi_z.
		\]
		Thus \(\omega_z\) is a smooth, compactly supported,
		\(\bar\partial\)-closed \((0,1)\)-form.
		
		The K\"ahler metric induced by
		\(\mathrm i\partial\bar\partial\phi_\beta\)
		is complete on \(\mathbb B_n\). Indeed, let
		\(\gamma:[0,1)\to\mathbb B_n\)
		be a piecewise \(C^1\) curve approaching the boundary. By
		\eqref{eq628a},
		\[
		|\gamma'(t)|_{\phi_\beta,\gamma(t)}
		\geq
		\sqrt\beta\,
		\delta(\gamma(t))^{-(\beta+2)/2}
		|\mathrm{P}_{\gamma(t)}\gamma'(t)|.
		\]
		Moreover,
		\[
		\left|
		\frac{d}{dt}\delta(\gamma(t))
		\right|
		\leq
		2|\mathrm{P}_{\gamma(t)}\gamma'(t)|.
		\]
		Consequently, the length of \(\gamma\) dominates a constant multiple
		of
		\[
		\int_0^1
		\delta(\gamma(t))^{-(\beta+2)/2}
		\left|
		\frac{d}{dt}\delta(\gamma(t))
		\right|dt.
		\]
		For \(0<T<1\), this integral is bounded below by
		\[
		\frac2\beta
		\left|
		\delta(\gamma(T))^{-\beta/2}
		-
		\delta(\gamma(0))^{-\beta/2}
		\right|,
		\]
		which tends to infinity as \(T\to1^-\).
		
		Applying the singular-weight \(L^2\)-estimate
		\cite[Theorem~5.1]{MR690650}, and using
		\[
		\mathrm i\partial\bar\partial\Psi_z
		\geq
		\frac m2\,
		\mathrm i\partial\bar\partial\phi_\beta,
		\]
		we obtain a solution \(\bar\partial u_z=\omega_z\) such that
		\begin{equation}\label{eq:uz-singular-L2}
			\int_{\mathbb B_n}|u_z|^2e^{-2\Psi_z}\,dV
			\lesssim
			\int_{\mathbb B_n}
			|\omega_z(\xi)|_{\phi_\beta,\xi,*}^2
			e^{-2\Psi_z(\xi)}\,dV(\xi).
		\end{equation}
		
		On \(\operatorname{supp}\omega_z\), we have
		\(r^2\leq q_z\leq2r^2.\)
		Hence
		\[
		n\log\frac14
		\leq
		\Theta_z
		\leq
		n\log\frac12
		\]
		on this set. In particular,
		\(|\Theta_z|\lesssim1\)
		on \(\operatorname{supp}\omega_z.\)
		Using the estimate for
		\(|\bar\partial\chi_z|_{\phi_\beta,\xi,*}\) and
		\eqref{eq:interpolation-local-weight}, we obtain
		\[
		\begin{aligned}
			\int_{\mathbb B_n}
			|\omega_z(\xi)|_{\phi_\beta,\xi,*}^2
			e^{-2\Psi_z(\xi)}\,dV(\xi)
			&\lesssim
			\frac1{\delta(z)^{n(\beta+1)+1}}
			\int_{\operatorname{supp}\omega_z}
			e^{2(
				\operatorname{Re}\mathcal F_z(\xi)
				+\psi(z)-\psi(\xi)
				)}
			\,dV(\xi)\\
			&\lesssim
			\frac{
				|D_{\phi_\beta}(z,2r)|
			}{
				\delta(z)^{n(\beta+1)+1}
			}
			\lesssim1,
		\end{aligned}
		\]
		where the last inequality follows from Lemma
		\ref{lem:Dphi-volume}. Therefore
		\[
		\int_{\mathbb B_n}
		|u_z|^2e^{-2\Psi_z}\,dV
		\lesssim1.
		\]
		Since \(\Theta_z\leq C\), we have
		\(e^{-2\psi}
		=
		e^{2\Theta_z}e^{-2\Psi_z}
		\lesssim
		e^{-2\Psi_z}.\)
		It follows that
		\(\|u_z\|_{2,\psi}
		\lesssim1.\)
		
		Because
		\(\omega_z=0\)
		whenever \(q_z<r^2,\)
		the function \(u_z\) is holomorphic on this set. Moreover, since
		\[
		\Theta_z
		=
		n\log\frac{q_z}{4r^2}
		\quad\text{on }\{0<q_z<r^2\},
		\]
		estimate \eqref{eq:uz-singular-L2} gives
		\[
		\int_{\{q_z<r^2\}}
		|u_z|^2e^{-2\psi}
		\left(
		\frac{q_z}{4r^2}
		\right)^{-2n}
		dV
		<
		\infty.
		\]
		
		We claim that
		\(u_z(z)=0.\)
		Indeed, introduce the linear coordinates
		\[
		y_1
		:=
		\frac{\xi_1-z_1}{\delta(z)^{(\beta+2)/2}},
		\qquad
		y'
		:=
		\frac{\xi'}{\delta(z)^{(\beta+1)/2}}.
		\]
		Then
		\(q_z(\xi)=|y|^2\)
		and
		\[
		dV(\xi)
		=
		\delta(z)^{n(\beta+1)+1}dV(y).
		\]
		If \(u_z(z)\neq0\), then, since \(u_z\) is holomorphic near \(z\)
		and \(\psi\) is continuous, there exists a neighborhood of \(z\)
		on which
		\(|u_z|^2e^{-2\psi}
		\geq c>0.\)
		The preceding integral would then dominate a positive constant
		multiple of
		\[
		\int_{|y|<\varepsilon}
		|y|^{-4n}\,dV(y),
		\]
		which diverges in real dimension \(2n\). This contradiction proves
		that
		\(u_z(z)=0.\)
		
		We also have
		\[
		\begin{aligned}
			\|G_z\|_{2,\psi}^2
			&=
			\frac1{\delta(z)^{n(\beta+1)+1}}
			\int_{\operatorname{supp}\chi_z}
			e^{2(
				\operatorname{Re}\mathcal F_z(\xi)
				+\psi(z)-\psi(\xi)
				)}
			|\chi_z(\xi)|^2\,dV(\xi)\\
			&\lesssim
			\frac{
				|D_{\phi_\beta}(z,2r)|
			}{
				\delta(z)^{n(\beta+1)+1}
			}\lesssim1.
		\end{aligned}
		\]
		
		Set
		\(f_z:=G_z-u_z.\)
		Since
		\(\bar\partial f_z
		=
		\bar\partial G_z-\bar\partial u_z
		=
		0\)
		in the sense of distributions, \(f_z\) is holomorphic on
		\(\mathbb B_n\). Moreover,
		\[
		\|f_z\|_{2,\psi}
		\leq
		\|G_z\|_{2,\psi}
		+
		\|u_z\|_{2,\psi}
		\lesssim1,
		\]
		so \(f_z\in A_\psi^2\).
		
		Finally,
		\[
		\chi_z(z)=1,
		\qquad
		\mathcal F_z(z)=0,
		\qquad
		u_z(z)=0.
		\]
		Therefore
		\[
		f_z(z)
		=
		G_z(z)
		=
		\frac{
			e^{\psi(z)}
		}{
			\delta(z)^{\left(n(\beta+1)+1\right)/2}
		}.
		\]
		
		Now let \(z\in\mathbb B_n\) be arbitrary. Choose a unitary matrix
		\(U\) such that
		\(Uz=(|z|,0,\ldots,0),\)
		and set
		\(\widetilde\psi
		:=
		\psi\circ U^{-1}.\)
		By Lemma \ref{uni1},
		\[
		mH_{\phi_\beta}
		\leq
		H_{\widetilde\psi}
		\leq
		MH_{\phi_\beta}.
		\]
		Applying the preceding construction to \(\widetilde\psi\) at
		\(Uz\), we obtain a function
		\(\widetilde f_{Uz}
		\in
		A_{\widetilde\psi}^2\)
		such that
		\[
		\|\widetilde f_{Uz}\|_{2,\widetilde\psi}
		\leq C
		\]
		and
		\[
		\left|
		\widetilde f_{Uz}(Uz)
		\right|
		=
		e^{\widetilde\psi(Uz)}
		\delta(Uz)^{-\left(n(\beta+1)+1\right)/2}.
		\]
		
		Define
		\(f_z
		:=
		\widetilde f_{Uz}\circ U.\)
		By the unitary invariance of Lebesgue measure,
		\[
		\begin{aligned}
			\|f_z\|_{2,\psi}^2
			&=
			\int_{\mathbb B_n}
			|\widetilde f_{Uz}(U\xi)|^2
			e^{-2\psi(\xi)}\,dV(\xi)\\
			&=
			\int_{\mathbb B_n}
			|\widetilde f_{Uz}(\eta)|^2
			e^{-2\widetilde\psi(\eta)}\,dV(\eta)\\
			&=
			\|\widetilde f_{Uz}\|_{2,\widetilde\psi}^2.
		\end{aligned}
		\]
		Also,
		\[
		|f_z(z)|
		=
		|\widetilde f_{Uz}(Uz)|
		=
		e^{\psi(z)}
		\delta(z)^{-\left(n(\beta+1)+1\right)/2}.
		\]
		This completes the proof.
	\end{proof}
	
	\begin{corollary}\label{cor:kernel-diagonal-lower}
		Under the assumptions of Theorem
		\ref{thm:one-point-interpolation},
		\[
		K_\psi(z,z)
		\gtrsim
		e^{2\psi(z)}
		\delta(z)^{-\left(n(\beta+1)+1\right)},
		\qquad z\in\mathbb B_n.
		\]
	\end{corollary}
	
	\begin{proof}
		Let \(f_z\) be given by Theorem
		\ref{thm:one-point-interpolation}. Then
		\[
		\begin{aligned}
			K_\psi(z,z)
			=
			\sup_{0\neq f\in A_\psi^2}
			\frac{|f(z)|^2}{\|f\|_{2,\psi}^2}
			\geq
			\frac{|f_z(z)|^2}{\|f_z\|_{2,\psi}^2}
			\gtrsim
			e^{2\psi(z)}
			\delta(z)^{-\left(n(\beta+1)+1\right)}.
		\end{aligned}
		\]
	\end{proof}
	
	\begin{lemma}\label{lem:Q-duality}
		For \(f\in C^1(\mathbb B_n;\mathbb C)\),
		\[
		Q_f(z)
		=
		\sup_{\xi\neq0}
		\frac{|\xi Df(z)^T|^2}
		{\xi H_{\phi_\beta}(z)\overline{\xi}^{\,T}}.
		\]
	\end{lemma}
	
	\begin{proof}
		Set \(\eta:=\xi H_{\phi_\beta}(z)^{1/2}.\) Then the quotient becomes
		\[
		\frac{
			|\eta H_{\phi_\beta}(z)^{-1/2}Df(z)^T|^2
		}{|\eta|^2}.
		\]
		Taking the supremum over \(\eta\neq0\) gives
		\[
		|H_{\phi_\beta}(z)^{-1/2}Df(z)^T|^2
		=
		Q_f(z).
		\]
	\end{proof}
	
	\begin{lemma}\label{lem:near-diagonal-persistence}
		Fix \(0<\rho_0\leq1/5\). Let
		\(\psi\in C^2(\mathbb B_n)\) be real-valued and
		plurisubharmonic, and assume that
		\(H_\psi\leq MH_{\phi_\beta}\)
		for some \(M>0\). For every \(c>0\), there exists \(r_0>0\),
		depending only on \(\beta,c,M,n\), and \(\rho_0\), such that the
		following holds: whenever \(z\in\mathbb B_n\) and \(f\in A_\psi^2\)
		satisfy
		\[
		|f(z)|e^{-\psi(z)}
		\geq
		c\,\delta(z)^{-\left(n(\beta+1)+1\right)/2}
		\|f\|_{2,\psi},
		\]
		one has
		\[
		|f(w)|e^{-\psi(w)}
		\geq
		\frac c2\,
		\delta(z)^{-\left(n(\beta+1)+1\right)/2}
		\|f\|_{2,\psi}
		\]
		for every \(w\in\mathbb B_n\) satisfying
		\(d_{\phi_\beta}(z,w)\leq r_0.\)
	\end{lemma}
	
	\begin{proof}
		Set
		\(a:=\rho_0/2,\)
		and
		\(G:=|f|^2e^{-2\psi}.\)
		Then \(G\in C^1(\mathbb B_n)\) is real-valued. Proposition
		\ref{qf}, applied with
		\(p=2\)
		and
		\(\gamma=2,\)
		gives
		\[
		Q_G(\xi)
		\lesssim
		\left(
		\frac1{|D_{\phi_\beta}(\xi,a)|}
		\int_{D_{\phi_\beta}(\xi,a)}
		|f(\zeta)e^{-\psi(\zeta)}|^2\,dV(\zeta)
		\right)^2.
		\]
		Since
		\[
		\int_{D_{\phi_\beta}(\xi,a)}
		|f(\zeta)e^{-\psi(\zeta)}|^2\,dV(\zeta)
		\leq
		\|f\|_{2,\psi}^2,
		\]
		we obtain
		\begin{equation}\label{eq:persistence-QG}
			Q_G(\xi)^{1/2}
			\lesssim
			\frac{\|f\|_{2,\psi}^2}
			{|D_{\phi_\beta}(\xi,a)|},
			\qquad
			\xi\in\mathbb B_n.
		\end{equation}
		
		Let \(r_\beta>0\) and \(C_\beta\geq1\) be the constants in Lemma
		\ref{lem:local-ball-cylinder-comparison}, and set
		\[
		r_*
		:=
		\frac12
		\min\left\{
		r_\beta,
		\frac{\rho_0}{C_\beta}
		\right\}.
		\]
		If
		\(d_{\phi_\beta}(z,\xi)<r_*,\)
		then Lemma \ref{lem:local-ball-cylinder-comparison} gives
		\[
		\xi
		\in
		D_{\phi_\beta}(z,C_\beta r_*)
		\subset
		D_{\phi_\beta}(z,\rho_0).
		\]
		Lemma \ref{lem:delta-comparison} therefore yields
		\begin{equation}\label{eq:persistence-delta-comparison}
			\delta(\xi)\asymp\delta(z).
		\end{equation}
		Moreover, Lemma \ref{lem:Dphi-volume} and
		\(a=\rho_0/2\) give
		\[
		\begin{aligned}
			|D_{\phi_\beta}(\xi,a)|
			&\asymp
			a^{2n}\delta(\xi)^{n(\beta+1)+1}\\
			&\asymp
			\delta(z)^{n(\beta+1)+1}.
		\end{aligned}
		\]
		Consequently, \eqref{eq:persistence-QG} implies
		\begin{equation}\label{eq:persistence-local-QG}
			Q_G(\xi)^{1/2}
			\leq
			C_1\delta(z)^{-\left(n(\beta+1)+1\right)}
			\|f\|_{2,\psi}^2
		\end{equation}
		whenever
		\(d_{\phi_\beta}(z,\xi)<r_*,\)
		where \(C_1>0\) depends only on
		\(\beta,M,n\), and \(\rho_0\).
		
		Let \(w\in\mathbb B_n\) satisfy
		\(d_{\phi_\beta}(z,w)\leq r_*/2.\)
		Choose
		\(0<\eta<r_*-d_{\phi_\beta}(z,w).\)
		By the definition of \(d_{\phi_\beta}\), there exists a piecewise
		\(C^1\) curve
		\(\gamma:[0,1]\to\mathbb B_n\)
		joining \(z\) to \(w\) such that
		\[
		\ell_{\phi_\beta}(\gamma)
		<
		d_{\phi_\beta}(z,w)+\eta
		<
		r_*.
		\]
		For every \(t\in[0,1]\),
		\[
		\begin{aligned}
			d_{\phi_\beta}(z,\gamma(t))
			\leq
			\ell_{\phi_\beta}\bigl(\gamma|_{[0,t]}\bigr)
			\leq
			\ell_{\phi_\beta}(\gamma)
			<
			r_*.
		\end{aligned}
		\]
		Thus \eqref{eq:persistence-local-QG} holds at \(\gamma(t)\) for
		every \(t\in[0,1]\).
		
		Since \(G\) is real-valued,
		\[
		\frac{d}{dt}G(\gamma(t))
		=
		2\operatorname{Re}
		\left(
		\gamma'(t)DG(\gamma(t))^T
		\right)
		\]
		at every point where \(\gamma\) is differentiable. Hence
		\[
		\left|
		\frac{d}{dt}G(\gamma(t))
		\right|
		\leq
		2
		\left|
		\gamma'(t)DG(\gamma(t))^T
		\right|.
		\]
		By Lemma \ref{lem:Q-duality},
		\[
		\left|
		\gamma'(t)DG(\gamma(t))^T
		\right|
		\leq
		Q_G(\gamma(t))^{1/2}
		|\gamma'(t)|_{\phi_\beta,\gamma(t)}.
		\]
		Using \eqref{eq:persistence-local-QG}, we obtain
		\[
		\left|
		\frac{d}{dt}G(\gamma(t))
		\right|
		\leq
		2C_1
		\delta(z)^{-\left(n(\beta+1)+1\right)}
		\|f\|_{2,\psi}^2
		|\gamma'(t)|_{\phi_\beta,\gamma(t)}.
		\]
		Integrating along \(\gamma\) gives
		\[
		\begin{aligned}
			|G(z)-G(w)|
			&\leq
			2C_1
			\delta(z)^{-\left(n(\beta+1)+1\right)}
			\|f\|_{2,\psi}^2
			\ell_{\phi_\beta}(\gamma)\\
			&<
			2C_1
			\delta(z)^{-\left(n(\beta+1)+1\right)}
			\|f\|_{2,\psi}^2
			\bigl(d_{\phi_\beta}(z,w)+\eta\bigr).
		\end{aligned}
		\]
		Letting \(\eta\to0^+\), we conclude that
		\begin{equation}\label{eq:persistence-G-Lipschitz}
			|G(z)-G(w)|
			\leq
			C_2
			\delta(z)^{-\left(n(\beta+1)+1\right)}
			\|f\|_{2,\psi}^2
			d_{\phi_\beta}(z,w),
		\end{equation}
		where \(C_2:=2C_1\).
		
		The hypothesis at \(z\) gives
		\[
		\begin{aligned}
			G(z)
			=
			|f(z)|^2e^{-2\psi(z)}
			\geq
			c^2
			\delta(z)^{-\left(n(\beta+1)+1\right)}
			\|f\|_{2,\psi}^2.
		\end{aligned}
		\]
		Set
		\[
		r_0
		:=
		\min\left\{
		\frac{r_*}{2},
		\frac{c^2}{2C_2}
		\right\}.
		\]
		If
		\(d_{\phi_\beta}(z,w)\leq r_0,\)
		then \eqref{eq:persistence-G-Lipschitz} gives
		\[
		\begin{aligned}
			G(w)
			\geq
			G(z)-|G(z)-G(w)|
			\geq
			\frac{c^2}{2}
			\delta(z)^{-\left(n(\beta+1)+1\right)}
			\|f\|_{2,\psi}^2.
		\end{aligned}
		\]
		Taking square roots, we obtain
		\[
		\begin{aligned}
			|f(w)|e^{-\psi(w)}
			\geq
			\frac{c}{\sqrt2}
			\delta(z)^{-\left(n(\beta+1)+1\right)/2}
			\|f\|_{2,\psi}
			\geq
			\frac c2
			\delta(z)^{-\left(n(\beta+1)+1\right)/2}
			\|f\|_{2,\psi}.
		\end{aligned}
		\]
		This completes the proof.
	\end{proof}
	
	\begin{lemma}\label{lem:kernel-near-diagonal-lower}
		Fix \(0<\rho_0\leq1/5\). Let
		\(\psi\in C^2(\mathbb B_n)\) be real-valued and assume that
		\(mH_{\phi_\beta}
		\leq
		H_\psi
		\leq
		MH_{\phi_\beta}\)
		for some \(m,M>0\). Then there exists \(r_0>0\), depending only on
		\(\beta,m,M,n\), and \(\rho_0\), such that
		\[
		|K_\psi(z,w)|
		\gtrsim
		e^{\psi(z)+\psi(w)}
		\delta(z)^{-\left(n(\beta+1)+1\right)}
		\]
		whenever
		\(z,w\in\mathbb B_n\)
		and
		\(d_{\phi_\beta}(z,w)\leq r_0.\)
		The implicit constant depends only on
		\(\beta,m,M,n\), and \(\rho_0\).
	\end{lemma}
	
	\begin{proof}
		By Corollary \ref{cor:kernel-diagonal-lower}, there exists a constant
		\(c_*>0\), depending only on
		\(\beta,m,M,n\), and \(\rho_0\), such that
		\[
		K_\psi(z,z)^{1/2}e^{-\psi(z)}
		\geq
		c_*\delta(z)^{-\left(n(\beta+1)+1\right)/2},
		\qquad
		z\in\mathbb B_n.
		\]
		
		Fix \(z\in\mathbb B_n\), and set
		\(f_z
		:=
		K_\psi(\cdot,z).\)
		By the reproducing property,
		\(\|f_z\|_{2,\psi}^2
		=
		K_\psi(z,z),\)
		and
		\(f_z(z)=K_\psi(z,z).\)
		Consequently,
		\[
		\begin{aligned}
			|f_z(z)|e^{-\psi(z)}
			&=
			K_\psi(z,z)e^{-\psi(z)}\\
			&=
			K_\psi(z,z)^{1/2}e^{-\psi(z)}
			\|f_z\|_{2,\psi}\\
			&\geq
			c_*\delta(z)^{-\left(n(\beta+1)+1\right)/2}
			\|f_z\|_{2,\psi}.
		\end{aligned}
		\]
		
		Apply Lemma \ref{lem:near-diagonal-persistence} with \(c=c_*\).
		There exists \(r_0>0\), depending only on
		\(\beta,m,M,n\), and \(\rho_0\), such that
		\[
		|f_z(w)|e^{-\psi(w)}
		\geq
		\frac{c_*}{2}
		\delta(z)^{-\left(n(\beta+1)+1\right)/2}
		\|f_z\|_{2,\psi}
		\]
		whenever
		\(d_{\phi_\beta}(z,w)\leq r_0.\)
		Since
		\(f_z(w)=K_\psi(w,z)\)
		and
		\(\|f_z\|_{2,\psi}=K_\psi(z,z)^{1/2},\)
		we obtain
		\[
		|K_\psi(w,z)|
		\geq
		\frac{c_*}{2}
		e^{\psi(w)}
		\delta(z)^{-\left(n(\beta+1)+1\right)/2}
		K_\psi(z,z)^{1/2}.
		\]
		Using the diagonal lower estimate once more gives
		\[
		K_\psi(z,z)^{1/2}
		\geq
		c_*e^{\psi(z)}
		\delta(z)^{-\left(n(\beta+1)+1\right)/2}.
		\]
		Therefore
		\[
		|K_\psi(w,z)|
		\geq
		\frac{c_*^2}{2}
		e^{\psi(z)+\psi(w)}
		\delta(z)^{-\left(n(\beta+1)+1\right)}.
		\]
		Finally, the Hermitian symmetry of the reproducing kernel gives
		\(|K_\psi(z,w)|
		=
		|K_\psi(w,z)|,\)
		which proves the result.
	\end{proof}
	
	\subsection{An off-diagonal upper bound}
	For a positive-definite Hermitian matrix \(H\) and a
	\((1,0)\)-form
	\(\theta=\sum_{j=1}^n\theta_j\,dz_j\), we use the convention
	\[
	|\theta|_{H,*}^2
	:=
	\overline{(\theta_1,\ldots,\theta_n)}
	H^{-1}
	(\theta_1,\ldots,\theta_n)^T.
	\]
	Thus, for every real-valued \(u\in C^1(\mathbb B_n)\),
	\[
	|\partial u(z)|_{\phi_\beta,z,*}^2
	=
	|\bar\partial u(z)|_{\phi_\beta,z,*}^2
	=
	Q_u(z).
	\]
	\begin{lemma}\label{lem:smooth-distance}
		For every \(z\in\mathbb B_n\) and every \(\varepsilon>0\), there
		exists
		\(u_{z,\varepsilon}\in C^\infty(\mathbb B_n;\mathbb R)\)
		such that
		\[
		|u_{z,\varepsilon}(\zeta)-d_{\phi_\beta}(z,\zeta)|
		\leq
		\varepsilon,
		\qquad
		|\partial u_{z,\varepsilon}(\zeta)|_{\phi_\beta,\zeta,*}
		\leq
		1,
		\qquad
		\zeta\in\mathbb B_n.
		\]
	\end{lemma}
	
	\begin{proof}
		The function
		\(\zeta\mapsto d_{\phi_\beta}(z,\zeta)\)
		is \(1\)-Lipschitz with respect to \(d_{\phi_\beta}\). By
		\cite[Theorem~1]{MR2280987}, there exists
		\(u_{z,\varepsilon}\in C^\infty(\mathbb B_n;\mathbb R)\)
		such that
		\[
		|u_{z,\varepsilon}(\zeta)-d_{\phi_\beta}(z,\zeta)|
		\leq
		\varepsilon
		\]
		and
		\[
		\operatorname{Lip}_{d_{\phi_\beta}}(u_{z,\varepsilon})
		:=
		\sup_{\zeta\neq\eta}
		\frac{
			|u_{z,\varepsilon}(\zeta)-u_{z,\varepsilon}(\eta)|
		}{
			d_{\phi_\beta}(\zeta,\eta)
		}
		\leq
		2.
		\]
		For every real-valued \(u\in C^1(\mathbb B_n)\),
		Lemma~\ref{lem:Q-duality} gives
		\[
		2|\partial u(\zeta)|_{\phi_\beta,\zeta,*}
		=
		\sup_{\xi\neq0}
		\frac{|du_\zeta(\xi)|}
		{|\xi|_{\phi_\beta,\zeta}}
		\leq
		\operatorname{Lip}_{d_{\phi_\beta}}(u),
		\]
		where
		\(du_\zeta(\xi)=2\operatorname{Re}(\xi Du(\zeta)^T)\).
		Applying this to \(u=u_{z,\varepsilon}\) proves the desired
		gradient bound.
	\end{proof}
	
	\begin{lemma}\label{lem:off-diagonal-cutoff}
		For every \(\xi\in\mathbb B_n\) and every \(r>0\), there exists
		\(\chi_\xi\in C_c^\infty(\mathbb B_n;[0,1])\)
		such that
		\[
		\chi_\xi\equiv1
		\quad\text{on }
		B_{\phi_\beta}\left(\xi,\frac r4\right),
		\qquad
		\operatorname{supp}\chi_\xi
		\subset
		B_{\phi_\beta}(\xi,r),
		\]
		and
		\begin{equation}\label{eq:off-diagonal-cutoff}
			|\bar\partial\chi_\xi(\zeta)|_{\phi_\beta,\zeta,*}^2
			\lesssim
			r^{-2}\chi_\xi(\zeta),
			\qquad
			\zeta\in\mathbb B_n.
		\end{equation}
		The implicit constant is independent of \(\xi\) and \(r\).
	\end{lemma}
	
	\begin{proof}
		Apply Lemma \ref{lem:smooth-distance} with
		\(\varepsilon=r/16\), and let
		\(u_{\xi,r/16}\) be the resulting function. Choose a nonincreasing
		function
		\(\vartheta\in C^\infty(\mathbb R;[0,1])\)
		such that
		\[
		\vartheta(t)=1
		\quad\text{for }t\leq\frac38,
		\qquad
		\vartheta(t)=0
		\quad\text{for }t\geq\frac78.
		\]
		Set
		\[
		\chi_\xi(\zeta)
		:=
		\vartheta\left(
		\frac{u_{\xi,r/16}(\zeta)}r
		\right)^2.
		\]
		If
		\(d_{\phi_\beta}(\xi,\zeta)\leq r/4,\)
		then
		\[
		u_{\xi,r/16}(\zeta)
		\leq
		d_{\phi_\beta}(\xi,\zeta)+\frac r{16}
		\leq
		\frac{5r}{16}
		<
		\frac{3r}{8},
		\]
		and hence \(\chi_\xi(\zeta)=1\).
		
		If \(\chi_\xi(\zeta)\neq0\), then
		\[
		u_{\xi,r/16}(\zeta)<\frac{7r}{8},
		\]
		and therefore
		\[
		d_{\phi_\beta}(\xi,\zeta)
		\leq
		u_{\xi,r/16}(\zeta)+\frac r{16}
		<
		\frac{15r}{16}.
		\]
		Since the metric induced by \(H_{\phi_\beta}\) is complete, closed
		\(d_{\phi_\beta}\)-balls are compact. It follows that
		\[
		\operatorname{supp}\chi_\xi
		\Subset
		B_{\phi_\beta}(\xi,r).
		\]
		
		Finally,
		\[
		\bar\partial\chi_\xi
		=
		\frac2r
		\vartheta\left(
		\frac{u_{\xi,r/16}}r
		\right)
		\vartheta'\left(
		\frac{u_{\xi,r/16}}r
		\right)
		\bar\partial u_{\xi,r/16}.
		\]
		Since \(u_{\xi,r/16}\) is real-valued, Lemma
		\ref{lem:smooth-distance} gives
		\[
		|\bar\partial u_{\xi,r/16}(\zeta)|_{\phi_\beta,\zeta,*}
		=
		|\partial u_{\xi,r/16}(\zeta)|_{\phi_\beta,\zeta,*}
		\leq1.
		\]
		Consequently,
		\[
		\begin{aligned}
			|\bar\partial\chi_\xi(\zeta)|_{\phi_\beta,\zeta,*}^2
			\leq
			\frac{
				4\|\vartheta'\|_\infty^2
			}{r^2}
			\vartheta\left(
			\frac{u_{\xi,r/16}(\zeta)}r
			\right)^2
			\lesssim
			r^{-2}\chi_\xi(\zeta),
		\end{aligned}
		\]
		which proves \eqref{eq:off-diagonal-cutoff}.
	\end{proof}
	
	\begin{theorem}\label{thm:kernel-off-diagonal-upper}
		Fix \(0<\rho_0\leq1/5\). Let
		\(\psi\in C^2(\mathbb B_n)\) be real-valued and assume that
		\(mH_{\phi_\beta}
		\leq
		H_\psi
		\leq
		MH_{\phi_\beta}\)
		for some \(m,M>0\). Then there exist \(C>0\) and \(\sigma>0\),
		depending only on
		\(\beta,m,M,n\), and \(\rho_0\), such that
		\[
		|K_\psi(z,w)|^2
		\leq
		C
		\frac{
			e^{2\psi(z)+2\psi(w)}
		}{
			\delta(z)^{n(\beta+1)+1}
			\delta(w)^{n(\beta+1)+1}
		}
		e^{-\sigma d_{\phi_\beta}(z,w)},
		\qquad
		z,w\in\mathbb B_n.
		\]
	\end{theorem}
	
	\begin{proof}
		The proof is an adaptation of Delin's weighted minimal-solution
		argument \cite{MR1656004}. Let \(C_0\geq1\) be the constant in
		Lemma \ref{lem:local-ball-cylinder-comparison}. Choose \(r>0\),
		depending only on
		\(\beta,n\), and \(\rho_0\), sufficiently small that Lemma
		\ref{lem:local-ball-cylinder-comparison} applies with radius
		\(r/4\) and
		\[
		\frac{r}{4C_0}<\frac{\rho_0}{n}.
		\]
		Set
		\[
		a:=\frac{r}{4C_0}.
		\]
		Applying Lemma \ref{lem:local-ball-cylinder-comparison} with radius
		\(r/4\), we obtain
		\begin{equation}\label{eq:off-diagonal-D-in-B}
			D_{\phi_\beta}(\xi,a)
			\subset
			B_{\phi_\beta}\left(\xi,\frac r4\right),
			\qquad
			\xi\in\mathbb B_n.
		\end{equation}
		
		For every \(\xi\in\mathbb B_n\), let
		\(\chi_\xi\in C_c^\infty(\mathbb B_n;[0,1])\)
		be given by Lemma \ref{lem:off-diagonal-cutoff}. Thus
		\[
		\chi_\xi\equiv1
		\quad\text{on }
		B_{\phi_\beta}\left(\xi,\frac r4\right),
		\qquad
		\operatorname{supp}\chi_\xi
		\subset
		B_{\phi_\beta}(\xi,r),
		\]
		and
		\[
		|\bar\partial\chi_\xi(\zeta)|_{\phi_\beta,\zeta,*}^2
		\lesssim
		r^{-2}\chi_\xi(\zeta),
		\qquad
		\zeta\in\mathbb B_n.
		\]
		
		Fix
		\(\sigma:=\sqrt m.\)
		Suppose first that
		\(d_{\phi_\beta}(z,w)\leq2r.\)
		The diagonal estimate in Lemma
		\ref{lem:kernel-near-diagonal-upper}, together with the
		Cauchy--Schwarz inequality, gives
		\[
		\begin{aligned}
			|K_\psi(z,w)|^2
			\leq
			K_\psi(z,z)K_\psi(w,w)
			\lesssim
			\frac{
				e^{2\psi(z)+2\psi(w)}
			}{
				\delta(z)^{n(\beta+1)+1}
				\delta(w)^{n(\beta+1)+1}
			}.
		\end{aligned}
		\]
		Since
		\[
		1
		\leq
		e^{2\sigma r}
		e^{-\sigma d_{\phi_\beta}(z,w)},
		\]
		the desired estimate follows in this case.
		
		Assume now that
		\(d_{\phi_\beta}(z,w)>2r.\)
		Set
		\(K_z(\zeta):=K_\psi(\zeta,z)\)
		and
		\[
		J_{z,w}
		:=
		\int_{\mathbb B_n}
		\chi_w(\zeta)|K_z(\zeta)|^2
		e^{-2\psi(\zeta)}\,dV(\zeta).
		\]
		Since \(a<\rho_0/n\), Proposition \ref{bi}, applied at \(w\) with
		radius \(a\), gives
		\[
		\begin{aligned}
			|K_\psi(w,z)|^2e^{-2\psi(w)}
			&\lesssim
			\frac1{|D_{\phi_\beta}(w,a)|}
			\int_{D_{\phi_\beta}(w,a)}
			|K_z(\zeta)|^2e^{-2\psi(\zeta)}\,dV(\zeta).
		\end{aligned}
		\]
		By \eqref{eq:off-diagonal-D-in-B},
		\[
		D_{\phi_\beta}(w,a)
		\subset
		B_{\phi_\beta}\left(w,\frac r4\right),
		\]
		and hence \(\chi_w=1\) on \(D_{\phi_\beta}(w,a)\). Thus Lemma
		\ref{lem:Dphi-volume} yields
		\begin{equation}\label{eq:off-diagonal-local-kernel}
			|K_\psi(w,z)|^2e^{-2\psi(w)}
			\lesssim
			\delta(w)^{-\left(n(\beta+1)+1\right)}
			J_{z,w}.
		\end{equation}
		
		Let
		\(P_\psi:L_\psi^2\rightarrow A_\psi^2\)
		denote the orthogonal Bergman projection, and define
		\[
		h:=P_\psi(\chi_wK_z),
		\qquad
		v:=\chi_wK_z-h.
		\]
		Then
		\(v\perp A_\psi^2,\)
		and hence \(v\) is the \(L_\psi^2\)-minimal solution of
		\(\bar\partial v=K_z\bar\partial\chi_w.\)
		The \((0,1)\)-form \(K_z\bar\partial\chi_w\) is
		\(\bar\partial\)-closed. Moreover, since \(h\in A_\psi^2\), the
		reproducing property gives
		\[
		\begin{aligned}
			h(z)
			=
			\langle h,K_z\rangle_\psi
			=
			\langle\chi_wK_z,K_z\rangle_\psi
			=
			J_{z,w}.
		\end{aligned}
		\]
		
		If \(\zeta\in D_{\phi_\beta}(z,a)\), then
		\(d_{\phi_\beta}(z,\zeta)<\frac r4.\)
		If \(\chi_w(\zeta)\neq0\), then
		\[
		\zeta\in\operatorname{supp}\chi_w
		\subset
		B_{\phi_\beta}(w,r),
		\]
		and consequently
		\[
		\begin{aligned}
			d_{\phi_\beta}(z,w)
			\leq
			d_{\phi_\beta}(z,\zeta)
			+
			d_{\phi_\beta}(\zeta,w)
			<
			\frac r4+r
			<
			2r,
		\end{aligned}
		\]
		which contradicts the present assumption. It follows that
		\(\chi_w(\zeta)=0\)
		whenever
		\(\zeta\in D_{\phi_\beta}(z,a)\). Hence
		\begin{equation}\label{eq:off-diagonal-v-minus-h}
			v=-h
			\quad\text{on }D_{\phi_\beta}(z,a).
		\end{equation}
		
		Let \(u_z\) be given by Lemma \ref{lem:smooth-distance} with
		\(\varepsilon=1\), and set
		\[
		W(\zeta):=e^{-\sigma u_z(\zeta)}.
		\]
		Since
		\(H_{2\psi}
		=
		2H_\psi
		\geq
		2mH_{\phi_\beta},\)
		we have
		\[
		H_{2\psi}^{-1}
		\leq
		\frac1{2m}H_{\phi_\beta}^{-1}.
		\]
		Consequently,
		\[
		\begin{aligned}
			|\partial W(\zeta)|_{H_{2\psi}(\zeta),*}
			&=
			\sigma W(\zeta)
			|\partial u_z(\zeta)|_{H_{2\psi}(\zeta),*}\\
			&\leq
			\frac{\sigma}{\sqrt{2m}}
			W(\zeta)
			|\partial u_z(\zeta)|_{\phi_\beta,\zeta,*}\\
			&\leq
			\frac1{\sqrt2}W(\zeta).
		\end{aligned}
		\]
		Since \(1/\sqrt2<\sqrt2\), \cite[Theorem~1]{MR1656004},
		applied with the strictly plurisubharmonic weight \(2\psi\), gives
		\[
		\begin{aligned}
			\int_{\mathbb B_n}
			|v|^2e^{-2\psi}W\,dV
			&\lesssim
			\int_{\mathbb B_n}
			|K_z\bar\partial\chi_w|_{H_{2\psi},*}^2
			e^{-2\psi}W\,dV\\
			&\lesssim
			\int_{\mathbb B_n}
			|K_z|^2
			|\bar\partial\chi_w(\zeta)|_{\phi_\beta,\zeta,*}^2
			e^{-2\psi}W\,dV\\
			&\lesssim
			\int_{\mathbb B_n}
			\chi_w|K_z|^2e^{-2\psi}W\,dV.
		\end{aligned}
		\]
		
		For
		\(\zeta\in\operatorname{supp}\chi_w\), Lemma
		\ref{lem:smooth-distance} and the triangle inequality give
		\[
		\begin{aligned}
			u_z(\zeta)
			&\geq
			d_{\phi_\beta}(z,\zeta)-1\\
			&\geq
			d_{\phi_\beta}(z,w)
			-
			d_{\phi_\beta}(w,\zeta)-1\\
			&>
			d_{\phi_\beta}(z,w)-r-1.
		\end{aligned}
		\]
		Therefore
		\[
		W(\zeta)
		\leq
		e^{\sigma(r+1)}
		e^{-\sigma d_{\phi_\beta}(z,w)}
		\lesssim
		e^{-\sigma d_{\phi_\beta}(z,w)}
		\]
		on \(\operatorname{supp}\chi_w\), and hence
		\begin{equation}\label{eq:off-diagonal-weighted-v}
			\int_{\mathbb B_n}
			|v|^2e^{-2\psi}W\,dV
			\lesssim
			e^{-\sigma d_{\phi_\beta}(z,w)}
			J_{z,w}.
		\end{equation}
		
		On \(D_{\phi_\beta}(z,a)\), one has
		\(d_{\phi_\beta}(z,\zeta)<\frac r4.\)
		Thus
		\[
		u_z(\zeta)
		\leq
		d_{\phi_\beta}(z,\zeta)+1
		<
		1+\frac r4,
		\]
		and consequently
		\[
		W(\zeta)
		\geq
		e^{-\sigma(1+r/4)}
		\asymp1.
		\]
		Applying Proposition \ref{bi} to \(h\in A_\psi^2\), with radius
		\(a\), and then using
		\eqref{eq:off-diagonal-v-minus-h} and
		\eqref{eq:off-diagonal-weighted-v}, we obtain
		\[
		\begin{aligned}
			J_{z,w}^2e^{-2\psi(z)}
			&=
			|h(z)|^2e^{-2\psi(z)}
			\lesssim
			\frac1{|D_{\phi_\beta}(z,a)|}
			\int_{D_{\phi_\beta}(z,a)}
			|h|^2e^{-2\psi}\,dV\\
			&\lesssim
			\delta(z)^{-\left(n(\beta+1)+1\right)}
			\int_{D_{\phi_\beta}(z,a)}
			|v|^2e^{-2\psi}\,dV\\
			&\lesssim
			\delta(z)^{-\left(n(\beta+1)+1\right)}
			\int_{\mathbb B_n}
			|v|^2e^{-2\psi}W\,dV\\
			&\lesssim
			\delta(z)^{-\left(n(\beta+1)+1\right)}
			e^{-\sigma d_{\phi_\beta}(z,w)}
			J_{z,w}.
		\end{aligned}
		\]
		
		If \(J_{z,w}=0\), then
		\eqref{eq:off-diagonal-local-kernel} implies that
		\(K_\psi(w,z)=0.\)
		Otherwise, dividing by \(J_{z,w}\) gives
		\[
		J_{z,w}
		\lesssim
		e^{2\psi(z)}
		\delta(z)^{-\left(n(\beta+1)+1\right)}
		e^{-\sigma d_{\phi_\beta}(z,w)}.
		\]
		Substituting this estimate into
		\eqref{eq:off-diagonal-local-kernel}, we obtain
		\[
		|K_\psi(w,z)|^2
		\lesssim
		\frac{
			e^{2\psi(z)+2\psi(w)}
		}{
			\delta(z)^{n(\beta+1)+1}
			\delta(w)^{n(\beta+1)+1}
		}
		e^{-\sigma d_{\phi_\beta}(z,w)}.
		\]
		Finally, the Hermitian symmetry of the reproducing kernel gives
		\(|K_\psi(z,w)|
		=
		|K_\psi(w,z)|,\)
		and the proof is complete. 
	\end{proof}
	
	\section{Nonisotropic decay and weighted \texorpdfstring{\(L^p\)}{Lp} estimates for the Bergman kernel}
	\label{sec:nonisotropic-polynomial-decay}
	
	The exponential estimate of the preceding section is expressed in the
	intrinsic distance. Here we translate that estimate into explicit
	normal--tangential decay and use it to compute the sharp weighted
	\(L^p\)-norm of each kernel function. These integral estimates will be the
	main quantitative input for the function-space results that follow.
	
	We now incorporate the normal--tangential geometry directly into the
	polynomial decay estimate. For \(z,w\in\mathbb B_n\), define the
	nonisotropic gauge
	\[
	\mathcal G_z(w)
	:=
	\max\left\{
	\frac{|\mathrm{P}_z(w-z)|}{\delta(z)^{(\beta+2)/2}},
	\frac{|\mathrm{Q}_z(w-z)|}{\delta(z)^{(\beta+1)/2}}
	\right\}.
	\]
	With the convention \(\mathrm{P}_0=\mathrm{I}_n\) and \(\mathrm{Q}_0=0\), this definition is valid
	also at \(z=0\). Set
	\[
	\mathcal G(z,w)
	:=
	\max\{\mathcal G_z(w),\mathcal G_w(z)\}.
	\]
	
	\begin{lemma}\label{lem:nonisotropic-expdecay}
		Let \(\beta>0\). For every \(\tau>0\) and \(L>0\), there exists
		\(C_{\tau,L,\beta,n}>0\) such that
		\[
		e^{-\tau d_{\phi_\beta}(z,w)}
		\leq
		C_{\tau,L,\beta,n}
		\bigl(1+\mathcal G(z,w)\bigr)^{-L},
		\qquad
		z,w\in\mathbb B_n.
		\]
	\end{lemma}
	
	\begin{proof}
		It suffices to prove the one-sided estimate
		\begin{equation}\label{eq:nonisotropic-one-sided}
			e^{-\tau d_{\phi_\beta}(z,w)}
			\lesssim
			\bigl(1+\mathcal G_z(w)\bigr)^{-L}.
		\end{equation}
		Recall that
		\(x(z):=\delta(z)^{-\beta/2}.\)
		Let \(c_1,C_1>0\) be the constants in Lemma
		\ref{lem:medium-ball-polycylinder}.
		Set
		\(A:=\mathcal G_z(w).\)
		If \(A=0\), then \(w=z\), and there is nothing to prove. Assume
		\(A>0\), and define
		\[
		R
		:=
		\min\left\{
		\frac{A}{2C_1},
		c_1x(z)
		\right\}.
		\]
		Then
		\(0<R\leq c_1x(z)\)
		and
		\(C_1R\leq A/2.\)
		If
		\(d_{\phi_\beta}(z,w)<R,\)
		Lemma \ref{lem:medium-ball-polycylinder} would give
		\[
		w
		\in
		B_{\phi_\beta}(z,R)
		\subset
		D_{\phi_\beta}(z,C_1R)
		\subset
		D_{\phi_\beta}\left(z,\frac A2\right).
		\]
		This contradicts the definition
		\(A=\mathcal G_z(w).\)
		Therefore
		\begin{equation}\label{eq:gauge-metric-lower}
			d_{\phi_\beta}(z,w)
			\geq
			\min\left\{
			\frac{A}{2C_1},
			c_1x(z)
			\right\}.
		\end{equation}
		On the other hand, since \(z,w\in\mathbb B_n\),
		\(|w-z|\leq2.\)
		Hence
		\[
		\begin{aligned}
			A
			&=
			\max\left\{
			\frac{|\mathrm{P}_z(w-z)|}
			{\delta(z)^{(\beta+2)/2}},
			\frac{|\mathrm{Q}_z(w-z)|}
			{\delta(z)^{(\beta+1)/2}}
			\right\}\\
			&\leq
			2\delta(z)^{-(\beta+2)/2}\\
			&=
			2x(z)^{(\beta+2)/\beta}.
		\end{aligned}
		\]
		Set
		\(\alpha:=\beta/(\beta+2).\)
		Then \(0<\alpha<1\), and the preceding inequality gives
		\(x(z)
		\geq
		2^{-\alpha}A^\alpha.\)
		Combining this with \eqref{eq:gauge-metric-lower}, we obtain
		\[
		d_{\phi_\beta}(z,w)
		\geq
		c
		\min\{A,A^\alpha\},
		\]
		where \(c>0\) depends only on \(\beta\).
		If \(0<A\leq1\), then
		\[
		e^{-\tau d_{\phi_\beta}(z,w)}
		\leq
		1
		\leq
		2^L(1+A)^{-L}.
		\]
		If \(A>1\), then
		\(\min\{A,A^\alpha\}
		=
		A^\alpha,\)
		and hence
		\[
		e^{-\tau d_{\phi_\beta}(z,w)}
		\leq
		e^{-c\tau A^\alpha}.
		\]
		Since exponential decay dominates every negative power,
		\[
		e^{-c\tau A^\alpha}
		\leq
		C_{\tau,L,\beta,n}(1+A)^{-L}.
		\]
		Thus \eqref{eq:nonisotropic-one-sided} holds for all
		\(z,w\in\mathbb B_n\).
		
		Interchanging \(z\) and \(w\), we also obtain
		\[
		e^{-\tau d_{\phi_\beta}(z,w)}
		\lesssim
		\bigl(1+\mathcal G_w(z)\bigr)^{-L}.
		\]
		Therefore
		\[
		\begin{aligned}
			e^{-\tau d_{\phi_\beta}(z,w)}
			&\lesssim
			\min\left\{
			(1+\mathcal G_z(w))^{-L},
			(1+\mathcal G_w(z))^{-L}
			\right\}\\
			&=
			\bigl(
			1+\max\{\mathcal G_z(w),\mathcal G_w(z)\}
			\bigr)^{-L}\\
			&=
			\bigl(1+\mathcal G(z,w)\bigr)^{-L}.
		\end{aligned}
		\]
		This completes the proof.
	\end{proof}
	
	\begin{lemma}\label{lem:exponential-weighted-integral}
		Let \(\beta>0\), \(\tau>0\), and \(s\in\mathbb R\). Set
		\(N_\beta:=n(\beta+1)+1.\)
		Then
		\[
		\int_{\mathbb B_n}
		\delta(w)^s
		e^{-\tau d_{\phi_\beta}(z,w)}
		\,dV(w)
		\lesssim
		\delta(z)^{s+N_\beta},
		\qquad
		z\in\mathbb B_n.
		\]
		The implicit constant depends only on
		\(\beta,\tau,s\), and \(n\).
	\end{lemma}
	
	\begin{proof}
		Set
		\[
		a:=\frac{\beta+1}{2},
		\qquad
		b:=\frac{\beta+2}{2},
		\qquad
		d:=\delta(z).
		\]
		Then
		\(2b+2(n-1)a
		=
		n(\beta+1)+1
		=
		N_\beta.\)
		Choose \(L>0\) sufficiently large that
		\begin{equation}\label{eq:nonisotropic-choice-L}
			L>2n,
			\qquad
			s+bL>-1,
			\qquad
			L>s+1,
			\qquad
			1+(b-1)L\geq N_\beta.
		\end{equation}
		Such a choice is possible because
		\(b-1=\beta/2>0.\)
		We split
		\(\mathbb B_n\) into
		\[
		E_0
		=
		\left\{
		w:
		\frac d2\leq\delta(w)\leq2d
		\right\},
		\quad
		E_-
		=
		\left\{
		w:
		\delta(w)<\frac d2
		\right\},
		\quad
		E_+
		=
		\left\{
		w:
		\delta(w)>2d
		\right\}.
		\]
		
		\textbf{The region \(E_0\).}
		On \(E_0\), \(\delta(w)^s\asymp d^s\). If \(z\neq0\), choose a
		unitary coordinate system whose first complex coordinate is the
		complex line \([z]\). In these coordinates write
		\[
		w-z=v_1+v',
		\qquad
		v_1=\mathrm{P}_z(w-z),
		\qquad
		v'=\mathrm{Q}_z(w-z).
		\]
		With the change of variables
		\[
		u_1:=\frac{v_1}{d^b},
		\qquad
		u':=\frac{v'}{d^a},
		\]
		the real Jacobian is
		\(d^{2b+2(n-1)a}
		=
		d^{N_\beta}.\)
		Lemma \ref{lem:nonisotropic-expdecay} therefore gives
		\[
		\begin{aligned}
			\int_{E_0}
			\delta(w)^s
			e^{-\tau d_{\phi_\beta}(z,w)}
			\,dV(w)
			&\lesssim
			d^s
			\int_{\mathbb B_n}
			(1+\mathcal G_z(w))^{-L}\,dV(w)\\
			&\lesssim
			d^{s+N_\beta}
			\int_{\mathbb C\times\mathbb C^{n-1}}
			(1+\max\{|u_1|,|u'|\})^{-L}\,dV(u)\\
			&\lesssim
			d^{s+N_\beta},
		\end{aligned}
		\]
		because \(L>2n\). If \(z=0\), then \(d=1\) and
		\(E_0\subset\{\delta(w)\geq1/2\}\), so the same estimate is immediate.
		
		\textbf{The region \(E_+\).}
		If \(E_+=\varnothing\), there is nothing to prove on this region.
		Otherwise \(d<1/2\). Let \(w\in E_+\), and set
		\(t:=\delta(w)>2d.\)
		If \(z=0\), this region is empty. Otherwise,
		\[
		\begin{aligned}
			t-d
			&=
			|z|^2-|w|^2
			=
			-2\operatorname{Re}\langle z,w-z\rangle-|w-z|^2\\
			&\leq
			2|\langle z,w-z\rangle|
			\leq
			2|\mathrm{P}_z(w-z)|.
		\end{aligned}
		\]
		Hence
		\[
		|\mathrm{P}_z(w-z)|
		\geq
		\frac{t-d}{2}
		\geq
		\frac t4,
		\]
		and therefore
		\[
		\mathcal G_z(w)
		\geq
		\frac{t}{4d^b}.
		\]
		Since \(t>2d\) and \(b>1\), the right-hand side is bounded below by
		a positive absolute constant. Lemma
		\ref{lem:nonisotropic-expdecay} gives
		\[
		e^{-\tau d_{\phi_\beta}(z,w)}
		\lesssim
		\left(d^b/t\right)^L.
		\]
		Using polar coordinates and \eqref{eq:nonisotropic-choice-L},
		\[
		\begin{aligned}
			\int_{E_+}
			\delta(w)^s
			e^{-\tau d_{\phi_\beta}(z,w)}
			\,dV(w)
			\lesssim
			d^{bL}
			\int_{2d}^1 t^{s-L}\,dt
			\lesssim
			d^{s+1+(b-1)L}
			\lesssim
			d^{s+N_\beta}.
		\end{aligned}
		\]
		
		\textbf{The region \(E_-\).}
		Let \(w\in E_-\), and set
		\(t:=\delta(w)< d/2.\)
		Then \(w\neq0\). Writing \(z=w+(z-w)\), we obtain
		\[
		\begin{aligned}
			d-t
			&=
			|w|^2-|z|^2
			=
			-2\operatorname{Re}\langle w,z-w\rangle-|z-w|^2\\
			&\leq
			2|\langle w,z-w\rangle|
			\leq
			2|\mathrm{P}_w(z-w)|.
		\end{aligned}
		\]
		Thus
		\[
		|\mathrm{P}_w(z-w)|
		\geq
		\frac{d-t}{2}
		\geq
		\frac d4,
		\]
		and hence
		\[
		\mathcal G_w(z)
		\geq
		\frac{d}{4t^b}.
		\]
		Lemma \ref{lem:nonisotropic-expdecay} therefore gives
		\[
		e^{-\tau d_{\phi_\beta}(z,w)}
		\lesssim
		\left(t^b/d\right)^L.
		\]
		Since \(s+bL>-1\), polar coordinates give
		\[
		\int_{\{\delta(w)<d/2\}}
		\delta(w)^{s+bL}\,dV(w)
		\lesssim
		d^{s+bL+1}.
		\]
		Using \eqref{eq:nonisotropic-choice-L},
		\[
		\begin{aligned}
			\int_{E_-}
			\delta(w)^s
			e^{-\tau d_{\phi_\beta}(z,w)}
			\,dV(w)
			\lesssim
			d^{-L}
			\int_{\{\delta(w)<d/2\}}
			\delta(w)^{s+bL}\,dV(w)
			\lesssim
			d^{s+1+(b-1)L}
			\lesssim
			d^{s+N_\beta}.
		\end{aligned}
		\]
		Combining the three regions proves the lemma.
	\end{proof}
	
	We now obtain the sharp \(L^p\)-size of the reproducing kernel.
	
	\begin{theorem}\label{thm:kernel-Lp-estimate}
		Fix \(0<\rho_0\leq1/5\), and let
		\(\psi\in C^2(\mathbb B_n)\) be real-valued and satisfy
		\(mH_{\phi_\beta}
		\leq
		H_\psi
		\leq
		MH_{\phi_\beta}\)
		for some \(m,M>0\). Then, for every \(0<p<\infty\),
		\[
		\|K_z\|_{p,\psi}
		\asymp
		e^{\psi(z)}
		\delta(z)^{N_\beta(1/p-1)}.
		\]
		The implicit constants depend only on
		\(\beta,m,M,n,p\), and \(\rho_0\).
	\end{theorem}
	
	\begin{proof}
		By Theorem \ref{thm:kernel-off-diagonal-upper}, there exists
		\(\sigma_0>0\) such that
		\[
		|K_\psi(w,z)|^2
		\lesssim
		\frac{
			e^{2\psi(w)+2\psi(z)}
		}{
			\delta(w)^{N_\beta}
			\delta(z)^{N_\beta}
		}
		e^{-\sigma_0d_{\phi_\beta}(z,w)}.
		\]
		Therefore
		\[
		|K_z(w)|^pe^{-p\psi(w)}
		\lesssim
		e^{p\psi(z)}
		\delta(z)^{-pN_\beta/2}
		\delta(w)^{-pN_\beta/2}
		e^{-\sigma_0p d_{\phi_\beta}(z,w)/2}.
		\]
		Applying Lemma \ref{lem:exponential-weighted-integral} with
		\[
		s=-\frac{pN_\beta}{2},
		\qquad
		\tau=\frac{\sigma_0p}{2},
		\]
		we obtain
		\[
		\begin{aligned}
			\|K_z\|_{p,\psi}^p
			\lesssim
			e^{p\psi(z)}
			\delta(z)^{-pN_\beta/2}
			\delta(z)^{-pN_\beta/2+N_\beta}
			=
			e^{p\psi(z)}
			\delta(z)^{N_\beta(1-p)}.
		\end{aligned}
		\]
		Hence
		\[
		\|K_z\|_{p,\psi}
		\lesssim
		e^{\psi(z)}
		\delta(z)^{N_\beta(1/p-1)}.
		\]
		
		For the reverse inequality, choose a sufficiently small fixed
		\(r_*>0\). By Lemma \ref{lem:kernel-near-diagonal-lower},
		\[
		|K_\psi(w,z)|
		\gtrsim
		e^{\psi(w)+\psi(z)}
		\delta(z)^{-N_\beta},
		\qquad
		w\in B_{\phi_\beta}(z,r_*).
		\]
		Lemmas \ref{lem:local-ball-cylinder-comparison} and
		\ref{lem:Dphi-volume} give
		\(|B_{\phi_\beta}(z,r_*)|
		\asymp
		\delta(z)^{N_\beta}.\)
		Consequently,
		\[
		\begin{aligned}
			\|K_z\|_{p,\psi}^p
			&\geq
			\int_{B_{\phi_\beta}(z,r_*)}
			|K_\psi(w,z)|^p e^{-p\psi(w)}\,dV(w)\\
			&\gtrsim
			e^{p\psi(z)}
			\delta(z)^{-pN_\beta}
			|B_{\phi_\beta}(z,r_*)|\\
			&\gtrsim
			e^{p\psi(z)}
			\delta(z)^{N_\beta(1-p)}.
		\end{aligned}
		\]
		Taking \(p\)-th roots proves the reverse inequality and hence the
		sharp two-sided estimate.
	\end{proof}
	
	\section{Boundedness of the Bergman projection}\label{sec:bergman-projection}
	
	We use the sharp kernel-integral estimates to extend the orthogonal Bergman
	projection from \(L_\psi^2\) to the full Banach scale. We first verify that
	the integral operator is well defined at the endpoint \(p=1\), and then
	apply a weighted Schur argument to obtain boundedness for
	\(1\leq p\leq\infty\).
	
	For \(f\in L_\psi^1\), define
	\begin{equation}\label{eq:def-Bergman-projection-integral}
		P_\psi f(z)
		:=
		\int_{\mathbb B_n}
		f(w)K_\psi(z,w)e^{-2\psi(w)}\,dV(w),
		\qquad
		z\in\mathbb B_n.
	\end{equation}
	\begin{lemma}\label{lem:Bergman-projection-well-defined}
		Let \(\psi\in C^2(\mathbb B_n)\) be real-valued and assume that
		\(mH_{\phi_\beta}\leq H_\psi\leq MH_{\phi_\beta}\)
		for some \(m,M>0\). Then, for every \(f\in L_\psi^1\), the integral defined by
		\eqref{eq:def-Bergman-projection-integral} is well defined and $P_\psi f\in H(\mathbb{B}_n)$.
	\end{lemma}
	\begin{proof}
		Set
		\(N_\beta:=n(\beta+1)+1.\)
		We first verify that the integral in
		\eqref{eq:def-Bergman-projection-integral} is absolutely convergent.
		Indeed, by Theorem
		\ref{thm:kernel-off-diagonal-upper} and Lemma \ref{lem:radial-x-control}, for each fixed \(z\in\mathbb B_n\),
		\[
		\begin{aligned}
			|K_\psi(z,w)|e^{-\psi(z)-\psi(w)}
			&\leq
			C\delta(z)^{-N_\beta/2}\delta(w)^{-N_\beta/2}
			e^{-\sigma_0d_{\phi_\beta}(z,w)/2}
			\\
			&\lesssim
			\delta(z)^{-N_\beta/2}
			x(w)^{N_\beta/\beta}
			e^{-\frac{\sigma_0}{2}|x(w)-x(z)|}.
		\end{aligned}
		\]
		Since
		\[
		\sup_{t\geq1}
		t^{N_\beta/\beta} e^{-\frac{\sigma_0}{2}|t-x(z)|}
		<\infty,
		\]
		we obtain
		\begin{equation}\label{eq:normalized-kernel-fixed-z-bounded}
			\Lambda_z
			:=
			\sup_{w\in\mathbb B_n}
			|K_\psi(z,w)|e^{-\psi(z)-\psi(w)}
			<\infty.
		\end{equation}
		Consequently, if \(f\in L_\psi^1\), then
		\[
		\begin{aligned}
			&\int_{\mathbb B_n}
			|f(w)K_\psi(z,w)|e^{-2\psi(w)}\,dV(w)
			\\
			&=
			e^{\psi(z)}
			\int_{\mathbb B_n}
			|f(w)|e^{-\psi(w)}
			|K_\psi(z,w)|e^{-\psi(z)-\psi(w)}
			\,dV(w)
			\\
			&\leq
			e^{\psi(z)}\Lambda_z\|f\|_{1,\psi}
			<\infty.
		\end{aligned}
		\]
		Thus \(P_\psi f(z)\) is well defined for every
		\(f\in L_\psi^1\) and \(z\in\mathbb B_n\).
		
		Fix a compact
		set \(E\Subset\mathbb B_n\) and a point \(z_0\in E\). By the triangle
		inequality,
		\[
		d_{\phi_\beta}(z,w)
		\geq
		d_{\phi_\beta}(z_0,w)-d_{\phi_\beta}(z_0,z),
		\qquad
		z\in E.
		\]
		Since \(\psi\), \(\delta^{-1}\), and
		\(z\mapsto d_{\phi_\beta}(z_0,z)\) are bounded on \(E\), the
		off-diagonal estimate gives
		\[
		|K_\psi(z,w)|e^{-\psi(w)}
		\lesssim_E
		\delta(w)^{-N_\beta/2}
		e^{-\sigma_0d_{\phi_\beta}(z_0,w)/2},
		\qquad
		z\in E.
		\]
		By Lemma \ref{lem:radial-x-control}, the expression on the right is
		bounded as a function of \(w\). Therefore
		\[
		|f(w)K_\psi(z,w)|e^{-2\psi(w)}
		\lesssim_E
		|f(w)e^{-\psi(w)}|,
		\qquad
		z\in E,
		\]
		and the function on the right is integrable. Since
		\(z\mapsto K_\psi(z,w)\) is holomorphic, Morera's theorem shows that
		\(P_\psi f\) is holomorphic on \(\mathbb B_n\).
	\end{proof}
	
	\begin{theorem}\label{thm:Bergman-projection-Lp}
		Let \(\psi\in C^2(\mathbb B_n)\) be real-valued and assume that
		\(mH_{\phi_\beta}\leq H_\psi\leq MH_{\phi_\beta}\)
		for some \(m,M>0\). Let \(1\leq p\leq \infty\). Then the operator \(P_\psi\) defined by
		\eqref{eq:def-Bergman-projection-integral} is bounded from
		\(L_\psi^p\) into \(A_\psi^p\).
	\end{theorem}
	
	\begin{proof}
		Since \(\mathbb B_n\) has finite Lebesgue measure,
		\(L_\psi^p\subset L_\psi^1\) for
		\(1\leq p\leq\infty.\) Thus Lemma \ref{lem:Bergman-projection-well-defined} shows that
		\(P_\psi f\) is well defined and holomorphic for every
		\(f\in L_\psi^p.\)
		Let
		\(f\in L_\psi^p.\)
		Set
		\(G(w):=|f(w)|e^{-\psi(w)},
		\)
		and
		\(
		\mathscr L_\psi(z,w):=
		|K_\psi(z,w)|e^{-\psi(z)-\psi(w)}.\)
		Then
		\[
		|P_\psi f(z)|e^{-\psi(z)}
		\leq
		\int_{\mathbb B_n}\mathscr L_\psi(z,w)G(w)\,dV(w).
		\]
		Fix $\rho_0=1/5$ in Theorem
		\ref{thm:kernel-Lp-estimate}. Taking $p=1$ in that theorem gives
		\begin{equation}\label{eq:kernel-Schur}
			\sup_{z\in\mathbb B_n}
			\int_{\mathbb B_n}\mathscr L_\psi(z,w)\,dV(w)
			+
			\sup_{w\in\mathbb B_n}
			\int_{\mathbb B_n}\mathscr L_\psi(z,w)\,dV(z)
			\lesssim 1.
		\end{equation}
		
		Suppose that $1<p<\infty$. For each fixed $z\in\mathbb B_n$,
		H\"older's inequality gives
		\[
		\begin{aligned}
			\left(
			\int_{\mathbb B_n}\mathscr L_\psi(z,w)G(w)\,dV(w)
			\right)^p
			&=
			\left(
			\int_{\mathbb B_n}
			\mathscr L_\psi(z,w)^{1/p}G(w)
			\mathscr L_\psi(z,w)^{1-1/p}\,dV(w)
			\right)^p\\
			&\leq
			\left(
			\int_{\mathbb B_n}
			\mathscr L_\psi(z,w)G(w)^p\,dV(w)
			\right)
			\left(
			\int_{\mathbb B_n}
			\mathscr L_\psi(z,w)\,dV(w)
			\right)^{p-1}\\
			&\lesssim
			\int_{\mathbb B_n}
			\mathscr L_\psi(z,w)G(w)^p\,dV(w),
		\end{aligned}
		\]
		where the last inequality follows from
		\eqref{eq:kernel-Schur}. Consequently, Tonelli's theorem and
		\eqref{eq:kernel-Schur} imply
		\[
		\begin{aligned}
			\|P_\psi f\|_{p,\psi}^p
			&\leq
			\int_{\mathbb B_n}
			\left(
			\int_{\mathbb B_n}
			\mathscr L_\psi(z,w)G(w)\,dV(w)
			\right)^p dV(z)\\
			&\lesssim
			\int_{\mathbb B_n}
			\int_{\mathbb B_n}
			\mathscr L_\psi(z,w)G(w)^p\,dV(w)\,dV(z)\\
			&=
			\int_{\mathbb B_n}
			G(w)^p
			\left(
			\int_{\mathbb B_n}
			\mathscr L_\psi(z,w)\,dV(z)
			\right)dV(w)\\
			&\lesssim
			\int_{\mathbb B_n}G(w)^p\,dV(w)\\
			&=
			\|f\|_{p,\psi}^p.
		\end{aligned}
		\]
		Suppose that $p=1$. By Tonelli's theorem and
		\eqref{eq:kernel-Schur}, we obtain
		\[
		\begin{aligned}
			\|P_\psi f\|_{1,\psi}
			&\leq
			\int_{\mathbb B_n}
			\int_{\mathbb B_n}
			\mathscr L_\psi(z,w)G(w)\,dV(w)\,dV(z)\\
			&=
			\int_{\mathbb B_n}
			G(w)
			\left(
			\int_{\mathbb B_n}
			\mathscr L_\psi(z,w)\,dV(z)
			\right)dV(w)\\
			&\lesssim
			\int_{\mathbb B_n}G(w)\,dV(w)\\
			&=
			\|f\|_{1,\psi}.
		\end{aligned}
		\]
		Suppose that $p=\infty$. Using
		\eqref{eq:kernel-Schur}, we have
		\[
		\begin{aligned}
			|P_\psi f(z)|e^{-\psi(z)}
			&\leq
			\int_{\mathbb B_n}\mathscr L_\psi(z,w)G(w)\,dV(w)\\
			&\leq
			\|G\|_{L^\infty(\mathbb B_n)}
			\int_{\mathbb B_n}\mathscr L_\psi(z,w)\,dV(w)\\
			&\lesssim
			\|f\|_{\infty,\psi}.
		\end{aligned}
		\]
		Taking the essential supremum over $z$ gives
		\(\|P_\psi f\|_{\infty,\psi}
		\lesssim
		\|f\|_{\infty,\psi}.\)
		Thus
		\(\|P_\psi f\|_{p,\psi}
		\lesssim
		\|f\|_{p,\psi}
		\)
		for every $1\leq p\leq\infty$ and \(f\in L_\psi^p\).
	\end{proof}

	\section{Reproducing formulas and density}
	\label{sec:reproducing-density}
	
	The Hilbert-space reproducing identity does not automatically extend to the
	quasi-Banach range. In this section we prove the reproducing formula for
	every \(0<p\leq\infty\), using localization when \(p<1\), and then deduce
	density of finite linear combinations of kernel functions in
	\(A_\psi^p\) for \(0<p<\infty\).
	
	Throughout this section, let \(\beta>0\), and let
	\(\psi\in C^2(\mathbb B_n)\) be real-valued and satisfy
	\(mH_{\phi_\beta}
	\leq
	H_\psi
	\leq
	MH_{\phi_\beta}\)
	for some constants \(m,M>0\). Set
	\(N_\beta:=n(\beta+1)+1.\)
	For a subset \(\Omega\subset\mathbb B_n\) and \(r>0\), write
	\[
	\Omega^{[r]}
	:=
	\left\{
	z\in\mathbb B_n:
	d_{\phi_\beta}(z,\Omega)<r
	\right\},
	\]
	where
	\[
	d_{\phi_\beta}(z,\Omega)
	:=
	\inf_{\zeta\in\Omega}d_{\phi_\beta}(z,\zeta).
	\]
	
	\subsection{Localization of the kernel integral}
	
	The first lemma is the quasi-Banach substitute for the use of
	H\"older's inequality in the range \(p\geq1\).
	
	\begin{lemma}\label{lem:qb-local-L1-Lp}
		Let \(0<p<1\). There exist constants
		\(r_*>0\) and \(C>0\), depending only on
		\(p,\beta,m,M,n\), such that, for every measurable set
		\(\Omega\subset\mathbb B_n\) and every
		\(h\in H(\mathbb B_n)\),
		\begin{equation}\label{eq:qb-local-L1-Lp}
			\left(
			\int_\Omega
			|h(w)|e^{-2\psi(w)}\,dV(w)
			\right)^p
			\leq
			C
			\int_{\Omega^{[r_*]}}
			|h(w)|^pe^{-2p\psi(w)}
			\delta(w)^{N_\beta(p-1)}
			\,dV(w).
		\end{equation}
	\end{lemma}
	
	\begin{proof}
		Choose \(R_0>0\) so small that the local metric-ball volume
		estimate, the local \(\delta\)-comparison, and Lemma
		\ref{lem:lattice-finite-overlap} are valid for radii not exceeding
		\(2R_0\). Fix
		\(0<r<R_0/8,\)
		and let \(\{a_j\}\) be an \(r\)-lattice.
		Set
		\(B_j:=B_{\phi_\beta}(a_j,r).\)
		Let
		\(J_\Omega
		:=
		\{j:B_j\cap\Omega\neq\varnothing\}.\)
		Since the balls \(B_j\) cover \(\mathbb B_n\),
		\[
		\int_\Omega |h|e^{-2\psi}\,dV
		\leq
		\sum_{j\in J_\Omega}
		\int_{B_j}|h|e^{-2\psi}\,dV.
		\]
		Because \(0<p<1\),
		\[
		\left(\sum_j b_j\right)^p
		\leq
		\sum_j b_j^p,
		\qquad b_j\geq0.
		\]
		Therefore
		\begin{equation}\label{eq:qb-local-sum}
			\left(
			\int_\Omega |h|e^{-2\psi}\,dV
			\right)^p
			\leq
			\sum_{j\in J_\Omega}
			\left(
			\int_{B_j}|h|e^{-2\psi}\,dV
			\right)^p.
		\end{equation}
		
		Choose a fixed number \(a>0\), sufficiently small and independent
		of \(j\), such that Proposition \ref{bi} can be applied with
		potential \(2\psi\) and exponent \(p\) on
		\(D_{\phi_\beta}(w,a)\). By the local ball comparison and
		Lemma \ref{ball_size_triangle}, after decreasing \(r\) and \(a\)
		if necessary, there is a fixed \(R\in(0,R_0)\) such that
		\(D_{\phi_\beta}(w,a)
		\subset
		B_{\phi_\beta}(a_j,R)\)
		whenever \(w\in B_j\). Moreover,
		\(\delta(w)\asymp\delta(a_j)\)
		on \(B_{\phi_\beta}(a_j,R)\). Proposition \ref{bi}, applied to the
		potential \(2\psi\), and Lemma \ref{lem:Dphi-volume} give
		\[
		\begin{aligned}
			\sup_{w\in B_j}
			|h(w)|^pe^{-2p\psi(w)}
			&\lesssim
			\delta(a_j)^{-N_\beta}
			\int_{B_{\phi_\beta}(a_j,R)}
			|h(\zeta)|^pe^{-2p\psi(\zeta)}\,dV(\zeta).
		\end{aligned}
		\]
		On the other hand,
		\(|B_j|
		\asymp
		r^{2n}\delta(a_j)^{N_\beta}.\)
		Hence
		\[
		\begin{aligned}
			\left(
			\int_{B_j}|h|e^{-2\psi}\,dV
			\right)^p
			&\leq
			|B_j|^p
			\sup_{w\in B_j}
			|h(w)|^pe^{-2p\psi(w)}\\
			&\lesssim
			\delta(a_j)^{N_\beta(p-1)}
			\int_{B_{\phi_\beta}(a_j,R)}
			|h(\zeta)|^pe^{-2p\psi(\zeta)}\,dV(\zeta)\\
			&\lesssim
			\int_{B_{\phi_\beta}(a_j,R)}
			|h(\zeta)|^pe^{-2p\psi(\zeta)}
			\delta(\zeta)^{N_\beta(p-1)}
			\,dV(\zeta).
		\end{aligned}
		\]
		If \(j\in J_\Omega\), choose
		\(\xi_j\in B_j\cap\Omega\). Then
		\(B_{\phi_\beta}(a_j,R)
		\subset
		\Omega^{[R+r]}.\)
		Using Lemma \ref{lem:lattice-finite-overlap} and
		\eqref{eq:qb-local-sum}, we obtain
		\[
		\begin{aligned}
			\left(
			\int_\Omega |h|e^{-2\psi}\,dV
			\right)^p
			&\lesssim
			\sum_{j\in J_\Omega}
			\int_{B_{\phi_\beta}(a_j,R)}
			|h(\zeta)|^pe^{-2p\psi(\zeta)}
			\delta(\zeta)^{N_\beta(p-1)}
			\,dV(\zeta)\\
			&\lesssim
			\int_{\Omega^{[R+r]}}
			|h(\zeta)|^pe^{-2p\psi(\zeta)}
			\delta(\zeta)^{N_\beta(p-1)}
			\,dV(\zeta).
		\end{aligned}
		\]
		Taking
		\(r_*:=R+r\)
		proves the result.
	\end{proof}
	
	For a measurable set \(\Omega\subset\mathbb B_n\), define formally
	\[
	T_\Omega f(z)
	:=
	\int_\Omega
	f(w)K_\psi(z,w)e^{-2\psi(w)}\,dV(w).
	\]
	The preceding lemma and the sharp \(L^p\)-estimate for \(K_z\) show that
	this operator is well defined on holomorphic \(A_\psi^p\)-functions even
	when \(p<1\).
	
	\begin{proposition}\label{prop:qb-projection-localization}
		Let \(0<p<1\), and let \(r_*>0\) be as in
		Lemma \ref{lem:qb-local-L1-Lp}. Let
		\(f\in A_\psi^p\), let
		\(\Omega\subset\mathbb B_n\) be measurable, and let
		\(\vartheta:\Omega\to\mathbb C\) be measurable and satisfy
		\[
		|\vartheta|\leq1
		\qquad\text{a.e. on }\Omega.
		\]
		Define
		\[
		T_{\Omega,\vartheta}f(z)
		:=
		\int_\Omega
		\vartheta(w)f(w)K_\psi(z,w)e^{-2\psi(w)}\,dV(w).
		\]
		Then the defining integral is absolutely convergent for every
		\(z\in\mathbb B_n\),
		\(T_{\Omega,\vartheta}f\in H(\mathbb B_n)\), and
		\begin{equation}\label{eq:qb-projection-localization}
			\|T_{\Omega,\vartheta}f\|_{p,\psi}^p
			\lesssim
			\int_{\Omega^{[r_*]}}
			|f(w)e^{-\psi(w)}|^p\,dV(w).
		\end{equation}
		In particular, taking \(\vartheta\equiv1\), one obtains
		\[
		T_\Omega f(z)
		:=
		\int_\Omega
		f(w)K_\psi(z,w)e^{-2\psi(w)}\,dV(w),
		\]
		with the same estimate.
	\end{proposition}
	
	\begin{proof}
		We first prove absolute convergence. By Proposition \ref{bi} and
		Lemma \ref{lem:Dphi-volume},
		\[
		|f(w)e^{-\psi(w)}|^p
		\lesssim
		\delta(w)^{-N_\beta}
		\|f\|_{p,\psi}^p,
		\]
		and hence
		\begin{equation}\label{eq:qb-localization-pointwise-f}
			|f(w)e^{-\psi(w)}|
			\lesssim
			\|f\|_{p,\psi}
			\delta(w)^{-N_\beta/p}.
		\end{equation}
		On the other hand, Theorem
		\ref{thm:kernel-off-diagonal-upper} gives
		\[
		|K_\psi(z,w)|e^{-\psi(z)-\psi(w)}
		\lesssim
		\delta(z)^{-N_\beta/2}
		\delta(w)^{-N_\beta/2}
		e^{-\sigma_0d_{\phi_\beta}(z,w)/2}
		\]
		for some \(\sigma_0>0\). Therefore, for each fixed
		\(z\in\mathbb B_n\),
		\[
		\begin{aligned}
			|\vartheta(w)f(w)K_\psi(z,w)|e^{-2\psi(w)}
			\lesssim
			e^{\psi(z)}
			\delta(z)^{-N_\beta/2}
			\|f\|_{p,\psi}
			\delta(w)^{-N_\beta(\frac1p+\frac12)}
			e^{-\sigma_0d_{\phi_\beta}(z,w)/2}.
		\end{aligned}
		\]
		By Lemma \ref{lem:exponential-weighted-integral}, applied with
		\[
		s
		=
		-N_\beta\left(\frac1p+\frac12\right),
		\qquad
		\tau
		=
		\frac{\sigma_0}{2},
		\]
		the function on the right is integrable in \(w\). Thus the defining
		integral is absolutely convergent for every \(z\in\mathbb B_n\).
		Moreover, let \(E\Subset\mathbb B_n\) be compact and fix
		\(z_0\in E\). By the triangle inequality,
		\[
		d_{\phi_\beta}(z,w)
		\geq
		d_{\phi_\beta}(z_0,w)
		-
		d_{\phi_\beta}(z_0,z),
		\qquad
		z\in E.
		\]
		Since \(\psi\), \(\delta^{-1}\), and
		\(z\mapsto d_{\phi_\beta}(z_0,z)\) are bounded on \(E\), we obtain
		\[
		|\vartheta(w)f(w)K_\psi(z,w)|e^{-2\psi(w)}
		\lesssim_E
		\|f\|_{p,\psi}
		\delta(w)^{-N_\beta(\frac1p+\frac12)}
		e^{-\sigma_0d_{\phi_\beta}(z_0,w)/2},
		\qquad
		z\in E.
		\]
		The right-hand side is integrable by
		Lemma \ref{lem:exponential-weighted-integral}. Hence the defining
		integral converges locally uniformly in \(z\), and therefore
		\(T_{\Omega,\vartheta}f\in H(\mathbb B_n)\).
		
		We now prove the \(A_\psi^p\)-estimate. Fix
		\(z\in\mathbb B_n\). By the Hermitian symmetry of the kernel,
		\(|K_\psi(z,w)|
		=
		|K_\psi(w,z)|.\)
		The function
		\(h_z(w):=f(w)K_\psi(w,z)\)
		is holomorphic in \(w\). Since \(|\vartheta|\leq1\),
		\[
		\begin{aligned}
			|T_{\Omega,\vartheta}f(z)|
			&\leq
			\int_\Omega
			|f(w)K_\psi(z,w)|e^{-2\psi(w)}\,dV(w).
		\end{aligned}
		\]
		Applying Lemma \ref{lem:qb-local-L1-Lp} to \(h_z\), we obtain
		\[
		\begin{aligned}
			|T_{\Omega,\vartheta}f(z)|^p
			&\lesssim
			\int_{\Omega^{[r_*]}}
			|f(w)|^p|K_\psi(w,z)|^p
			e^{-2p\psi(w)}
			\delta(w)^{N_\beta(p-1)}
			\,dV(w).
		\end{aligned}
		\]
		Integrating in \(z\) against \(e^{-p\psi(z)}dV(z)\), and using
		Tonelli's theorem, gives
		\[
		\begin{aligned}
			\|T_{\Omega,\vartheta}f\|_{p,\psi}^p
			&\lesssim
			\int_{\Omega^{[r_*]}}
			|f(w)|^pe^{-2p\psi(w)}
			\delta(w)^{N_\beta(p-1)}
			\left(
			\int_{\mathbb B_n}
			|K_\psi(w,z)|^pe^{-p\psi(z)}\,dV(z)
			\right)dV(w)\\
			&=
			\int_{\Omega^{[r_*]}}
			|f(w)|^pe^{-2p\psi(w)}
			\delta(w)^{N_\beta(p-1)}
			\|K_w\|_{p,\psi}^p
			\,dV(w).
		\end{aligned}
		\]
		By Theorem \ref{thm:kernel-Lp-estimate},
		\[
		\|K_w\|_{p,\psi}^p
		\asymp
		e^{p\psi(w)}
		\delta(w)^{N_\beta(1-p)}.
		\]
		Therefore
		\[
		\|T_{\Omega,\vartheta}f\|_{p,\psi}^p
		\lesssim
		\int_{\Omega^{[r_*]}}
		|f(w)e^{-\psi(w)}|^p\,dV(w),
		\]
		which proves the proposition.
	\end{proof}

	For later use, we also note the corresponding estimate in the Banach
	range. If \(1\leq p<\infty\), \(f\in A_\psi^p\), and
	\(\Omega\subset\mathbb B_n\) is measurable, then
	\(T_\Omega f
	=
	P_\psi(f\mathbf 1_\Omega),\)
	and Theorem \ref{thm:Bergman-projection-Lp} gives
	\begin{equation}\label{eq:banach-projection-localization}
		\|T_\Omega f\|_{p,\psi}
		\lesssim
		\left(
		\int_\Omega
		|f(w)e^{-\psi(w)}|^p\,dV(w)
		\right)^{1/p}.
	\end{equation}
	For \(0<p<1\), \(f\in A_\psi^p\), and a bounded measurable
	function \(\vartheta\) on \(\mathbb B_n\), we write
	\(P_\psi(\vartheta f)\) for the absolutely convergent
	kernel integral established in
	Proposition~\ref{prop:qb-projection-localization}.
	In particular,
	\(P_\psi f:=T_{\mathbb B_n}f\).
	\subsection{The reproducing formula}
	
	We now prove the reproducing identity simultaneously for every finite
	positive exponent. The same cutoff functions also give approximation in
	\(A_\psi^p\).
	
	\begin{theorem}\label{thm:reproducing-finite-p}
		Let \(0<p<\infty\). Then, for every \(f\in A_\psi^p\),
		\(P_\psi f=f.\)
		Moreover, there exist functions
		\(\chi_j\in C_c^\infty(\mathbb B_n)\), \(0\leq\chi_j\leq1\),
		such that \(\chi_j(z)\to1\) for every \(z\in\mathbb B_n\) and
		\(\|P_\psi(f\chi_j)-f\|_{p,\psi}
		\rightarrow0.\)
	\end{theorem}
	
	\begin{proof}
		Set
		\(r:=\min\{p,1\}.\)
		Then \(0<r\leq1\) and \(f\in A_\psi^r\). Indeed, this is immediate
		when \(0<p<1\), while for \(p\geq1\) it follows from the finiteness of
		the Lebesgue measure of \(\mathbb B_n\).
		Choose a function
		\(\eta\in C^\infty(\mathbb R;[0,1])\) such that
		\[
		\eta(t)=0
		\quad\text{for }t\leq1,
		\qquad
		\eta(t)=1
		\quad\text{for }t\geq2.
		\]
		For \(j\geq1\), set
		\[
		\chi_j(w):=\eta\bigl(j\delta(w)\bigr),
		\qquad
		w\in\mathbb B_n.
		\]
		Then
		\[
		\chi_j\in C_c^\infty(\mathbb B_n),
		\qquad
		0\leq\chi_j\leq1,
		\qquad
		\chi_j(w)\longrightarrow1
		\]
		for every \(w\in\mathbb B_n\). Moreover,
		\[
		\operatorname{supp}\bar\partial\chi_j
		\subset
		E_j
		:=
		\left\{
		w\in\mathbb B_n:
		\frac1j\leq\delta(w)\leq\frac2j
		\right\}.
		\]
		Since
		\(\bar\partial\chi_j(w)
		=
		j\eta'\bigl(j\delta(w)\bigr)\bar\partial\delta(w)\)
		and
		\(\bar\partial\delta(w)=-(w_1,\ldots,w_n),\)
		formula \eqref{h-inv-phi} gives
		\[
		|\bar\partial\delta(w)|_{\phi_\beta,w,*}^2
		=
		\frac{
			\delta(w)^{\beta+2}|w|^2
		}{
			\beta(1+\beta|w|^2)
		}
		\leq
		\frac1\beta\delta(w)^{\beta+2}.
		\]
		Consequently,
		\begin{equation}\label{eq:reproducing-cutoff-gradient}
			|\bar\partial\chi_j(w)|_{\phi_\beta,w,*}^2
			\lesssim
			\mathbf1_{E_j}(w),
		\end{equation}
		with a constant independent of \(j\).
		
		Set
		\(g_j:=f\chi_j.\)
		Since \(g_j\) has compact support and \(f\) and \(\psi\) are locally
		bounded, \(g_j\in L_\psi^2\). Hence
		\(v_j:=g_j-P_\psi g_j\)
		is the \(L_\psi^2\)-minimal solution of
		\(\bar\partial v_j
		=
		f\bar\partial\chi_j.\)
		Fix \(z\in\mathbb B_n\). Choose \(a>0\) sufficiently small that
		the local weighted submean-value estimate is valid on
		\(D_{\phi_\beta}(z,a)\). For all sufficiently large \(j\),
		\(\chi_j=1\) on \(D_{\phi_\beta}(z,a)\), and therefore
		\(v_j=f-P_\psi g_j\) is holomorphic there. Proposition \ref{bi},
		applied with exponent \(2\), gives
		\begin{equation}\label{eq:reproducing-vj-local}
			|v_j(z)|^2e^{-2\psi(z)}
			\lesssim
			\delta(z)^{-N_\beta}
			\int_{D_{\phi_\beta}(z,a)}
			|v_j(w)|^2e^{-2\psi(w)}\,dV(w).
		\end{equation}
		Let \(u_z:=u_{z,1}\) be the smooth approximation to
		\(d_{\phi_\beta}(z,\cdot)\) given by Lemma
		\ref{lem:smooth-distance}, and set
		\(W_z(w):=e^{-\sqrt m\,u_z(w)}.\)
		Then
		\[
		W_z(w)
		\lesssim
		e^{-\sqrt m\,d_{\phi_\beta}(z,w)},
		\]
		and \(W_z\asymp1\) on \(D_{\phi_\beta}(z,a)\). Exactly as in the
		proof of Theorem \ref{thm:kernel-off-diagonal-upper}, the weighted
		minimal-solution estimate and \eqref{eq:reproducing-cutoff-gradient}
		give
		\begin{equation}\label{eq:reproducing-vj-weighted}
			\int_{\mathbb B_n}
			|v_j(w)|^2e^{-2\psi(w)}W_z(w)\,dV(w)
			\lesssim
			\int_{E_j}
			|f(w)e^{-\psi(w)}|^2W_z(w)\,dV(w).
		\end{equation}
		Proposition \ref{bi}, applied with exponent \(r\), together with
		Lemma \ref{lem:Dphi-volume}, yields
		\[
		|f(w)e^{-\psi(w)}|^r
		\lesssim
		\delta(w)^{-N_\beta}
		\|f\|_{r,\psi}^r.
		\]
		Hence
		\[
		|f(w)e^{-\psi(w)}|^{2-r}
		\lesssim
		\|f\|_{r,\psi}^{2-r}
		\delta(w)^{-N_\beta(2-r)/r}.
		\]
		By Lemma \ref{lem:radial-x-control},
		\[
		d_{\phi_\beta}(z,w)
		\geq
		|x(w)-x(z)|,
		\qquad
		x(w)=\delta(w)^{-\beta/2}.
		\]
		Therefore
		\[
		\begin{aligned}
			W_z(w)|f(w)e^{-\psi(w)}|^{2-r}
			\lesssim
			\|f\|_{r,\psi}^{2-r}
			e^{-\sqrt m\,|x(w)-x(z)|}
			x(w)^{\frac{2N_\beta(2-r)}{\beta r}}
			\leq
			C_{z,r}\|f\|_{r,\psi}^{2-r},
		\end{aligned}
		\]
		where \(C_{z,r}<\infty\) is independent of \(w\) and \(j\). It
		follows that
		\[
		\begin{aligned}
			\int_{E_j}
			|f(w)e^{-\psi(w)}|^2W_z(w)\,dV(w)
			\lesssim
			C_{z,r}\|f\|_{r,\psi}^{2-r}
			\int_{E_j}|f(w)e^{-\psi(w)}|^r\,dV(w)
			\longrightarrow0.
		\end{aligned}
		\]
		Combining this with \eqref{eq:reproducing-vj-weighted} and
		\eqref{eq:reproducing-vj-local}, we obtain
		\(v_j(z)\rightarrow0.\)
		Thus
		\begin{equation}\label{eq:reproducing-truncated-pointwise}
			P_\psi(f\chi_j)(z)
			\longrightarrow
			f(z)
		\end{equation}
		for every \(z\in\mathbb B_n\).
		
		It remains to identify the norm limit of \(P_\psi(f\chi_j)\).
		Suppose first that \(1\leq p<\infty\). By Theorem
		\ref{thm:Bergman-projection-Lp},
		\[
		\begin{aligned}
			\|P_\psi(f\chi_j)-P_\psi f\|_{p,\psi}
			=
			\|P_\psi(f(\chi_j-1))\|_{p,\psi}
			\lesssim
			\|f(\chi_j-1)\|_{p,\psi}
			\longrightarrow0
		\end{aligned}
		\]
		by dominated convergence. Point evaluations are continuous on
		\(A_\psi^p\) by Proposition \ref{bi}; hence
		\(P_\psi(f\chi_j)(z)\to P_\psi f(z)\). Comparing this with
		\eqref{eq:reproducing-truncated-pointwise}, we obtain
		\(P_\psi f=f\), and consequently
		\[
		\|P_\psi(f\chi_j)-f\|_{p,\psi}
		\longrightarrow0.
		\]
		Now suppose that \(0<p<1\). Let
		\[
		\Omega_j
		:=
		\left\{
		w\in\mathbb B_n:
		\delta(w)\leq\frac2j
		\right\}.
		\]
		Since
		\[
		0\leq1-\chi_j\leq1,
		\qquad
		\operatorname{supp}(1-\chi_j)
		\subset
		\Omega_j,
		\]
		Proposition \ref{prop:qb-projection-localization}, applied with
		\[
		\vartheta=1-\chi_j,
		\qquad
		\Omega=\Omega_j,
		\]
		gives
		\begin{equation}\label{eq:reproducing-qb-tail}
			\|P_\psi(f(1-\chi_j))\|_{p,\psi}^p
			\lesssim
			\int_{\Omega_j^{[r_*]}}
			|f(w)e^{-\psi(w)}|^p\,dV(w).
		\end{equation}
		We claim that there exists a constant \(C>0\), independent of
		\(j\), such that
		\begin{equation}\label{eq:reproducing-qb-neighborhood-boundary}
			\Omega_j^{[r_*]}
			\subset
			\left\{
			w\in\mathbb B_n:
			\delta(w)\leq\frac{C}{j}
			\right\}
		\end{equation}
		for all sufficiently large \(j\).
		Indeed, let \(w\in\Omega_j^{[r_*]}\). Then there exists
		\(\xi\in\Omega_j\) such that
		\(d_{\phi_\beta}(w,\xi)<r_*.\)
		Set
		\(x(u):=\delta(u)^{-\beta/2}.\)
		By Lemma \ref{lem:radial-x-control},
		\[
		|x(w)-x(\xi)|
		\leq
		d_{\phi_\beta}(w,\xi)
		<
		r_*.
		\]
		Since
		\(\delta(\xi)\leq2/j,\)
		we have
		\(x(\xi)
		\geq
		(j/2)^{\beta/2}.\)
		Hence
		\[
		x(w)
		\geq
		\left(\frac j2\right)^{\beta/2}
		-r_*.
		\]
		For all sufficiently large \(j\),
		\[
		\left(\frac j2\right)^{\beta/2}
		-r_*
		\geq
		\frac12
		\left(\frac j2\right)^{\beta/2}.
		\]
		Therefore
		\[
		\delta(w)
		=
		x(w)^{-2/\beta}
		\leq
		2^{1+2/\beta}\frac1j.
		\]
		This proves \eqref{eq:reproducing-qb-neighborhood-boundary}.
		Since
		\(|fe^{-\psi}|^p
		\in
		L^1(\mathbb B_n),\)
		we obtain
		\[
		\int_{\Omega_j^{[r_*]}}
		|f(w)e^{-\psi(w)}|^p\,dV(w)
		\longrightarrow0.
		\]
		It follows from \eqref{eq:reproducing-qb-tail} that
		\[
		\|P_\psi(f(1-\chi_j))\|_{p,\psi}
		\longrightarrow0.
		\]
		Consequently,
		\[
		P_\psi(f\chi_j)
		\longrightarrow
		P_\psi f
		\qquad
		\text{in }A_\psi^p.
		\]
		Point evaluations are continuous on \(A_\psi^p\) by Proposition
		\ref{bi}. Hence
		\[
		P_\psi(f\chi_j)(z)
		\longrightarrow
		P_\psi f(z)
		\]
		for every fixed \(z\in\mathbb B_n\). Comparing this with
		\eqref{eq:reproducing-truncated-pointwise}, we conclude that
		\(P_\psi f=f.\)
		Finally,
		\(P_\psi(f\chi_j)-f
		=
		-P_\psi(f(1-\chi_j)),\)
		and hence
		\(\|P_\psi(f\chi_j)-f\|_{p,\psi}
		\rightarrow0.\)
	\end{proof}
	
	\begin{proposition}\label{pf=f}
		Let \(0<p\leq\infty\). Then, for every
		\(f\in A_\psi^p\),
		\[
		f(z)
		=
		\int_{\mathbb B_n}
		f(w)K_\psi(z,w)e^{-2\psi(w)}\,dV(w),
		\qquad
		z\in\mathbb B_n.
		\]
		In particular, with the natural extension of the notation
		\(P_\psi\) to holomorphic functions for which the above integral is
		absolutely convergent,
		\(P_\psi f=f.\)
	\end{proposition}
	
	\begin{proof}
		For \(0<p<\infty\), the assertion follows from Theorem
		\ref{thm:reproducing-finite-p}. If \(p=\infty\), then
		\(A_\psi^\infty
		\subset
		A_\psi^1\)
		because \(|\mathbb B_n|<\infty\), and the conclusion follows from
		the case \(p=1\).
	\end{proof}
	
	\subsection{Density of finite linear combinations of kernels}
	
	Let
	\[
	\mathscr K_\psi
	:=
	\operatorname{span}
	\{K_w:w\in\mathbb B_n\}.
	\]
	We first record a compact-parameter estimate for the kernel.
	
	\begin{lemma}\label{lem:kernel-compact-parameter}
		Let \(0<p<\infty\) and \(0<R<1\). There exists a nonnegative
		function \(H_R\in L_\psi^p\) such that
		\[
		|K_\psi(z,w)-K_\psi(z,\zeta)|
		\leq
		C_R|w-\zeta|H_R(z)
		\]
		for all \(w,\zeta\in\overline{\mathbb{B}(0,R)}\) and all
		\(z\in\mathbb B_n\). Consequently,
		\[
		\|K_w-K_\zeta\|_{p,\psi}
		\leq
		C_R|w-\zeta|,
		\qquad
		w,\zeta\in\overline{\mathbb{B}(0,R)}.
		\]
		In particular, the map
		\(w\mapsto K_w\)
		is continuous from \(\mathbb B_n\) into \(A_\psi^p\).
	\end{lemma}
	
	\begin{proof}
		Choose numbers
		\(R<R_1<R_2<1.\)
		Since \(K_\psi(z,\cdot)\) is antiholomorphic, the ordinary Cauchy
		estimates in the second variable give
		\[
		\sup_{|\xi|\leq R_1}
		|\nabla_{\overline\xi}K_\psi(z,\xi)|
		\leq
		C_R
		\sup_{|\eta|\leq R_2}|K_\psi(z,\eta)|.
		\]
		Set
		\[
		H_R(z)
		:=
		\sup_{|\eta|\leq R_2}|K_\psi(z,\eta)|.
		\]
		The mean value estimate along the line segment joining \(w\) to
		\(\zeta\) gives
		\[
		|K_\psi(z,w)-K_\psi(z,\zeta)|
		\leq
		C_R|w-\zeta|H_R(z).
		\]
		
		It remains to prove that \(H_R\in L_\psi^p\). By Theorem
		\ref{thm:kernel-off-diagonal-upper}, there exists
		\(\sigma_0>0\) such that
		\[
		|K_\psi(z,\eta)|e^{-\psi(z)}
		\lesssim
		e^{\psi(\eta)}
		\delta(z)^{-N_\beta/2}
		\delta(\eta)^{-N_\beta/2}
		e^{-\sigma_0d_{\phi_\beta}(z,\eta)/2}.
		\]
		For \(|\eta|\leq R_2\), the quantities
		\(e^{\psi(\eta)}\) and
		\(\delta(\eta)^{-N_\beta/2}\) are uniformly bounded. Moreover,
		\[
		d_{\phi_\beta}(z,\eta)
		\geq
		d_{\phi_\beta}(z,0)-d_{\phi_\beta}(0,\eta)
		\geq
		d_{\phi_\beta}(z,0)-C_R.
		\]
		Hence
		\[
		H_R(z)^pe^{-p\psi(z)}
		\lesssim
		\delta(z)^{-pN_\beta/2}
		e^{-\sigma_0p\,d_{\phi_\beta}(z,0)/2}.
		\]
		Lemma \ref{lem:exponential-weighted-integral}, with
		\[
		s=-\frac{pN_\beta}{2},
		\qquad
		\tau=\frac{\sigma_0p}{2},
		\]
		shows that the function on the right is integrable. Thus
		\(H_R\in L_\psi^p\), and the remaining assertions follow.
	\end{proof}
	
	\begin{proposition}\label{prop:kernel-span-density}
		Let \(0<p<\infty\). Then
		\(\overline{\mathscr K_\psi}^{\,A_\psi^p}
		=
		A_\psi^p.\)
	\end{proposition}
	
	\begin{proof}
		Let \(f\in A_\psi^p\). For \(0<R<1\), set
		\(E_R:=\{w\in\mathbb B_n:|w|\leq R\}\)
		and
		\[
		f_R:=T_{E_R}f
		=
		\int_{E_R}
		f(w)K_\psi(\,\cdot\,,w)e^{-2\psi(w)}\,dV(w).
		\]
		By Proposition \ref{pf=f},
		\(f=P_\psi f.\)
		Hence
		\(f-f_R
		=
		T_{\mathbb B_n\setminus E_R}f.\)
		If \(0<p<1\), Proposition \ref{prop:qb-projection-localization} gives
		\[
		\|f-f_R\|_{p,\psi}^p
		\lesssim
		\int_{(\mathbb B_n\setminus E_R)^{[r_*]}}
		|f(w)e^{-\psi(w)}|^p\,dV(w).
		\]
		We claim that
		\begin{equation}\label{eq:density-enlarged-boundary-set}
			(\mathbb B_n\setminus E_R)^{[r_*]}
			\subset
			\left\{
			w\in\mathbb B_n:
			\delta(w)\leq C(1-R^2)
			\right\}
		\end{equation}
		for all \(R\) sufficiently close to \(1\), where \(C>0\) is
		independent of \(R\).
		Indeed, if
		\(w\in
		(\mathbb B_n\setminus E_R)^{[r_*]},\)
		then there exists
		\(\xi\in\mathbb B_n\setminus E_R\) such that
		\(d_{\phi_\beta}(w,\xi)<r_*.\)
		Since \(|\xi|>R\),
		\[
		\delta(\xi)
		=
		1-|\xi|^2
		<
		1-R^2.
		\]
		With
		\(x(u):=\delta(u)^{-\beta/2},\)
		Lemma \ref{lem:radial-x-control} gives
		\[
		x(w)
		\geq
		x(\xi)-r_*
		>
		(1-R^2)^{-\beta/2}-r_*.
		\]
		For \(R\) sufficiently close to \(1\),
		\[
		(1-R^2)^{-\beta/2}-r_*
		\geq
		\frac12(1-R^2)^{-\beta/2}.
		\]
		Thus
		\[
		\delta(w)
		=
		x(w)^{-2/\beta}
		\leq
		2^{2/\beta}(1-R^2),
		\]
		which proves \eqref{eq:density-enlarged-boundary-set}.
		Since
		\(|fe^{-\psi}|^p\in L^1(\mathbb B_n),\)
		we conclude that
		\[
		\int_{(\mathbb B_n\setminus E_R)^{[r_*]}}
		|f(w)e^{-\psi(w)}|^p\,dV(w)
		\longrightarrow0
		\qquad\text{as }
		R\to1^-.
		\]
		Therefore
		\[
		\|f-f_R\|_{p,\psi}
		\longrightarrow0
		\qquad\text{as }
		R\to1^-.
		\]
		If \(1\leq p<\infty\), equation
		\eqref{eq:banach-projection-localization} gives directly
		\[
		\|f-f_R\|_{p,\psi}
		\lesssim
		\left(
		\int_{\mathbb B_n\setminus E_R}
		|f(w)e^{-\psi(w)}|^p\,dV(w)
		\right)^{1/p}
		\longrightarrow0.
		\]
		
		Fix \(R<1\). We show that \(f_R\) can be approximated in
		\(A_\psi^p\) by elements of \(\mathscr K_\psi\). Partition \(E_R\) into
		finitely many measurable sets
		\[
		E_R=\bigcup_{\nu=1}^N Q_\nu,
		\qquad
		Q_\nu\cap Q_\mu=\varnothing
		\quad(\nu\neq\mu),
		\]
		such that
		\(\operatorname{diam}Q_\nu\leq\varepsilon.\)
		Choose \(w_\nu\in Q_\nu\), and set
		\[
		c_\nu
		:=
		\int_{Q_\nu}
		f(w)e^{-2\psi(w)}\,dV(w),
		\]
		\[
		S_{\varepsilon,R}f
		:=
		\sum_{\nu=1}^N c_\nu K_{w_\nu}.
		\]
		Then \(S_{\varepsilon,R}f\in\mathscr K_\psi\). Let
		\[
		M_R
		:=
		\sup_{w\in E_R}
		|f(w)|e^{-2\psi(w)}
		<\infty.
		\]
		By Lemma \ref{lem:kernel-compact-parameter},
		\[
		\begin{aligned}
			|f_R(z)-S_{\varepsilon,R}f(z)|
			&\leq
			\sum_{\nu=1}^N
			\int_{Q_\nu}
			|f(w)|e^{-2\psi(w)}
			|K_\psi(z,w)-K_\psi(z,w_\nu)|
			\,dV(w)\\
			&\leq
			C_RM_R\varepsilon H_R(z)
			\sum_{\nu=1}^N|Q_\nu|\\
			&\leq
			C_R'M_R\varepsilon H_R(z).
		\end{aligned}
		\]
		Consequently,
		\[
		\|f_R-S_{\varepsilon,R}f\|_{p,\psi}^p
		\lesssim
		\varepsilon^p
		\|H_R\|_{p,\psi}^p
		\longrightarrow0
		\qquad \text{as }
		\varepsilon\to0.
		\]
		Thus \(f_R\in\overline{\mathscr K_\psi}^{\,A_\psi^p}\). Since
		\(f_R\to f\) in \(A_\psi^p\), the proof is complete.
	\end{proof}

	\begin{corollary}\label{cor:dense-L2-Lp-all}
		Let \(0<p<\infty\). Then
		\(\overline{A_\psi^2\cap A_\psi^p}^{\,A_\psi^p}
		=
		A_\psi^p.\)
	\end{corollary}
	
	\begin{proof}
		For every \(w\in\mathbb B_n\), one has \(K_w\in A_\psi^2\), while
		Theorem \ref{thm:kernel-Lp-estimate} gives \(K_w\in A_\psi^p\).
		Hence
		\(\mathscr K_\psi\subset A_\psi^2\cap A_\psi^p.\)
		The conclusion follows from Proposition \ref{prop:kernel-span-density}.
	\end{proof}
	
	\section{Necessary density conditions for sampling and interpolation}
	\label{sec:sampling-interpolation-density}
	
	Throughout this section, let \(\beta>0\), and let
	\(\psi\in C^2(\mathbb B_n)\) be real-valued and satisfy
	\(mH_{\phi_\beta}
	\leq H_\psi
	\leq MH_{\phi_\beta}\)
	for some \(m,M>0\). Set
	\(N_\beta:=n(\beta+1)+1.\)
	
	In this section we establish necessary boundary density conditions
	for sampling and interpolation in the Hilbert space
	\(A_\psi^2\). More precisely, we show that every sampling sequence
	has lower boundary density at least one, whereas every
	interpolating sequence has upper boundary density at most one.
	
	The density is computed over balls with respect to the model
	distance \(d_{\phi_\beta}\), while the denominator is defined
	using the diagonal kernel measure associated with the 
	weight \(\psi\):
	\begin{equation}\label{eq:dens-kernel-measure}
		d\lambda_\psi(z)
		:=
		K_\psi(z,z)e^{-2\psi(z)}\,dV(z).
	\end{equation}
	This choice is natural under the unitary normalization
	\[
	(Uf)(z)
	:=
	\frac{f(z)}{\sqrt{K_\psi(z,z)}},
	\]
	because the resulting reproducing kernel
	\[
	\kappa_\psi(z,w)
	:=
	\frac{K_\psi(z,w)}
	{\sqrt{K_\psi(z,z)K_\psi(w,w)}}
	\]
	satisfies
	\(\kappa_\psi(z,z)=1.\)
	The normalized kernel therefore has constant diagonal equal to one.
	This normalization accounts for the value \(1\) in the necessary
	density inequalities proved below.
	\subsection{Definitions and statement of the result}
	If \(\Lambda\subset\mathbb B_n\) is a sequence of distinct points, define
	\[
	\mathcal T_{\Lambda} f
	:=
	\left\{
	\frac{f(\xi)}{\sqrt{K_\psi(\xi,\xi)}}
	\right\}_{\xi\in\Lambda}.
	\]
	
	\begin{definition}\label{def:dens-sampling-interpolation}
		The sequence \(\Lambda\) is called a sampling sequence for \(A_\psi^2\)
		if there exist constants \(0<A\leq B<\infty\) such that
		\[
		A\|f\|_{2,\psi}^2
		\leq
		\sum_{\xi\in\Lambda}
		\frac{|f(\xi)|^2}{K_\psi(\xi,\xi)}
		\leq
		B\|f\|_{2,\psi}^2,
		\qquad f\in A_\psi^2.
		\]
		It is called an interpolating sequence for \(A_\psi^2\) if
		\(\mathcal T_{\Lambda}:A_\psi^2\to\ell^2(\Lambda)\) is bounded and onto.
	\end{definition}
	
	For \(a\in\mathbb B_n\) and \(R>0\), write
	\[
	B(a,R):=B_{\phi_\beta}(a,R).
	\]
	For a locally finite set of distinct points
	\(\Lambda\subset\mathbb B_n\), define its lower and upper
	boundary densities by 
	\begin{align*}
		D_{\psi,\partial}^-(\Lambda)
		:=
		\liminf_{R\to\infty}
		\liminf_{|a|\to1^-}
		\frac{\#(\Lambda\cap B(a,R))}
		{\lambda_\psi(B(a,R))},
	\end{align*}
	\begin{align*}
		D_{\psi,\partial}^+(\Lambda)
		:=
		\limsup_{R\to\infty}
		\limsup_{|a|\to1^-}
		\frac{\#(\Lambda\cap B(a,R))}
		{\lambda_\psi(B(a,R))}.
	\end{align*}
	The dependence of these densities on the fixed parameter \(\beta\)
	through the metric \(d_{\phi_\beta}\) is suppressed from the notation. Here, for example,
	\[
	\liminf_{|a|\to1^-}F(a)
	=
	\lim_{r\to1^-}\inf_{r<|a|<1}F(a).
	\]
	Thus the center tends to the boundary before the metric radius tends to
	infinity.
	
	\begin{theorem}\label{thm:dens-necessary-density}
		Let \(\beta>0\), and let
		\(\psi\in C^2(\mathbb B_n)\) be real-valued and satisfy
		\(mH_{\phi_\beta}\leq H_\psi\leq MH_{\phi_\beta}\)
		for some \(m,M>0\). Then the following statements hold.
		\begin{enumerate}
			\item[(i)] If \(\Lambda\) is a sampling sequence for \(A_\psi^2\), then
			\(D_{\psi,\partial}^-(\Lambda)\geq1.\)
			\item[(ii)] If \(\Lambda\) is an interpolating sequence for
			\(A_\psi^2\), then
			\(D_{\psi,\partial}^+(\Lambda)\leq1.\)
		\end{enumerate}
	\end{theorem}
	
	\subsection{Boundary flattening and the annular estimate}
	We shall use the estimates already proved in the preceding sections. The
	near-diagonal upper and lower bounds give
	\begin{equation}\label{eq:dens-diagonal-estimate}
		K_\psi(z,z)e^{-2\psi(z)}
		\asymp
		\delta(z)^{-N_\beta}.
	\end{equation}
	Theorem~\ref{thm:kernel-off-diagonal-upper} and
	\eqref{eq:dens-diagonal-estimate} give constants \(C,\sigma>0\) such that
	\begin{equation}\label{eq:dens-normalized-decay}
		|\kappa_\psi(z,w)|^2
		\leq
		Ce^{-\sigma d_{\phi_\beta}(z,w)},
		\qquad z,w\in\mathbb B_n.
	\end{equation}
	Finally, there exist constants \(r_*>0\) and \(c_*>0\) such that
	\begin{equation}\label{eq:dens-normalized-near-diagonal}
		|\kappa_\psi(z,w)|
		\geq c_*
		\qquad\text{if}\qquad
		d_{\phi_\beta}(z,w)<r_*.
	\end{equation}
	Indeed, this follows from Lemma~\ref{lem:kernel-near-diagonal-lower},
	\eqref{eq:dens-diagonal-estimate}, and the local \(\delta\)-comparison.
	
	Define the model measure
	\begin{equation}\label{eq:dens-model-measure}
		d\nu_\beta(z):=\delta(z)^{-N_\beta}\,dV(z).
	\end{equation}
	By \eqref{eq:dens-diagonal-estimate}, there exist constants
	\(0<c_0\leq C_0<\infty\) such that
	\begin{equation}\label{eq:dens-measure-comparison}
		c_0\nu_\beta(E)
		\leq
		\lambda_\psi(E)
		\leq
		C_0\nu_\beta(E)
	\end{equation}
	for every measurable \(E\subset\mathbb B_n\).
	
	For \(a\neq0\), let \(\mathrm P_a\) and \(\mathrm Q_a\) be the projections
	introduced in Section~\ref{sec2}, and set
	\begin{align*}
		A_a
		&:=\frac{\beta(1+\beta|a|^2)}{\delta(a)^{\beta+2}},
		&
		T_a
		&:=\frac{\beta}{\delta(a)^{\beta+1}},\\
		\mathcal L_a
		&:=A_a^{-1/2}\mathrm P_a+T_a^{-1/2}\mathrm Q_a,
		&
		F_a(u)
		&:=a+\mathcal L_au.
	\end{align*}
	Formula \eqref{hphi} shows that
	\begin{equation}\label{eq:dens-base-isometry}
		|\mathcal L_av|_{\phi_\beta,a}=|v|,
		\qquad v\in\mathbb C^n.
	\end{equation}
	
	\begin{lemma}\label{lem:dens-boundary-flattening}
		Let \(L>0\) be fixed.
		\begin{itemize}
			\item[(i)]
			As \(|a|\to1^-\), uniformly for \(|u|\leq L\),
			\begin{equation}\label{eq:dens-delta-flattening}
				\frac{\delta(F_a(u))}{\delta(a)}
				=
				1+o(1).
			\end{equation}
			In particular,
			\(F_a\bigl(\{u\in\mathbb C^n:|u|\leq L\}\bigr)
			\subset\mathbb B_n\)
			whenever \(|a|\) is sufficiently close to \(1\).
			
			\item[(ii)]
			As \(|a|\to1^-\), uniformly for \(|u|\leq L\) and
			\(v\in\mathbb C^n\),
			\begin{equation}\label{eq:dens-metric-flattening}
				|\mathcal L_av|_{\phi_\beta,F_a(u)}^2
				=
				\bigl(1+o(1)\bigr)|v|^2.
			\end{equation}
		\end{itemize}
	\end{lemma}
	
	\begin{proof}
		Note that
		\[
		\delta(F_a(u))=1-|a+\mathcal{L}_a u|^2=\delta(a)-2\operatorname{Re}\langle\mathcal L_au,a\rangle-|\mathcal{L}_a u|^2.
		\]
		Uniformly for \(|u|\leq L\),
		\[
		|\langle\mathcal L_au,a\rangle|
		\lesssim_L \delta(a)^{(\beta+2)/2},
		\qquad
		|\mathcal L_au|^2
		\lesssim_L \delta(a)^{\beta+1}.
		\]
		Hence
		\[
		\left|
		\frac{\delta(F_a(u))}{\delta(a)}-1
		\right|
		\leq
		C_L\bigl(\delta(a)^{\beta/2}+\delta(a)^\beta\bigr)
		\longrightarrow0.
		\]
		This proves \eqref{eq:dens-delta-flattening}.
		
		By \eqref{hphi}  and \eqref{eq:dens-delta-flattening},
		\begin{equation}\label{eq:dens-model-quadratic-form}
			\begin{aligned}
				|\mathcal L_av|_{\phi_\beta,F_a(u)}^2
				&=
				\frac{\beta}{\delta(F_a(u))^{\beta+1}}|\mathcal{L}_a v|^2
				+
				\frac{\beta(\beta+1)}{\delta(F_a(u))^{\beta+2}}
				|\langle \mathcal{L}_a v,F_a(u)\rangle|^2\\
				&=(1+o(1))\left[\frac{\beta}{\delta(a)^{\beta+1}}|\mathcal{L}_a v|^2
				+
				\frac{\beta(\beta+1)}{\delta(a)^{\beta+2}}
				|\langle \mathcal{L}_a v,F_a(u)\rangle|^2\right].
			\end{aligned}
		\end{equation}
		By \eqref{hphi} and \eqref{eq:dens-base-isometry},
		\[
		|v|^2=|\mathcal L_av|^2_{\phi_\beta,a}=\frac{\beta}{\delta(a)^{\beta+1}}|\mathcal{L}_a v|^2
		+
		\frac{\beta(\beta+1)}{\delta(a)^{\beta+2}}
		|\langle \mathcal{L}_a v,a\rangle|^2
		\]
		To prove \eqref{eq:dens-metric-flattening}, it suffices to show that
		\[
		\left|
		|\langle \mathcal{L}_a v,F_a(u)\rangle|^2-|\langle\mathcal L_av,a\rangle|^2
		\right|
		=o(1)|v|^2\delta(a)^{\beta+2}.
		\]
		In fact, note that
		\[
		|\langle \mathcal{L}_a v,a\rangle|\lesssim \delta(a)^{(\beta+2)/2}|v|,
		\qquad
		|\langle \mathcal{L}_a v,\mathcal{L}_a u\rangle|\lesssim_L \delta(a)^{\beta+1}|v|.
		\]
		Consequently,
		\[
		\begin{aligned}
			\left|
			|\langle \mathcal{L}_a v,F_a(u)\rangle|^2-|\langle\mathcal L_av,a\rangle|^2
			\right|
			&\leq 2|\langle \mathcal{L}_a v,\mathcal{L}_a u\rangle||\langle \mathcal{L}_a v,a\rangle|+|\langle \mathcal{L}_a v,\mathcal{L}_a u\rangle|^2\\
			&\lesssim_L\bigl(\delta(a)^{\beta/2}+\delta(a)^\beta\bigr)|v|^2\delta(a)^{\beta+2}\\
			&=o(1)|v|^2\delta(a)^{\beta+2}.
		\end{aligned}
		\]
		This proves
		\eqref{eq:dens-metric-flattening}.
	\end{proof}
	
	Let \(v_{2n}=\pi^n/n!\), the Euclidean volume of the unit ball in
	\(\mathbb C^n\).
	
	\begin{lemma}\label{lem:dens-boundary-ball-volume}
		For every fixed \(R>0\),
		\begin{equation}\label{eq:dens-boundary-ball-volume}
			\lim_{|a|\to1^-}\nu_\beta(B(a,R))
			=
			\frac{v_{2n}}{\beta^n(1+\beta)}R^{2n}.
		\end{equation}
	\end{lemma}
	
	\begin{proof}
		Fix \(R>0\), and choose \(L>2R+2\). 
		We only consider \(a\) sufficiently close to the boundary, so that
		\(a\neq0\).
		By Lemma~\ref{lem:dens-boundary-flattening}, there exists
		\(\varepsilon_a=\varepsilon_a(L)>0\), with
		\(\varepsilon_a\to0\) as \(|a|\to1^-\), such that
		\begin{equation}\label{eq:dens-direct-metric-comparison}
			(1-\varepsilon_a)|v|^2
			\leq
			|\mathcal L_av|_{\phi_\beta,F_a(u)}^2
			\leq
			(1+\varepsilon_a)|v|^2
		\end{equation}
		for every \(|u|\leq L\) and every \(v\in\mathbb C^n\).
		Moreover,
		\begin{equation}\label{eq:dens-direct-delta-comparison}
			\sup_{|u|\leq L}
			\left|
			\frac{\delta(F_a(u))}{\delta(a)}-1
			\right|
			\longrightarrow0
		\end{equation}
		as \(|a|\to1^-\). After increasing the threshold on \(|a|\), we may
		also assume that
		\[
		F_a\bigl(\mathbb B(0,L)\bigr)\subset\mathbb B_n,
		\qquad
		0<\varepsilon_a<\frac12.
		\]
		
		We first compare the metric ball \(B(a,R)\) with Euclidean balls in
		the \(u\)-variable. We claim that
		\begin{equation}\label{eq:dens-direct-ball-sandwich}
			F_a\left(
			\mathbb B\left(0,\frac{R}{\sqrt{1+\varepsilon_a}}\right)
			\right)
			\subset
			B(a,R)
			\subset
			F_a\left(
			\mathbb B\left(0,\frac{R}{\sqrt{1-\varepsilon_a}}\right)
			\right).
		\end{equation}
		Indeed, let
		\[
		|u|<\frac{R}{\sqrt{1+\varepsilon_a}}<L.
		\]
		Consider the curve
		\[
		\gamma(t):=F_a(tu)
		=a+\mathcal L_a(tu),
		\qquad 0\leq t\leq1.
		\]
		Then $\gamma(0)=a$ and $\gamma(1)=F_a(u)$. Since \(|tu|\leq |u|<L\), estimate
		\eqref{eq:dens-direct-metric-comparison} gives
		\[
		\begin{aligned}
			\ell_{\phi_\beta}(\gamma)
			&=
			\int_0^1
			|\mathcal L_au|_{\phi_\beta,F_a(tu)}\,dt\\
			&\leq
			\sqrt{1+\varepsilon_a}
			\int_0^1|u|\,dt\\
			&=
			\sqrt{1+\varepsilon_a}|u|
			<R.
		\end{aligned}
		\]
		It follows that $d_{\phi_\beta}(a,F_a(u))\leq \ell_{\phi_\beta}(\gamma)<R$. Hence \(F_a(u)\in B(a,R)\), which proves the first inclusion in
		\eqref{eq:dens-direct-ball-sandwich}.
		
		For the reverse inclusion, let \(z\in B(a,R)\). Since
		\(d_{\phi_\beta}(a,z)<R\), there exists a piecewise \(C^1\) curve
		\(\gamma:[0,1]\to\mathbb B_n\), joining \(a\) to \(z\), such that
		\(\ell_{\phi_\beta}(\gamma)<R.\)
		Write
		\[
		u(t):=\mathcal L_a^{-1}(\gamma(t)-a),\qquad 0\leq t\leq1.
		\]
		Then
		\(\gamma(t)=F_a(u(t)),\)
		and
		\(u(0)=0.\)
		We claim that \(|u(t)|<L\) for every \(t\in[0,1]\). Otherwise, if
		\(t_0\) is the first time at which \(|u(t_0)|=L\), then
		\eqref{eq:dens-direct-metric-comparison} gives
		\[
		\begin{aligned}
			\ell_{\phi_\beta}(\gamma)
			&\geq
			\int_0^{t_0}
			|\mathcal L_au'(t)|_{\phi_\beta,F_a(u(t))}\,dt\\
			&\geq
			\sqrt{1-\varepsilon_a}
			\int_0^{t_0}|u'(t)|\,dt\\
			&\geq
			\sqrt{1-\varepsilon_a}
			|u(t_0)-u(0)|\\
			&=
			\sqrt{1-\varepsilon_a}L.
		\end{aligned}
		\]
		Since \(L>2R+2\) and \(\varepsilon_a<1/2\), the last expression is
		larger than \(R\), which contradicts
		\(\ell_{\phi_\beta}(\gamma)<R\). Thus the entire curve stays in
		\(F_a(\mathbb B(0,L))\).
		Applying \eqref{eq:dens-direct-metric-comparison} along the whole
		curve, we obtain
		\[
		\begin{aligned}
			R
			>
			\ell_{\phi_\beta}(\gamma)
			\geq
			\sqrt{1-\varepsilon_a}
			\int_0^1|u'(t)|\,dt
			\geq
			\sqrt{1-\varepsilon_a}|u(1)|.
		\end{aligned}
		\]
		Therefore
		\[
		|u(1)|
		<
		\frac{R}{\sqrt{1-\varepsilon_a}}.
		\]
		Since \(z=F_a(u(1))\), this proves the second inclusion in
		\eqref{eq:dens-direct-ball-sandwich}.
		
		We now calculate the measure by the linear change of variables
		\(z=F_a(u)=a+\mathcal L_au.\)
		Let
		\[
		E_a(R):=
		\{u\in\mathbb C^n:F_a(u)\in B(a,R)\}.
		\]
		By \eqref{eq:dens-direct-ball-sandwich},
		\begin{equation}\label{eq:dens-direct-domain-sandwich}
			\mathbb B\left(
			0,\frac{R}{\sqrt{1+\varepsilon_a}}
			\right)
			\subset
			E_a(R)
			\subset
			\mathbb B\left(
			0,\frac{R}{\sqrt{1-\varepsilon_a}}
			\right).
		\end{equation}
		In particular, \(E_a(R)\subset\mathbb B(0,L)\) for all \(a\)
		sufficiently close to the boundary.
		The real Jacobian of \(\mathcal L_a\) is
		\[
		J_a
		:=
		\det_{\mathbb R}\mathcal L_a
		=
		A_a^{-1}T_a^{-(n-1)}
		=
		\frac{\delta(a)^{N_\beta}}
		{\beta^n(1+\beta|a|^2)}.
		\]
		Consequently,
		\begin{align}
			\nu_\beta(B(a,R))
			&=
			\int_{B(a,R)}
			\delta(z)^{-N_\beta}\,dV(z)\notag\\
			&=
			J_a
			\int_{E_a(R)}
			\delta(F_a(u))^{-N_\beta}\,dV(u)\notag\\
			&=
			\int_{E_a(R)}
			\frac{
				\left(\delta(F_a(u))/\delta(a)\right)^{-N_\beta}
			}{
				\beta^n(1+\beta|a|^2)
			}
			\,dV(u).
			\label{eq:dens-direct-measure-formula}
		\end{align}
		By \eqref{eq:dens-direct-delta-comparison},
		\[
		\frac{
			\left(\delta(F_a(u))/\delta(a)\right)^{-N_\beta}
		}{
			\beta^n(1+\beta|a|^2)
		}
		\longrightarrow
		\frac{1}{\beta^n(1+\beta)}
		\]
		uniformly for \(|u|\leq L\). Hence there is a number
		\(\eta_a=\eta_a(L)\to0\) such that
		\begin{equation}\label{eq:dens-direct-integrand-comparison}
			\frac{1}{\beta^n(1+\beta)}-\eta_a
			\leq
			\frac{
				\left(\delta(F_a(u))/\delta(a)\right)^{-N_\beta}
			}{
				\beta^n(1+\beta|a|^2)
			}
			\leq
			\frac{1}{\beta^n(1+\beta)}+\eta_a
		\end{equation}
		for every \(|u|\leq L\).
		Using \eqref{eq:dens-direct-domain-sandwich},
		\eqref{eq:dens-direct-measure-formula}, and
		\eqref{eq:dens-direct-integrand-comparison}, we obtain
		\[
		\begin{aligned}
			\left(
			\frac{1}{\beta^n(1+\beta)}-\eta_a
			\right)
			v_{2n}
			\left(
			\frac{R}{\sqrt{1+\varepsilon_a}}
			\right)^{2n}
			\leq
			\nu_\beta(B(a,R))
			\leq
			\left(
			\frac{1}{\beta^n(1+\beta)}+\eta_a
			\right)
			v_{2n}
			\left(
			\frac{R}{\sqrt{1-\varepsilon_a}}
			\right)^{2n}.
		\end{aligned}
		\]
		Since
		\(\varepsilon_a\rightarrow0,
		\eta_a\rightarrow0\)
		as \(|a|\to1^-,\)
		the squeeze theorem yields
		\[
		\lim_{|a|\to1^-}\nu_\beta(B(a,R))
		=
		\frac{v_{2n}}{\beta^n(1+\beta)}R^{2n}.
		\]
		This completes the proof.
	\end{proof}
	
	\begin{lemma}\label{lem:dens-boundary-annular-decay}
		Let $c_0,C_0$ be the constants in \eqref{eq:dens-measure-comparison}. If \(R>h>0\), then
		\begin{equation}\label{eq:dens-annular-ratio-exact}
			\limsup_{|a|\to1^-}
			\frac{\lambda_\psi\bigl(B(a,R+h)\setminus B(a,R-h)\bigr)}
			{\lambda_\psi(B(a,R))}
			\leq
			\frac{C_0}{c_0}
			\frac{(R+h)^{2n}-(R-h)^{2n}}{R^{2n}}.
		\end{equation}
		Here \(R\) and \(h\) are fixed when the boundary limit is taken;
		the constant in the last estimate is independent of \(R\) and \(h\). In particular, for \(R\geq2h\),
		\begin{equation}\label{eq:dens-annular-ratio-linear}
			\limsup_{|a|\to1^-}
			\frac{\lambda_\psi\bigl(B(a,R+h)\setminus B(a,R-h)\bigr)}
			{\lambda_\psi(B(a,R))}
			\lesssim
			\frac{h}{R}.
		\end{equation}
	\end{lemma}
	
	\begin{proof}
		By \eqref{eq:dens-measure-comparison}, the quotient on the left of
		\eqref{eq:dens-annular-ratio-exact} is at most \(C_0/c_0\) times the
		corresponding quotient for \(\nu_\beta\). Apply
		Lemma~\ref{lem:dens-boundary-ball-volume} at the three fixed radii
		\(R-h\), \(R\), and \(R+h\). This proves
		\eqref{eq:dens-annular-ratio-exact}. The mean-value theorem applied to
		\(t^{2n}\) gives \eqref{eq:dens-annular-ratio-linear}.
	\end{proof}
	
	\subsection{The normalized space}
	
	Define
	\[
	(Uf)(z):=\frac{f(z)}{\sqrt{K_\psi(z,z)}},
	\qquad
	\mathcal H_\psi:=U(A_\psi^2)\subset L^2(\mathbb B_n,d\lambda_\psi).
	\]
	Then \(U\) is an isometry.
	The space \(\mathcal H_\psi\) is a reproducing kernel Hilbert space with
	kernel \(\kappa_\psi\). 
	Put
	\(\kappa_z:=\kappa_\psi(\,\cdot\,,z).\)
	Then
	\begin{equation}\label{eq:dens-normalized-reproducing-identities}
		\|\kappa_z\|_{\mathcal H_\psi}=1,
		\qquad
		h(z)=\langle h,\kappa_z\rangle_{\mathcal H_\psi},
		\qquad
		h\in\mathcal H_\psi.
	\end{equation}
	If \(\Lambda\subset\mathbb B_n\) is a sequence of distinct points, define
	\[\mathcal R_\Lambda h:=\{h(\xi)\}_{\xi\in \Lambda},
	\qquad
	h\in\mathcal H_\psi.\]
	Then
	\(\mathcal T_{\Lambda}=\mathcal R_\Lambda U.\)
	Under the unitary identification \(U:A_\psi^2\to\mathcal H_\psi\),
	by a standard argument as in \cite{MR1828799}, sampling is equivalent to the assertion that
	\(\{\kappa_\xi:\xi\in\Lambda\}\) is a frame, whereas
	interpolation is equivalent to the assertion that \(\{\kappa_\xi:\xi\in\Lambda\}\) is a Riesz sequence.
	
	\begin{lemma}\label{lem:dens-continuous-localization}
		For every \(t>0\), there exists \(C_t<\infty\) such that
		\begin{equation}\label{eq:dens-exponential-integrability}
			\sup_{z\in\mathbb B_n}
			\int_{\mathbb B_n}
			e^{-t d_{\phi_\beta}(z,w)}
			\,d\lambda_\psi(w)
			\leq C_t .
		\end{equation}
		Moreover, if \(\sigma>0\) is the constant in
		\eqref{eq:dens-normalized-decay}, then
		\begin{equation}\label{eq:dens-continuous-tail}
			\sup_{z\in\mathbb B_n}
			\int_{d_{\phi_\beta}(z,w)>L}
			|\kappa_\psi(z,w)|^2\,d\lambda_\psi(w)
			\leq C e^{-\sigma L/2}.
		\end{equation}
	\end{lemma}
	
	\begin{proof}
		By \eqref{eq:dens-measure-comparison}, the first assertion follows from
		Lemma~\ref{lem:exponential-weighted-integral} with
		\(s=-N_\beta\). For the second assertion, split the exponential in
		\eqref{eq:dens-normalized-decay} into two equal factors on the set
		\(d_{\phi_\beta}(z,w)>L\), and then apply
		\eqref{eq:dens-exponential-integrability} with $t=\sigma/2$.
	\end{proof}
	
	In particular, every finite metric window has finite kernel measure. Indeed,
	for \(a\in\mathbb B_n\) and \(R>0\),
	\begin{equation}\label{finitevolume}
		\lambda_\psi(B(a,R))
		\leq
		e^{R}\int_{B(a,R)}
		e^{-d_{\phi_\beta}(a,w)}\,d\lambda_\psi(w)
		\leq
		e^{R}\int_{\mathbb B_n}
		e^{-d_{\phi_\beta}(a,w)}\,d\lambda_\psi(w)<\infty.
	\end{equation}
	
	Let \(\Lambda\subset\mathbb B_n\) be a sequence of distinct points.
	We say that \(\Lambda\) is a kernel-Bessel sequence if
	\(\{\kappa_\xi:\xi\in\Lambda\}\) is a Bessel sequence in
	\(\mathcal H_\psi\); equivalently, there exists a constant
	\(B_\Lambda<\infty\) such that
	\begin{equation}\label{bessel}
		\sum_{\xi\in\Lambda}
		|\langle h,\kappa_\xi\rangle_{\mathcal H_\psi}|^2
		\leq
		B_\Lambda\|h\|_{\mathcal H_\psi}^2,
		\qquad h\in\mathcal H_\psi.
	\end{equation}
	Both sampling and interpolating sequences in
	Definition~\ref{def:dens-sampling-interpolation} are kernel-Bessel sequences.
	
	\begin{lemma}\label{lem:dens-local-multiplicity}
		If \(\Lambda\) is a kernel-Bessel sequence, then
		\begin{equation}\label{eq:dens-local-multiplicity}
			\sup_{z\in\mathbb B_n}
			\#\bigl(\Lambda\cap B(z,r_*)\bigr)<\infty,
		\end{equation}
		after decreasing \(r_*>0\) if necessary.
	\end{lemma}
	
	\begin{proof}
		Let \(B_\Lambda\) be a Bessel bound in \eqref{bessel}. By
		\eqref{eq:dens-normalized-near-diagonal} and \eqref{bessel},
		\[
		c_*^2\#\bigl(\Lambda\cap B(z,r_*)\bigr)
		\leq
		\sum_{\xi\in\Lambda}|\kappa_\psi(z,\xi)|^2
		\leq
		B_\Lambda\|\kappa_z\|_{\mathcal H_\psi}^2
		=B_\Lambda.
		\]
		The proof is complete.
	\end{proof}
	
	Choose \(r_{\mathrm{loc}}>0\) such that
	\eqref{eq:metric-ball-volume-atomic} and
	\eqref{eq:delta-comparison-atomic} hold for every radius not exceeding
	\(r_{\mathrm{loc}}\). Fix
	\[
	0<r_0<\frac14\min\{r_*,r_{\mathrm{loc}}\}.
	\]
	It follows from these estimates and
	\eqref{eq:dens-measure-comparison} that
	\begin{equation}\label{eq:dens-small-ball-mass}
		v_0
		:=\inf_{z\in\mathbb B_n}\lambda_\psi(B(z,r_0))>0.
	\end{equation}
	\begin{lemma}\label{lem:dens-uniform-overlap}
		Let \(\Lambda\) be a kernel-Bessel sequence. Then there exists
		\(M_\Lambda<\infty\) such that
		\begin{equation}\label{finitemul}
			\sum_{\xi\in\Lambda}
			\mathbf 1_{B(\xi,r_0)}(z)
			\leq M_\Lambda,
			\qquad z\in\mathbb B_n.
		\end{equation}
		Moreover, for every \(a\in\mathbb B_n\) and \(R>0\),
		\begin{equation}\label{finitepoints}
			\#(\Lambda\cap B(a,R))
			\leq
			\frac{M_\Lambda}{v_0}
			\lambda_\psi(B(a,R+r_0))
			<\infty.
		\end{equation}
	\end{lemma}
	
	\begin{proof}
		If \(\xi\in\Lambda\) and \(z\in B(\xi,r_0)\), then \(\xi \in \Lambda\cap B(z,r_0)\subset \Lambda\cap B(z,r_*)\). Inequality \eqref{finitemul} follows immediately from Lemma \ref{lem:dens-local-multiplicity}.
		If
		\(F\subset\Lambda\cap B(a,R)\) is finite, then the triangle inequality
		gives
		\[
		B(\xi,r_0)\subset B(a,R+r_0),
		\qquad \xi\in F.
		\]
		Therefore,
		\[
		\begin{aligned}
			v_0\#F
			&\leq
			\sum_{\xi\in F}\lambda_\psi(B(\xi,r_0))\\
			&=
			\int_{B(a,R+r_0)}
			\sum_{\xi\in F}
			\mathbf 1_{B(\xi,r_0)}(z)\,d\lambda_\psi(z)\\
			&\leq
			M_\Lambda\lambda_\psi(B(a,R+r_0)).
		\end{aligned}
		\]
		The last quantity is finite and independent of \(F\) by \eqref{finitevolume}. Taking the
		supremum over all finite subsets
		\(F\subset\Lambda\cap B(a,R)\) yields \eqref{finitepoints}.
	\end{proof}
	
	\begin{lemma}\label{lem:dens-discrete-localization}
		If \(\Lambda\) is a kernel-Bessel sequence of points, then there are constants
		\(C,c>0\) such that
		\begin{equation}\label{eq:dens-discrete-tail}
			\sup_{z\in\mathbb B_n}
			\sum_{\substack{\xi\in\Lambda\\
					d_{\phi_\beta}(z,\xi)>L}}
			|\kappa_\psi(z,\xi)|^2
			\leq
			Ce^{-cL},
			\qquad L\geq0.
		\end{equation}
	\end{lemma}
	
	\begin{proof} 
		Let \(\sigma>0\) be the constant in
		\eqref{eq:dens-normalized-decay} and set $t=\sigma/2$. The
		triangle inequality gives
		\begin{align*}
			\sum_{\xi\in\Lambda}e^{-t d_{\phi_\beta}(z,\xi)}
			&\leq
			\frac{e^{t r_0}}{v_0}
			\sum_{\xi\in\Lambda}
			\int_{B(\xi,r_0)}e^{-t d_{\phi_\beta}(z,w)}
			\,d\lambda_\psi(w)\\
			&\leq
			\frac{e^{t r_0}M_\Lambda}{v_0}
			\int_{\mathbb B_n}e^{-t d_{\phi_\beta}(z,w)}
			\,d\lambda_\psi(w).
		\end{align*}
		If \(d_{\phi_\beta}(z,\xi)>L\), then
		\[
		e^{-\sigma d_{\phi_\beta}(z,\xi)}
		\leq
		e^{-\sigma L/2}
		e^{-(\sigma/2)d_{\phi_\beta}(z,\xi)}.
		\]
		Hence \eqref{eq:dens-normalized-decay} and the preceding estimate,
		with \(t=\sigma/2\), give
		\begin{align*}
			\sum_{\substack{\xi\in\Lambda\\
					d_{\phi_\beta}(z,\xi)>L}}
			|\kappa_\psi(z,\xi)|^2
			\leq
			C e^{-\sigma L/2}
			\sum_{\xi\in\Lambda}
			e^{-(\sigma/2)d_{\phi_\beta}(z,\xi)}
			\leq
			C'e^{-\sigma L/2}.
		\end{align*}
		This proves \eqref{eq:dens-discrete-tail}.
	\end{proof}
	
	For a kernel-Bessel sequence \(\Lambda\),
	\(a\in\mathbb B_n\), and \(R>h>0\), define
	\[
	\begin{aligned}
		\mathcal A(a,R,h)
		:&=
		\left\{
		\xi\in\Lambda:
		R-h\leq d_{\phi_\beta}(a,\xi)<R+h
		\right\},\\
		Q(a,R,h)
		:&=
		\#\mathcal A(a,R,h).
	\end{aligned}
	\]
	Since
	\(\mathcal A(a,R,h)
	\subset
	\Lambda\cap B(a,R+h),\)
	the set \(\mathcal A(a,R,h)\) is finite by
	\eqref{finitepoints}.
	
	\begin{lemma}\label{lem:dens-annular-count}
		Let \(\Lambda\) be a kernel-Bessel sequence. If \(R>h+r_0\), then
		\begin{equation}\label{eq:dens-annular-count}
			Q(a,R,h)
			\lesssim_\Lambda
			\lambda_\psi\bigl(
			B(a,R+h+r_0)\setminus B(a,R-h-r_0)
			\bigr).
		\end{equation}
		Consequently, there exists a constant \(C_\Lambda>0\),
		independent of \(a,R\), and \(h\) such that whenever
		\(R\geq2(h+r_0)\),
		\begin{equation}\label{eq:dens-annular-count-ratio}
			\limsup_{|a|\to1^-}
			\frac{Q(a,R,h)}
			{\lambda_\psi(B(a,R))}
			\leq
			C_\Lambda\frac{h+r_0}{R}.
		\end{equation}
	\end{lemma}
	
	\begin{proof}
		By the triangle inequality, for every
		\(\xi\in\mathcal A(a,R,h)\),
		\begin{equation}\label{eq:dens-annular-small-ball-inclusion}
			B(\xi,r_0)
			\subset
			B(a,R+h+r_0)
			\setminus
			B(a,R-h-r_0).
		\end{equation}
		Notice that the
		assumption \(R>h+r_0\) ensures that the inner radius
		\(R-h-r_0\) is positive.
		Let $v_0$ be the constant in \eqref{eq:dens-small-ball-mass}. Then
		\begin{equation}\label{eq:dens-annular-count-lower-sum}
			v_0Q(a,R,h)
			\leq
			\sum_{\xi\in\mathcal A(a,R,h)}
			\lambda_\psi(B(\xi,r_0)).
		\end{equation}
		Using the inclusion
		\eqref{eq:dens-annular-small-ball-inclusion}, we obtain
		\[
		\begin{aligned}
			\sum_{\xi\in\mathcal A(a,R,h)}
			\lambda_\psi(B(\xi,r_0))
			&=
			\sum_{\xi\in\mathcal A(a,R,h)}
			\int_{\mathbb B_n}
			\mathbf 1_{B(\xi,r_0)}(z)\,
			d\lambda_\psi(z)\\
			&=
			\int_{B(a,R+h+r_0)
				\setminus
				B(a,R-h-r_0)}
			\sum_{\xi\in\mathcal A(a,R,h)}
			\mathbf 1_{B(\xi,r_0)}(z)\,
			d\lambda_\psi(z).
		\end{aligned}
		\]
		By \eqref{finitemul}, for every \(z\in\mathbb B_n\),
		\[
		\sum_{\xi\in\mathcal A(a,R,h)}
		\mathbf 1_{B(\xi,r_0)}(z)
		\leq
		\sum_{\xi\in\Lambda}
		\mathbf 1_{B(\xi,r_0)}(z)
		\leq M_\Lambda.
		\]
		It follows that
		\[
		\begin{aligned}
			\sum_{\xi\in\mathcal A(a,R,h)}
			\lambda_\psi(B(\xi,r_0))
			\leq
			M_\Lambda
			\lambda_\psi\bigl(
			B(a,R+h+r_0)
			\setminus
			B(a,R-h-r_0)
			\bigr).
		\end{aligned}
		\]
		Combining this estimate with
		\eqref{eq:dens-annular-count-lower-sum}, we obtain the more
		explicit estimate
		\begin{equation}\label{eq:dens-annular-count-explicit}
			Q(a,R,h)
			\leq
			\frac{M_\Lambda}{v_0}
			\lambda_\psi\bigl(
			B(a,R+h+r_0)
			\setminus
			B(a,R-h-r_0)
			\bigr).
		\end{equation}
		This proves \eqref{eq:dens-annular-count}.
		
		It remains to prove
		\eqref{eq:dens-annular-count-ratio}.  By \eqref{eq:dens-annular-count-explicit}, we have
		\[
		\frac{Q(a,R,h)}
		{\lambda_\psi(B(a,R))}
		\leq
		\frac{M_\Lambda}{v_0}
		\frac{
			\lambda_\psi\bigl(
			B(a,R+h+r_0)\setminus B(a,R-h-r_0)
			\bigr)
		}{
			\lambda_\psi(B(a,R))
		}.
		\]
		Taking \(\limsup_{|a|\to1^-}\) and applying
		Lemma~\ref{lem:dens-boundary-annular-decay}, we obtain, whenever
		\(R\geq2(h+r_0)\),
		\[
		\begin{aligned}
			\limsup_{|a|\to1^-}
			\frac{Q(a,R,h)}
			{\lambda_\psi(B(a,R))}
			&\leq
			\frac{M_\Lambda}{v_0}
			\limsup_{|a|\to1^-}
			\frac{
				\lambda_\psi\bigl(
				B(a,R+h+r_0)\setminus B(a,R-h-r_0)
				\bigr)
			}{
				\lambda_\psi(B(a,R))
			}\\
			&\lesssim
			\frac{M_\Lambda}{v_0}
			\frac{h+r_0}{R}.
		\end{aligned}
		\]
		Absorbing the fixed factor \(M_\Lambda/v_0\) into the implicit
		constant proves
		\eqref{eq:dens-annular-count-ratio}.
	\end{proof}
	In the sampling case, let
	\(\{g_\xi:\xi\in\Lambda\}\) be the canonical dual frame of
	\(\{\kappa_\xi:\xi\in\Lambda\}\). In the interpolation case, set
	\(V
	:=
	\overline{\operatorname{span}}
	\{\kappa_\xi:\xi\in\Lambda\},\)
	and let \(\{g_\xi:\xi\in\Lambda\}\subset V\) be the
	biorthogonal dual Riesz sequence.
	
	Define
	\begin{equation*}
		\Theta(y)
		:=
		\sum_{\xi\in\Lambda}
		\kappa_\xi(y)\overline{g_\xi(y)},
		\qquad
		p_\xi
		:=
		\langle\kappa_\xi,g_\xi\rangle_{\mathcal H_\psi}.
	\end{equation*}
	Since \(\mathcal H_\psi\) has reproducing kernel
	\(\kappa_\psi\) and
	\(\kappa_\psi(y,y)=1\), the diagonal boundedness assumption in
	\cite[Lemma~3.9]{MR3742438} is automatically satisfied. Applying \cite[Lemma~3.9]{MR3742438} to \(\{\kappa_\xi:\xi\in\Lambda\}\), we obtain
	\begin{equation}\label{eq:dens-dual-sup}
		G_1
		:=
		\sup_{y\in\mathbb B_n}
		\sum_{\xi\in\Lambda}|g_\xi(y)|^2
		<\infty,
		\qquad
		G_2
		:=
		\sup_{\xi\in\Lambda}
		\|g_\xi\|_{\mathcal H_\psi}
		<\infty.
	\end{equation}
	The same lemma gives
	\[
	\Theta(y)=1,\qquad |p_\xi|\leq1
	\]
	in the sampling case. Moreover, if \(S\) denotes the frame
	operator of \(\{\kappa_\xi\}_{\xi\in\Lambda}\), then
	\[
	p_\xi
	=
	\langle\kappa_\xi,S^{-1}\kappa_\xi
	\rangle_{\mathcal H_\psi}
	\geq0,
	\]
	because \(S^{-1}\) is positive. Therefore, in the sampling case,
	\begin{equation}\label{eq:dens-sampling-trace-identity}
		\Theta(y)=1,\qquad 0\leq p_\xi\leq1.
	\end{equation}
	In the interpolation case,
	\cite[Lemma~3.9]{MR3742438} gives directly
	\begin{equation}\label{eq:dens-interpolation-trace-identity}
		0\leq\Theta(y)\leq1,\qquad p_\xi=1.
	\end{equation}
	
	\begin{proposition}\label{prop:dens-window-comparison}
		Fix either a sampling sequence or an interpolating sequence
		\(\Lambda\). Given \(\varepsilon>0\), there exists
		\(h=h(\varepsilon,\Lambda)>0\), independent of \(a\) and \(R\),
		such that, whenever \(R>h+r_0\),
		\begin{equation}\label{eq:dens-window-comparison}
			\left|
			\int_{B(a,R)}\Theta(y)\,d\lambda_\psi(y)
			-
			\sum_{\xi\in\Lambda\cap B(a,R-h)}p_\xi
			\right|
			\leq
			\varepsilon G_2 n_-
			+
			\varepsilon\sqrt{G_1}\,v
			+
			G_2Q,
		\end{equation}
		where
		\[
		v:=\lambda_\psi(B(a,R)),
		\qquad
		n_-:=\#(\Lambda\cap B(a,R-h)),
		\qquad
		Q:=Q(a,R,h).
		\]
	\end{proposition}
	
	\begin{proof}
		Choose \(h\) sufficiently large that
		Lemmas~\ref{lem:dens-continuous-localization} and
		\ref{lem:dens-discrete-localization} give
		\begin{equation}\label{eq:dens-epsilon-tails}
			\sup_{x\in\mathbb B_n}
			\int_{d_{\phi_\beta}(x,y)>h}
			|\kappa_\psi(y,x)|^2\,d\lambda_\psi(y)
			\leq\varepsilon^2,
			\qquad
			\sup_{y\in\mathbb B_n}
			\sum_{\substack{\xi\in\Lambda\\
					d_{\phi_\beta}(y,\xi)>h}}
			|\kappa_\psi(y,\xi)|^2
			\leq\varepsilon^2.
		\end{equation}
		The choice of \(h\) depends only on
		\(\varepsilon\) and \(\Lambda\), and is independent of \(a\)
		and \(R\).
		
		Partition \(\Lambda\) into the disjoint sets
		\begin{align*}
			I
			&:=
			\Lambda\cap B(a,R-h),\\
			O
			&:=
			\{\xi\in\Lambda:
			d_{\phi_\beta}(a,\xi)\geq R+h\},\\
			J
			&:=
			\{\xi\in\Lambda:
			R-h\leq d_{\phi_\beta}(a,\xi)<R+h\}.
		\end{align*}
		Thus
		\[
		\Lambda=I\mathbin{\dot\cup}J\mathbin{\dot\cup}O,
		\qquad
		\#I=n_-,
		\qquad
		\#J=Q.
		\]
		
		Let \(B_\Lambda\) be a Bessel bound for
		\(\{\kappa_\xi\}_{\xi\in\Lambda}\). Since
		\(\|\kappa_y\|_{\mathcal H_\psi}=1\), we have
		\[
		\sum_{\xi\in\Lambda}|\kappa_\xi(y)|^2
		=
		\sum_{\xi\in\Lambda}
		|\langle\kappa_y,\kappa_\xi\rangle_{\mathcal H_\psi}|^2
		\leq B_\Lambda,
		\qquad y\in\mathbb B_n.
		\]
		Together with \eqref{eq:dens-dual-sup}, this gives
		\begin{align}
			\sum_{\xi\in\Lambda}
			|\kappa_\xi(y)\overline{g_\xi(y)}|
			\leq
			\left(
			\sum_{\xi\in\Lambda}|\kappa_\xi(y)|^2
			\right)^{1/2}
			\left(
			\sum_{\xi\in\Lambda}|g_\xi(y)|^2
			\right)^{1/2}
			\leq
			\sqrt{B_\Lambda G_1}.
			\label{eq:dens-theta-absolute-bound}
		\end{align}
		Therefore the series defining \(\Theta(y)\) converges absolutely.
		Since \(\lambda_\psi(B(a,R))<\infty\), the partial sums in
		\eqref{eq:dens-theta-absolute-bound} are dominated on \(B(a,R)\)
		by the integrable constant \(\sqrt{B_\Lambda G_1}\). Hence
		dominated convergence justifies termwise integration over
		\(B(a,R)\).
		
		Using the above partition, write
		\begin{align*}
			\int_{B(a,R)}\Theta(y)\,d\lambda_\psi(y)
			={}&
			\sum_{\xi\in I}
			\int_{B(a,R)}
			\kappa_\xi(y)\overline{g_\xi(y)}
			\,d\lambda_\psi(y)\\
			&+
			\sum_{\xi\in O}
			\int_{B(a,R)}
			\kappa_\xi(y)\overline{g_\xi(y)}
			\,d\lambda_\psi(y)\\
			&+
			\sum_{\xi\in J}
			\int_{B(a,R)}
			\kappa_\xi(y)\overline{g_\xi(y)}
			\,d\lambda_\psi(y).
		\end{align*}
		We estimate these three terms separately.
		
		First, let \(\xi\in I\). Note that
		\[
		p_\xi
		=
		\langle\kappa_\xi,g_\xi\rangle_{\mathcal H_\psi}
		=
		\int_{\mathbb B_n}
		\kappa_\xi(y)\overline{g_\xi(y)}
		\,d\lambda_\psi(y).
		\]
		Consequently,
		\[
		\int_{B(a,R)}
		\kappa_\xi(y)\overline{g_\xi(y)}
		\,d\lambda_\psi(y)
		=
		p_\xi
		-
		\int_{\mathbb B_n\setminus B(a,R)}
		\kappa_\xi(y)\overline{g_\xi(y)}
		\,d\lambda_\psi(y).
		\]
		If \(y\notin B(a,R)\) and \(\xi\in I\), then
		\[
		d_{\phi_\beta}(a,y)\geq R,
		\qquad
		d_{\phi_\beta}(a,\xi)<R-h.
		\]
		The triangle inequality therefore gives
		\[
		d_{\phi_\beta}(y,\xi)
		\geq
		d_{\phi_\beta}(a,y)-d_{\phi_\beta}(a,\xi)
		>h.
		\]
		By Cauchy--Schwarz, \eqref{eq:dens-epsilon-tails}, and
		\eqref{eq:dens-dual-sup},
		\begin{align*}
			\left|
			\int_{\mathbb B_n\setminus B(a,R)}
			\kappa_\xi(y)\overline{g_\xi(y)}
			\,d\lambda_\psi(y)
			\right|
			&\leq
			\left(
			\int_{\mathbb B_n\setminus B(a,R)}
			|\kappa_\xi(y)|^2\,d\lambda_\psi(y)
			\right)^{1/2}
			\|g_\xi\|_{\mathcal H_\psi}\\
			&\leq
			\left(
			\int_{d_{\phi_\beta}(y,\xi)>h}
			|\kappa_\psi(y,\xi)|^2
			\,d\lambda_\psi(y)
			\right)^{1/2}
			G_2\\
			&\leq
			\varepsilon G_2.
		\end{align*}
		Summing over \(\xi\in I\) gives
		\begin{equation}\label{eq:dens-window-inner-error}
			\left|
			\sum_{\xi\in I}
			\int_{B(a,R)}
			\kappa_\xi(y)\overline{g_\xi(y)}
			\,d\lambda_\psi(y)
			-
			\sum_{\xi\in I}p_\xi
			\right|
			\leq
			\varepsilon G_2 n_-.
		\end{equation}
		
		Next, suppose that \(y\in B(a,R)\) and \(\xi\in O\). Then
		\[
		d_{\phi_\beta}(a,y)<R,
		\qquad
		d_{\phi_\beta}(a,\xi)\geq R+h,
		\]
		and hence
		\[
		d_{\phi_\beta}(y,\xi)
		\geq
		d_{\phi_\beta}(a,\xi)-d_{\phi_\beta}(a,y)
		>h.
		\]
		It follows from Cauchy--Schwarz,
		\eqref{eq:dens-epsilon-tails}, and
		\eqref{eq:dens-dual-sup} that
		\begin{align*}
			\left|
			\sum_{\xi\in O}
			\kappa_\xi(y)\overline{g_\xi(y)}
			\right|
			\leq
			\left(
			\sum_{\xi\in O}|\kappa_\xi(y)|^2
			\right)^{1/2}
			\left(
			\sum_{\xi\in O}|g_\xi(y)|^2
			\right)^{1/2}
			\leq
			\varepsilon\sqrt{G_1}.
		\end{align*}
		Integrating over \(B(a,R)\), we obtain
		\begin{equation}\label{eq:dens-window-outer-error}
			\left|
			\sum_{\xi\in O}
			\int_{B(a,R)}
			\kappa_\xi(y)\overline{g_\xi(y)}
			\,d\lambda_\psi(y)
			\right|
			\leq
			\varepsilon\sqrt{G_1}\,v.
		\end{equation}
		
		Finally, if \(\xi\in J\), then the Cauchy--Schwarz inequality in
		\(L^2(\mathbb B_n,d\lambda_\psi)\) and \(\|\kappa_\xi\|_{\mathcal H_\psi}=1\)
		give
		\begin{align*}
			\int_{B(a,R)}
			|\kappa_\xi(y)g_\xi(y)|
			\,d\lambda_\psi(y)
			\leq
			\int_{\mathbb B_n}
			|\kappa_\xi(y)g_\xi(y)|
			\,d\lambda_\psi(y)
			\leq
			\|\kappa_\xi\|_{\mathcal H_\psi}
			\|g_\xi\|_{\mathcal H_\psi}
			\leq G_2.
		\end{align*}
		Since \(\#J=Q\), it follows that
		\begin{equation}\label{eq:dens-window-annular-error}
			\left|
			\sum_{\xi\in J}
			\int_{B(a,R)}
			\kappa_\xi(y)\overline{g_\xi(y)}
			\,d\lambda_\psi(y)
			\right|
			\leq G_2Q.
		\end{equation}
		Combining
		\eqref{eq:dens-window-inner-error},
		\eqref{eq:dens-window-outer-error}, and
		\eqref{eq:dens-window-annular-error} proves
		\eqref{eq:dens-window-comparison}.
	\end{proof}

	\subsection{Proof of Theorem~\ref{thm:dens-necessary-density}}
	
	\begin{proof}[Proof of Theorem~\ref{thm:dens-necessary-density}]
		The proof is a boundary-localized version of the 
		argument in \cite{MR3742438}. The abstract theorem there
		assumes a global weak annular decay property. Our proof uses the boundary annular estimate of
		Lemma~\ref{lem:dens-boundary-annular-decay}.
		We therefore give the corresponding boundary version of the argument
		explicitly.
		
		Both sampling and interpolating sequences are kernel-Bessel
		sequences, so all the preceding localization estimates apply. Fix
		\(\varepsilon>0\), and let \(h=h(\varepsilon,\Lambda)\) be given by
		Proposition~\ref{prop:dens-window-comparison}. For \(a\in\mathbb B_n\)
		and \(R>h+r_0\), put
		\[
		n_R
		:=
		\#(\Lambda\cap B(a,R)),
		\qquad
		v
		:=
		\lambda_\psi(B(a,R)),
		\]
		\[
		n_-
		:=
		\#(\Lambda\cap B(a,R-h)),
		\qquad
		Q
		:=
		Q(a,R,h).
		\]
		Also set
		\(I:=\Lambda\cap B(a,R-h),\)
		so that \(n_-=\#I\). Since
		\(B(a,R-h)\subset B(a,R)\)
		and
		\[
		\Lambda\cap B(a,R)
		\subset
		\bigl(\Lambda\cap B(a,R-h)\bigr)
		\cup
		\{\xi\in\Lambda:
		R-h\leq d_{\phi_\beta}(a,\xi)<R+h\},
		\]
		we have
		\begin{equation}\label{eq:dens-count-sandwich}
			n_-\leq n_R\leq n_-+Q.
		\end{equation}
		
		Suppose first that \(\Lambda\) is a sampling sequence. By
		\eqref{eq:dens-sampling-trace-identity},
		\(\Theta(y)=1\)
		and
		\(0\leq p_\xi\leq1.\)
		Proposition~\ref{prop:dens-window-comparison} therefore gives
		\begin{align*}
			v
			&=
			\int_{B(a,R)}\Theta(y)\,d\lambda_\psi(y)\\
			&\leq
			\sum_{\xi\in I}p_\xi
			+
			\varepsilon G_2n_-
			+
			\varepsilon\sqrt{G_1}\,v
			+
			G_2Q\\
			&\leq
			n_-
			+
			\varepsilon G_2n_-
			+
			\varepsilon\sqrt{G_1}\,v
			+
			G_2Q\\
			&\leq
			(1+\varepsilon G_2)n_R
			+
			\varepsilon\sqrt{G_1}\,v
			+
			G_2Q.
		\end{align*}
		Consequently,
		\[
		\bigl(1-\varepsilon\sqrt{G_1}\bigr)v-G_2Q
		\leq
		(1+\varepsilon G_2)n_R,
		\]
		and hence
		\begin{equation}\label{eq:dens-finite-window-sampling}
			\frac{n_R}{v}
			\geq
			\frac{
				1-\varepsilon\sqrt{G_1}-G_2Q/v
			}{
				1+\varepsilon G_2
			}.
		\end{equation}
		
		Fix \(0<\varepsilon<1\), and hence fix
		\(h=h(\varepsilon,\Lambda)\). For
		\(R\geq2(h+r_0)\), first take
		\(\liminf_{|a|\to1^-}\) in
		\eqref{eq:dens-finite-window-sampling}. By
		Lemma~\ref{lem:dens-annular-count},
		\[
		\limsup_{|a|\to1^-}\frac{Q(a,R,h)}
		{\lambda_\psi(B(a,R))}
		\leq
		C_\Lambda\frac{h+r_0}{R}.
		\]
		It follows that
		\[
		\liminf_{|a|\to1^-}
		\frac{\#(\Lambda\cap B(a,R))}
		{\lambda_\psi(B(a,R))}
		\geq
		\frac{
			1-\varepsilon\sqrt{G_1}
			-
			C_\Lambda G_2(h+r_0)/R
		}{
			1+\varepsilon G_2
		}.
		\]
		Next take \(\liminf_{R\to\infty}\), keeping \(h\) fixed. We obtain
		\[
		D_{\psi,\partial}^-(\Lambda)
		\geq
		\frac{
			1-\varepsilon\sqrt{G_1}
		}{
			1+\varepsilon G_2
		}.
		\]
		Letting \(\varepsilon\to0^+\) proves
		\(D_{\psi,\partial}^-(\Lambda)\geq1.\)
		
		Now suppose that \(\Lambda\) is an interpolating sequence. By
		\eqref{eq:dens-interpolation-trace-identity},
		\(0\leq\Theta(y)\leq1\)
		and
		\(p_\xi=1.\)
		Proposition~\ref{prop:dens-window-comparison} gives
		\begin{align*}
			n_-
			&=
			\sum_{\xi\in I}p_\xi
			\leq
			\int_{B(a,R)}\Theta(y)\,d\lambda_\psi(y)
			+
			\varepsilon G_2n_-
			+
			\varepsilon\sqrt{G_1}\,v
			+
			G_2Q\\
			&\leq
			v
			+
			\varepsilon G_2n_-
			+
			\varepsilon\sqrt{G_1}\,v
			+
			G_2Q\\
			&=
			\bigl(1+\varepsilon\sqrt{G_1}\bigr)v
			+
			\varepsilon G_2n_-
			+
			G_2Q.
		\end{align*}
		Choose \(\varepsilon>0\) sufficiently small that
		\(\varepsilon G_2<1.\)
		Then
		\[
		n_-
		\leq
		\frac{
			1+\varepsilon\sqrt{G_1}
		}{
			1-\varepsilon G_2
		}v
		+
		\frac{G_2}{1-\varepsilon G_2}Q.
		\]
		Using \(n_R\leq n_-+Q\), we obtain
		\begin{equation}\label{eq:dens-finite-window-interpolation}
			\frac{n_R}{v}
			\leq
			\frac{
				1+\varepsilon\sqrt{G_1}
			}{
				1-\varepsilon G_2
			}
			+
			\left(
			\frac{G_2}{1-\varepsilon G_2}+1
			\right)
			\frac{Q}{v}.
		\end{equation}
		
		For fixed \(\varepsilon\) and
		\(h=h(\varepsilon,\Lambda)\), first take
		\(\limsup_{|a|\to1^-}\) in
		\eqref{eq:dens-finite-window-interpolation}. For
		\(R\geq2(h+r_0)\), Lemma~\ref{lem:dens-annular-count} gives
		\[
		\limsup_{|a|\to1^-}\frac{Q(a,R,h)}
		{\lambda_\psi(B(a,R))}
		\leq
		C_\Lambda\frac{h+r_0}{R}.
		\]
		Therefore
		\begin{align*}
			\limsup_{|a|\to1^-}
			\frac{\#(\Lambda\cap B(a,R))}
			{\lambda_\psi(B(a,R))}
			\leq
			\frac{
				1+\varepsilon\sqrt{G_1}
			}{
				1-\varepsilon G_2
			}
			+
			\left(
			\frac{G_2}{1-\varepsilon G_2}+1
			\right)
			C_\Lambda\frac{h+r_0}{R}.
		\end{align*}
		Now take \(\limsup_{R\to\infty}\), keeping \(h\) fixed. It follows
		that
		\[
		D_{\psi,\partial}^+(\Lambda)
		\leq
		\frac{
			1+\varepsilon\sqrt{G_1}
		}{
			1-\varepsilon G_2
		}.
		\]
		Finally, letting \(\varepsilon\to0^+\) proves
		\(D_{\psi,\partial}^+(\Lambda)\leq1.\)
		This completes the proof.
	\end{proof}
	
	\section{Strict boundary density inequalities}
	\label{sec:strict-boundary-density}
	
	Throughout this section, let \(\beta>0\), and suppose that
	\(\psi\in C^2(\mathbb B_n;\mathbb R)\) satisfies
	\begin{equation}\label{eq:general-Hessian-comparison}
		mH_{\phi_\beta}\leq H_\psi\leq MH_{\phi_\beta},
		\qquad 0<m\leq M<\infty.
	\end{equation}
	We retain the Hilbert space definitions of sampling and interpolation,
	together with the model balls \(B(a,R)\), kernel measure
	\(\lambda_\psi\), and boundary densities
	\(D_{\psi,\partial}^{\pm}\) from
	Section~\ref{sec:sampling-interpolation-density}.
	In the density limits, the center approaches the boundary at fixed
	radius before the radius tends to infinity.
	
	\begin{theorem}[Strict boundary density]
		\label{thm:strict-boundary-density}
		\label{thm:general-strict-boundary-density}
		Under \eqref{eq:general-Hessian-comparison},
		\begin{align}
			\Lambda\text{ sampling for }A_\psi^2
			&\quad\Longrightarrow\quad D_{\psi,\partial}^-(\Lambda)>1,
			\label{eq:strict-sampling-density}\\
			\Lambda\text{ interpolating for }A_\psi^2
			&\quad\Longrightarrow\quad D_{\psi,\partial}^+(\Lambda)<1.
			\label{eq:strict-interpolation-density}
		\end{align}
		The sampling assertion requires no additional separation assumption.
	\end{theorem}
	
	The proof has three parts. We first construct generalized Fock limits
	of the rescaled weighted spaces and prove that sampling and interpolation
	pass to those limits. We then identify the boundary densities using a
	compact space of limiting counting measures and diagonal kernel
	densities. Finally, we extract a limit that controls the relevant
	extremal density and apply the strict Fock density theorem
	\cite[Theorem~1.2]{MR4019089}.
	
	\subsection{Generalized Fock spaces and convergence of the kernels}
	
	The aim of this subsection is to describe what the weighted Bergman
	spaces look like near the boundary. After introducing the affine boundary
	coordinates \(F_a\), the coordinate domains
	\(\Omega_a=F_a^{-1}(\mathbb B_n)\) exhaust \(\mathbb C^n\) as
	\(|a|\to1^-\), while the pulled-back metric becomes locally
	asymptotically Euclidean. For each boundary sequence, we shall subtract
	the real parts of suitable holomorphic polynomials from the pulled-back
	weights. This gauge normalization gives locally convergent weights
	without changing their complex Hessians or diagonal kernel densities.
	We then prove that the corresponding reproducing kernels converge to
	the kernel of a generalized Fock space on \(\mathbb C^n\).
	
	For a real \(C^1_{\mathrm{loc}}\) potential \(\Phi\) on
	\(\mathbb C^n\) satisfying
	\(m\mathrm I_n\leq H_\Phi\leq M\mathrm I_n\) in currents, the generalized Fock space \(\mathcal F_\Phi^2\) associated with the potential \(\Phi\) is defined by
	\[
	\mathcal F_\Phi^2
	=
	\left\{
	f\in H(\mathbb C^n):
	\|f\|_\Phi^2
	=
	\int_{\mathbb C^n}|f|^2e^{-2\Phi}\,dV
	<\infty
	\right\}.
	\]
	Write \(K_\Phi\) for its reproducing kernel and set
	\[
	b_\Phi(u)
	=
	K_\Phi(u,u)e^{-2\Phi(u)},
	\qquad
	d\lambda_\Phi=b_\Phi\,dV.
	\]
	
	Write \(\delta(a)=1-|a|^2\), and
	\(V_R=|\mathbb B(0,R)|=(\pi^n/n!)R^{2n}\). Here and below,
	\(\mathbb B(x,R)\) denotes a Euclidean ball in \(\mathbb C^n\).
	Recall the affine coordinates
	\begin{gather*}
		A_a=\frac{\beta(1+\beta|a|^2)}{\delta(a)^{\beta+2}},
		\qquad T_a=\frac{\beta}{\delta(a)^{\beta+1}},\\
		\mathcal L_a=A_a^{-1/2}\mathrm P_a+T_a^{-1/2}\mathrm Q_a,
		\qquad F_a(u)=a+\mathcal L_a u,
		\qquad \Omega_a=F_a^{-1}(\mathbb B_n).
	\end{gather*}
	Only centers close to the boundary will be used. The real Jacobian is
	\begin{equation}\label{eq:strict-chart-Jacobian}
		J_a:=|\det_{\mathbb C}\mathcal L_a|^2
		=A_a^{-1}T_a^{-(n-1)}
		=\frac{\delta(a)^{n(\beta+1)+1}}{\beta^n(1+\beta|a|^2)}.
	\end{equation}
	With the convention \(H_f=(\partial_j\bar\partial_kf)_{j,k}\),
	the chain rule gives
	\begin{equation}\label{eq:strict-affine-hessian}
		H_{\psi\circ F_a}(u)
		=\mathcal L_a^T H_\psi(F_a(u))\overline{\mathcal L_a}.
	\end{equation}
	Lemma~\ref{lem:dens-boundary-flattening} therefore implies, on every
	fixed compact ball,
	\begin{equation}\label{eq:strict-chart-Hessian-bounds}
		m(1-o(1))\mathrm I_n\leq H_{\psi\circ F_a}(u)
		\leq M(1+o(1))\mathrm I_n
		\qquad (|a|\to1^-).
	\end{equation}
	Let \(a\in\mathbb B_n\) and define
	\[
	\mathrm d_a(u,v)
	:=
	d_{\phi_\beta}(F_a(u),F_a(v)),
	\qquad
	u,v\in\Omega_a .
	\]
	For a set
	\(E\subset\Omega_a\), write
	\[
	E_a^{+r}
	:=
	\{u\in\Omega_a:
	\mathrm d_a(u,E)<r\}.
	\]
	
	We first record the geometric properties of the affine boundary charts
	\(F_a(u)\). 
	\begin{lemma}
		\label{lem:strict-chart-consequences}
		Let \(a\in\mathbb B_n\).
		Then the following assertions hold.
		\begin{enumerate}
			\item[(i)]
			For every fixed \(L>0\), uniformly for
			\(u,v\in\mathbb B(0,L)\),
			\[
			(1-o(1))|u-v|
			\leq
			\mathrm d_a(u,v)
			\leq
			(1+o(1))|u-v|,\qquad \text{as }|a|\to1^{-}.
			\]
			Consequently, for every fixed \(R>0\) and every
			\(0<\varepsilon<R\), there exists \(a_0\in(0,1)\) such that
			\[
			\mathbb B(0,R-\varepsilon)
			\subset
			F_a^{-1}(B_{\phi_\beta}(a,R))
			\subset
			\mathbb B(0,R+\varepsilon),\qquad \text{whenever }|a|>a_0.
			\]
			\item[(ii)]
			Let \(r\in(0,1/4)\) and \(S>2\).
			Then, whenever \(|a|\) is sufficiently close to \(1\),
			\[
			(\mathbb B(0,S))_a^{+r}
			\subset
			\mathbb B(0,S+1),
			\]
			and
			\[
			(\Omega_a\setminus\mathbb B(0,S))_a^{+r}
			\subset
			\Omega_a\setminus
			\overline{\mathbb B(0,S-1)} .
			\]
			
			\item[(iii)]
			Fix \(L>0\). For \(x\in\mathbb B(0,L)\), put
			\[
			c=F_a(x),
			\qquad
			C_{a,x}=\mathcal L_a^{-1}\mathcal L_c.
			\]
			For \(|a|\) sufficiently close to \(1\), these quantities are
			well defined, and uniformly for \(x\in\mathbb B(0,L)\),
			\begin{equation}\label{eq:strict-recentering-limit}
				\frac{\delta(c)}{\delta(a)}\longrightarrow1,
				\qquad
				C_{a,x}\longrightarrow \mathrm I_n
				\quad\text{as }|a|\to1^-.
			\end{equation}
			Moreover, the following identities are exact:
			\begin{equation}\label{eq:strict-recentering-identities}
				\Omega_c=C_{a,x}^{-1}(\Omega_a-x),
				\qquad
				F_c(v)=F_a(x+C_{a,x}v),
			\end{equation}
			and
			\begin{equation}\label{eq:strict-recentering-Jacobian}
				\frac{J_c}{J_a}
				=
				\left|\det_{\mathbb C}C_{a,x}\right|^2
				\longrightarrow1.
			\end{equation}
		\end{enumerate}
	\end{lemma}

	\begin{proof}
		For every fixed \(K>0\),
		Lemma~\ref{lem:dens-boundary-flattening}(ii) yields a number
		\(\eta_a(K)\to0\) as \(|a|\to1^-\) such that
		\begin{equation}\label{eq:strict-local-length-comparison}
			(1-\eta_a(K))|\xi|
			\leq
			|\mathcal L_a\xi|_{\phi_\beta,F_a(w)}
			\leq
			(1+\eta_a(K))|\xi|
		\end{equation}
		whenever \(|w|\leq K\) and \(\xi\in\mathbb C^n\). We increase
		\(|a|\), when necessary, so that \(\eta_a(K)<1\) and
		\(\overline{\mathbb B(0,K)}\subset\Omega_a\).
		
		Fix \(L>0\), let \(u,v\in\mathbb B(0,L)\), and set
		\(K=3L+1\). The line segment from \(u\) to \(v\) lies in
		\(\mathbb B(0,L)\). Hence \eqref{eq:strict-local-length-comparison}
		gives
		\begin{equation}\label{eq:strict-distance-upper}
			\mathrm d_a(u,v)
			\leq
			(1+\eta_a(K))|u-v|.
		\end{equation}
		For the reverse estimate, consider an arbitrary piecewise
		\(C^1\)-curve \(\gamma\) in \(\Omega_a\) joining \(u\) to \(v\).
		If \(\gamma\subset\mathbb B(0,K)\), integration of the lower
		bound in \eqref{eq:strict-local-length-comparison} gives
		\[
		\ell_{\phi_\beta}(F_a\circ\gamma)
		\geq
		(1-\eta_a(K))|u-v|.
		\]
		If \(\gamma\) leaves \(\mathbb B(0,K)\), let \(t_0\) be its
		first exit time. The initial arc \(\gamma|_{[0,t_0]}\) lies in
		\(\overline{\mathbb B(0,K)}\), and its Euclidean length is at least
		\[
		|\gamma(t_0)-u|
		\geq K-|u|
		>2L+1.
		\]
		Consequently,
		\[
		\ell_{\phi_\beta}(F_a\circ\gamma)
		\geq
		(1-\eta_a(K))(2L+1)
		\geq
		(1-\eta_a(K))|u-v|.
		\]
		Thus every admissible curve satisfies the same lower bound. Taking
		the infimum over \(\gamma\), and combining with
		\eqref{eq:strict-distance-upper}, proves the uniform assertion in (i).
		
		We next prove the comparison of balls. If \(|u|<R-\varepsilon\),
		the straight segment from \(0\) to \(u\), together with
		\eqref{eq:strict-local-length-comparison} on
		\(\overline{\mathbb B(0,R)}\), shows that
		\(\mathrm d_a(0,u)<R\) for \(|a|\) sufficiently close to \(1\).
		This proves the first inclusion. For the second, suppose that
		\(|u|\geq R+\varepsilon\). Every curve from \(0\) to \(u\) has
		an initial arc ending on \(\partial\mathbb B(0,R+\varepsilon)\)
		and contained in \(\overline{\mathbb B(0,R+\varepsilon)}\). By the
		lower estimate in \eqref{eq:strict-local-length-comparison}, the
		metric length of this arc is at least
		\[
		(1-\eta_a(R+\varepsilon))(R+\varepsilon)>R
		\]
		for \(|a|\) sufficiently close to \(1\). Hence
		\(\mathrm d_a(0,u)>R\), which proves the second inclusion without
		assuming in advance that \(u\) lies in a fixed coordinate ball.
		
		We now prove (ii). For \(|a|\) sufficiently close to \(1\), the
		balls used below are contained in \(\Omega_a\), and we may assume
		\(1-\eta_a(S+1)>r\). Suppose that
		\(u\in(\mathbb B(0,S))_a^{+r}\). Then some
		\(v\in\mathbb B(0,S)\) satisfies \(\mathrm d_a(u,v)<r\). If
		\(|u|\geq S+1\), every curve from \(v\) to \(u\) has an initial
		arc contained in \(\overline{\mathbb B(0,S+1)}\) and ending on its
		boundary. That arc has Euclidean length greater than \(1\), and hence
		metric length greater than \(1-\eta_a(S+1)>r\), a contradiction.
		Therefore
		\[
		(\mathbb B(0,S))_a^{+r}
		\subset\mathbb B(0,S+1).
		\]
		Similarly, suppose that
		\(u\in(\Omega_a\setminus\mathbb B(0,S))_a^{+r}\) and
		\(|u|\leq S-1\). There is a \(v\in\Omega_a\) with \(|v|\geq S\)
		and \(\mathrm d_a(u,v)<r\). Every curve from \(u\) to \(v\) has
		an initial arc contained in \(\overline{\mathbb B(0,S)}\), ending
		on \(\partial\mathbb B(0,S)\), whose Euclidean length is at least
		\(1\). Its metric length is therefore greater than \(r\), again a
		contradiction. This proves the second inclusion in (ii).
		
		It remains to prove (iii). Write
		\[
		\alpha_z=A_z^{-1/2},
		\qquad
		\tau_z=T_z^{-1/2},
		\qquad
		\mathcal L_z=\alpha_z\mathrm P_z+\tau_z\mathrm Q_z.
		\]
		Thus
		\begin{equation}\label{eq:strict-alpha-tau}
			\alpha_z
			=
			\frac{\delta(z)^{(\beta+2)/2}}
			{\sqrt{\beta(1+\beta|z|^2)}},
			\qquad
			\tau_z
			=
			\frac{\delta(z)^{(\beta+1)/2}}{\sqrt\beta},
			\qquad
			\alpha_z\leq\tau_z.
		\end{equation}
		Let \(|x|\leq L\) and \(c=F_a(x)\). By
		Lemma~\ref{lem:dens-boundary-flattening}(i), uniformly in such \(x\),
		\begin{equation}\label{eq:strict-delta-recentering}
			\frac{\delta(c)}{\delta(a)}=1+o(1).
		\end{equation}
		In particular, \(c\in\mathbb B_n\), \(|c|\to1\), and
		\begin{equation}\label{eq:strict-scale-recentering}
			\frac{\alpha_c}{\alpha_a}=1+o(1),
			\qquad
			\frac{\tau_c}{\tau_a}=1+o(1),
		\end{equation}
		uniformly for \(|x|\leq L\).
		Since \(\|\mathcal L_a\|\leq\tau_a\),
		\(|c-a|\leq L\tau_a.\)
		For \(|a|\) sufficiently close to \(1\), both \(|a|\) and \(|c|\)
		are bounded below by \(1/2\). The elementary Lipschitz estimate for
		orthogonal projections onto one-dimensional subspaces then gives
		\begin{equation}\label{eq:strict-projection-recentering}
			\|\mathrm P_c-\mathrm P_a\|
			\leq 2\left|\frac{c}{|c|}-\frac{a}{|a|}\right|
			\leq \frac{4}{\min\{|a|,|c|\}}|c-a|
			\leq 8L\tau_a.
		\end{equation}
		Using \(\mathrm Q_z=\mathrm I_n-\mathrm P_z\), we have the exact identity
		\[
		\mathcal L_c-\mathcal L_a
		=
		(\alpha_c-\alpha_a)\mathrm P_a
		+(\tau_c-\tau_a)\mathrm Q_a
		+(\alpha_c-\tau_c)(\mathrm P_c-\mathrm P_a).
		\]
		Because \(\|\mathcal L_a^{-1}\|=\alpha_a^{-1}\), it follows from
		\eqref{eq:strict-scale-recentering}--\eqref{eq:strict-projection-recentering}
		that
		\begin{align*}
			\|C_{a,x}-\mathrm I_n\|
			&\leq
			\left|\frac{\alpha_c}{\alpha_a}-1\right|
			+
			\left|\frac{\tau_c}{\tau_a}-1\right|
			+
			|\alpha_c-\tau_c|\,\alpha_a^{-1}
			\|\mathrm P_c-\mathrm P_a\|\\
			&\leq o(1)+C_L\frac{\tau_a^2}{\alpha_a}
			=o(1)+O_L\bigl(\delta(a)^{\beta/2}\bigr)
			=o(1).
		\end{align*}
		Here the last limit uses \(\beta>0\). This proves
		\eqref{eq:strict-recentering-limit}.
		
		Finally,
		\[
		F_a(x+C_{a,x}v)
		=a+\mathcal L_ax+\mathcal L_cv
		=c+\mathcal L_cv
		=F_c(v),
		\]
		which gives both identities in
		\eqref{eq:strict-recentering-identities}. Taking complex determinants
		in \(C_{a,x}=\mathcal L_a^{-1}\mathcal L_c\), and recalling that
		\(J_z=|\det_{\mathbb C}\mathcal L_z|^2\), proves
		\eqref{eq:strict-recentering-Jacobian} and completes the proof.
	\end{proof}
	
	For a holomorphic function \(q\) on \(\Omega_a\), set
	\(\Psi=\psi\circ F_a-\operatorname{Re}q\). Change of variables gives
	the onto isometry
	\begin{equation}\label{eq:strict-unitary-rescaling}
		(\mathcal U_{a,q}f)(u)=J_a^{1/2}e^{-q(u)}f(F_a(u))
		:A_\psi^2\longrightarrow A^2(\Omega_a,e^{-2\Psi}).
	\end{equation}
	Indeed, the squared modulus of the gauge factor cancels the term
	\(2\operatorname{Re}q\) in the weight, and the remaining factor
	\(J_a\) is exactly the Jacobian. Consequently the corresponding
	reproducing kernel is
	\begin{equation}\label{eq:strict-kernel-rescaling}
		K_{a,q}(u,v)
		=J_a e^{-q(u)-\overline{q(v)}}K_\psi(F_a(u),F_a(v)).
	\end{equation}
	Define the gauge-independent density
	\[
	b_a(u)=J_aK_\psi(F_a(u),F_a(u))e^{-2\psi(F_a(u))}.
	\]
	Then
	\begin{equation}\label{eq:general-measure-rescaling}
		b_a(u)=K_{a,q}(u,u)e^{-2\Psi(u)},\qquad
		\lambda_\psi(F_a(E))=\int_E b_a(u)\,dV(u)
	\end{equation}
	for every measurable \(E\subset\Omega_a\).
	The normalized restriction values are changed only by unimodular
	factors. Thus their sampling bounds and their upper and lower Riesz
	bounds are unchanged by \(\mathcal U_{a,q}\).
	
	We use the classical weighted \(\bar\partial\) estimate in the
	following form. Let \(D\) be pseudoconvex, let
	\(\vartheta\in C^2(D)\) be strictly plurisubharmonic, and let
	\(\alpha\) be a distributionally \(\bar\partial\)-closed
	\((0,1)\)-form. Then there is a solution
	\(\bar\partial u=\alpha\) satisfying
	\begin{equation}\label{eq:strict-Hormander-estimate}
		\int_D |u(z)|^2e^{-\vartheta(z)}\,dV(z)
		\leq
		\int_D
		\alpha(z)H_\vartheta(z)^{-1}\overline{\alpha(z)}^T
		e^{-\vartheta(z)}\,dV(z).
	\end{equation}
	See
	\cite{MR690650}. In particular, if \(H_\vartheta\geq c\mathrm I_n\) on
	\(\operatorname{supp}\alpha\), then
	\[
	\int_D |u|^2e^{-\vartheta}\,dV
	\leq
	c^{-1}\int_D|\alpha|^2e^{-\vartheta}\,dV.
	\]
	
	Uniform bounds on the complex Hessians do not guarantee local convergence
	of the weights, because such bounds do not control their pluriharmonic
	parts. Lemma \ref{lem:general-expanding-gauge} subtracts suitable real parts of holomorphic
	polynomials so that a subsequence of the normalized weights converges in
	\(C^1_{\mathrm{loc}}(\mathbb C^n)\).
	
	\begin{lemma}
		\label{lem:general-expanding-gauge}
		Let \(\Omega_j\subset\mathbb C^n\) be domains that eventually contain
		every compact subset of \(\mathbb C^n\), and let
		\(f_j\in C^2(\Omega_j;\mathbb R)\). Suppose that there is a constant
		\(C_0<\infty\) such that, for every \(R>0\),
		\(\|H_{f_j}\|_{L^\infty(\mathbb B(0,R))}
		\leq C_0\)
		for all sufficiently large \(j\).
		After passing to a subsequence, there exist holomorphic polynomials
		\(q_j\) on \(\mathbb C^n\) and a real-valued function
		\(\Phi\in C^1_{\mathrm{loc}}(\mathbb C^n)\) such that, with
		\(g_j:=f_j-\operatorname{Re}q_j,\)
		the following assertions hold.
		\begin{enumerate}
			\item[(i)]
			One has
			\(g_j\rightarrow\Phi\)
			in
			\(C^1_{\mathrm{loc}}(\mathbb C^n).\)
			
			\item[(ii)]
			Since \(\operatorname{Re}q_j\) is pluriharmonic,
			\(H_{g_j}=H_{f_j}\)
			on \(\Omega_j\), and
			\(H_{f_j}=H_{g_j}
			\rightarrow H_\Phi\)
			on
			\(\mathbb C^n\) in currents.
			
			\item[(iii)]
			Suppose, in addition, that there are constants
			\(0<m\leq M<\infty\) such that, for every \(R>0\), there are
			numbers \(\varepsilon_{j,R}\geq0\), with
			\(\varepsilon_{j,R}\to0\), for which
			\(m(1-\varepsilon_{j,R})\mathrm I_n
			\leq H_{f_j}
			\leq
			M(1+\varepsilon_{j,R})\mathrm I_n\)
			on 
			\(\mathbb B(0,R)\)
			for all sufficiently large \(j\). Then
			\(m\mathrm I_n
			\leq H_\Phi
			\leq M\mathrm I_n\)
			on
			\(\mathbb C^n\)
			in currents.
		\end{enumerate}
	\end{lemma}
	
	\begin{proof}
		By a diagonal selection, we may pass to a subsequence, still indexed by
		\(j\), such that
		\(\overline{\mathbb B(0,4j)}\subset\Omega_j\)
		and
		\(\|H_{f_j}\|_{L^\infty(\mathbb B(0,4j))}
		\leq C_0.\)
		Set
		\(D_j:=\mathbb B(0,2j)\)
		and consider on \(D_j\) the real two-form
		\(\theta_j:=i\partial\bar\partial f_j.\)
		It is distributionally closed. Its coefficients are bounded in absolute
		value by \(C_nC_0\).
		Because \(D_j\) is star-shaped with respect to the origin, define the
		radial homotopy primitive \(v_j\) by
		\[
		(v_j)_z(V)
		:=
		\int_0^1
		t\,(\theta_j)_{tz}(z,V)\,dt,
		\qquad z\in D_j,\quad V\in\mathbb R^{2n}.
		\]
		The Poincare homotopy formula gives
		\begin{equation}\label{eq:general-radial-primitive}
			dv_j=\theta_j
			\qquad\text{in }D_j.
		\end{equation}
		Furthermore,
		\begin{equation*}
			|v_j(z)|
			\leq
			C_nC_0|z|,
			\qquad z\in D_j.
		\end{equation*}
		For completeness, \eqref{eq:general-radial-primitive} can be justified
		at the present \(C^2\) regularity as follows. Mollify \(f_j\) on
		\(\mathbb B(0,3j)\), apply the smooth Poincare homotopy formula on
		\(D_j\), and then pass to the limit locally uniformly for the
		coefficients of the Hessians and their radial primitives.
		
		Write
		\(v_j=v_j^{1,0}+v_j^{0,1}.\)
		Since \(\theta_j\) has type \((1,1)\), the \((0,2)\)-component of
		\(dv_j=\theta_j\) vanishes. Hence
		\(\bar\partial v_j^{0,1}=0\)
		in the sense of distributions.
		Consider the fixed strictly plurisubharmonic weight
		\[
		\eta(z):=(n+4)\log(1+|z|^2).
		\]
		A direct computation gives
		\[
		H_\eta(z)
		\geq
		\frac{n+4}{(1+|z|^2)^2}\mathrm I_n.
		\]
		Apply the weighted \(\bar\partial\) estimate
		\eqref{eq:strict-Hormander-estimate} on the pseudoconvex domain \(D_j\)
		to the \(\bar\partial\)-closed form
		\(-i\,v_j^{0,1}.\)
		There exists \(w_j\) such that
		\begin{equation}\label{eq:general-wj-equation}
			\bar\partial w_j=-i\,v_j^{0,1},
			\qquad\text{equivalently}\qquad
			i\bar\partial w_j=v_j^{0,1},
		\end{equation}
		and
		\begin{align*}
			\int_{D_j}|w_j|^2e^{-\eta}\,dV
			&\leq
			C_n
			\int_{D_j}
			|v_j|^2(1+|z|^2)^2e^{-\eta}\,dV
			\notag\\
			&\leq
			C_nC_0^2
			\int_{\mathbb C^n}
			(1+|z|^2)^{-n-1}\,dV
			\notag\\
			&\leq C.
		\end{align*}
		In particular, for every fixed \(R>0\), there is $j(R)>0$ such that
		\begin{equation}\label{eq:general-wj-local-L2}
			\sup_{j\geq j(R)}
			\|w_j\|_{L^2(\mathbb B(0,R))}
			<\infty,
		\end{equation}
		because \(e^{-\eta}\) is bounded below by a positive constant on
		\(\mathbb B(0,R)\).
		Define the real-valued distribution
		\(r_j:=w_j+\overline{w_j}.\)
		Since \(v_j\) is real, taking complex conjugates in
		\eqref{eq:general-wj-equation} gives
		\(v_j^{1,0}
		=
		-i\partial\overline{w_j}.\)
		Thus
		\[
		\begin{aligned}
			dv_j
			=
			\partial v_j^{0,1}
			+
			\bar\partial v_j^{1,0}
			=
			i\partial\bar\partial w_j
			+
			i\partial\bar\partial\overline{w_j}
			=
			i\partial\bar\partial r_j.
		\end{aligned}
		\]
		Combining this with \eqref{eq:general-radial-primitive}, we obtain
		\begin{equation}\label{eq:general-rj-hessian}
			i\partial\bar\partial r_j
			=
			i\partial\bar\partial f_j
		\end{equation}
		in distributions on \(D_j\). Taking the trace gives
		\begin{equation}\label{eq:general-rj-Poisson}
			\Delta r_j
			=
			4\operatorname{tr}H_{f_j}
		\end{equation}
		in distributions.
		
		Fix \(R>0\). For all sufficiently large \(j\),
		\(\overline{\mathbb B(0,R+2)}\subset D_j.\)
		Choose
		\(\chi_R\in C_c^\infty(\mathbb B(0,R+2))\)
		such that
		\[
		0\leq\chi_R\leq1,
		\qquad
		\chi_R=1
		\quad\text{on }\mathbb B(0,R+1).
		\]
		Set
		\(G_j
		:=
		4\chi_R\operatorname{tr}H_{f_j}.\)
		Then
		\[
		\|G_j\|_{L^\infty(\mathbb R^{2n})}
		\leq C_nC_0,
		\]
		and all \(G_j\) are supported in the same fixed compact set.
		Let \(E_\Delta\) be the fundamental solution of the Euclidean Laplacian
		in \(\mathbb R^{2n}\), using the logarithmic fundamental solution when
		\(n=1\), and put
		\(N_j:=E_\Delta*G_j.\)
		Then
		\(\Delta N_j=G_j.\)
		For every \(1<p<\infty\), the Calderon--Zygmund estimate for the
		second derivatives of the Newtonian potential, together with the local
		integrability of \(E_\Delta\), gives
		\begin{equation}\label{eq:general-Newton-estimate}
			\|N_j\|_{W^{2,p}(\mathbb B(0,R+1))}
			\leq C_{R,p,n}C_0.
		\end{equation}
		In particular, the \(L^2\)-norms of \(N_j\) on
		\(\mathbb B(0,R+1)\) are uniformly bounded.
		On \(\mathbb B(0,R+1)\), equations
		\eqref{eq:general-rj-Poisson} and
		\(\chi_R=1\) imply
		\(\Delta(r_j-N_j)=0.\)
		Thus \(r_j-N_j\) is harmonic there. By
		\eqref{eq:general-wj-local-L2} and
		\eqref{eq:general-Newton-estimate},
		\[
		\|r_j-N_j\|_{L^2(\mathbb B(0,R+1))}
		\leq C_{R,n}C_0.
		\]
		Interior estimates for harmonic functions therefore give, for every
		integer \(k\geq0\),
		\[
		\|r_j-N_j\|_{C^k(\overline{\mathbb B(0,R)})}
		\leq C_{R,k,n}C_0.
		\]
		Combining this with \eqref{eq:general-Newton-estimate}, we conclude that
		for every \(1<p<\infty\),
		\begin{equation}\label{eq:general-gauge-W2p}
			\|r_j\|_{W^{2,p}(\mathbb B(0,R))}
			\leq C_{R,p,n}C_0
		\end{equation}
		for all sufficiently large \(j\). Notice that this argument only uses
		the \(L^\infty\)-bound for the complex Hessian of \(f_j\); no
		derivatives of \(H_{f_j}\) are required.
		
		By \eqref{eq:general-rj-hessian},
		\(i\partial\bar\partial(f_j-r_j)=0\)
		in distributions on \(D_j\). Taking the trace shows that \(f_j-r_j\)
		is distributionally harmonic. Weyl's lemma therefore gives a smooth
		harmonic representative, which is still pluriharmonic because its
		complex Hessian vanishes distributionally.
		Since \(D_j\) is simply connected, there exists a holomorphic function
		\(h_j\in H(D_j)\) such that
		\begin{equation}\label{eq:general-pluriharmonic-conjugate}
			f_j-r_j=\operatorname{Re}h_j
			\qquad\text{on }D_j.
		\end{equation}
		Because \(h_j\) is holomorphic on \(\mathbb B(0,2j)\), its Taylor
		polynomials at the origin converge together with all derivatives on
		\(\overline{\mathbb B(0,j)}\). We may therefore choose a holomorphic
		polynomial \(q_j\) on \(\mathbb C^n\) such that
		\begin{equation}\label{eq:general-polynomial-gauge-approximation}
			\|h_j-q_j\|_{C^2(\overline{\mathbb B(0,j)})}
			<2^{-j}.
		\end{equation}
		Set
		\(g_j:=f_j-\operatorname{Re}q_j.\)
		Then, by \eqref{eq:general-pluriharmonic-conjugate},
		\begin{equation*}
			g_j
			=
			r_j+\operatorname{Re}(h_j-q_j)
			\qquad\text{on }\mathbb B(0,j).
		\end{equation*}
		We now return to an arbitrary fixed radius \(R>0\). If
		\(j\geq R\), then
		\(\mathbb B(0,R)\subset\mathbb B(0,j),\)
		and hence
		\[
		\|h_j-q_j\|_{C^2(\overline{\mathbb B(0,R)})}
		\leq
		\|h_j-q_j\|_{C^2(\overline{\mathbb B(0,j)})}
		<2^{-j}.
		\]
		Combining this estimate with
		\eqref{eq:general-gauge-W2p}, we obtain, for every fixed
		\(R>0\) and \(1<p<\infty\),
		\[
		\sup_{j\geq j(R)}
		\|g_j\|_{W^{2,p}(\mathbb B(0,R))}
		<\infty.
		\]
		This estimate is used only to obtain compactness.
		Choose one exponent \(p>2n\). By the compact Sobolev embedding
		\[
		W^{2,p}(\mathbb B(0,R+1))
		\Subset
		C^1(\overline{\mathbb B(0,R)}),
		\]
		followed by a diagonal extraction over \(R=1,2,\ldots\), there is
		a real-valued function
		\(\Phi\in C^1_{\mathrm{loc}}(\mathbb C^n)\) such that
		\(g_j\rightarrow\Phi\)
		in 
		\(C^1_{\mathrm{loc}}(\mathbb C^n).\)
		This proves assertion (i).
		
		Since \(q_j\) is holomorphic,
		\(H_{g_j}=H_{f_j}.\)
		The convergence in \(C^1_{\mathrm{loc}}\), and hence in
		\(L^1_{\mathrm{loc}}\), implies
		\(H_{g_j}\rightarrow H_\Phi\)
		in distributions. This proves assertion (ii).
		
		Finally, assume the additional hypotheses in (iii). Fix a
		compactly supported positive test form and choose \(R>0\) so that
		its support is contained in \(\mathbb B(0,R)\). Testing
		\[
		m(1-\varepsilon_{j,R})\mathrm I_n
		\leq H_{g_j}
		\leq
		M(1+\varepsilon_{j,R})\mathrm I_n
		\]
		against this form and letting \(j\to\infty\), using
		\(H_{f_j}=H_{g_j}
		\rightarrow H_\Phi\) and
		\(\varepsilon_{j,R}\to0\), gives
		\(m\mathrm I_n\leq H_\Phi\leq M\mathrm I_n\)
		on \(\mathbb B(0,R)\) in the sense of currents. Since \(R\) is
		arbitrary, the same inequalities hold on \(\mathbb C^n\).
		This proves assertion (iii).
	\end{proof}
	
	We next pass from convergence of the weights to convergence of their
	reproducing kernels. 
	\begin{lemma}
		\label{lem:strict-varying-domain-kernels}
		Let \(\Omega_j\) be pseudoconvex domains eventually containing every
		compact subset of \(\mathbb C^n\), and let
		\(\Psi_j\in C^2(\Omega_j;\mathbb R)\) be strictly plurisubharmonic.
		Suppose that \(\Psi_j\to\Phi\) locally uniformly, where
		\(m\mathrm I_n\leq H_\Phi\leq M\mathrm I_n\) in currents and \(0<m\leq M<\infty\). Suppose also that some
		\(m_0>0\) satisfies the following condition: on each fixed compact
		ball, \(H_{\Psi_j}\geq m_0\mathrm I_n\) for all sufficiently large \(j\).
		If \(K_j\) is the kernel of \(A^2(\Omega_j,e^{-2\Psi_j})\), then
		\(K_j\rightarrow K_\Phi\)
		locally uniformly on
		\(\mathbb C^n\times\mathbb C^n\),  in the usual sense of normal families on exhausting domains.
		Moreover, \(K_j(u,u)e^{-2\Psi_j(u)}\to b_\Phi(u)\) locally uniformly.
	\end{lemma}
	
	\begin{proof}
		Use \(\|\cdot\|_j\) for the
		\(L^2(\Omega_j,e^{-2\Psi_j})\) norm.
		Let \(E\subset\mathbb C^n\) be compact, and choose a fixed
		Euclidean neighborhood \(U\) of \(E\) whose closure is contained in
		\(\Omega_j\) for all sufficiently large \(j\). The ordinary submean
		inequality and the local uniform boundedness of \(\Psi_j\) on \(U\)
		give
		\[
		\sup_{z\in E}|h(z)|
		\leq C_E\|h\|_j,
		\qquad
		h\in A^2(\Omega_j,e^{-2\Psi_j}),
		\]
		where \(C_E\) is independent of \(j\) for all sufficiently large
		\(j\). The extremal characterization of the diagonal kernel therefore
		gives \(K_j(z,z)\leq C_E^2\) on \(E\). Moreover, the
		Cauchy--Schwarz inequality for reproducing kernels gives
		\[
		|K_j(u,v)|^2
		\leq K_j(u,u)K_j(v,v)
		\leq C_E^4,
		\qquad u,v\in E.
		\]
		Thus, in the usual sense of normal families on exhausting domains,
		\(\{K_j\}\) is locally normal on
		\(\mathbb C^n\times\mathbb C^n\). More precisely, after replacing the
		second variable by its complex conjugate, Montel's theorem and a
		diagonal extraction over compact balls show that every subsequence has
		a further subsequence converging locally uniformly, with limit
		holomorphic in the first variable and antiholomorphic in the second.
		
		We first prove that, for every fixed \(z\in\mathbb C^n\),
		\begin{equation}\label{eq:strict-kernel-limit}
			\lim_{j\to\infty}K_j(z,z)=K_\Phi(z,z).
		\end{equation}
		
		Fix \(z\in\mathbb C^n\), and set
		\[
		L_z:=\limsup_{j\to\infty}K_j(z,z).
		\]
		Choose a subsequence \(\{j_\nu\}\), which at this stage may depend on
		\(z\), such that
		\(K_{j_\nu}(z,z)\rightarrow L_z.\)
		Suppose first that \(L_z>0\). After discarding finitely many terms,
		define the normalized extremals
		\(f_{j_\nu}
		:=
		K_{j_\nu}(\cdot,z)
		/\sqrt{K_{j_\nu}(z,z)}.\)
		They satisfy
		\(\|f_{j_\nu}\|_{j_\nu}=1\) and
		\(f_{j_\nu}(z)=\sqrt{K_{j_\nu}(z,z)}\). The preceding local evaluation
		estimate, followed by a diagonal application of Montel's theorem,
		gives a further subsequence \(\{f_{j_{\nu_k}}\}\) converging locally
		uniformly on \(\mathbb C^n\) to an entire function \(f\).
		For each fixed \(R>0\), the ball \(\overline{\mathbb B(0,R)}\) is
		contained in \(\Omega_{j_{\nu_k}}\) for all sufficiently large \(k\).
		The local uniform convergences
		\(f_{j_{\nu_k}}\to f\) and
		\(\Psi_{j_{\nu_k}}\to\Phi\) therefore give
		\[
		\int_{\mathbb B(0,R)}
		|f|^2e^{-2\Phi}\,dV
		=
		\lim_{k\to\infty}
		\int_{\mathbb B(0,R)}
		|f_{j_{\nu_k}}|^2e^{-2\Psi_{j_{\nu_k}}}\,dV
		\leq1.
		\]
		Exhaustion by Euclidean balls gives \(\|f\|_\Phi\leq1\).
		Furthermore, since
		\(K_{j_\nu}(z,z)\to L_z\), the additional extraction does not change
		this numerical limit, and hence
		\[
		f(z)
		=
		\lim_{k\to\infty}f_{j_{\nu_k}}(z)
		=
		\sqrt{L_z}.
		\]
		The extremal characterization of \(K_\Phi(z,z)\) now yields
		\(L_z=|f(z)|^2\leq K_\Phi(z,z)\). If \(L_z=0\), the same inequality
		is immediate because \(K_\Phi(z,z)\geq0\). Thus, in either case,
		\begin{equation}\label{eq:strict-kernel-upper-limit}
			\limsup_{j\to\infty}K_j(z,z)=L_z
			\leq K_\Phi(z,z).
		\end{equation}
		
		We next prove the corresponding lower estimate. Let
		\(f\in\mathcal F_\Phi^2\). For \(R>1\), choose a smooth cutoff
		\(0\leq\chi_R\leq1\), equal to one on \(\mathbb B(0,R)\) and
		supported in \(\mathbb B(0,R+1)\), with
		\(\|\bar\partial\chi_R\|_\infty\leq C_n\) independently of \(R\).
		First fix \(R\). For all sufficiently large \(j\), the support of
		\(f\bar\partial\chi_R\) is contained in \(\Omega_j\), and
		\(H_{2\Psi_j}\geq2m_0\mathrm I_n\)
		on that support. The form \(f\bar\partial\chi_R\) is
		\(\bar\partial\)-closed. Applying the inverse-Hessian form of
		\eqref{eq:strict-Hormander-estimate} with weight \(2\Psi_j\), we
		obtain a solution
		\(\bar\partial u_{j,R}=f\bar\partial\chi_R\) satisfying
		\begin{align}\label{eq:strict-cutoff-correction}
			\|u_{j,R}\|_j^2
			\leq
			C_{m_0,n}
			\int_{R\leq|u|\leq R+1}
			|f(u)|^2e^{-2\Psi_j(u)}\,dV(u).
		\end{align}
		Indeed, the right-hand side of the inverse-Hessian estimate is
		supported where \(H_{2\Psi_j}\geq2m_0\mathrm I_n\). Thus no uniform
		lower bound for \(H_{\Psi_j}\) outside this fixed annulus is needed.
		
		The corrected function
		\(g_{j,R}=\chi_Rf-u_{j,R}\) is holomorphic on \(\Omega_j\), and
		\eqref{eq:strict-cutoff-correction} shows that
		\(g_{j,R}\in A^2(\Omega_j,e^{-2\Psi_j})\). Since \(R\) is fixed,
		local uniform convergence of the weights on the annulus gives
		\begin{equation}\label{eq:strict-cutoff-error-limit}
			\limsup_{j\to\infty}\|u_{j,R}\|_j
			\leq
			C_{m_0,n}
			\left(
			\int_{|u|\geq R}
			|f(u)|^2e^{-2\Phi(u)}\,dV(u)
			\right)^{1/2}.
		\end{equation}
		Similarly,
		\(\|\chi_Rf\|_j
		\rightarrow
		\|\chi_Rf\|_\Phi.\)
		The correction \(u_{j,R}\) is holomorphic on
		\(\mathbb B(0,R)\). In particular, if \(R>|z|+2\), then
		\(u_{j,R}\) is holomorphic on the fixed ball \(\mathbb B(z,1)\).
		The submean inequality and the local uniform boundedness of
		\(\Psi_j\) on this ball give
		\begin{equation}\label{eq:strict-correction-point-estimate}
			|u_{j,R}(z)|
			\leq C_z\|u_{j,R}\|_j,
		\end{equation}
		where \(C_z\) is independent of \(j\) and \(R\).
		If \(K_\Phi(z,z)=0\), then
		\eqref{eq:strict-kernel-upper-limit}, together with
		\(K_j(z,z)\geq0\), already gives \(K_j(z,z)\to0\). We may therefore
		assume that \(K_\Phi(z,z)>0\), and take
		\(f=K_\Phi(\cdot,z)/\sqrt{K_\Phi(z,z)}.\)
		Then \(\|f\|_\Phi=1\) and
		\(f(z)=\sqrt{K_\Phi(z,z)}\). Given \(\varepsilon>0\), choose
		\(R>|z|+2\) sufficiently large that
		\[
		\int_{|u|\geq R}|f(u)|^2e^{-2\Phi(u)}\,dV(u)
		<\varepsilon^2.
		\]
		Since \(\|\chi_Rf\|_\Phi\leq\|f\|_\Phi=1\), the triangle inequality,
		\eqref{eq:strict-cutoff-error-limit}, and
		\eqref{eq:strict-correction-point-estimate} give
		\[
		\limsup_{j\to\infty}\|g_{j,R}\|_j
		\leq1+C\varepsilon
		\]
		and
		\[
		\liminf_{j\to\infty}|g_{j,R}(z)|
		\geq
		\sqrt{K_\Phi(z,z)}-C_z\varepsilon.
		\]
		For sufficiently small \(\varepsilon\), the second quantity is
		positive. The extremal characterization of \(K_j(z,z)\) 
		gives
		\[
		\liminf_{j\to\infty}K_j(z,z)
		\geq
		\frac{
			\bigl(\sqrt{K_\Phi(z,z)}-C_z\varepsilon\bigr)^2
		}{
			(1+C\varepsilon)^2
		}.
		\]
		Letting \(\varepsilon\downarrow0\) and combining this with
		\eqref{eq:strict-kernel-upper-limit} proves
		\eqref{eq:strict-kernel-limit}.
		
		Notice that the subsequence used above to identify
		\(\limsup_jK_j(z,z)\) may depend on \(z\), but
		\eqref{eq:strict-kernel-limit} is a conclusion about the full
		numerical sequence \(\{K_j(z,z)\}\). Since \(z\) was arbitrary, we
		have therefore proved
		\(K_j(z,z)\rightarrow K_\Phi(z,z)\)
		for every 
		\(z\in\mathbb C^n.\)
		
		We now pass from diagonal convergence to convergence of the full
		kernels. Let \(\{K_{j_\nu}\}\) be an arbitrary subsequence. By
		normality, it has a further subsequence
		\(\{K_{j_{\nu_k}}\}\) converging locally uniformly to a function
		\(L(u,v)\), holomorphic in \(u\) and antiholomorphic in \(v\). This
		subsequence is fixed independently of \(z\). For every fixed
		\(z\in\mathbb C^n\), local uniform convergence and
		\eqref{eq:strict-kernel-limit} give
		\[
		L(z,z)
		=
		\lim_{k\to\infty}K_{j_{\nu_k}}(z,z)
		=
		K_\Phi(z,z).
		\]
		Thus \(L\) and \(K_\Phi\) agree on the diagonal. By polarization, \(L(u,v)=K_\Phi(u,v)\) for all \(u,v\in\mathbb C^n\).
		Hence every subsequence of \(\{K_j\}\) has a further subsequence
		converging locally uniformly to \(K_\Phi\).
		
		It follows that the full sequence converges locally uniformly to
		\(K_\Phi\). Indeed, otherwise there would exist a compact set
		\(Q\subset\mathbb C^n\times\mathbb C^n\), a number
		\(\varepsilon>0\), and a subsequence \(\{K_{j_\nu}\}\) such that
		\[
		\sup_{(u,v)\in Q}
		|K_{j_\nu}(u,v)-K_\Phi(u,v)|
		\geq\varepsilon
		\]
		for every \(\nu\). Normality would provide a further subsequence
		converging locally uniformly to \(K_\Phi\), contradicting the last
		inequality.
		
		Finally, restricting the locally uniform kernel convergence to the
		diagonal gives
		\(K_j(u,u)\to K_\Phi(u,u)\) locally uniformly in \(u\). Since
		\(\Psi_j\to\Phi\) locally uniformly, we also have
		\(e^{-2\Psi_j}\to e^{-2\Phi}\) locally uniformly. Therefore
		\(K_j(u,u)e^{-2\Psi_j(u)}
		\rightarrow
		K_\Phi(u,u)e^{-2\Phi(u)}
		=
		b_\Phi(u)\)
		locally uniformly on \(\mathbb C^n\).
	\end{proof}
	
	We can now combine the geometric and analytic arguments above. Proposition \ref{prop:general-tangent-compactness} shows that every sequence of boundary centers has a
	subsequence whose rescaled weights, reproducing kernels, and diagonal
	kernel densities all converge to the corresponding objects of a
	generalized Fock space on \(\mathbb C^n\).
	\begin{proposition}
		\label{prop:general-tangent-compactness}
		Let \(\{a_j\}\subset\mathbb B_n\) satisfy \(|a_j|\to1\). After
		passing to a subsequence, still denoted by \(\{a_j\}\), there exist
		holomorphic polynomials \(q_j\) and a real-valued function
		\(\Phi\in C^1_{\mathrm{loc}}(\mathbb C^n)\) such that, with
		\(F_j:=F_{a_j},
		\Omega_j:=\Omega_{a_j},
		\Psi_j:=\psi\circ F_j-\operatorname{Re}q_j,\)
		one has
		\(\Psi_j\rightarrow\Phi\)
		in \(C^1_{\mathrm{loc}}(\mathbb C^n),\) 
		and
		\(m\mathrm I_n\leq H_\Phi\leq M\mathrm I_n\)
		in the sense of currents
		where \(0<m\leq M<\infty\). 
		Moreover, if \(K_j\) is the kernel of \(A^2(\Omega_j,e^{-2\Psi_j})\), then
		\(K_j\rightarrow K_\Phi\)
		locally uniformly on 
		\(\mathbb C^n\times\mathbb C^n,\)
		and
		\(K_j(u,u)e^{-2\Psi_j(u)}
		\rightarrow
		b_\Phi(u)\)
		locally uniformly on \(\mathbb C^n\).
	\end{proposition}
	
	\begin{proof}
		Set \(f_j:=\psi\circ F_j\). By
		\eqref{eq:strict-chart-Hessian-bounds}, for every fixed \(R>0\)
		there exist numbers \(\varepsilon_{j,R}\geq0\), with
		\(\varepsilon_{j,R}\to0\) as \(j\to\infty\), such that
		\begin{equation}\label{eq:general-tangent-local-Hessian-bounds}
			m(1-\varepsilon_{j,R})\mathrm I_n
			\leq H_{f_j}(u)
			\leq M(1+\varepsilon_{j,R})\mathrm I_n,
			\qquad u\in\mathbb B(0,R),
		\end{equation}
		for all sufficiently large \(j\). Here the error is uniform for
		\(u\in\mathbb B(0,R)\).
		In particular, after increasing the threshold index if necessary,
		\(\|H_{f_j}\|_{L^\infty(\mathbb B(0,R))}
		\leq2M\)
		for all sufficiently large \(j\). For every fixed \(R>0\), apply
		Lemma~\ref{lem:strict-chart-consequences}(i) with metric radius
		\(R+1\) and \(\varepsilon=1/2\). For all sufficiently large \(j\),
		\[
		\overline{\mathbb B(0,R)}
		\subset
		\mathbb B(0,R+1/2)
		\subset
		F_{a_j}^{-1}\bigl(B_{\phi_\beta}(a_j,R+1)\bigr)
		\subset
		\Omega_j.
		\]
		Thus \(\Omega_j\) eventually contains every compact subset of
		\(\mathbb C^n\). So all the
		hypotheses of Lemma~\ref{lem:general-expanding-gauge} are satisfied
		with \(C_0=2M\). After passing to a subsequence and relabeling, that
		lemma provides holomorphic polynomials \(q_j\) and a real-valued
		function \(\Phi\in C^1_{\mathrm{loc}}(\mathbb C^n)\) such that
		\(\Psi_j
		=
		f_j-\operatorname{Re}q_j
		\rightarrow\Phi\)
		in 
		\(C^1_{\mathrm{loc}}(\mathbb C^n).\)
		
		Since each \(q_j\) is holomorphic,
		\(\operatorname{Re}q_j\) is pluriharmonic. Consequently,
		\begin{equation}\label{eq:general-tangent-gauge-Hessian}
			H_{\Psi_j}
			=
			H_{f_j}
			=
			H_{\psi\circ F_j}
		\end{equation}
		on \(\Omega_j\). Thus
		\eqref{eq:general-tangent-local-Hessian-bounds} remains valid with
		\(H_{\Psi_j}\) in place of \(H_{f_j}\).
		The asymptotic bounds
		\eqref{eq:general-tangent-local-Hessian-bounds}
		are precisely the additional hypotheses in
		Lemma~\ref{lem:general-expanding-gauge}(iii). Therefore
		\(m\mathrm I_n
		\leq H_\Phi
		\leq M\mathrm I_n\)
		on \(\mathbb C^n\) in the sense of currents.
		
		It remains to prove the kernel assertions. Since \(F_j\) is an
		invertible affine map and \(\Omega_j=F_j^{-1}(\mathbb B_n)\), each
		\(\Omega_j\) is convex and hence pseudoconvex. Moreover,
		\(\psi\) is \(C^2\) and strictly plurisubharmonic, so
		\(\psi\circ F_j\) is \(C^2\) and strictly plurisubharmonic on
		\(\Omega_j\). By \eqref{eq:general-tangent-gauge-Hessian}, the same
		is true of \(\Psi_j\).
		
		For each fixed \(R>0\), the lower bound in
		\eqref{eq:general-tangent-local-Hessian-bounds} gives
		\(H_{\Psi_j}\geq\frac m2 \mathrm I_n\)
		on \(\mathbb B(0,R)\)
		for all sufficiently large \(j\). Thus the local lower-Hessian
		hypothesis in Lemma~\ref{lem:strict-varying-domain-kernels} holds
		with the single constant \(m_0=m/2\). We have already shown that
		\(\Psi_j\to\Phi\) locally uniformly and that
		\(m\mathrm I_n\leq H_\Phi\leq M\mathrm I_n\) in currents. Therefore all the
		hypotheses of Lemma~\ref{lem:strict-varying-domain-kernels} are
		satisfied, and it follows that
		\(K_j\rightarrow K_\Phi\)
		locally uniformly on
		\(\mathbb C^n\times\mathbb C^n\)
		and
		\(K_j(u,u)e^{-2\Psi_j(u)}
		\rightarrow
		b_\Phi(u)\)
		locally uniformly on \(\mathbb C^n\).
	\end{proof}
	
	The limiting potential obtained above is generally only
	\(C^1_{\mathrm{loc}}\), although its complex Hessian remains bounded
	between two positive constants in the sense of currents. Lemma \ref{lem:strict-current-fock-kernel-continuity} shows that this approximation preserves the Hessian
	bounds and does not change the reproducing kernel in the limit.
	
	\begin{lemma}
		\label{lem:strict-current-fock-kernel-continuity}
		Let \(\Phi\in C^1_{\mathrm{loc}}(\mathbb C^n;\mathbb R)\) satisfy
		\(m\mathrm I_n\leq H_\Phi\leq M\mathrm I_n\)
		in the sense of currents, where \(0<m\leq M<\infty\). Let
		\(\rho\in C_c^\infty(\mathbb C^n)\) be nonnegative and radial,
		supported in \(\mathbb B(0,1)\), and normalized by
		\(\int_{\mathbb C^n}\rho\,dV=1\). For \(\varepsilon>0\), set
		\(\rho_\varepsilon(w)
		=
		\varepsilon^{-2n}\rho(w/\varepsilon)\)
		and
		\(\Phi_\varepsilon
		=
		\Phi*\rho_\varepsilon.\)
		Then \(\Phi_\varepsilon\in C^\infty(\mathbb C^n;\mathbb R)\) is
		strictly plurisubharmonic and
		\begin{equation}\label{eq:strict-radial-regularization}
			m\mathrm I_n
			\leq H_{\Phi_\varepsilon}
			\leq M\mathrm I_n,
			\qquad
			0\leq\Phi_\varepsilon-\Phi
			\leq M\varepsilon^2
			\quad\text{on }\mathbb C^n.
		\end{equation}
		If \(K_{\Phi_\varepsilon}\) are the reproducing
		kernels of
		\(\mathcal F_{\Phi_\varepsilon}^2\), then, as
		\(\varepsilon\downarrow0\),
		\(K_{\Phi_\varepsilon}
		\rightarrow K_\Phi\)
		locally uniformly on 
		\(\mathbb C^n\times\mathbb C^n,\)
		and
		\(K_{\Phi_\varepsilon}(u,u)e^{-2\Phi_\varepsilon(u)}
		\rightarrow
		b_\Phi(u)\)
		locally uniformly on \(\mathbb C^n\).
	\end{lemma}
	
	\begin{proof}
		Since differentiation commutes with convolution in the sense of
		distributions,
		\(H_{\Phi_\varepsilon}
		=
		H_\Phi*\rho_\varepsilon.\)
		Convolution with the nonnegative kernel \(\rho_\varepsilon\)
		preserves inequalities between Hermitian matrix-valued currents.
		Consequently,
		\(m\mathrm I_n
		\leq H_{\Phi_\varepsilon}
		\leq M\mathrm I_n\)
		pointwise on \(\mathbb C^n\). In particular,
		\(\Phi_\varepsilon\) is smooth and strictly plurisubharmonic.
		
		We next prove the global estimate for
		\(\Phi_\varepsilon-\Phi\). With the convention
		\(\Delta=4\operatorname{tr}H\), the current inequalities for
		\(H_\Phi\) imply
		\begin{equation}\label{eq:strict-current-Laplacian-bounds}
			4nm
			\leq\Delta\Phi
			\leq4nM
		\end{equation}
		in the sense of distributions. In particular,
		\(0\leq\Delta\Phi\leq4nM\).
		For \(z\in\mathbb C^n\) and \(r>0\), let
		\[
		M_\Phi(z,r)
		:=
		\frac{1}{|\mathbb S^{2n-1}|}
		\int_{\mathbb S^{2n-1}}
		\Phi(z+r\zeta)\,d\sigma(\zeta)
		\]
		be the normalized spherical mean of \(\Phi\) about \(z\). We claim
		that
		\begin{equation}\label{eq:strict-spherical-mean-error}
			0
			\leq
			M_\Phi(z,r)-\Phi(z)
			\leq Mr^2.
		\end{equation}
		First suppose that \(\Phi\) is smooth. The spherical mean formula in
		real dimension \(2n\) gives
		\[
		\frac{\partial}{\partial r}M_\Phi(z,r)
		=
		\frac{1}{|\mathbb S^{2n-1}|r^{2n-1}}
		\int_{\mathbb B(z,r)}
		\Delta\Phi(w)\,dV(w).
		\]
		Using \(0\leq\Delta\Phi\leq4nM\) and
		\(|\mathbb B(0,r)|
		=
		|\mathbb S^{2n-1}|r^{2n}/(2n),\)
		we obtain
		\[
		0
		\leq
		\frac{\partial}{\partial r}M_\Phi(z,r)
		\leq
		2Mr.
		\]
		Integration from \(0\) to \(r\), together with
		\(M_\Phi(z,0)=\Phi(z)\), proves
		\eqref{eq:strict-spherical-mean-error} in the smooth case.
		For the present \(C^1_{\mathrm{loc}}\) function \(\Phi\), convolve
		first with an auxiliary smooth approximate identity. The
		distributional bounds
		\eqref{eq:strict-current-Laplacian-bounds} are preserved by this
		convolution, so the preceding smooth argument applies with the same
		constants. The auxiliary regularizations converge locally uniformly
		to \(\Phi\), and their spherical means converge locally uniformly to
		the spherical means of \(\Phi\). Passing to the limit proves
		\eqref{eq:strict-spherical-mean-error} for \(\Phi\).
		Since \(\rho\) is radial, write
		\(\rho(w)=\varrho(|w|)\). 
		Define a measure \(\mu_\varepsilon\) on
		\([0,\varepsilon]\) by
		\begin{equation*}
			d\mu_\varepsilon(r)
			=
			|\mathbb S^{2n-1}|
			\varepsilon^{-2n}
			\varrho\!\left(\frac r\varepsilon\right)
			r^{2n-1}\,dr.
		\end{equation*}
		Since \(\rho_\varepsilon\geq0\),
		\(\operatorname{supp}\rho_\varepsilon
		\subset\overline{\mathbb B(0,\varepsilon)}\), and
		\(\int_{\mathbb C^n}\rho_\varepsilon\,dV=1\), the measure
		\(\mu_\varepsilon\) is a probability measure supported on
		\([0,\varepsilon]\). Using polar coordinates and the radiality of
		\(\rho_\varepsilon\), we obtain
		\begin{align*}
			\Phi_\varepsilon(z)
			=
			\int_{\mathbb C^n}
			\Phi(z-w)\rho_\varepsilon(w)\,dV(w)
			=
			\int_0^\varepsilon
			M_\Phi(z,r)\,d\mu_\varepsilon(r).
		\end{align*}
		Integrating \eqref{eq:strict-spherical-mean-error} against
		\(\mu_\varepsilon\) gives
		\[
		0
		\leq
		\Phi_\varepsilon(z)-\Phi(z)
		\leq
		M\int_0^\varepsilon r^2\,d\mu_\varepsilon(r)
		\leq M\varepsilon^2.
		\]
		This proves \eqref{eq:strict-radial-regularization}. Notice that the
		estimate is uniform in \(z\in\mathbb C^n\).
		
		For an entire function \(f\), write
		\[
		\|f\|_\Phi^2
		=
		\int_{\mathbb C^n}|f|^2e^{-2\Phi}\,dV,
		\qquad
		\|f\|_{\Phi_\varepsilon}^2
		=
		\int_{\mathbb C^n}|f|^2e^{-2\Phi_\varepsilon}\,dV.
		\]
		The estimate
		\(0\leq\Phi_\varepsilon-\Phi\leq M\varepsilon^2\) gives
		\begin{equation}\label{eq:strict-regularized-norm-comparison}
			e^{-2M\varepsilon^2}\|f\|_\Phi^2
			\leq
			\|f\|_{\Phi_\varepsilon}^2
			\leq
			\|f\|_\Phi^2.
		\end{equation}
		Hence
		\(\mathcal F_{\Phi_\varepsilon}^2=\mathcal F_\Phi^2\) as sets, and
		their norms are uniformly equivalent.
		Using the extremal characterization,
		\eqref{eq:strict-regularized-norm-comparison} yields
		\begin{equation}\label{eq:strict-regularized-diagonal-comparison}
			K_\Phi(z,z)
			\leq
			K_{\Phi_\varepsilon}(z,z)
			\leq
			e^{2M\varepsilon^2}K_\Phi(z,z).
		\end{equation}
		It follows that
		\[
		0
		\leq
		K_{\Phi_\varepsilon}(z,z)-K_\Phi(z,z)
		\leq
		\bigl(e^{2M\varepsilon^2}-1\bigr)K_\Phi(z,z).
		\]
		Since \(K_\Phi(z,z)\) is bounded on compact subsets of
		\(\mathbb C^n\), we conclude that
		\begin{equation}\label{eq:strict-regularized-diagonal-convergence}
			K_{\Phi_\varepsilon}(z,z)
			\longrightarrow K_\Phi(z,z)
		\end{equation}
		locally uniformly in \(z\).
		
		We now pass from diagonal convergence to convergence of the full
		kernels. For \(0<\varepsilon\leq1\), the kernel
		Cauchy--Schwarz inequality and
		\eqref{eq:strict-regularized-diagonal-comparison} give
		\[
		|K_{\Phi_\varepsilon}(u,v)|^2
		\leq
		K_{\Phi_\varepsilon}(u,u)
		K_{\Phi_\varepsilon}(v,v)
		\leq
		e^{4M}
		K_\Phi(u,u)K_\Phi(v,v).
		\]
		Thus \(\{K_{\Phi_\varepsilon}:0<\varepsilon\leq1\}\) is locally
		normal on \(\mathbb C^n\times\mathbb C^n\).
		Let \(\varepsilon_j\downarrow0\) be arbitrary. By normality, every
		subsequence has a further subsequence converging locally uniformly
		to a function \(L(u,v)\), holomorphic in \(u\) and antiholomorphic
		in \(v\). By
		\eqref{eq:strict-regularized-diagonal-convergence},
		\(L(z,z)=K_\Phi(z,z)\)
		for 
		\(z\in\mathbb C^n.\)
		The uniqueness of polarization for
		holomorphic--antiholomorphic functions therefore gives
		\(L(u,v)=K_\Phi(u,v).\)
		Thus every sequence \(\varepsilon_j\downarrow0\) has only
		\(K_\Phi\) as a possible locally uniform kernel limit. The standard
		subsequence contradiction argument now proves
		that \(K_{\Phi_\varepsilon}
		\rightarrow K_\Phi\)
		locally uniformly on 
		\(\mathbb C^n\times\mathbb C^n,\) for the full family
		as \(\varepsilon\downarrow0\).
		
		Finally, \eqref{eq:strict-radial-regularization} gives
		\[
		\sup_{u\in\mathbb C^n}
		|\Phi_\varepsilon(u)-\Phi(u)|
		\leq M\varepsilon^2,
		\]
		and hence
		\(e^{-2\Phi_\varepsilon}\to e^{-2\Phi}\) locally uniformly.
		Restricting this locally uniform convergence to the diagonal gives
		\(K_{\Phi_\varepsilon}(u,u)
		\rightarrow K_\Phi(u,u)\)
		locally uniformly. Multiplying these two locally uniformly
		convergent factors yields
		\(K_{\Phi_\varepsilon}(u,u)e^{-2\Phi_\varepsilon(u)}
		\rightarrow
		K_\Phi(u,u)e^{-2\Phi(u)}
		=
		b_\Phi(u)\)
		locally uniformly on \(\mathbb C^n\).
	\end{proof}
	
	\begin{lemma}
		\label{lem:strict-current-fock-kernel-estimates}
		Let \(\Phi\in C^1_{\mathrm{loc}}(\mathbb C^n;\mathbb R)\) satisfy
		\(m\mathrm I_n\leq H_\Phi\leq M\mathrm I_n\)
		in the sense of currents, where \(0<m\leq M<\infty\). Then the
		reproducing kernel \(K_\Phi\) satisfies
		\begin{equation}\label{eq:general-fock-diagonal}
			0<c\leq K_\Phi(u,u)e^{-2\Phi(u)}=:b_\Phi(u)\leq C<\infty,
			\qquad u\in\mathbb C^n,
		\end{equation}
		and
		\begin{equation}\label{eq:strict-current-fock-off-diagonal}
			|K_\Phi(u,v)|e^{-\Phi(u)-\Phi(v)}
			\leq Ce^{-c|u-v|},
			\qquad u,v\in\mathbb C^n.
		\end{equation}
		The constants \(c,C\) depend only on \(m,M\), and \(n\).
	\end{lemma}
	
	\begin{proof}
		Let \(\Phi_\varepsilon=\Phi*\rho_\varepsilon\). By
		Lemma~\ref{lem:strict-current-fock-kernel-continuity},
		\(\Phi_\varepsilon\in C^\infty(\mathbb C^n)\) and
		\(m\mathrm I_n
		\leq H_{\Phi_\varepsilon}
		\leq M\mathrm I_n\)
		pointwise on \(\mathbb C^n\). Moreover,
		\(\Phi_\varepsilon\rightarrow\Phi\)
		locally uniformly
		and
		\(K_{\Phi_\varepsilon}
		\rightarrow K_\Phi\)
		locally uniformly on 
		\(\mathbb C^n\times\mathbb C^n.\)
		For the smooth weights \(\Phi_\varepsilon\), \cite{MR2891634} gives
		\[
		c
		\leq
		K_{\Phi_\varepsilon}(u,u)e^{-2\Phi_\varepsilon(u)}
		\leq C
		\]
		and
		\[
		|K_{\Phi_\varepsilon}(u,v)|
		e^{-\Phi_\varepsilon(u)-\Phi_\varepsilon(v)}
		\leq Ce^{-c|u-v|}.
		\]
		Since the Hessian bounds of \(\Phi_\varepsilon\) are the same for
		every \(\varepsilon\), the constants \(c,C\) may be chosen
		independently of \(\varepsilon\).
		Letting \(\varepsilon\downarrow0\), the local uniform convergence of
		the weights and kernels gives
		\[
		K_{\Phi_\varepsilon}(u,u)e^{-2\Phi_\varepsilon(u)}
		\longrightarrow
		K_\Phi(u,u)e^{-2\Phi(u)}
		\]
		and
		\[
		|K_{\Phi_\varepsilon}(u,v)|
		e^{-\Phi_\varepsilon(u)-\Phi_\varepsilon(v)}
		\longrightarrow
		|K_\Phi(u,v)|e^{-\Phi(u)-\Phi(v)}
		\]
		for every \(u,v\in\mathbb C^n\). Passing to the limit proves
		\eqref{eq:general-fock-diagonal} and
		\eqref{eq:strict-current-fock-off-diagonal}.
	\end{proof}
	In summary, every boundary sequence gives, after taking a subsequence, a
	generalized Fock model on \(\mathbb C^n\). The rescaled kernels and kernel
	densities converge to those of this model. We shall use this fact to pass
	sampling, interpolation, and density properties from the original
	weighted Bergman space to its boundary limits.
	
	\subsection{Preservation of sampling and interpolation}
	A locally finite multiset \(\Gamma\) in \(\mathbb C^n\) is specified by
	a set of distinct points \(\Gamma_{\mathrm{red}}\subset\mathbb C^n\)
	and a multiplicity function
	\[
	m_\Gamma:\Gamma_{\mathrm{red}}\longrightarrow\{1,2,\ldots\}
	\]
	such that
	\[
	\sum_{\gamma\in\Gamma_{\mathrm{red}}\cap K}
	m_\Gamma(\gamma)<\infty
	\]
	for every compact set \(K\subset\mathbb C^n\). Here
	\(\Gamma_{\mathrm{red}}\) is called the reduced set of \(\Gamma\), and
	\(m_\Gamma(\gamma)\) is the multiplicity of \(\gamma\).
	The counting measure associated with \(\Gamma\) is
	\[
	\nu_\Gamma
	:=
	\sum_{\gamma\in\Gamma_{\mathrm{red}}}
	m_\Gamma(\gamma)\delta_\gamma,
	\]
	where \(\delta_\gamma\) denotes the Dirac point mass at \(\gamma\).
	Thus \(\nu_\Gamma\) is a locally finite, purely atomic positive Radon
	measure whose nonzero atom masses are positive integers. Conversely,
	every measure with these properties is the counting measure of a unique
	locally finite multiset.
	
	Whenever the sums are defined, we use the convention
	\[
	\sum_{\gamma\in\Gamma}h(\gamma)
	:=
	\sum_{\gamma\in\Gamma_{\mathrm{red}}}
	m_\Gamma(\gamma)h(\gamma)
	=
	\int_{\mathbb C^n}h\,d\nu_\Gamma.
	\]
	We also write
	\[
	\nu_{\Gamma_{\mathrm{red}}}
	:=
	\sum_{\gamma\in\Gamma_{\mathrm{red}}}\delta_\gamma
	\]
	for the counting measure of the reduced set, in which every distinct
	point is counted exactly once.
	
	For locally finite positive Radon measures \(\nu_j\) and \(\nu\) on
	\(\mathbb C^n\), we say that \(\nu_j\) converges vaguely to \(\nu\)
	if
	\[
	\int_{\mathbb C^n}\eta\,d\nu_j
	\longrightarrow
	\int_{\mathbb C^n}\eta\,d\nu
	\qquad\text{for every }\eta\in C_c(\mathbb C^n).
	\]
	Here \(C_c(\mathbb C^n)\) denotes the space of continuous,
	compactly supported functions on \(\mathbb C^n\). In particular, for counting measures \(\nu_{\Gamma_j}\) and \(\nu_\Gamma\),
	the vague convergence
	\(\nu_{\Gamma_j}\rightarrow \nu_\Gamma\)
	means that
	\[
	\sum_{\gamma\in\Gamma_j}\eta(\gamma)
	\longrightarrow
	\sum_{\gamma\in\Gamma}\eta(\gamma)
	\qquad\text{for every }\eta\in C_c(\mathbb C^n),
	\]
	where both sums count multiplicities.
	
	We shall use the following portmanteau properties of vague convergence
	for positive Radon measures. They provide semicontinuity on open and
	compact sets, and convergence on relatively compact continuity sets.
	For the Euclidean setting used below, see
	\cite[Lemma~4.1]{Kallenberg2017RandomMeasures}.
	We include a proof in the stated generality.
	\begin{lemma}[Portmanteau theorem]
		\label{lem:vague-portmanteau}
		Let \(X\) be a locally compact metric space, and let
		\(\mu_j\) and \(\mu\) be locally finite positive Radon measures on
		\(X\). Suppose that
		\(\mu_j\rightarrow \mu\) vaguely.
		Then the following assertions hold.
		\begin{enumerate}
			\item[\textup{(i)}]
			For every open set \(G\subset X\),
			\(\mu(G)
			\leq
			\liminf_{j\to\infty}\mu_j(G).\)
			
			\item[\textup{(ii)}]
			For every compact set \(K\subset X\),
			\(\limsup_{j\to\infty}\mu_j(K)
			\leq
			\mu(K).\)
			
			\item[\textup{(iii)}]
			If \(E\subset X\) is a relatively compact Borel set and
			\(\mu(\partial E)=0,\)
			then
			\(\mu_j(E)\rightarrow\mu(E).\)
		\end{enumerate}
	\end{lemma}
	\begin{proof}
		To prove \textup{(i)}, fix a compact set \(K\subset G\).
		By local compactness, there exists \(f\in C_c(X)\) such that
		\(0\leq f\leq1\), \(f=1\) on \(K\), and
		\(\operatorname{supp}f\subset G\). Vague convergence gives
		\[
		\mu(K)
		\leq
		\int_X f\,d\mu
		=
		\lim_{j\to\infty}\int_X f\,d\mu_j
		\leq
		\liminf_{j\to\infty}\mu_j(G).
		\]
		Taking the supremum over compact subsets \(K\subset G\) and
		using the inner regularity of \(\mu\) on open sets proves
		\textup{(i)}.
		
		To prove \textup{(ii)}, let \(\varepsilon>0\).
		By regularity and local compactness, choose a relatively compact
		open set \(U\supset K\) such that
		\[
		\mu(U)\leq\mu(K)+\varepsilon.
		\]
		Choose \(f\in C_c(X)\) with \(0\leq f\leq1\),
		\(f=1\) on \(K\), and \(\operatorname{supp}f\subset U\).
		Then
		\[
		\limsup_{j\to\infty}\mu_j(K)
		\leq
		\lim_{j\to\infty}\int_X f\,d\mu_j
		=
		\int_X f\,d\mu
		\leq
		\mu(U)
		\leq
		\mu(K)+\varepsilon.
		\]
		Letting \(\varepsilon\downarrow0\) proves \textup{(ii)}.
		
		Finally, let \(E\) satisfy the assumptions in \textup{(iii)}.
		Its interior \(E^\circ\) is open and its closure
		\(\overline E\) is compact. Since \(\mu(\partial E)=0\),
		\[
		\mu(E^\circ)=\mu(E)=\mu(\overline E)<\infty.
		\]
		Using \(E^\circ\subset E\subset\overline E\), together with
		\textup{(i)} and \textup{(ii)}, gives
		\[
		\mu(E)
		\leq
		\liminf_{j\to\infty}\mu_j(E)
		\leq
		\limsup_{j\to\infty}\mu_j(E)
		\leq
		\mu(E).
		\]
		This proves \textup{(iii)}.
	\end{proof}
	
	\begin{lemma}
		\label{lem:strict-atomic-matching}
		Let \(\{\nu_j\}\) be counting measures on \(\mathbb C^n\), and suppose
		that
		\(\sup_j \nu_j(K)<\infty\)
		for every compact \(K\subset\mathbb C^n.\)
		Then the following assertions hold.
		\begin{enumerate}
			\item[\textup{(i)}]
			Every subsequence of \(\{\nu_j\}\) has a further subsequence
			that converges vaguely to a locally finite positive Radon
			measure on \(\mathbb C^n\), and every such vague limit is a
			counting measure.
			
			\item[\textup{(ii)}]
			Suppose, in addition, that
			\(\nu_j\to\nu_\Gamma\) vaguely. Let
			\(\{\gamma_1,\ldots,\gamma_N\}\) be any finite submultiset of
			\(\Gamma\), with repetitions listed according to multiplicity.
			Then, for all sufficiently large \(j\), there exist points
			\(\gamma_{1,j},\ldots,\gamma_{N,j}\in\mathbb C^n\) such that
			\begin{equation*}
				\sum_{t=1}^N\delta_{\gamma_{t,j}}
				\leq \nu_j,
				\qquad
				\gamma_{t,j}\longrightarrow\gamma_t,
				\quad 1\leq t\leq N.
			\end{equation*}
			
			\item[\textup{(iii)}]
			Under the assumptions of \textup{(ii)}, let
			\(U\subset\mathbb C^n\) be bounded and open, with
			\(\overline U\) compact and
			\(\nu_\Gamma(\partial U)=0\). List the points of \(\Gamma\) in
			\(U\), with repetitions according to multiplicity, as
			\[
			\Gamma\cap U
			=
			\{\gamma_1,\ldots,\gamma_N\}.
			\]
			Then, for all sufficiently large \(j\), there exist
			\(\gamma_{1,j},\ldots,\gamma_{N,j}\in U\) such that
			\begin{equation*}
				\nu_j|_U
				=
				\sum_{t=1}^N\delta_{\gamma_{t,j}},
				\qquad
				\gamma_{t,j}\longrightarrow\gamma_t,
				\quad 1\leq t\leq N.
			\end{equation*}
			
			\item[\textup{(iv)}]
			Under the assumptions of \textup{(iii)}, suppose that \(\varphi_j\)
			and \(\varphi\) are continuous on a fixed neighborhood of
			\(\overline U\) and that \(\varphi_j\to \varphi\) uniformly there. Then
			\begin{equation}\label{eq:strict-finite-sum-convergence}
				\int_U \varphi_j\,d\nu_j
				\longrightarrow
				\int_U \varphi\,d\nu_\Gamma.
			\end{equation}
		\end{enumerate}
	\end{lemma}
	
	\begin{proof}
		We first prove (i).
		Let \(\{\nu_{j_k}\}\) be an arbitrary subsequence. We shall extract
		from it a vaguely convergent further subsequence. For notational
		simplicity, relabel this subsequence as \(\{\nu_j\}\).
		For each \(m\geq1\), the Banach space
		\(C_0(\mathbb B(0,m))\), extended by zero outside
		\(\mathbb B(0,m)\), is separable in the uniform norm. Choose a
		countable dense subset
		\(\mathcal D_m\subset C_0(\mathbb B(0,m))
		\subset C_c(\mathbb C^n).\)
		The union
		\(\mathcal D:=\cup_{m=1}^\infty\mathcal D_m\)
		is countable. Enumerate it as
		\(\mathcal D=\{\varphi_\ell\}_{\ell\geq1}\).
		For every fixed \(\ell\), the support of \(\varphi_\ell\) is contained
		in some compact ball \(K_\ell\), and hence
		\[
		\left|
		\int_{\mathbb C^n}\varphi_\ell\,d\nu_j
		\right|
		\leq
		\|\varphi_\ell\|_\infty\,\nu_j(K_\ell).
		\]
		The right-hand side is uniformly bounded in \(j\). Successive extraction,
		followed by a diagonal argument, therefore gives a further subsequence,
		still denoted by \(\{\nu_j\}\), such that
		\[
		\lim_{j\to\infty}
		\int_{\mathbb C^n}\varphi_\ell\,d\nu_j
		\]
		exists for every \(\ell\geq1\).
		
		We claim that
		\(\int\varphi\,d\nu_j\) converges along this subsequence for every
		\(\varphi\in C_c(\mathbb C^n)\). Indeed, choose \(m\) so large that
		\(\operatorname{supp}\varphi\subset\mathbb B(0,m)\). Since
		\(\mathcal D_m\) is dense in \(C_0(\mathbb B(0,m))\), for every
		\(\varepsilon>0\) there is \(\psi\in\mathcal D_m\) such that
		\(\|\varphi-\psi\|_\infty<\varepsilon.\)
		Writing
		\[
		C_m:=\sup_j\nu_j(\overline{\mathbb B(0,m)})<\infty,
		\]
		we obtain, for all \(j,k\),
		\[
		\left|
		\int\varphi\,d\nu_j-\int\varphi\,d\nu_k
		\right|
		\leq
		2C_m\varepsilon
		+
		\left|
		\int\psi\,d\nu_j-\int\psi\,d\nu_k
		\right|.
		\]
		Since \(\int\psi\,d\nu_j\) converges, the last term tends to zero as \(j,k\to\infty\). Since
		\(\varepsilon>0\) is arbitrary,
		\(\{\int\varphi\,d\nu_j\}_j\) is Cauchy and therefore convergent.
		
		Define
		\[
		L(\varphi)
		:=
		\lim_{j\to\infty}
		\int_{\mathbb C^n}\varphi\,d\nu_j,
		\qquad
		\varphi\in C_c(\mathbb C^n).
		\]
		The functional \(L\) is positive and linear. Moreover, whenever
		\(\operatorname{supp}\varphi\subset K\), where \(K\) is compact,
		\[
		|L(\varphi)|
		\leq
		\left(\sup_j\nu_j(K)\right)\|\varphi\|_\infty.
		\]
		Thus \(L\) is a locally bounded positive linear functional on
		\(C_c(\mathbb C^n)\). The Riesz representation theorem therefore gives a locally finite
		positive Radon measure \(\nu\) such that
		\[
		L(\varphi)
		=
		\int_{\mathbb C^n}\varphi\,d\nu,
		\qquad
		\varphi\in C_c(\mathbb C^n).
		\]
		Hence the extracted subsequence converges vaguely to \(\nu\).
		Because we started with an arbitrary subsequence of
		\(\{\nu_j\}\), this proves the relative sequential compactness
		asserted in \textup{(i)}.
		
		It remains to prove that every such vague limit \(\nu\) is a counting
		measure. Fix \(x\in\mathbb C^n\). All but countably many radii
		\(r>0\) satisfy
		\(\nu(\partial\mathbb B(x,r))=0.\)
		Indeed, the spheres centered at \(x\) with distinct radii are disjoint,
		and the local finiteness of \(\nu\) implies that only countably many
		of them can have positive measure.
		For every such radius \(r\), the ball \(\mathbb B(x,r)\) is
		relatively compact and is a continuity set for \(\nu\). The Portmanteau theorem 
		for vague convergence therefore gives
		\[
		\nu_j(\mathbb B(x,r))
		\longrightarrow
		\nu(\mathbb B(x,r)).
		\]
		The quantities on the left are nonnegative integers. Consequently,
		\(\nu(\mathbb B(x,r))\) is a nonnegative integer, and
		\(\nu_j(\mathbb B(x,r))
		=
		\nu(\mathbb B(x,r))\)
		for all sufficiently large \(j\).
		Choose radii \(r_k\downarrow0\) such that
		\(\nu(\partial\mathbb B(x,r_k))=0\). Since
		\(\nu(\mathbb B(x,r_1))<\infty\), the continuity from above of measures therefore yields
		\[
		\nu(\{x\})
		=
		\lim_{k\to\infty}\nu(\mathbb B(x,r_k)).
		\]
		The terms on the right form a decreasing sequence of nonnegative
		integers. It is therefore eventually constant, and
		\(\nu(\{x\})\) is a nonnegative integer. If
		\(\nu(\{x\})=0\), then
		\[
		\nu(\mathbb B(x,r_k))=0
		\]
		for all sufficiently large \(k\), and hence
		\(x\notin\operatorname{supp}\nu\). Thus every point of
		\(\operatorname{supp}\nu\) is an atom of positive integer mass.
		
		Because \(\nu\) is locally finite and every nonzero atom has mass at
		least one, each compact subset of \(\mathbb C^n\) contains only
		finitely many points of \(\operatorname{supp}\nu\). Moreover, a Radon
		measure is concentrated on its support. Hence
		\[
		\nu
		=
		\sum_{\gamma\in\operatorname{supp}\nu}
		\nu(\{\gamma\})\delta_\gamma,
		\]
		with positive integer coefficients and locally finite support.
		Therefore \(\nu\) is a counting measure. This proves
		\textup{(i)}.
		
		For the remainder of the proof, assume that
		\(\nu_j\to\nu_\Gamma\) vaguely.
		
		We now prove (ii).
		Let \(\{\gamma_1,\ldots,\gamma_N\}\) be a finite submultiset of
		\(\Gamma\). Let \(\eta_1,\ldots,\eta_s\) be the distinct points among
		\(\gamma_1,\ldots,\gamma_N\). For each \(1\leq\ell\leq s\), set
		\[
		r_\ell
		:=
		\#\left\{
		t\in\{1,\ldots,N\}:
		\gamma_t=\eta_\ell
		\right\}.
		\]
		Thus \(r_\ell\) is the multiplicity of \(\eta_\ell\) in the selected
		finite submultiset, and
		\[
		\sum_{\ell=1}^s r_\ell=N,
		\qquad
		1\leq r_\ell\leq m_\Gamma(\eta_\ell).
		\]
		For each \(k\geq1\), choose radii \(\rho_{\ell,k}>0\) such that
		\[
		\rho_{\ell,k}<\frac1k,
		\qquad 1\leq\ell\leq s,
		\]
		the closed balls
		\[
		\overline{\mathbb B(\eta_\ell,\rho_{\ell,k})},
		\qquad 1\leq\ell\leq s,
		\]
		are pairwise disjoint, and each such closed ball contains no point of
		\(\Gamma_{\mathrm{red}}\) other than \(\eta_\ell\). This is possible
		because \(\Gamma_{\mathrm{red}}\) is locally finite. In particular,
		\[
		\nu_\Gamma
		\bigl(\partial\mathbb B(\eta_\ell,\rho_{\ell,k})\bigr)
		=0,
		\qquad
		\nu_\Gamma
		\bigl(\mathbb B(\eta_\ell,\rho_{\ell,k})\bigr)
		=
		m_\Gamma(\eta_\ell).
		\]
		For each fixed \(k\geq1\) and \(1\leq\ell\leq s\), the ball
		\(\mathbb B(\eta_\ell,\rho_{\ell,k})\) is a relatively compact
		continuity set for \(\nu_\Gamma\). Hence the vague convergence
		\(\nu_j\to\nu_\Gamma\) and the Portmanteau theorem give
		\[
		\lim_{j\to\infty}
		\nu_j\bigl(\mathbb B(\eta_\ell,\rho_{\ell,k})\bigr)
		=
		\nu_\Gamma\bigl(\mathbb B(\eta_\ell,\rho_{\ell,k})\bigr)
		=
		m_\Gamma(\eta_\ell).
		\]
		Since the quantities \(\nu_j
		(\mathbb B(\eta_\ell,\rho_{\ell,k}))\) are integers, for every \(k\) there
		is an index \(J_k\) such that
		\[
		\nu_j
		\bigl(\mathbb B(\eta_\ell,\rho_{\ell,k})\bigr)
		=
		m_\Gamma(\eta_\ell),
		\qquad 1\leq\ell\leq s,
		\]
		whenever \(j\geq J_k\). Enlarging the indices if necessary, we may
		assume that
		\(J_1<J_2<\cdots.\)
		For \(j\geq J_1\), define
		\(k(j):=\max\{k:J_k\leq j\}.\)
		Then \(k(j)\to\infty\) as \(j\to \infty\). For \(1\leq\ell\leq s\), define
		\[
		I_\ell
		:=
		\left\{
		t\in\{1,\ldots,N\}:
		\gamma_t=\eta_\ell
		\right\}.
		\]
		Then the sets \(I_1,\ldots,I_s\) form a partition of
		\(\{1,\ldots,N\}\), and
		\(\#I_\ell=r_\ell.\)
		For every \(j\geq J_1\), the definition of \(k(j)\) gives
		\(j\geq J_{k(j)}\). Hence
		\[
		\nu_j\bigl(
		\mathbb B(\eta_\ell,\rho_{\ell,k(j)})
		\bigr)
		=
		m_\Gamma(\eta_\ell)
		\geq r_\ell
		=
		\#I_\ell.
		\]
		It follows that, for each \(t\in I_\ell\), we can choose a point
		\(\gamma_{t,j}
		\in
		\mathbb B(\eta_\ell,\rho_{\ell,k(j)})\)
		in such a way that
		\[
		\sum_{t\in I_\ell}\delta_{\gamma_{t,j}}
		\leq
		\nu_j|_{\mathbb B(\eta_\ell,\rho_{\ell,k(j)})}.
		\]
		Since the balls
		\(\mathbb B(\eta_\ell,\rho_{\ell,k(j)})\)
		are pairwise disjoint, summing the preceding measure inequalities over
		\(\ell\) gives
		\(\sum_{t=1}^N\delta_{\gamma_{t,j}}
		\leq \nu_j.\)
		If \(t\in I_\ell\), then \(\gamma_t=\eta_\ell\), and therefore
		\[
		|\gamma_{t,j}-\gamma_t|
		=
		|\gamma_{t,j}-\eta_\ell|
		<
		\rho_{\ell,k(j)}
		<
		\frac1{k(j)}.
		\]
		Since \(k(j)\to\infty\), we conclude that
		\[
		\gamma_{t,j}\longrightarrow\gamma_t,
		\qquad
		1\leq t\leq N.
		\]
		This proves \textup{(ii)}.
		
		We proceed to prove (iii). Apply \textup{(ii)} to the finite submultiset
		\(\{\gamma_1,\ldots,\gamma_N\}\). For all sufficiently large \(j\),
		there exist points
		\(\gamma_{1,j},\ldots,\gamma_{N,j}\) such that
		\[
		\sum_{t=1}^N\delta_{\gamma_{t,j}}
		\leq\nu_j,
		\qquad
		\gamma_{t,j}\longrightarrow\gamma_t.
		\]
		Since every \(\gamma_t\) belongs to the open set \(U\), we have
		\[
		\gamma_{t,j}\in U,
		\qquad 1\leq t\leq N,
		\]
		for all sufficiently large \(j\).
		On the other hand, since \(U\) is relatively compact and
		\(\nu_\Gamma(\partial U)=0\), the Portmanteau theorem gives
		\[
		\nu_j(U)\longrightarrow\nu_\Gamma(U)=N.
		\]
		Because the quantities \(\nu_j(U)\) are nonnegative integers,
		\(\nu_j(U)=N\)
		for all sufficiently large \(j\). The measure
		\(\sum_{t=1}^N\delta_{\gamma_{t,j}}\)
		is supported in \(U\), has total mass \(N\), and is bounded above by
		\(\nu_j|_U\), whose total mass is also \(N\). Consequently,
		\[
		\nu_j|_U
		=
		\sum_{t=1}^N\delta_{\gamma_{t,j}}.
		\]
		If \(N=0\), the same mass convergence gives
		\(\nu_j(U)=0\) for all sufficiently large \(j\). This proves
		\textup{(iii)}.
		
		Finally, we prove (iv).
		By \textup{(iii)}, for all sufficiently large \(j\),
		\[
		\int_U \varphi_j\,d\nu_j
		=
		\sum_{t=1}^N \varphi_j(\gamma_{t,j}),
		\]
		whereas
		\[
		\int_U \varphi\,d\nu_\Gamma
		=
		\sum_{t=1}^N \varphi(\gamma_t).
		\]
		For every \(1\leq t\leq N\),
		\[
		|\varphi_j(\gamma_{t,j})-\varphi(\gamma_t)|
		\leq
		|\varphi_j(\gamma_{t,j})-\varphi(\gamma_{t,j})|
		+
		|\varphi(\gamma_{t,j})-\varphi(\gamma_t)|.
		\]
		The first term tends to zero because \(\varphi_j\to \varphi\) uniformly on a
		fixed neighborhood of \(\overline U\). The second tends to zero
		because \(\varphi\) is continuous and
		\(\gamma_{t,j}\to\gamma_t\). Since the sum contains only finitely
		many terms,
		\[
		\int_U \varphi_j\,d\nu_j
		\longrightarrow
		\int_U \varphi\,d\nu_\Gamma.
		\]
		This proves \textup{(iv)}.
	\end{proof}
	
	Fix now a set \(\Lambda\subset\mathbb B_n\) whose normalized
	reproducing kernels form a Bessel sequence.
	Equivalently, some
	\(B_\Lambda<\infty\) satisfies
	\begin{equation}\label{eq:strict-original-Bessel}
		\sum_{\xi\in\Lambda}\frac{|f(\xi)|^2}{K_\psi(\xi,\xi)}
		\leq B_\Lambda\|f\|_{2,\psi}^2,
		\qquad f\in A_\psi^2.
	\end{equation}
	This assumption holds for every sampling or interpolating sequence
	under the definitions in the preceding section.
	
	For a boundary sequence
	\(\{a_j\}\subset\mathbb B_n\) with \(|a_j|\to1\), put
	\[
	F_j:=F_{a_j},
	\qquad
	\Omega_j:=\Omega_{a_j},
	\qquad
	\Gamma_j:=F_j^{-1}(\Lambda).
	\]
	By Lemma~\ref{lem:dens-local-multiplicity}, the kernel-Bessel
	assumption implies that \(\Lambda\) is locally finite in
	\(\mathbb B_n\). Since
	\(F_j:\Omega_j\to\mathbb B_n\) is an affine homeomorphism,
	\(\Gamma_j\) is locally finite in \(\Omega_j\).
	However, its associated counting measure on \(\Omega_j\) need not
	extend to a locally finite measure \(\nu_{\Gamma_j}\) on all of \(\mathbb C^n\), since
	points of \(\Gamma_j\) may accumulate at \(\partial\Omega_j\).
	Set
	\[
	s_j
	:=
	\frac14\operatorname{dist}_{\mathrm{Eucl}}
	(0,\partial\Omega_j)
	\]
	and define the truncated counting measure on \(\mathbb C^n\) by
	\(\widehat\nu_j
	:=
	\nu_{\Gamma_j}|_{\mathbb B(0,s_j)},\)
	extended by zero outside \(\mathbb B(0,s_j)\). Since
	\(\overline{\mathbb B(0,s_j)}\Subset\Omega_j,\)
	the measure \(\widehat\nu_j\) is finite. Moreover, \(s_j\to\infty\), so
	for every fixed compact set \(K\subset\mathbb C^n\),
	\(\widehat\nu_j|_K
	=
	\nu_{\Gamma_j}|_K\)
	for all sufficiently large \(j\). Thus all statements concerning vague
	convergence refer to the truncated measures \(\widehat\nu_j\), whereas
	sampling, interpolation, and restriction inequalities on \(\Omega_j\)
	are always applied to the full sequence \(\Gamma_j\).
	
	\begin{lemma}
		\label{lem:strict-tangent-bessel-multiplicity}
		Assume that \(\Lambda\) is a kernel-Bessel sequence. Let
		\(|a_j|\to1\), set
		\(\Gamma_j
		:=
		F_{a_j}^{-1}(\Lambda)
		\subset\Omega_{a_j},\)
		and let \(\widehat\nu_j\) be the associated truncated counting
		measures introduced above. Then there are constants
		\(C_\Lambda<\infty\) and \(M_0\in\mathbb N\), independent of the
		chosen boundary sequence \(\{a_j\}\), such that the following
		assertions hold.
		\begin{enumerate}
			\item[\textup{(i)}]
			For every compact set \(K\subset\mathbb C^n\), there are
			\(j_K\) and \(C_K<\infty\) such that
			\begin{equation}\label{eq:strict-tangent-local-count}
				\widehat\nu_j(K)
				=
				\#(\Gamma_j\cap K)
				\leq C_K,
				\qquad j\geq j_K.
			\end{equation}
			In particular,
			\(\sup_j\widehat\nu_j(K)<\infty\)
			for every compact 
			\(K\subset\mathbb C^n.\)
			
			\item[\textup{(ii)}]
			Every subsequential vague limit \(\nu_\Gamma\) of
			\(\{\widehat\nu_j\}\) is a counting measure and satisfies
			\begin{equation}\label{eq:strict-tangent-unit-count}
				\sup_{x\in\mathbb C^n}
				\nu_\Gamma(\mathbb B(x,1))
				\leq C_\Lambda,
				\qquad
				\nu_\Gamma
				\leq
				M_0\nu_{\Gamma_{\mathrm{red}}}.
			\end{equation}
		\end{enumerate}
	\end{lemma}
	
	\begin{proof}
		Lemma~\ref{lem:dens-local-multiplicity} gives constants
		\(r_*>0\) and \(N_\Lambda<\infty\), depending only on the
		kernel-Bessel bound of \(\Lambda\), such that
		\begin{equation}\label{eq:strict-original-local-count}
			\#\bigl(
			\Lambda\cap B_{\phi_\beta}(w,r_*)
			\bigr)
			\leq N_\Lambda,
			\qquad
			w\in\mathbb B_n.
		\end{equation}
		Fix \(s>0\) such that
		\(2s<r_*.\)
		
		We first prove \textup{(i)}. Let
		\(K\subset\mathbb C^n\) be compact. Choose \(L>0\) sufficiently
		large that the closed Euclidean \(s\)-neighborhood of \(K\) is
		contained in \(\mathbb B(0,L)\). Since the domains
		\(\Omega_{a_j}\) eventually contain every compact subset of
		\(\mathbb C^n\), one has
		\(\mathbb B(0,L)\subset\Omega_{a_j}\)
		for all sufficiently large \(j\). After increasing the threshold
		index if necessary, Lemma~\ref{lem:strict-chart-consequences}
		\textup{(i)} also gives
		\begin{equation}\label{eq:strict-coordinate-upper-distance}
			\mathrm d_{a_j}(u,v)
			\leq2|u-v|,
			\qquad
			u,v\in\mathbb B(0,L).
		\end{equation}
		Cover \(K\) by finitely many Euclidean balls
		\[
		\mathbb B(x_\ell,s),
		\qquad
		1\leq\ell\leq N_K,
		\]
		with \(x_\ell\in K\). If
		\(\gamma\in\Gamma_j\cap\mathbb B(x_\ell,s)\), then both
		\(\gamma\) and \(x_\ell\) belong to \(\mathbb B(0,L)\), and
		\eqref{eq:strict-coordinate-upper-distance} gives
		\[
		\begin{aligned}
			d_{\phi_\beta}
			\bigl(F_{a_j}(\gamma),F_{a_j}(x_\ell)\bigr)
			=
			\mathrm d_{a_j}(\gamma,x_\ell)
			\leq
			2|\gamma-x_\ell|
			<
			2s
			<
			r_*.
		\end{aligned}
		\]
		Thus
		\[
		F_{a_j}(\gamma)
		\in
		\Lambda\cap
		B_{\phi_\beta}\bigl(F_{a_j}(x_\ell),r_*\bigr).
		\]
		Since \(F_{a_j}\) is injective,
		\eqref{eq:strict-original-local-count} implies
		\(\#\bigl(
		\Gamma_j\cap\mathbb B(x_\ell,s)
		\bigr)
		\leq N_\Lambda.\)
		Summing over the finite covering gives
		\(\#(\Gamma_j\cap K)
		\leq
		N_KN_\Lambda\)
		for all sufficiently large \(j\).
		Moreover, \(s_j\to\infty\), so after increasing the threshold index
		once more, we may assume that
		\(K\subset\mathbb B(0,s_j).\)
		By the definition of the truncated measure \(\widehat\nu_j\), it
		follows that
		\[
		\widehat\nu_j(K)
		=
		\#(\Gamma_j\cap K)
		\leq
		N_KN_\Lambda.
		\]
		This proves \eqref{eq:strict-tangent-local-count}, with
		\(C_K=N_KN_\Lambda\).
		Each \(\widehat\nu_j\) is a finite counting measure. Consequently,
		for the finitely many indices \(j<j_K\),
		\[
		\max_{1\leq j<j_K}\widehat\nu_j(K)<\infty.
		\]
		Combining this with \eqref{eq:strict-tangent-local-count} yields
		\(\sup_j\widehat\nu_j(K)<\infty.\)
		This completes the proof of \textup{(i)}.
		
		We now prove \textup{(ii)}. Let
		\(N_{\mathrm{cov}}(n,s)\) be an integer such that every Euclidean
		unit ball in
		\(\mathbb C^n\cong\mathbb R^{2n}\) can be covered by at most
		\(N_{\mathrm{cov}}(n,s)\) Euclidean balls of radius \(s\). This
		covering number is independent of the center of the unit ball. Set
		\(C_\Lambda
		:=
		N_{\mathrm{cov}}(n,s)N_\Lambda.\)
		Fix \(x\in\mathbb C^n\). Choose a covering
		\[
		\mathbb B(x,1)
		\subset
		\bigcup_{\ell=1}^{N_{\mathrm{cov}}(n,s)}
		\mathbb B(x_\ell,s).
		\]
		The finitely many balls in this covering are contained in some fixed
		Euclidean ball \(\mathbb B(0,L_x)\). For all sufficiently large \(j\),
		one has
		\(\mathbb B(0,L_x)\subset\Omega_{a_j}\)
		and
		\[
		\mathrm d_{a_j}(u,v)
		\leq2|u-v|,
		\qquad
		u,v\in\mathbb B(0,L_x).
		\]
		The argument used in the proof of \textup{(i)} therefore gives
		\[
		\#\bigl(
		\Gamma_j\cap\mathbb B(x_\ell,s)
		\bigr)
		\leq N_\Lambda
		\]
		for every \(\ell\) and all sufficiently large \(j\). Hence
		\begin{equation}\label{eq:strict-prelimit-unit-count}
			\widehat\nu_j(\mathbb B(x,1))
			\leq
			\#\bigl(\Gamma_j\cap\mathbb B(x,1)\bigr)
			\leq
			C_\Lambda
		\end{equation}
		for all sufficiently large \(j\). The threshold index may depend on
		\(x\), but \(C_\Lambda\) does not.
		Let \(\{\widehat\nu_{j_k}\}\) be a subsequence converging vaguely to
		a locally finite positive Radon measure \(\nu_\Gamma\). By
		\textup{(i)},
		\(\sup_j\widehat\nu_j(K)<\infty\)
		for every compact \(K\subset\mathbb C^n.\)
		Lemma~\ref{lem:strict-atomic-matching}\textup{(i)} therefore shows
		that \(\nu_\Gamma\) is a counting measure.
		Fix \(x\in\mathbb C^n\). The Portmanteau inequality gives
		\[
		\nu_\Gamma(\mathbb B(x,1))
		\leq
		\liminf_{k\to\infty}
		\widehat\nu_{j_k}(\mathbb B(x,1)).
		\]
		The estimate \eqref{eq:strict-prelimit-unit-count} holds for all
		sufficiently large indices of the original sequence, and therefore
		also for all sufficiently large \(k\). Consequently,
		\(\nu_\Gamma(\mathbb B(x,1))
		\leq C_\Lambda.\)
		Since \(x\in\mathbb C^n\) was arbitrary,
		\[
		\sup_{x\in\mathbb C^n}
		\nu_\Gamma(\mathbb B(x,1))
		\leq C_\Lambda.
		\]
		
		For every
		\(\gamma\in\Gamma_{\mathrm{red}}\), its multiplicity satisfies
		\[
		\begin{aligned}
			m_\Gamma(\gamma)
			=
			\nu_\Gamma(\{\gamma\})
			\leq
			\nu_\Gamma(\mathbb B(\gamma,1))
			\leq
			C_\Lambda.
		\end{aligned}
		\]
		Define
		\(M_0:=\lceil C_\Lambda\rceil.\)
		Then, for every Borel set \(E\subset\mathbb C^n\),
		\[
		\begin{aligned}
			\nu_\Gamma(E)
			=
			\sum_{\gamma\in\Gamma_{\mathrm{red}}\cap E}
			m_\Gamma(\gamma)
			\leq
			M_0
			\sum_{\gamma\in\Gamma_{\mathrm{red}}\cap E}1
			=
			M_0\nu_{\Gamma_{\mathrm{red}}}(E).
		\end{aligned}
		\]
		Therefore
		\(\nu_\Gamma
		\leq
		M_0\nu_{\Gamma_{\mathrm{red}}},\)
		which completes the proof.
	\end{proof}
	
	The global restriction bound must also be available for functions
	holomorphic only near a selected part of the sequence.
	
	\begin{lemma}
		\label{lem:general-localized-restriction}
		Assume that \(\Lambda\) is a kernel-Bessel sequence. Let
		\(|a_j|\to1\), and, after passing to a subsequence, let \(q_j\) be
		holomorphic polynomials as in
		Proposition~\ref{prop:general-tangent-compactness} and set
		\(F_j:=F_{a_j},
		\Omega_j:=\Omega_{a_j},
		\Psi_j:=\psi\circ F_j-\operatorname{Re}q_j.\)
		Let \(K_j\) be the reproducing kernel of
		\(A^2(\Omega_j,e^{-2\Psi_j})\), and set
		\(\Gamma_j:=F_j^{-1}(\Lambda)\subset\Omega_j.\)
		Let \(E\subset\Omega_j\). Then there
		exist constants \(r\in(0,1/4)\) and \(C_\Lambda<\infty\),
		independent of \(j\) and \(E\subset\Omega_j\), such that
		\begin{equation}\label{eq:general-localized-restriction}
			\sum_{\gamma\in\Gamma_j\cap E}
			\frac{|h(\gamma)|^2}{K_j(\gamma,\gamma)}
			\leq
			C_\Lambda
			\int_{E_{a_j}^{+r}}
			|h|^2e^{-2\Psi_j}\,dV
		\end{equation}
		whenever \(h\) is holomorphic on \(E_{a_j}^{+r}\).
	\end{lemma}
	
	\begin{proof}
		We first establish a local estimate in the original coordinates.
		By Lemma~\ref{lem:dens-local-multiplicity}, there are constants
		\(r_*>0\) and \(N_\Lambda<\infty\), depending only on the
		kernel-Bessel bound of \(\Lambda\), such that
		\begin{equation}\label{eq:strict-localized-original-count}
			\#\bigl(
			\Lambda\cap B_{\phi_\beta}(w,r_*)
			\bigr)
			\leq N_\Lambda,
			\qquad
			w\in\mathbb B_n.
		\end{equation}
		Choose \(r\in(0,1/4)\) sufficiently small that
		\(r\leq r_*\) and the local ball--polycylinder comparison in
		Lemma~\ref{lem:local-ball-cylinder-comparison} applies. Fix
		\(C_0\geq1\) such that
		\begin{equation}\label{eq:strict-local-polycylinder-containment}
			D_{\phi_\beta}\left(\xi,\frac r{C_0}\right)
			\subset
			B_{\phi_\beta}(\xi,r),
			\qquad
			\xi\in\mathbb B_n.
		\end{equation}
		After decreasing \(r\) if necessary, we may also assume that
		\(r/C_0\) lies in the range of parameters allowed in
		Proposition~\ref{bi}.
		
		The proof of Proposition~\ref{bi} uses only the holomorphicity of the
		function on the polycylinder appearing on the right-hand side.
		Consequently, its \(p=2\) estimate remains valid whenever \(f\) is
		holomorphic on a neighborhood of
		\(D_{\phi_\beta}(\xi,r/C_0)\). In particular, if \(f\) is holomorphic
		on \(B_{\phi_\beta}(\xi,r)\), then
		\eqref{eq:strict-local-polycylinder-containment} and
		Proposition~\ref{bi} give
		\[
		|f(\xi)|^2e^{-2\psi(\xi)}
		\leq
		\frac{C}{
			\left|
			D_{\phi_\beta}(\xi,r/C_0)
			\right|}
		\int_{D_{\phi_\beta}(\xi,r/C_0)}
		|f|^2e^{-2\psi}\,dV.
		\]
		By Lemma~\ref{lem:Dphi-volume},
		\[
		\left|
		D_{\phi_\beta}(\xi,r/C_0)
		\right|
		\asymp
		\delta(\xi)^{N_\beta},
		\]
		where the constants may depend on the fixed number \(r/C_0\), but
		not on \(\xi\). On the other hand,
		\eqref{eq:dens-diagonal-estimate} gives
		\[
		K_\psi(\xi,\xi)e^{-2\psi(\xi)}
		\asymp
		\delta(\xi)^{-N_\beta}.
		\]
		Combining these estimates and enlarging the domain of integration
		from \(D_{\phi_\beta}(\xi,r/C_0)\) to
		\(B_{\phi_\beta}(\xi,r)\), we obtain
		\begin{equation}\label{eq:strict-original-localized-point-estimate}
			\frac{|f(\xi)|^2}{K_\psi(\xi,\xi)}
			\leq
			C
			\int_{B_{\phi_\beta}(\xi,r)}
			|f|^2e^{-2\psi}\,dV
		\end{equation}
		whenever \(f\) is holomorphic on
		\(B_{\phi_\beta}(\xi,r)\). The constant \(C\) is independent of
		\(\xi\).
		
		Fix \(j\), let \(E\subset\Omega_j\), and let \(h\) be holomorphic on
		\(E_{a_j}^{+r}\). Set
		\[
		V_j:=F_j(E_{a_j}^{+r})\subset\mathbb B_n,
		\qquad
		J_j:=|\det_{\mathbb C}\mathcal L_{a_j}|^2.
		\]
		Define a function \(\widetilde h_j\) on \(V_j\) by
		\begin{equation}\label{eq:strict-localized-inverse-transform}
			\widetilde h_j(z)
			:=
			J_j^{-1/2}
			e^{q_j(F_j^{-1}(z))}
			h(F_j^{-1}(z)).
		\end{equation}
		Since \(F_j^{-1}\) is affine and holomorphic,
		\(\widetilde h_j\) is holomorphic on \(V_j\).
		Moreover,
		\eqref{eq:strict-localized-inverse-transform} is precisely the inverse
		of the coordinate isometry \(\mathcal U_{a_j,q_j}\), restricted to
		\(E_{a_j}^{+r}\).
		
		Let \(\gamma\in\Gamma_j\cap E\) and set
		\(\xi:=F_j(\gamma)\in\Lambda\cap F_j(E).\)
		We claim that
		\begin{equation}\label{eq:strict-localized-ball-containment}
			B_{\phi_\beta}(\xi,r)\subset V_j.
		\end{equation}
		Indeed, if \(z\in B_{\phi_\beta}(\xi,r)\), then
		\(z\in\mathbb B_n=F_j(\Omega_j)\), so
		\(u:=F_j^{-1}(z)\) belongs to \(\Omega_j\). Since
		\(F_j=F_{a_j}\), the definition of \(\mathrm d_{a_j}\) gives
		\[
		\mathrm d_{a_j}(u,\gamma)
		=
		d_{\phi_\beta}(F_{a_j}(u),F_{a_j}(\gamma))
		=
		d_{\phi_\beta}(z,\xi)
		<
		r.
		\]
		Because \(\gamma\in E\),
		\[
		\mathrm d_{a_j}(u,E)
		\leq
		\mathrm d_{a_j}(u,\gamma)
		<
		r.
		\]
		Thus \(u\in E_{a_j}^{+r}\), and hence
		\(z=F_j(u)\in V_j\). This proves
		\eqref{eq:strict-localized-ball-containment}.
		
		We next record the overlap bound for these metric balls. Since
		\(d_{\phi_\beta}\) is symmetric,
		\[
		w\in B_{\phi_\beta}(\xi,r)
		\quad\Longleftrightarrow\quad
		\xi\in B_{\phi_\beta}(w,r).
		\]
		Because \(r\leq r_*\), it follows from
		\eqref{eq:strict-localized-original-count} that
		\begin{equation}\label{eq:strict-localized-ball-overlap}
			\sum_{\xi\in\Lambda}
			\mathbf 1_{B_{\phi_\beta}(\xi,r)}(w)
			=
			\#\bigl(
			\Lambda\cap B_{\phi_\beta}(w,r)
			\bigr)
			\leq N_\Lambda,
			\qquad
			w\in\mathbb B_n.
		\end{equation}
		We may therefore apply
		\eqref{eq:strict-original-localized-point-estimate} to
		\(\widetilde h_j\) at every point
		\(\xi\in\Lambda\cap F_j(E)\). Summing the resulting inequalities and
		using Tonelli's theorem,
		\eqref{eq:strict-localized-ball-overlap}, and
		\eqref{eq:strict-localized-ball-containment}, we obtain
		\begin{align}
			\sum_{\xi\in\Lambda\cap F_j(E)}
			\frac{|\widetilde h_j(\xi)|^2}
			{K_\psi(\xi,\xi)}
			&\leq
			C
			\sum_{\xi\in\Lambda\cap F_j(E)}
			\int_{B_{\phi_\beta}(\xi,r)}
			|\widetilde h_j(z)|^2e^{-2\psi(z)}\,dV(z)
			\notag\\
			&=
			C
			\int_{V_j}
			|\widetilde h_j(z)|^2e^{-2\psi(z)}
			\sum_{\xi\in\Lambda\cap F_j(E)}
			\mathbf 1_{B_{\phi_\beta}(\xi,r)}(z)
			\,dV(z)
			\notag\\
			&\leq
			CN_\Lambda
			\int_{V_j}
			|\widetilde h_j(z)|^2e^{-2\psi(z)}\,dV(z).
			\label{eq:strict-localized-original-sum}
		\end{align}
		
		It remains to return to the rescaled coordinates. Since
		\[
		F_j(\Gamma_j\cap E)
		=
		\Lambda\cap F_j(E),
		\]
		the sum on the left-hand side of
		\eqref{eq:strict-localized-original-sum} can be indexed by
		\(\gamma\in\Gamma_j\cap E\).
		By the kernel transformation formula
		\eqref{eq:strict-kernel-rescaling},
		\[
		K_j(u,u)
		=
		J_j e^{-2\operatorname{Re}q_j(u)}
		K_\psi(F_j(u),F_j(u)).
		\]
		Therefore, for every \(\gamma\in\Gamma_j\cap E\),
		\begin{align}\label{eq:strict-localized-quotient-invariance}
			\frac{
				|\widetilde h_j(F_j(\gamma))|^2
			}{
				K_\psi(F_j(\gamma),F_j(\gamma))
			}
			=
			\frac{
				J_j^{-1}
				e^{2\operatorname{Re}q_j(\gamma)}
				|h(\gamma)|^2
			}{
				K_\psi(F_j(\gamma),F_j(\gamma))
			}
			=
			\frac{|h(\gamma)|^2}{K_j(\gamma,\gamma)}.
		\end{align}
		Finally, writing \(z=F_j(u)\) and using
		\(dV(z)=J_j\,dV(u)\), we obtain
		\begin{align}
			\int_{V_j}
			|\widetilde h_j(z)|^2e^{-2\psi(z)}\,dV(z)
			&=
			\int_{E_{a_j}^{+r}}
			J_j^{-1}
			e^{2\operatorname{Re}q_j(u)}
			|h(u)|^2
			e^{-2\psi(F_j(u))}
			J_j\,dV(u)
			\notag\\
			&=
			\int_{E_{a_j}^{+r}}
			|h(u)|^2
			e^{-2\Psi_j(u)}\,dV(u).
			\label{eq:strict-localized-integral-invariance}
		\end{align}
		Substituting
		\eqref{eq:strict-localized-quotient-invariance} and
		\eqref{eq:strict-localized-integral-invariance} into
		\eqref{eq:strict-localized-original-sum} gives
		\[
		\sum_{\gamma\in\Gamma_j\cap E}
		\frac{|h(\gamma)|^2}{K_j(\gamma,\gamma)}
		\leq
		CN_\Lambda
		\int_{E_{a_j}^{+r}}
		|h|^2e^{-2\Psi_j}\,dV.
		\]
		Thus \eqref{eq:general-localized-restriction} holds with
		\(C_\Lambda:=CN_\Lambda.\)
	\end{proof}
	
	\begin{proposition}
		\label{prop:general-tangent-permanence}
		Let \(|a_j|\to1\), and set
		\(F_j:=F_{a_j},
		\Omega_j:=\Omega_{a_j},
		\Gamma_j:=F_j^{-1}(\Lambda).\)
		Suppose that there exist holomorphic polynomials \(q_j\) and
		\(\Phi\in C^1_{\mathrm{loc}}(\mathbb C^n;\mathbb R)\) such that, with
		\(\Psi_j:=\psi\circ F_j-\operatorname{Re}q_j,\)
		one has
		\(\Psi_j\rightarrow\Phi\)
		in 
		\(C^1_{\mathrm{loc}}(\mathbb C^n),\)
		\(K_j\rightarrow K_\Phi\)
		locally uniformly.
		Let \(\widehat\nu_j\) be the associated truncated counting measures,
		and suppose that
		\(\widehat\nu_j\to\nu_\Gamma\) vaguely.
		Then the following assertions hold.
		\begin{enumerate}
			\item[\textup{(i)}]
			If \(B_\Lambda\) is a Bessel bound for \(\Lambda\), then
			\begin{equation}\label{eq:strict-limit-Bessel}
				\sum_{\gamma\in\Gamma}
				\frac{|f(\gamma)|^2}{K_\Phi(\gamma,\gamma)}
				\leq
				B_\Lambda\|f\|_\Phi^2,
				\qquad
				f\in\mathcal F_\Phi^2,
			\end{equation}
			where the sum is taken with multiplicities.
			
			\item[\textup{(ii)}]
			If \(\Lambda\) is sampling for \(A_\psi^2\), then both
			\(\Gamma\), counted with multiplicities, and
			\(\Gamma_{\mathrm{red}}\) are sampling for
			\(\mathcal F_\Phi^2\).
			
			\item[\textup{(iii)}]
			If \(\Lambda\) is interpolating for \(A_\psi^2\), then
			\(\nu_\Gamma=\nu_{\Gamma_{\mathrm{red}}}\), and
			\(\Gamma_{\mathrm{red}}\) is interpolating for
			\(\mathcal F_\Phi^2\).
		\end{enumerate}
	\end{proposition}
	
	\begin{proof}
		We use the polynomials \(q_j\), potentials \(\Psi_j\),
		and limiting potential \(\Phi\) specified in the hypotheses.
		Write 
		\[
		\|h\|_j^2
		:=
		\int_{\Omega_j}|h|^2e^{-2\Psi_j}\,dV
		\]
		and, for \(u\in\Omega_j\), set
		\[
		k_{j,u}
		:=
		\frac{K_j(\cdot,u)}{\sqrt{K_j(u,u)}},
		\qquad
		k_{\Phi,u}
		:=
		\frac{K_\Phi(\cdot,u)}{\sqrt{K_\Phi(u,u)}}.
		\]
		
		We first prove \textup{(i)} and \textup{(iii)}. Let
		\(\{\gamma_1,\ldots,\gamma_N\}\) be an arbitrary finite submultiset
		of \(\Gamma\). By
		Lemma~\ref{lem:strict-atomic-matching}\textup{(ii)}, for all
		sufficiently large \(j\), there are points
		\(\gamma_{1,j},\ldots,\gamma_{N,j}\) such that
		\begin{equation}\label{eq:strict-tangent-finite-selection}
			\sum_{t=1}^N\delta_{\gamma_{t,j}}
			\leq
			\widehat\nu_j,
			\qquad
			\gamma_{t,j}\longrightarrow\gamma_t,
			\quad 1\leq t\leq N.
		\end{equation}
		In particular, each \(\gamma_{t,j}\) belongs to \(\Gamma_j\).
		Since \(\Lambda\), and hence \(\Gamma_j\), consists of distinct
		points, the measure inequality in
		\eqref{eq:strict-tangent-finite-selection} also implies that
		\(\gamma_{1,j},\ldots,\gamma_{N,j}\) are distinct.
		Set
		\(\xi_{t,j}:=F_j(\gamma_{t,j})\in\Lambda.\)
		The isometry \(\mathcal U_{a_j,q_j}\) maps the normalized
		kernel at \(\xi_{t,j}\) to \(k_{j,\gamma_{t,j}}\), up to a unimodular
		factor. Such factors do not affect Bessel or Riesz bounds. Therefore,
		for every \(c_1,\ldots,c_N\in\mathbb C\),
		\begin{equation}\label{eq:strict-finite-prelimit-Bessel}
			\left\|
			\sum_{t=1}^N
			c_tk_{j,\gamma_{t,j}}
			\right\|_j^2
			\leq
			B_\Lambda
			\sum_{t=1}^N|c_t|^2.
		\end{equation}
		The entries of the corresponding Gram matrix are
		\[
		\left\langle
		k_{j,\gamma_{t,j}},
		k_{j,\gamma_{p,j}}
		\right\rangle_j
		=
		\frac{
			K_j(\gamma_{p,j},\gamma_{t,j})
		}{
			\sqrt{
				K_j(\gamma_{t,j},\gamma_{t,j})
				K_j(\gamma_{p,j},\gamma_{p,j})
			}
		}.
		\]
		Since
		\(K_j\to K_\Phi\) locally uniformly,
		\(\gamma_{t,j}\to\gamma_t\), and
		\(K_\Phi(\gamma_t,\gamma_t)>0\), these entries converge to
		\(\langle
		k_{\Phi,\gamma_t},
		k_{\Phi,\gamma_p}
		\rangle_\Phi.\)
		Passing to the limit in
		\eqref{eq:strict-finite-prelimit-Bessel} gives
		\begin{equation}\label{eq:strict-finite-limit-Bessel}
			\left\|
			\sum_{t=1}^N
			c_tk_{\Phi,\gamma_t}
			\right\|_\Phi^2
			\leq
			B_\Lambda
			\sum_{t=1}^N|c_t|^2.
		\end{equation}
		By duality, \eqref{eq:strict-finite-limit-Bessel} implies that, for
		every finite submultiset \(G\subset\Gamma\),
		\[
		\sum_{\gamma\in G}
		\frac{|f(\gamma)|^2}{K_\Phi(\gamma,\gamma)}
		\leq
		B_\Lambda\|f\|_\Phi^2.
		\]
		Taking the supremum over all finite submultisets \(G\) proves
		\eqref{eq:strict-limit-Bessel}.
		
		Suppose now that \(\Lambda\) is interpolating. Let
		\(A_\Lambda^{\mathrm I}>0\) be a lower Riesz bound for its normalized
		kernel family. In addition to
		\eqref{eq:strict-finite-prelimit-Bessel}, one has
		\[
		A_\Lambda^{\mathrm I}
		\sum_{t=1}^N|c_t|^2
		\leq
		\left\|
		\sum_{t=1}^N
		c_tk_{j,\gamma_{t,j}}
		\right\|_j^2.
		\]
		Passing to the limit gives
		\begin{equation}\label{eq:strict-limit-lower-Riesz}
			A_\Lambda^{\mathrm I}
			\sum_{t=1}^N|c_t|^2
			\leq
			\left\|
			\sum_{t=1}^N
			c_tk_{\Phi,\gamma_t}
			\right\|_\Phi^2.
		\end{equation}
		If \(m_\Gamma(\gamma)\geq2\) for some
		\(\gamma\in\Gamma_{\mathrm{red}}\), apply
		\eqref{eq:strict-limit-lower-Riesz} to the two-element submultiset
		\(\{\gamma,\gamma\}\) with coefficients \(1\) and \(-1\). The
		right-hand side is zero, whereas the left-hand side is
		\(2A_\Lambda^{\mathrm I}>0\), a contradiction. Hence
		\[
		m_\Gamma(\gamma)=1,
		\qquad
		\gamma\in\Gamma_{\mathrm{red}}.
		\]
		Therefore
		\(\nu_\Gamma=\nu_{\Gamma_{\mathrm{red}}}.\)
		The finite upper and lower Riesz inequalities define a bounded
		operator
		\[
		S_\Gamma:\ell^2(\Gamma_{\mathrm{red}})
		\longrightarrow\mathcal F_\Phi^2,
		\qquad
		S_\Gamma c
		=
		\sum_{\gamma\in\Gamma_{\mathrm{red}}}
		c_\gamma k_{\Phi,\gamma},
		\]
		which is bounded below. Hence \(S_\Gamma\) is injective and has
		closed range. The closed-range theorem gives
		\(\operatorname{Ran}S_\Gamma^*
		=
		(\ker S_\Gamma)^\perp
		=
		\ell^2(\Gamma_{\mathrm{red}}).\)
		Thus the operator \(S_\Gamma^*\) is onto,
		which is the interpolation property. This proves \textup{(iii)}.
		
		We now prove \textup{(ii)}. Assume that \(\Lambda\) is sampling, and
		let \(A_\Lambda>0\) be a lower sampling bound. The upper sampling
		inequality for \(\Gamma\) has already been proved in
		\textup{(i)}.
		By homogeneity, it suffices to consider
		\(f\in\mathcal F_\Phi^2\) with \(\|f\|_\Phi=1\). Fix
		\(0<\varepsilon<1\). Choose \(R>10\) so large that
		\begin{equation}\label{eq:strict-sampling-tail-choice}
			\int_{|u|>R-5}
			|f(u)|^2e^{-2\Phi(u)}\,dV(u)
			<
			\varepsilon^2,
			\qquad
			\nu_\Gamma(\partial\mathbb B(0,R-4))=0.
		\end{equation}
		This is possible because the weighted \(L^2\)-tail tends to zero,
		while only countably many spheres centered at the origin have
		positive \(\nu_\Gamma\)-measure.
		Choose a smooth function \(0\leq\chi\leq1\), equal to one on
		\(\mathbb B(0,R-2)\), supported in
		\(\mathbb B(0,R-1)\), and satisfying
		\(\|\bar\partial\chi\|_\infty\leq C\), with \(C\) independent of
		\(R\). For all sufficiently large \(j\), the support of
		\(f\bar\partial\chi\) is contained in \(\Omega_j\). The local lower
		Hessian bound for \(\Psi_j\) and 
		\eqref{eq:strict-Hormander-estimate} give a solution
		\(\bar\partial u_j=f\bar\partial\chi\)
		satisfying
		\[
		\|u_j\|_j^2
		\leq
		C
		\int_{R-2<|u|<R-1}
		|f(u)|^2e^{-2\Psi_j(u)}\,dV(u).
		\]
		For the fixed value of \(R\), the local uniform convergence
		\(\Psi_j\to\Phi\) and
		\eqref{eq:strict-sampling-tail-choice} imply
		\begin{equation}\label{eq:strict-sampling-correction-bound}
			\limsup_{j\to\infty}\|u_j\|_j
			\leq C\varepsilon.
		\end{equation}
		Set
		\(g_j:=\chi f-u_j.\)
		Then \(g_j\in A^2(\Omega_j,e^{-2\Psi_j})\). Moreover,
		\(\|\chi f\|_j\rightarrow\|\chi f\|_\Phi\)
		and
		\[
		\|\chi f\|_\Phi^2
		\geq
		\int_{|u|\leq R-2}|f(u)|^2e^{-2\Phi(u)}\,dV(u)
		\geq
		1-\varepsilon^2.
		\]
		Therefore
		\begin{equation}\label{eq:strict-sampling-recovery-norm}
			\liminf_{j\to\infty}\|g_j\|_j
			\geq
			\sqrt{1-\varepsilon^2}-C\varepsilon.
		\end{equation}
		Set
		\(E:=\mathbb B(0,R-4).\)
		The function \(u_j\) is holomorphic on
		\(\mathbb B(0,R-2)\). Let \(r\in(0,1/4)\) be the radius in
		Lemma~\ref{lem:general-localized-restriction}. By
		Lemma~\ref{lem:strict-chart-consequences}\textup{(ii)}, for all
		sufficiently large \(j\),
		\(E_{a_j}^{+r}
		\subset
		\mathbb B(0,R-3).\)
		Thus \(u_j\) is holomorphic on \(E_{a_j}^{+r}\), and
		Lemma~\ref{lem:general-localized-restriction} gives
		\begin{align}
			\limsup_{j\to\infty}
			\sum_{\gamma\in\Gamma_j\cap E}
			\frac{|u_j(\gamma)|^2}{K_j(\gamma,\gamma)}
			\leq
			C
			\limsup_{j\to\infty}
			\int_{E_{a_j}^{+r}}
			|u_j|^2e^{-2\Psi_j}\,dV
			\leq
			C\varepsilon^2.
			\label{eq:strict-sampling-inner-error}
		\end{align}
		Applying Lemma~\ref{lem:strict-chart-consequences}\textup{(ii)} to
		\(\Omega_j\setminus E\), we also have
		\[
		(\Omega_j\setminus E)_{a_j}^{+r}
		\subset
		\Omega_j\setminus
		\overline{\mathbb B(0,R-5)}
		\]
		for all sufficiently large \(j\). Since \(g_j\) is holomorphic on
		\(\Omega_j\), the localized restriction estimate gives
		\begin{align}
			\sum_{\gamma\in\Gamma_j\setminus E}
			\frac{|g_j(\gamma)|^2}{K_j(\gamma,\gamma)}
			&\leq
			C
			\int_{\Omega_j\setminus\mathbb B(0,R-5)}
			|g_j|^2e^{-2\Psi_j}\,dV
			\notag\\
			&\leq
			C
			\left(
			\int_{R-5<|u|<R-1}
			|\chi f|^2e^{-2\Psi_j}\,dV
			+
			\|u_j\|_j^2
			\right).
			\label{eq:strict-sampling-outer-error}
		\end{align}
		For fixed \(R\), local uniform convergence of the weights,
		\eqref{eq:strict-sampling-tail-choice}, and
		\eqref{eq:strict-sampling-correction-bound} yield
		\begin{equation}\label{eq:strict-sampling-outer-error-limit}
			\limsup_{j\to\infty}
			\sum_{\gamma\in\Gamma_j\setminus E}
			\frac{|g_j(\gamma)|^2}{K_j(\gamma,\gamma)}
			\leq
			C\varepsilon^2.
		\end{equation}
		The sampling inequality for \(\Lambda\), transported by the
		coordinate isometry, gives
		\[
		\sqrt{A_\Lambda}\,\|g_j\|_j
		\leq
		\left(
		\sum_{\gamma\in\Gamma_j}
		\frac{|g_j(\gamma)|^2}{K_j(\gamma,\gamma)}
		\right)^{1/2}.
		\]
		Since \(g_j=f-u_j\) on \(E\), the triangle inequality in
		\(\ell^2\) gives
		\begin{align}
			\sqrt{A_\Lambda}\,\|g_j\|_j
			\leq
			\left(
			\sum_{\gamma\in\Gamma_j\cap E}
			\frac{|f(\gamma)|^2}{K_j(\gamma,\gamma)}
			\right)^{1/2}
			+
			\left(
			\sum_{\gamma\in\Gamma_j\cap E}
			\frac{|u_j(\gamma)|^2}{K_j(\gamma,\gamma)}
			\right)^{1/2}
			+
			\left(
			\sum_{\gamma\in\Gamma_j\setminus E}
			\frac{|g_j(\gamma)|^2}{K_j(\gamma,\gamma)}
			\right)^{1/2}.
			\label{eq:strict-sampling-triangle}
		\end{align}
		Because
		\(\nu_\Gamma(\partial E)=0\), Lemma
		\ref{lem:strict-atomic-matching}\textup{(iii)}--\textup{(iv)}
		applies. For all sufficiently large \(j\), the truncated measure
		\(\widehat\nu_j\) agrees with the full counting measure of
		\(\Gamma_j\) on a neighborhood of \(\overline E\). Moreover,
		\[
		\frac{|f(u)|^2}{K_j(u,u)}
		\longrightarrow
		\frac{|f(u)|^2}{K_\Phi(u,u)}
		\]
		uniformly on that neighborhood. Hence
		\[
		\sum_{\gamma\in\Gamma_j\cap E}
		\frac{|f(\gamma)|^2}{K_j(\gamma,\gamma)}
		\longrightarrow
		\sum_{\gamma\in\Gamma\cap E}
		\frac{|f(\gamma)|^2}{K_\Phi(\gamma,\gamma)}.
		\]
		Passing to the limits in
		\eqref{eq:strict-sampling-triangle} and using
		\eqref{eq:strict-sampling-recovery-norm},
		\eqref{eq:strict-sampling-inner-error}, and
		\eqref{eq:strict-sampling-outer-error-limit}, we obtain
		\[
		\sqrt{A_\Lambda}
		\bigl(\sqrt{1-\varepsilon^2}-C\varepsilon\bigr)
		\leq
		\left(
		\sum_{\gamma\in\Gamma\cap E}
		\frac{|f(\gamma)|^2}{K_\Phi(\gamma,\gamma)}
		\right)^{1/2}
		+
		C\varepsilon.
		\]
		The sum over \(\Gamma\cap E\) is bounded above by the sum over
		\(\Gamma\). Letting \(\varepsilon\downarrow0\) therefore gives
		\[
		A_\Lambda
		\leq
		\sum_{\gamma\in\Gamma}
		\frac{|f(\gamma)|^2}{K_\Phi(\gamma,\gamma)}.
		\]
		By homogeneity,
		\[
		A_\Lambda\|f\|_\Phi^2
		\leq
		\sum_{\gamma\in\Gamma}
		\frac{|f(\gamma)|^2}{K_\Phi(\gamma,\gamma)}
		\]
		for every \(f\in\mathcal F_\Phi^2\). Thus \(\Gamma\), counted with
		multiplicities, is sampling.
		
		Finally, Lemma~\ref{lem:strict-tangent-bessel-multiplicity} gives an
		integer \(M_0<\infty\), independent of the tangent limit, such that
		\[
		m_\Gamma(\gamma)\leq M_0,
		\qquad
		\gamma\in\Gamma_{\mathrm{red}}.
		\]
		Consequently,
		\[
		\sum_{\gamma\in\Gamma}
		\frac{|f(\gamma)|^2}{K_\Phi(\gamma,\gamma)}
		\leq
		M_0
		\sum_{\gamma\in\Gamma_{\mathrm{red}}}
		\frac{|f(\gamma)|^2}{K_\Phi(\gamma,\gamma)}.
		\]
		The lower sampling inequality for \(\Gamma\) therefore gives a
		positive lower sampling bound for \(\Gamma_{\mathrm{red}}\), while
		the upper bound follows from \eqref{eq:strict-limit-Bessel}. Hence
		\(\Gamma_{\mathrm{red}}\) is sampling, completing the proof.
	\end{proof}
	
	\subsection{A compact hull of counting measures and kernel densities}
	
	We now fix the kernel-Bessel sequence \(\Lambda\) and collect all of its
	possible boundary limits into a compact space. Each state records
	two pieces of information: the limiting counting measure and the limiting
	diagonal kernel density. A particular potential realizing the latter is
	not included as part of the state.
	
	For \(a\in\mathbb B_n\), set
	\[
	\Gamma_a:=F_a^{-1}(\Lambda)\subset\Omega_a,
	\qquad
	s(a)
	:=
	\frac14
	\operatorname{dist}_{\mathrm{Eucl}}(0,\partial\Omega_a),
	\]
	and define the truncated counting measure
	\[
	\widehat\nu_a
	:=
	\nu_{\Gamma_a}\big|_{\mathbb B(0,s(a))}
	=
	\sum_{\gamma\in\Gamma_a\cap\mathbb B(0,s(a))}
	\delta_\gamma,
	\]
	regarded as a measure on \(\mathbb C^n\) by extension by zero. Thus, when
	\(a=a_j\), the measure \(\widehat\nu_{a_j}\) is precisely the truncated
	measure \(\widehat\nu_j\) introduced above.
	
	Choose a smooth function \(0\leq\zeta\leq1\), equal to one on
	\(\mathbb B(0,1)\) and supported in \(\mathbb B(0,2)\), and define
	\[
	\widetilde b_a(u)
	:=
	\begin{cases}
		\zeta\bigl(u/s(a)\bigr)b_a(u),
		&u\in\Omega_a,\\
		0,
		&u\notin\Omega_a.
	\end{cases}
	\]
	Since
	\(\overline{\mathbb B(0,2s(a))}\Subset\Omega_a\),
	the function \(\widetilde b_a\) is continuous and compactly supported on
	\(\mathbb C^n\). The measure \(\widehat\nu_a\) is finite because
	\(\overline{\mathbb B(0,s(a))}\Subset\Omega_a\) and
	\(\Gamma_a\) is locally finite in \(\Omega_a\).
	As \(|a|\to1\), the domains \(\Omega_a\) eventually contain every fixed
	compact subset of \(\mathbb C^n\), and hence \(s(a)\to\infty\). Therefore,
	for every compact \(K\subset\mathbb C^n\),
	\[
	\widehat\nu_a|_K=\nu_{\Gamma_a}|_K,
	\qquad
	\widetilde b_a|_K=b_a|_K
	\]
	whenever \(|a|\) is sufficiently close to one.
	
	Define the hull by
	\begin{equation}\label{eq:general-measure-hull}
		\mathfrak H
		:=
		\left\{
		(\nu,b):
		\begin{array}{l}
			\widehat\nu_{a_j}\to\nu
			\text{ vaguely and }
			\widetilde b_{a_j}\to b
			\text{ locally uniformly}\\[-2pt]
			\text{along some sequence }|a_j|\to1
		\end{array}
		\right\}.
	\end{equation}
	For precision, choose a countable convergence-determining family
	\[
	\{\eta_\ell\}_{\ell\geq1}
	\subset C_c(\mathbb C^n;\mathbb R)
	\]
	which also contains nonnegative cutoff functions equal to one on an
	exhaustion of \(\mathbb C^n\) by compact balls. On locally mass-bounded
	families of positive Radon measures, the metric
	\[
	d_{\mathrm v}(\nu,\nu')
	:=
	\sum_{\ell=1}^{\infty}
	2^{-\ell}
	\min\left\{
	1,
	\left|
	\int_{\mathbb C^n}\eta_\ell\,d(\nu-\nu')
	\right|
	\right\}
	\]
	metrizes vague convergence. For continuous functions, use
	\[
	d_{\mathrm c}(b,b')
	:=
	\sum_{k=1}^{\infty}
	2^{-k}
	\min\left\{
	1,
	\|b-b'\|_{C(\overline{\mathbb B(0,k)})}
	\right\}.
	\]
	We equip \(\mathfrak H\) with the metric induced by
	\(d_{\mathrm v}+d_{\mathrm c}\).
	For a state \(h=(\nu_\Gamma,b)\in\mathfrak H\), define
	\[
	d\mu_h(u):=b(u)\,dV(u).
	\]
	For \(x\in\mathbb C^n\), define
	\[
	T_xh
	:=
	\bigl(
	\nu_\Gamma(\,\cdot+x),
	b(\,\cdot+x)
	\bigr),
	\]
	where
	\[
	\nu_\Gamma(\,\cdot+x)(E)
	:=
	\nu_\Gamma(E+x)
	\]
	for every Borel set \(E\subset\mathbb C^n\).
	
	\begin{proposition}
		\label{prop:general-measure-hull}
		Assume that \(\Lambda\) is a kernel-Bessel sequence, and let
		\(\mathfrak H\) be defined by
		\eqref{eq:general-measure-hull}. Then the following assertions hold.
		\begin{enumerate}
			\item[\textup{(i)}]
			The hull \(\mathfrak H\) is nonempty and compact. Every state
			\(h=(\nu_\Gamma,b)\in\mathfrak H\) can be realized by a potential
			\(\Phi\in C^1_{\mathrm{loc}}(\mathbb C^n;\mathbb R)\) satisfying
			\(m\mathrm I_n
			\leq H_\Phi
			\leq M\mathrm I_n\)
			in the sense of currents, and
			\(b(u)=K_\Phi(u,u)e^{-2\Phi(u)}.\)
			If \(\Lambda\) is sampling, then
			\(\Gamma_{\mathrm{red}}\) is sampling for
			\(\mathcal F_\Phi^2\). If \(\Lambda\) is interpolating, then
			\(\nu_\Gamma=\nu_{\Gamma_{\mathrm{red}}},\)
			and \(\Gamma_{\mathrm{red}}\) is interpolating for
			\(\mathcal F_\Phi^2\).
			
			\item[\textup{(ii)}]
			For every \(x\in\mathbb C^n\),
			\(T_x\mathfrak H=\mathfrak H.\)
			Moreover, the map
			\[
			\mathbb C^n\times\mathfrak H
			\longrightarrow
			\mathfrak H,
			\qquad
			(x,h)\longmapsto T_xh,
			\]
			is jointly continuous.
			
			\item[\textup{(iii)}]
			There are constants \(0<c\leq C<\infty\) and
			\(C_\Lambda<\infty\), independent of the state
			\(h=(\nu_\Gamma,b)\), such that
			\(c\leq b(u)\leq C\)
			and
			\(\nu_\Gamma(\mathbb B(x,1))\leq C_\Lambda\)
			for
			\(u,x\in\mathbb C^n.\)
		\end{enumerate}
	\end{proposition}
	
	\begin{proof}
		We first prove the nonemptiness and realization assertions in
		\textup{(i)}. Choose any sequence
		\(\{a_j\}\subset\mathbb B_n\) such that \(|a_j|\to1\).
		By
		Lemma~\ref{lem:strict-tangent-bessel-multiplicity}\textup{(i)},
		the measures \(\{\widehat\nu_{a_j}\}\) have uniformly bounded mass on
		every compact subset of \(\mathbb C^n\). Hence
		Lemma~\ref{lem:strict-atomic-matching}\textup{(i)} gives a subsequence,
		still indexed by \(j\), such that
		\(\widehat\nu_{a_j}
		\rightarrow
		\nu_\Gamma\)
		vaguely, where \(\nu_\Gamma\) is a counting measure.
		
		Apply Proposition~\ref{prop:general-tangent-compactness} to this
		subsequence. After passing to a further subsequence, which preserves
		the preceding vague convergence, we obtain holomorphic polynomials
		\(q_j\) and a potential
		\(\Phi\in C^1_{\mathrm{loc}}(\mathbb C^n;\mathbb R)\) such that
		\(m\mathrm I_n
		\leq H_\Phi
		\leq M\mathrm I_n\)
		in the sense of currents and
		\(b_{a_j}\rightarrow b_\Phi\)
		locally uniformly, where
		\(b_\Phi(u):=K_\Phi(u,u)e^{-2\Phi(u)}.\)
		Since \(s(a_j)\to\infty\), the functions
		\(\widetilde b_{a_j}\) and \(b_{a_j}\) agree on every fixed compact
		set for all sufficiently large \(j\). Thus
		\(\widetilde b_{a_j}\rightarrow b_\Phi\)
		locally uniformly.
		Consequently,
		\((\nu_\Gamma,b_\Phi)\in\mathfrak H,\)
		and hence \(\mathfrak H\neq\varnothing\).
		
		Now fix an arbitrary state
		\(h=(\nu_\Gamma,b)\in\mathfrak H\). By the definition of
		\(\mathfrak H\), there is a sequence \(|a_j|\to1\) such that
		\(\widehat\nu_{a_j}\rightarrow\nu_\Gamma\)
		vaguely,
		\(\widetilde b_{a_j}\rightarrow b\)
		locally uniformly.
		Apply Proposition~\ref{prop:general-tangent-compactness} and pass to
		a further subsequence. It gives a potential
		\(\Phi\in C^1_{\mathrm{loc}}(\mathbb C^n;\mathbb R)\) satisfying
		\(m\mathrm I_n
		\leq H_\Phi
		\leq M\mathrm I_n\)
		in currents and
		\(b_{a_j}(u)
		\rightarrow
		K_\Phi(u,u)e^{-2\Phi(u)}\)
		locally uniformly. Since
		\(\widetilde b_{a_j}=b_{a_j}\) on every fixed compact set for all
		large \(j\), uniqueness of the locally uniform limit gives
		\(b(u)=K_\Phi(u,u)e^{-2\Phi(u)}.\)
		
		If \(\Lambda\) is sampling or interpolating, the vague convergence
		of \(\widehat\nu_{a_j}\) and the convergence of the rescaled kernels
		hold along this same subsequence. Proposition
		\ref{prop:general-tangent-permanence} therefore shows that
		\(\Gamma_{\mathrm{red}}\) is sampling in the sampling case. In the
		interpolation case, it gives
		\(\nu_\Gamma=\nu_{\Gamma_{\mathrm{red}}},\)
		and shows that \(\Gamma_{\mathrm{red}}\) is interpolating.
		
		It remains to prove the compactness assertion in \textup{(i)}. Let
		\[
		h_k=(\nu_k,b_k)\in\mathfrak H,
		\qquad k\geq1.
		\]
		For each \(k\), choose a sequence of boundary centers realizing
		\(h_k\). From that sequence choose one center \(a_k\) sufficiently
		close to the boundary that
		\[
		|a_k|>1-\frac1k,
		\]
		\[
		\left|
		\int\eta_\ell\,d\widehat\nu_{a_k}
		-
		\int\eta_\ell\,d\nu_k
		\right|
		<
		\frac1k,
		\qquad
		1\leq\ell\leq k,
		\]
		and
		\[
		\|\widetilde b_{a_k}-b_k\|_
		{C(\overline{\mathbb B(0,k)})}
		<
		\frac1k.
		\]
		The definitions of \(d_{\mathrm v}\) and \(d_{\mathrm c}\) then give
		\begin{equation}\label{eq:general-hull-diagonal-approximation}
			d_{\mathrm v}(\widehat\nu_{a_k},\nu_k)
			+
			d_{\mathrm c}(\widetilde b_{a_k},b_k)
			\longrightarrow0.
		\end{equation}
		Since \(|a_k|\to1\), the nonemptiness argument applied to
		\(\{a_k\}\) gives a subsequence, still indexed by \(k\), such that
		\((\widehat\nu_{a_k},\widetilde b_{a_k})
		\rightarrow
		(\nu_*,b_*)\)
		in the product metric, where
		\((\nu_*,b_*)\in\mathfrak H\). By
		\eqref{eq:general-hull-diagonal-approximation}, the corresponding
		subsequence of \(\{h_k\}\) converges to the same state
		\((\nu_*,b_*)\). Thus \(\mathfrak H\) is sequentially compact.
		Because \(\mathfrak H\) is metrizable by
		\(d_{\mathrm v}+d_{\mathrm c}\), it is compact. This completes the
		proof of \textup{(i)}.
		
		We next prove the translation invariance in \textup{(ii)}. Fix
		\(h=(\nu_\Gamma,b)\in\mathfrak H\), and choose a realizing sequence
		\(\{a_j\}\):
		\(\widehat\nu_{a_j}\rightarrow\nu_\Gamma\)
		vaguely,
		\(\widetilde b_{a_j}\rightarrow b\)
		locally uniformly.
		Fix \(x\in\mathbb C^n\). Since the domains \(\Omega_{a_j}\)
		eventually contain every compact set, \(x\in\Omega_{a_j}\) for all
		sufficiently large \(j\). Set
		\[
		c_j:=F_{a_j}(x),
		\qquad
		C_j:=\mathcal L_{a_j}^{-1}\mathcal L_{c_j}.
		\]
		By Lemma~\ref{lem:strict-chart-consequences}\textup{(iii)},
		\[
		|c_j|\longrightarrow1,
		\qquad
		C_j\longrightarrow\mathrm I_n,
		\qquad
		F_{c_j}(v)=F_{a_j}(x+C_jv),
		\]
		and
		\[
		\frac{J_{c_j}}{J_{a_j}}
		=
		|\det_{\mathbb C}C_j|^2
		\longrightarrow1.
		\]
		Direct substitution into the definition of \(b_a\) gives
		\begin{equation}\label{eq:general-kernel-density-recentering}
			b_{c_j}(v)
			=
			|\det_{\mathbb C}C_j|^2
			b_{a_j}(x+C_jv).
		\end{equation}
		On every fixed compact set of \(v\)'s, the points \(x+C_jv\) remain
		in a common compact set and converge uniformly to \(x+v\). Therefore
		\eqref{eq:general-kernel-density-recentering} gives
		\(b_{c_j}(v)\rightarrow b(x+v)\)
		locally uniformly. Since \(s(c_j)\to\infty\), this is equivalent to
		\begin{equation}\label{eq:general-translated-density-convergence}
			\widetilde b_{c_j}
			\longrightarrow
			b(\,\cdot+x)
			\quad\text{locally uniformly}.
		\end{equation}
		Let \(\eta\in C_c(\mathbb C^n)\). Since
		\(s(a_j),s(c_j)\to\infty\), both truncations contain all points
		relevant to the support of \(\eta\) for sufficiently large \(j\).
		The identity
		\(F_{c_j}(v)=F_{a_j}(x+C_jv)\) then gives
		\begin{equation*}
			\int_{\mathbb C^n}\eta(v)\,d\widehat\nu_{c_j}(v)
			=
			\int_{\mathbb C^n}
			\eta\bigl(C_j^{-1}(u-x)\bigr)
			\,d\widehat\nu_{a_j}(u).
		\end{equation*}
		The functions
		\(u\mapsto
		\eta\bigl(C_j^{-1}(u-x)\bigr)\)
		have supports in one fixed compact set and converge uniformly there
		to \(u\mapsto\eta(u-x)\). The uniform local mass bounds for
		\(\widehat\nu_{a_j}\) therefore imply
		\[
		\int
		\left[
		\eta\bigl(C_j^{-1}(u-x)\bigr)-\eta(u-x)
		\right]
		d\widehat\nu_{a_j}(u)
		\longrightarrow0.
		\]
		Using the vague convergence
		\(\widehat\nu_{a_j}\to\nu_\Gamma\), we conclude that
		\[
		\int\eta\,d\widehat\nu_{c_j}
		\longrightarrow
		\int_{\mathbb C^n}\eta(u-x)\,d\nu_\Gamma(u)
		=
		\int_{\mathbb C^n}
		\eta(v)\,d\bigl(\nu_\Gamma(\,\cdot+x)\bigr)(v).
		\]
		Hence
		\begin{equation}\label{eq:general-translated-counting-convergence}
			\widehat\nu_{c_j}
			\longrightarrow
			\nu_\Gamma(\,\cdot+x)
			\quad\text{vaguely}.
		\end{equation}
		Equations
		\eqref{eq:general-translated-density-convergence} and
		\eqref{eq:general-translated-counting-convergence} show that
		\[
		T_xh
		=
		\bigl(
		\nu_\Gamma(\,\cdot+x),
		b(\,\cdot+x)
		\bigr)
		\in\mathfrak H.
		\]
		Thus \(T_x\mathfrak H\subset\mathfrak H\). Applying this inclusion to
		\(-x\) gives the reverse inclusion, and hence
		\(T_x\mathfrak H=\mathfrak H.\)
		
		We now prove the joint continuity in \textup{(ii)}. Suppose that
		\[
		h_j=(\nu_j,b_j)\longrightarrow(\nu,b)=h
		\quad\text{in }\mathfrak H,
		\qquad
		x_j\longrightarrow x
		\quad\text{in }\mathbb C^n.
		\]
		Let \(\eta\in C_c(\mathbb C^n)\). Then
		\[
		\int\eta\,d\bigl(\nu_j(\,\cdot+x_j)\bigr)
		=
		\int\eta(u-x_j)\,d\nu_j(u).
		\]
		For all sufficiently large \(j\), the functions
		\(u\mapsto\eta(u-x_j)\) are supported in one fixed compact set \(K\).
		The vague convergence \(\nu_j\to\nu\), together with the compact-set
		Portmanteau inequality, gives
		\(\sup_j\nu_j(K)<\infty.\)
		Consequently,
		\begin{align*}
			&
			\left|
			\int\eta(u-x_j)\,d\nu_j(u)
			-
			\int\eta(u-x)\,d\nu(u)
			\right|
			\\
			&\leq
			\sup_{u\in K}
			|\eta(u-x_j)-\eta(u-x)|\,\nu_j(K)
			+
			\left|
			\int\eta(u-x)\,d(\nu_j-\nu)(u)
			\right|\longrightarrow0.
		\end{align*}
		Thus
		\(\nu_j(\,\cdot+x_j)
		\rightarrow
		\nu(\,\cdot+x)\)
		vaguely.
		Let \(E\subset\mathbb C^n\) be compact. For all sufficiently large
		\(j\), the sets \(E+x_j\) are contained in one fixed compact set
		\(E'\). Hence
		\begin{align*}
			\sup_{u\in E}|b_j(u+x_j)-b(u+x)|
			\leq
			\sup_{w\in E'}|b_j(w)-b(w)|
			+
			\sup_{u\in E}|b(u+x_j)-b(u+x)|.
		\end{align*}
		The first term tends to zero by local uniform convergence, and the
		second tends to zero by uniform continuity of \(b\) on \(E'\).
		Therefore
		\(b_j(\,\cdot+x_j)
		\rightarrow
		b(\,\cdot+x)\)
		locally uniformly. This proves the joint continuity in
		\textup{(ii)}.
		
		It remains to prove \textup{(iii)}. Let
		\(h=(\nu_\Gamma,b)\in\mathfrak H\), and choose a realizing potential
		\(\Phi\) from \textup{(i)}. By
		\eqref{eq:general-fock-diagonal},
		\[
		c
		\leq
		K_\Phi(u,u)e^{-2\Phi(u)}
		=
		b(u)
		\leq
		C,
		\qquad
		u\in\mathbb C^n,
		\]
		where \(c\) and \(C\) depend only on \(m,M,n\), and hence are
		independent of \(h\).
		Since \(h\) is realized by a boundary sequence,
		Lemma~\ref{lem:strict-tangent-bessel-multiplicity}\textup{(ii)}
		gives
		\[
		\nu_\Gamma(\mathbb B(x,1))
		\leq
		C_\Lambda,
		\qquad
		x\in\mathbb C^n,
		\]
		where \(C_\Lambda\) is independent of the state and of the chosen
		realizing sequence. This completes the proof.
	\end{proof}
	
	\begin{lemma}
		\label{lem:strict-hull-shell-bounds}
		There are constants
		\(c,C,C_\Lambda>0\), independent of
		\(h=(\nu_\Gamma,b)\in\mathfrak H\) and
		\(x\in\mathbb C^n\), such that
		\begin{equation*}
			\begin{aligned}
				cV_R
				\leq
				\mu_h(\mathbb B(x,R))
				&\leq
				CV_R,
				&&R>0,\\
				\nu_\Gamma(\mathbb B(x,R))
				&\leq
				C_\Lambda(R+1)^{2n},
				&&R>0.
			\end{aligned}
		\end{equation*}
		Moreover, for every fixed \(t>0\), there is a constant
		\(C_{\Lambda,t}<\infty\), independent of \(h,x\), and \(R\), such
		that
		\begin{equation}\label{eq:general-hull-shell}
			(\nu_\Gamma+\mu_h)
			\bigl(
			\overline{\mathbb B(x,R+t)}
			\setminus
			\mathbb B(x,R-t)
			\bigr)
			\leq
			C_{\Lambda,t}(R+1)^{2n-1},
			\qquad R>t+1.
		\end{equation}
	\end{lemma}
	
	\begin{proof}
		By Proposition~\ref{prop:general-measure-hull}, there are constants
		\(c,C,N_\Lambda>0\), independent of the state
		\(h=(\nu_\Gamma,b)\), such that
		\[
		c\leq b(u)\leq C,
		\qquad
		\nu_\Gamma(\mathbb B(y,1))\leq N_\Lambda,
		\qquad
		u,y\in\mathbb C^n.
		\]
		Since \(d\mu_h=b\,dV\), integration over
		\(\mathbb B(x,R)\) immediately gives
		\[
		cV_R
		\leq
		\mu_h(\mathbb B(x,R))
		\leq
		CV_R.
		\]
		
		We next estimate the counting measure. Fix a partition of
		\(\mathbb R^{2n}=\mathbb C^n\) into half-open cubes of equal side
		length, chosen so that every cube has diameter strictly less than one.
		Denote their common volume by \(v_0>0\). For each such cube \(Q\),
		choose \(y_Q\in Q\). Then
		\(Q\subset\mathbb B(y_Q,1),\)
		and hence
		\begin{equation}\label{eq:general-hull-cube-count}
			\nu_\Gamma(Q)
			\leq
			\nu_\Gamma(\mathbb B(y_Q,1))
			\leq
			N_\Lambda.
		\end{equation}
		Every grid cube meeting \(\mathbb B(x,R)\) is contained in
		\(\mathbb B(x,R+1)\). Since the cubes are pairwise disjoint and have
		volume \(v_0\), the number of such cubes is at most
		\[
		v_0^{-1}V_{R+1}
		\leq
		C_{n}(R+1)^{2n}.
		\]
		Summing \eqref{eq:general-hull-cube-count} over these cubes gives
		\[
		\nu_\Gamma(\mathbb B(x,R))
		\leq
		C_{n}N_\Lambda(R+1)^{2n}.
		\]
		
		It remains to estimate the shell. Fix \(t>0\), and write
		\[
		S(x;R,t)
		:=
		\overline{\mathbb B(x,R+t)}
		\setminus
		\mathbb B(x,R-t),
		\qquad R>t+1.
		\]
		Every grid cube meeting \(S(x;R,t)\) is contained in
		\[
		\overline{\mathbb B(x,R+t+1)}
		\setminus
		\mathbb B(x,R-t-1).
		\]
		The volume of this enlarged shell is
		\[
		V_{R+t+1}-V_{R-t-1}
		=
		V_1\bigl(
		(R+t+1)^{2n}-(R-t-1)^{2n}
		\bigr).
		\]
		By the mean value theorem,
		\[
		(R+t+1)^{2n}-(R-t-1)^{2n}
		\leq
		C_{n,t}(R+1)^{{2n}-1}.
		\]
		Because the grid cubes have pairwise disjoint interiors and fixed
		volume \(v_0\), the number of cubes meeting \(S(x;R,t)\) is therefore
		at most
		\(C_{n,t}'(R+1)^{2n-1}.\)
		Using \eqref{eq:general-hull-cube-count} and summing over these cubes,
		we obtain
		\begin{equation}\label{eq:general-hull-counting-shell}
			\nu_\Gamma(S(x;R,t))
			\leq
			C_{\Lambda,t}'(R+1)^{2n-1}.
		\end{equation}
		The use of half-open cubes ensures that every atom is assigned to
		exactly one cube; in particular, atoms on either boundary sphere are
		included in this estimate.
		
		Finally, the upper bound \(b\leq C\) gives
		\begin{align*}
			\mu_h(S(x;R,t))
			\leq
			C\lvert S(x;R,t)\rvert
			=
			C\bigl(V_{R+t}-V_{R-t}\bigr)
			\leq
			C_t(R+1)^{2n-1},
		\end{align*}
		where the last inequality follows again from the mean value theorem.
		Adding this estimate to
		\eqref{eq:general-hull-counting-shell} and enlarging the constant
		proves \eqref{eq:general-hull-shell}.
	\end{proof}
	\subsection{Identification of boundary densities}
	
	For \(h=(\nu_\Gamma,b)\in\mathfrak H\), recall that \(d\mu_h(u):=b(u)\,dV(u)\) and define
	\begin{gather*}
		q_R(h)
		:=
		\frac{\nu_\Gamma(\mathbb B(0,R))}
		{\mu_h(\mathbb B(0,R))},\\
		d_{\mathfrak H}^-
		:=
		\liminf_{R\to\infty}
		\inf_{h\in\mathfrak H}q_R(h),
		\qquad
		d_{\mathfrak H}^+
		:=
		\limsup_{R\to\infty}
		\sup_{h\in\mathfrak H}q_R(h).
	\end{gather*}
	The lower and upper densities of an individual state
	\(h=(\nu_\Gamma,b)\) are
	\begin{align*}
		D_h^-
		&:=
		\liminf_{R\to\infty}
		\inf_{x\in\mathbb C^n}
		\frac{\nu_\Gamma(\mathbb B(x,R))}
		{\mu_h(\mathbb B(x,R))},\\
		D_h^+
		&:=
		\limsup_{R\to\infty}
		\sup_{x\in\mathbb C^n}
		\frac{\nu_\Gamma(\mathbb B(x,R))}
		{\mu_h(\mathbb B(x,R))}.
	\end{align*}
	All counting measures in these definitions count multiplicities. By
	Lemma \ref{lem:strict-hull-shell-bounds}, all the preceding quantities are finite
	and nonnegative.
	
	For each fixed \(R>0\), the function \(q_R\) is a bounded Borel function
	on \(\mathfrak H\). Indeed, the map
	\[
	h=(\nu_\Gamma,b)
	\longmapsto
	\nu_\Gamma(\mathbb B(0,R))
	\]
	is lower semicontinuous for vague convergence, while
	\[
	h=(\nu_\Gamma,b)
	\longmapsto
	\mu_h(\mathbb B(0,R))
	=
	\int_{\mathbb B(0,R)}b\,dV
	\]
	is positive and continuous for the locally uniform topology on \(b\).
	The quotient need not be continuous because atoms of \(\nu_\Gamma\)
	may lie on \(\partial\mathbb B(0,R)\).
	
	If \(\Phi\) is a potential realizing \(h\), then
	\[
	d\mu_h(u)
	=
	K_\Phi(u,u)e^{-2\Phi(u)}\,dV(u)
	=
	d\lambda_\Phi(u).
	\]
	We therefore write
	\(D_\Phi^\pm(\Gamma):=D_h^\pm.\)
	When \(\Gamma\) is an ordinary point set, these are the generalized Fock
	densities used in \cite{MR4019089}.
	
	\begin{lemma}
		\label{lem:general-density-identification}
		One has
		\(D_{\psi,\partial}^-(\Lambda)
		=
		d_{\mathfrak H}^-\)
		and
		\(D_{\psi,\partial}^+(\Lambda)
		=
		d_{\mathfrak H}^+.\)
	\end{lemma}
	
	\begin{proof}
		For \(R>3\), put
		\[
		\rho_R(a)
		:=
		\frac{\#(\Lambda\cap B(a,R))}
		{\lambda_\psi(B(a,R))}.
		\]
		We first compare \(\rho_R\) along a realizing sequence with the
		corresponding ratio on the hull.
		Fix \(h=(\nu_\Gamma,b)\in\mathfrak H\), and let
		\(\{a_j\}\subset\mathbb B_n\) be a sequence realizing \(h\). Thus
		\(\widehat\nu_{a_j}
		\rightarrow
		\nu_\Gamma\)
		vaguely,
		\(\widetilde b_{a_j}
		\rightarrow b\)
		locally uniformly.
		Set
		\(W_j
		:=
		F_{a_j}^{-1}(B(a_j,R)).\)
		For every fixed \(\varepsilon\in(0,1)\),
		Lemma~\ref{lem:strict-chart-consequences}\textup{(i)} gives
		\begin{equation}\label{eq:strict-fixed-radius-window}
			\mathbb B(0,R-\varepsilon)
			\subset
			W_j
			\subset
			\mathbb B(0,R+\varepsilon)
		\end{equation}
		for all sufficiently large \(j\).
		Since \(s(a_j)\to\infty\), the truncations defining
		\(\widehat\nu_{a_j}\) and \(\widetilde b_{a_j}\) do not affect
		\(\mathbb B(0,R+\varepsilon)\) for large \(j\). In particular,
		\(\widetilde b_{a_j}=b_{a_j}\)
		on 
		\(\mathbb B(0,R+\varepsilon).\)
		By \eqref{eq:general-measure-rescaling},
		\[
		\lambda_\psi(B(a_j,R))
		=
		\int_{W_j}b_{a_j}(u)\,dV(u).
		\]
		The inclusions \eqref{eq:strict-fixed-radius-window} therefore imply
		\[
		\int_{\mathbb B(0,R-\varepsilon)}
		b_{a_j}\,dV
		\leq
		\lambda_\psi(B(a_j,R))
		\leq
		\int_{\mathbb B(0,R+\varepsilon)}
		b_{a_j}\,dV.
		\]
		Passing to the limit as \(j\to\infty\), we obtain
		\begin{align*}
			\mu_h(\mathbb B(0,R-\varepsilon))
			&\leq
			\liminf_{j\to\infty}
			\lambda_\psi(B(a_j,R))
			\\
			&\leq
			\limsup_{j\to\infty}
			\lambda_\psi(B(a_j,R))
			\\
			&\leq
			\mu_h(\mathbb B(0,R+\varepsilon)).
		\end{align*}
		Because \(d\mu_h=b\,dV\), Euclidean spheres have zero
		\(\mu_h\)-measure. Letting \(\varepsilon\downarrow0\) gives
		\begin{equation}\label{eq:strict-fixed-radius-mass}
			\lambda_\psi(B(a_j,R))
			\longrightarrow
			\mu_h(\mathbb B(0,R)).
		\end{equation}
		Moreover, Lemma~\ref{lem:strict-hull-shell-bounds} gives
		\begin{equation}\label{eq:strict-fixed-radius-mass-lower}
			\mu_h(\mathbb B(0,R))
			\geq
			cV_R.
		\end{equation}
		
		We next compare the numerators. Taking
		\(\varepsilon=1/2\) in
		\eqref{eq:strict-fixed-radius-window}, we obtain, in particular,
		\[
		\mathbb B(0,R-1)
		\subset
		W_j
		\subset
		\mathbb B(0,R+1)
		\]
		for all sufficiently large \(j\). The truncation in
		\(\widehat\nu_{a_j}\) has no effect on these fixed balls, and hence
		\[
		\#(\Lambda\cap B(a_j,R))
		=
		\widehat\nu_{a_j}(W_j)
		\]
		for all sufficiently large \(j\). Consequently,
		\[
		\widehat\nu_{a_j}(\mathbb B(0,R-1))
		\leq
		\#(\Lambda\cap B(a_j,R))
		\leq
		\widehat\nu_{a_j}
		(\overline{\mathbb B(0,R+1)}).
		\]
		The open- and compact-set inequalities in the Portmanteau theorem
		now give
		\begin{align*}
			\nu_\Gamma(\mathbb B(0,R-1))
			&\leq
			\liminf_{j\to\infty}
			\#(\Lambda\cap B(a_j,R))
			\\
			&\leq
			\limsup_{j\to\infty}
			\#(\Lambda\cap B(a_j,R))
			\\
			&\leq
			\nu_\Gamma(\overline{\mathbb B(0,R+1)}).
		\end{align*}
		Put
		\(N_R(h)
		:=
		\nu_\Gamma(\mathbb B(0,R)).\)
		Both differences
		\[
		N_R(h)
		-
		\nu_\Gamma(\mathbb B(0,R-1))
		\]
		and
		\[
		\nu_\Gamma(\overline{\mathbb B(0,R+1)})
		-
		N_R(h)
		\]
		are bounded above by
		\[
		\nu_\Gamma
		\bigl(
		\overline{\mathbb B(0,R+1)}
		\setminus
		\mathbb B(0,R-1)
		\bigr).
		\]
		Applying Lemma~\ref{lem:strict-hull-shell-bounds} with \(t=1\)
		therefore yields
		\begin{equation}\label{eq:strict-fixed-radius-count-error}
			\limsup_{j\to\infty}
			\left|
			\#(\Lambda\cap B(a_j,R))-N_R(h)
			\right|
			\leq
			C_{\Lambda,1}(R+1)^{2n-1}.
		\end{equation}
		For clarity, write
		\[
		L_j
		:=
		\lambda_\psi(B(a_j,R)),
		\qquad
		L
		:=
		\mu_h(\mathbb B(0,R)).
		\]
		Then \(L_j\to L\) by
		\eqref{eq:strict-fixed-radius-mass}, and
		\(L\geq cV_R>0\) by
		\eqref{eq:strict-fixed-radius-mass-lower}. Therefore
		\[
		\limsup_{j\to\infty}
		\left|
		\frac{\#(\Lambda\cap B(a_j,R))}{L_j}
		-
		\frac{N_R(h)}{L}
		\right|
		\leq
		\frac{
			\displaystyle
			\limsup_{j\to\infty}
			\left|
			\#(\Lambda\cap B(a_j,R))-N_R(h)
			\right|
		}{L}.
		\]
		Combining this with
		\eqref{eq:strict-fixed-radius-count-error} and
		\(V_R=V_1R^{2n}\), we obtain
		\begin{equation}\label{eq:strict-realizing-ratio-error}
			\limsup_{j\to\infty}
			\left|
			\rho_R(a_j)-q_R(h)
			\right|
			\leq
			\frac{
				C_{\Lambda,1}(R+1)^{2n-1}
			}{
				cV_R
			}
			\leq
			\frac{C_*}{R},
			\qquad R>3.
		\end{equation}
		Here \(C_*\) is independent of \(h\), of the realizing sequence, and
		of \(R\).
		Define
		\[
		\ell_R
		:=
		\liminf_{|a|\to1^-}\rho_R(a),
		\qquad
		u_R
		:=
		\limsup_{|a|\to1^-}\rho_R(a).
		\]
		The local counting bound and the uniform lower estimate for
		\(\lambda_\psi(B(a,R))\) show that \(\ell_R\) and \(u_R\) are finite.
		Choose a sequence \(\{a_j\}\subset\mathbb B_n\) such that
		\(|a_j|\rightarrow1,
		\rho_R(a_j)\rightarrow\ell_R.\)
		By Lemmas
		\ref{lem:strict-tangent-bessel-multiplicity} and
		\ref{lem:strict-atomic-matching}, followed by
		Proposition~\ref{prop:general-tangent-compactness}, we may pass to a
		subsequence such that
		\((\widehat\nu_{a_j},\widetilde b_{a_j})
		\rightarrow
		h\)
		for some \(h\in\mathfrak H\), where the convergence is vague in the
		first component and locally uniform in the second. Applying
		\eqref{eq:strict-realizing-ratio-error} along this subsequence gives
		\[
		\ell_R
		\geq
		q_R(h)-\frac{C_*}{R}
		\geq
		\inf_{h'\in\mathfrak H}q_R(h')
		-
		\frac{C_*}{R}.
		\]
		
		Conversely, let \(h\in\mathfrak H\) be arbitrary and choose a
		realizing sequence \(\{a_j\}\). By the definition of the boundary
		lower limit,
		\(\ell_R
		\leq
		\liminf_{j\to\infty}\rho_R(a_j).\)
		Equation~\eqref{eq:strict-realizing-ratio-error} implies
		\[
		\liminf_{j\to\infty}\rho_R(a_j)
		\leq
		q_R(h)+\frac{C_*}{R},
		\]
		and hence
		\(\ell_R
		\leq
		q_R(h)+C_*/R.\)
		Taking the infimum over \(h\in\mathfrak H\), we obtain
		\begin{equation}\label{eq:strict-fixed-radius-lower-comparison}
			\left|
			\ell_R
			-
			\inf_{h\in\mathfrak H}q_R(h)
			\right|
			\leq
			\frac{C_*}{R}.
		\end{equation}
		The upper boundary limit is treated similarly. Choose
		\(\{a_j\}\subset\mathbb B_n\) such that
		\(|a_j|\rightarrow1,
		\rho_R(a_j)\rightarrow u_R,\)
		and extract a subsequence satisfying
		\((\widehat\nu_{a_j},\widetilde b_{a_j})
		\rightarrow h\)
		for some \(h\in\mathfrak H\). Equation
		\eqref{eq:strict-realizing-ratio-error} gives
		\[
		u_R
		\leq
		q_R(h)+\frac{C_*}{R}
		\leq
		\sup_{h'\in\mathfrak H}q_R(h')
		+
		\frac{C_*}{R}.
		\]
		On the other hand, if \(h\in\mathfrak H\) is arbitrary and
		\(\{a_j\}\) is a realizing sequence, then
		\[
		u_R
		\geq
		\limsup_{j\to\infty}\rho_R(a_j)
		\geq
		q_R(h)-\frac{C_*}{R}.
		\]
		Taking the supremum over \(h\in\mathfrak H\), we obtain
		\begin{equation}\label{eq:strict-fixed-radius-upper-comparison}
			\left|
			u_R
			-
			\sup_{h\in\mathfrak H}q_R(h)
			\right|
			\leq
			\frac{C_*}{R}.
		\end{equation}
		
		Finally, by the definitions of the boundary densities,
		\[
		D_{\psi,\partial}^-(\Lambda)
		=
		\liminf_{R\to\infty}\ell_R,
		\qquad
		D_{\psi,\partial}^+(\Lambda)
		=
		\limsup_{R\to\infty}u_R.
		\]
		Since \(C_*/R\to0\), equations
		\eqref{eq:strict-fixed-radius-lower-comparison} and
		\eqref{eq:strict-fixed-radius-upper-comparison} yield
		\[
		D_{\psi,\partial}^-(\Lambda)
		=
		\liminf_{R\to\infty}
		\inf_{h\in\mathfrak H}q_R(h)
		=
		d_{\mathfrak H}^-,
		\]
		and
		\[
		D_{\psi,\partial}^+(\Lambda)
		=
		\limsup_{R\to\infty}
		\sup_{h\in\mathfrak H}q_R(h)
		=
		d_{\mathfrak H}^+.
		\]
		Thus, for every fixed \(R\), the boundary limit is taken before the
		limit \(R\to\infty\); no interchange of these two limiting
		operations is used.
	\end{proof}
	
	Identification of the boundary densities does not by itself produce a
	single state attaining the corresponding extremal density. This point is
	essential for obtaining a strict inequality: even if every member of a
	family is strictly larger than one, the infimum of the family may still
	equal one.
	
	\begin{lemma}
		\label{lem:general-critical-extraction}
		There exist states \(h_-,h_+\in\mathfrak H\) such that
		\(D_{h_-}^-
		=
		d_{\mathfrak H}^-\)
		and
		\(D_{h_+}^+
		=
		d_{\mathfrak H}^+.\)
	\end{lemma}
	
	\begin{proof}
		We first treat the lower density.
		By the definition of \(d_{\mathfrak H}^-\), we may choose radii
		\(R_j\to\infty\), with \(R_j>3\), such that
		\(\inf_{h\in\mathfrak H}q_{R_j}(h)
		\rightarrow
		d_{\mathfrak H}^-.\)
		For each \(j\), choose \(h_j^-\in\mathfrak H\) satisfying
		\[
		q_{R_j}(h_j^-)
		\leq
		\inf_{h\in\mathfrak H}q_{R_j}(h)
		+
		\frac1j.
		\]
		Then
		\(q_{R_j}(h_j^-)\rightarrow d_{\mathfrak H}^-.\)
		This choice uses only the definition of the infimum; neither
		attainment nor continuity of \(q_{R_j}\) is required.
		Define a probability measure \(\mathbb P_j^-\) on
		\(\mathfrak H\) by requiring that
		\begin{equation}\label{eq:general-lower-orbit-average}
			\int_{\mathfrak H}F(h)\,d\mathbb P_j^-(h)
			:=
			\frac1{V_{R_j}}
			\int_{\mathbb B(0,R_j)}
			F(T_xh_j^-)\,dV(x),
			\qquad
			F\in C(\mathfrak H).
		\end{equation}
		Equivalently,
		\[
		\mathbb P_j^-
		=
		\frac1{V_{R_j}}
		\int_{\mathbb B(0,R_j)}
		\delta_{T_xh_j^-}\,dV(x).
		\]
		The joint continuity of the translation action ensures that the map
		\(x\mapsto T_xh_j^-\) is continuous. Since \(\mathfrak H\) is a
		compact metric space, the space of probability measures on
		\(\mathfrak H\) is weakly compact. After passing to a subsequence,
		we may therefore assume that
		\(\mathbb P_j^-
		\rightarrow
		\mathbb P_-\)
		weakly for some probability measure \(\mathbb P_-\) on
		\(\mathfrak H\).
		
		We claim that \(\mathbb P_-\) is translation invariant. Indeed, let
		\(F\in C(\mathfrak H)\) and fix \(y\in\mathbb C^n\). Since
		\(T_yT_x=T_{x+y}\), one has
		\begin{align*}
			\left|
			\int_{\mathfrak H}F\circ T_y\,d\mathbb P_j^-
			-
			\int_{\mathfrak H}F\,d\mathbb P_j^-
			\right|
			\leq
			\|F\|_\infty
			\frac{
				\left|
				(\mathbb B(0,R_j)+y)
				\mathbin{\triangle}
				\mathbb B(0,R_j)
				\right|
			}{V_{R_j}}
			=
			O_y(R_j^{-1}).
		\end{align*}
		The symmetric difference is contained in a Euclidean shell whose
		width depends only on \(|y|\), and its volume is
		\(O_y(R_j^{2n-1})\). Letting \(j\to\infty\), and using the continuity
		of \(T_y\), gives
		\[
		\int_{\mathfrak H}F\circ T_y\,d\mathbb P_-
		=
		\int_{\mathfrak H}F\,d\mathbb P_-.
		\]
		Thus \(\mathbb P_-\) is invariant under every translation \(T_y\).
		
		We next introduce two continuous local observables. Choose
		\(\chi\in C_c^\infty(\mathbb B(0,1))\) such that
		\[
		\chi\geq0,
		\qquad
		\int_{\mathbb C^n}\chi\,dV=1,
		\]
		and, for \(h=(\nu_\Gamma,b)\in\mathfrak H\), define
		\[
		\mathcal N(h)
		:=
		\int_{\mathbb C^n}\chi\,d\nu_\Gamma,
		\qquad
		\mathcal M(h)
		:=
		\int_{\mathbb C^n}\chi(u)b(u)\,dV(u).
		\]
		The vague topology in the first component and the locally uniform
		topology in the second show that \(\mathcal N\) and \(\mathcal M\)
		are continuous on \(\mathfrak H\). The uniform local counting and
		kernel-density estimates show that they are bounded. Moreover,
		\[
		c
		\leq
		\mathcal M(h)
		\leq
		C,
		\qquad
		h\in\mathfrak H.
		\]
		For \(R>1\), define
		\[
		w_R(u)
		:=
		\int_{\mathbb B(0,R)}
		\chi(u-x)\,dV(x).
		\]
		Then \(0\leq w_R\leq1\), and
		\[
		w_R=1
		\quad\text{on }\mathbb B(0,R-1),
		\qquad
		w_R=0
		\quad\text{outside }\mathbb B(0,R+1).
		\]
		Fubini's theorem and the definition of \(T_x\) give
		\begin{align*}
			\int_{\mathbb B(0,R)}
			\mathcal N(T_xh)\,dV(x)
			&=
			\int_{\mathbb C^n}w_R\,d\nu_\Gamma,\\
			\int_{\mathbb B(0,R)}
			\mathcal M(T_xh)\,dV(x)
			&=
			\int_{\mathbb C^n}w_R\,d\mu_h.
		\end{align*}
		The function
		\(w_R-\mathbf1_{\mathbb B(0,R)}\)
		is supported in
		\(\overline{\mathbb B(0,R+1)}
		\setminus
		\mathbb B(0,R-1)\)
		and has absolute value at most one. For \(R>2\), 
		Lemma~\ref{lem:strict-hull-shell-bounds} gives, uniformly for
		\(h=(\nu_\Gamma,b)\in\mathfrak H\),
		\begin{align}
			\frac1{V_R}
			\int_{\mathbb B(0,R)}
			\mathcal N(T_xh)\,dV(x)
			&=
			\frac{\nu_\Gamma(\mathbb B(0,R))}{V_R}
			+
			O(R^{-1}),
			\label{eq:general-average-count}\\
			\frac1{V_R}
			\int_{\mathbb B(0,R)}
			\mathcal M(T_xh)\,dV(x)
			&=
			\frac{\mu_h(\mathbb B(0,R))}{V_R}
			+
			O(R^{-1}).
			\label{eq:general-average-measure}
		\end{align}
		Write \(h_j^-=(\nu_j^-,b_j^-)\). Applying
		\eqref{eq:general-average-count} and
		\eqref{eq:general-average-measure} to \((h_j^-,R_j)\), we obtain
		\begin{align*}
			\int_{\mathfrak H}
			(\mathcal N-d_{\mathfrak H}^-\mathcal M)\,d\mathbb P_j^-
			&=
			\frac{
				\nu_j^-(\mathbb B(0,R_j))
				-
				d_{\mathfrak H}^-\mu_{h_j^-}(\mathbb B(0,R_j))
			}{
				V_{R_j}
			}
			+
			O(R_j^{-1})\\
			&=
			\bigl(q_{R_j}(h_j^-)-d_{\mathfrak H}^-\bigr)
			\frac{
				\mu_{h_j^-}(\mathbb B(0,R_j))
			}{
				V_{R_j}
			}
			+
			O(R_j^{-1}).
		\end{align*}
		By Lemma~\ref{lem:strict-hull-shell-bounds},
		\[
		c
		\leq
		\frac{
			\mu_{h_j^-}(\mathbb B(0,R_j))
		}{
			V_{R_j}
		}
		\leq
		C.
		\]
		Since \(q_{R_j}(h_j^-)\to d_{\mathfrak H}^-\), it follows that
		\[
		\int_{\mathfrak H}
		(\mathcal N-d_{\mathfrak H}^-\mathcal M)\,d\mathbb P_j^-
		\longrightarrow0.
		\]
		The function \(\mathcal N-d_{\mathfrak H}^-\mathcal M\) is continuous, so the weak
		convergence of \(\mathbb P_j^-\) gives
		\begin{equation}\label{eq:general-balanced-lower-intensity}
			\int_{\mathfrak H}
			(\mathcal N-d_{\mathfrak H}^-\mathcal M)\,d\mathbb P_-
			=
			0.
		\end{equation}
		
		We now extract a state attaining the lower extremum. For integers
		\(k\geq3\), define
		\[
		Z_k^-(h)
		:=
		\frac{
			\nu_\Gamma(\mathbb B(0,k))
			-
			d_{\mathfrak H}^-\mu_h(\mathbb B(0,k))
		}{
			V_k
		},
		\qquad
		h=(\nu_\Gamma,b).
		\]
		The functions \(Z_k^-\) are Borel measurable: evaluation of a Radon
		measure on an open ball is Borel measurable, whereas
		\[
		h\longmapsto\mu_h(\mathbb B(0,k))
		\]
		is continuous. Furthermore,
		Lemma~\ref{lem:strict-hull-shell-bounds} and the finiteness of \(d_{\mathfrak H}^-\)
		show that the family \(\{Z_k^-:k\geq3\}\) is uniformly bounded above
		and below.
		Integrating
		\eqref{eq:general-average-count} and
		\eqref{eq:general-average-measure} with respect to
		\(\mathbb P_-\), and using translation invariance, gives
		\begin{align*}
			\int_{\mathfrak H}Z_k^-\,d\mathbb P_-
			=
			\int_{\mathfrak H}
			(\mathcal N-d_{\mathfrak H}^-\mathcal M)\,d\mathbb P_-
			+
			O(k^{-1})
			=
			O(k^{-1}).
		\end{align*}
		Choose \(L<\infty\) such that
		\[
		Z_k^-(h)+L\geq0,
		\qquad
		h\in\mathfrak H,\quad k\geq3.
		\]
		Fatou's lemma applied to \(Z_k^-+L\) gives
		\[
		\int_{\mathfrak H}
		\liminf_{k\to\infty}Z_k^-(h)\,d\mathbb P_-(h)
		\leq
		\liminf_{k\to\infty}
		\int_{\mathfrak H}Z_k^-\,d\mathbb P_-
		=
		0.
		\]
		Consequently, there exists \(h_-\in\mathfrak H\) such that
		\(\liminf_{k\to\infty}Z_k^-(h_-)
		\leq0.\)
		Set
		\[
		s_k^-
		:=
		\frac{\mu_{h_-}(\mathbb B(0,k))}{V_k}.
		\]
		Then \(c\leq s_k^-\leq C\), and
		\[
		q_k(h_-)
		=
		d_{\mathfrak H}^-
		+
		\frac{Z_k^-(h_-)}{s_k^-}.
		\]
		The inequality
		\(\liminf_k Z_k^-(h_-)\leq0\), together with
		\(s_k^-\geq c\), therefore implies
		\(\liminf_{k\to\infty}q_k(h_-)
		\leq
		d_{\mathfrak H}^-.\)
		The definition of the translation action gives
		\begin{equation}\label{eq:general-density-under-translation}
			q_R(T_xh)
			=
			\frac{
				\nu_\Gamma(\mathbb B(x,R))
			}{
				\mu_h(\mathbb B(x,R))
			},
			\qquad
			h=(\nu_\Gamma,b).
		\end{equation}
		Hence
		\begin{align*}
			D_{h_-}^-
			=
			\liminf_{R\to\infty}
			\inf_{x\in\mathbb C^n}q_R(T_xh_-)
			\leq
			\liminf_{k\to\infty}q_k(h_-)
			\leq
			d_{\mathfrak H}^-.
		\end{align*}
		
		For the reverse inequality, translation invariance of the hull gives,
		for every \(h\in\mathfrak H\) and \(R>0\),
		\[
		\inf_{x\in\mathbb C^n}q_R(T_xh)
		\geq
		\inf_{h'\in\mathfrak H}q_R(h'),
		\]
		because \(T_xh\in\mathfrak H\) for every \(x\). Taking lower limits
		as \(R\to\infty\), we obtain
		\(D_h^-
		\geq
		d_{\mathfrak H}^-.\)
		Applying this to \(h_-\) gives
		\(D_{h_-}^-
		=
		d_{\mathfrak H}^-.\)
		
		We finally treat the upper density. 
		Choose \(R_j\to\infty\), with \(R_j>3\), such that
		\(\sup_{h\in\mathfrak H}q_{R_j}(h)
		\rightarrow
		d_{\mathfrak H}^+,\)
		and choose \(h_j^+\in\mathfrak H\) satisfying
		\[
		q_{R_j}(h_j^+)
		\geq
		\sup_{h\in\mathfrak H}q_{R_j}(h)
		-
		\frac1j.
		\]
		Then \(q_{R_j}(h_j^+)\to d_{\mathfrak H}^+\).
		Define
		\[
		\int_{\mathfrak H}F(h)\,d\mathbb P_j^+(h)
		:=
		\frac1{V_{R_j}}
		\int_{\mathbb B(0,R_j)}
		F(T_xh_j^+)\,dV(x),
		\qquad
		F\in C(\mathfrak H).
		\]
		After passing to a subsequence,
		\(\mathbb P_j^+\) converges weakly to a translation-invariant
		probability measure \(\mathbb P_+\). Repeating the preceding
		calculation gives
		\begin{equation}\label{eq:general-balanced-upper-intensity}
			\int_{\mathfrak H}
			(\mathcal N-d_{\mathfrak H}^+\mathcal M)\,d\mathbb P_+
			=
			0.
		\end{equation}
		For integers \(k\geq3\), define
		\[
		Z_k^+(h)
		:=
		\frac{
			\nu_\Gamma(\mathbb B(0,k))
			-
			d_{\mathfrak H}^+\mu_h(\mathbb B(0,k))
		}{
			V_k
		},
		\qquad
		h=(\nu_\Gamma,b).
		\]
		As above,
		\[
		\int_{\mathfrak H}Z_k^+\,d\mathbb P_+
		=
		O(k^{-1}),
		\]
		and the functions \(Z_k^+\) have a common finite upper bound \(U\).
		Applying Fatou's lemma to the nonnegative functions \(U-Z_k^+\)
		gives
		\[
		\int_{\mathfrak H}
		\limsup_{k\to\infty}Z_k^+(h)\,d\mathbb P_+(h)
		\geq
		\limsup_{k\to\infty}
		\int_{\mathfrak H}Z_k^+\,d\mathbb P_+
		=
		0.
		\]
		Consequently, there exists \(h_+\in\mathfrak H\) such that
		\(\limsup_{k\to\infty}Z_k^+(h_+)
		\geq0.\)
		Set
		\[
		s_k^+
		:=
		\frac{\mu_{h_+}(\mathbb B(0,k))}{V_k}.
		\]
		Then \(c\leq s_k^+\leq C\), and
		\[
		q_k(h_+)
		=
		d_{\mathfrak H}^+
		+
		\frac{Z_k^+(h_+)}{s_k^+}.
		\]
		It follows that
		\(\limsup_{k\to\infty}q_k(h_+)
		\geq
		d_{\mathfrak H}^+.\)
		Using \eqref{eq:general-density-under-translation}, we obtain
		\[
		D_{h_+}^+
		=
		\limsup_{R\to\infty}
		\sup_{x\in\mathbb C^n}q_R(T_xh_+)
		\geq
		\limsup_{k\to\infty}q_k(h_+)
		\geq
		d_{\mathfrak H}^+.
		\]
		On the other hand, since \(T_xh\in\mathfrak H\),
		\[
		\sup_{x\in\mathbb C^n}q_R(T_xh)
		\leq
		\sup_{h'\in\mathfrak H}q_R(h')
		\]
		for every \(h\in\mathfrak H\) and \(R>0\). Taking upper limits as
		\(R\to\infty\) gives
		\(D_h^+
		\leq
		d_{\mathfrak H}^+.\)
		Applying this to \(h_+\) proves
		\(D_{h_+}^+
		=
		d_{\mathfrak H}^+.\)
	\end{proof}
	
	\subsection{Proof of the strict density theorem}
	
	We first recall the generalized Fock density theorem used below. Let
	\(\Phi\in C^1_{\mathrm{loc}}(\mathbb C^n;\mathbb R)\) satisfy
	\(m\mathrm I_n
	\leq
	H_\Phi
	\leq
	M\mathrm I_n\)
	in the sense of currents. Equivalently,
	\[
	m\,i\partial\bar\partial|z|^2
	\leq
	i\partial\bar\partial\Phi
	\leq
	M\,i\partial\bar\partial|z|^2
	\]
	in the sense of positive \((1,1)\)-currents. In particular,
	\(i\partial\bar\partial\Phi\geq0\). Since \(\Phi\) is continuous, the
	distributional characterization of plurisubharmonic functions shows
	that \(\Phi\) is plurisubharmonic.
	For every ordinary point set
	\(\Gamma\subset\mathbb C^n\), \cite[Theorem~1.2]{MR4019089} gives
	\begin{equation}\label{eq:strict-fock-theorem}
		\begin{aligned}
			\Gamma\text{ sampling for }\mathcal F_\Phi^2
			&\quad\Longrightarrow\quad
			D_\Phi^-(\Gamma)>1,\\
			\Gamma\text{ interpolating for }\mathcal F_\Phi^2
			&\quad\Longrightarrow\quad
			D_\Phi^+(\Gamma)<1.
		\end{aligned}
	\end{equation}
	
	We next verify that the normalization in
	\eqref{eq:strict-fock-theorem} agrees with ours. Recall that
	\[
	b_\Phi(\gamma)
	=
	K_\Phi(\gamma,\gamma)e^{-2\Phi(\gamma)}.
	\]
	It follows that
	\begin{equation}\label{eq:strict-fock-restriction-normalization}
		\frac{f(\gamma)}
		{\sqrt{K_\Phi(\gamma,\gamma)}}
		=
		b_\Phi(\gamma)^{-1/2}
		f(\gamma)e^{-\Phi(\gamma)}.
	\end{equation}
	Thus our normalized restriction operator and the weighted restriction
	operator used in \cite{MR4019089} differ by the diagonal operator
	\[
	(c_\gamma)_{\gamma\in\Gamma}
	\longmapsto
	\bigl(
	b_\Phi(\gamma)^{-1/2}c_\gamma
	\bigr)_{\gamma\in\Gamma}.
	\]
	By \eqref{eq:general-fock-diagonal},
	\[
	0<c
	\leq
	b_\Phi(\gamma)
	\leq
	C<\infty,
	\qquad
	\gamma\in\Gamma.
	\]
	Hence this diagonal operator is bounded and invertible on
	\(\ell^2(\Gamma)\). The two sampling inequalities are therefore
	equivalent. Likewise, the two restriction operators are simultaneously
	surjective, so the corresponding interpolation properties are
	equivalent.
	
	Finally, the density denominator in \cite{MR4019089} is
	\[
	\int_{\mathbb B(x,R)}
	K_\Phi(u,u)e^{-2\Phi(u)}\,dV(u)
	=
	\lambda_\Phi(\mathbb B(x,R)).
	\]
	This agrees exactly with the denominator in our definition of
	\(D_\Phi^\pm(\Gamma)\). Thus the critical constant in
	\eqref{eq:strict-fock-theorem} is \(1\) with our normalization.
	
	\begin{proof}[Proof of Theorem~\ref{thm:strict-boundary-density}]
		Suppose first that \(\Lambda\) is sampling for \(A_\psi^2\). Its upper
		sampling inequality implies that the corresponding normalized
		reproducing kernels form a Bessel family.
		By Lemma~\ref{lem:general-density-identification},
		\(D_{\psi,\partial}^-(\Lambda)
		=
		d_{\mathfrak H}^-.\)
		Lemma~\ref{lem:general-critical-extraction} supplies a state
		\(h_-
		=
		(\nu_{\Gamma_-},b_-)
		\in\mathfrak H\)
		such that
		\(D_{h_-}^-
		=
		d_{\mathfrak H}^-.\)
		Consequently,
		\begin{equation}\label{eq:strict-sampling-critical-state}
			D_{h_-}^-
			=
			D_{\psi,\partial}^-(\Lambda).
		\end{equation}
		By Proposition~\ref{prop:general-measure-hull}, the state \(h_-\)
		has a realization by a potential
		\(\Phi_-\in C^1_{\mathrm{loc}}(\mathbb C^n;\mathbb R)\) satisfying
		\(m\mathrm I_n
		\leq
		H_{\Phi_-}
		\leq
		M\mathrm I_n\)
		in the sense of currents, with
		\(b_-(u)
		=
		K_{\Phi_-}(u,u)e^{-2\Phi_-(u)}.\)
		Since \(\Lambda\) is sampling, the same proposition also shows that
		the reduced set \(\Gamma_{-,\mathrm{red}}\) is sampling for
		\(\mathcal F_{\Phi_-}^2\).
		The potential \(\Phi_-\) satisfies the hypotheses of
		\eqref{eq:strict-fock-theorem}. Applying its sampling assertion to
		the ordinary point set \(\Gamma_{-,\mathrm{red}}\), we obtain
		\(D_{\Phi_-}^-(\Gamma_{-,\mathrm{red}})
		>
		1.\)
		Removing multiplicities can only decrease the counting measure of
		every ball, while the density denominator remains unchanged.
		Therefore
		\begin{equation}\label{eq:strict-final-sampling-eq2}
			1<D_{\Phi_-}^-(\Gamma_{-,\mathrm{red}})
			\leq
			D_{\Phi_-}^-(\Gamma_-).
		\end{equation}
		Because \((\Phi_-,\nu_{\Gamma_-})\) realizes \(h_-\), one has
		\begin{equation}\label{eq:strict-final-sampling-eq3}
			D_{\Phi_-}^-(\Gamma_-)
			=
			D_{h_-}^-.
		\end{equation}
		Combining \eqref{eq:strict-final-sampling-eq2} and \eqref{eq:strict-final-sampling-eq3} with
		\eqref{eq:strict-sampling-critical-state} gives
		\begin{equation*}
			1
			<
			D_{\Phi_-}^-(\Gamma_{-,\mathrm{red}})
			\leq
			D_{\Phi_-}^-(\Gamma_-)
			=
			D_{h_-}^-
			=
			D_{\psi,\partial}^-(\Lambda).
		\end{equation*}
		This proves the sampling assertion.
		
		Now suppose that \(\Lambda\) is interpolating for \(A_\psi^2\). Its
		normalized reproducing kernels form a Riesz sequence and hence, in
		particular, a Bessel family. 
		Lemmas~\ref{lem:general-density-identification} and
		\ref{lem:general-critical-extraction} give a state
		\(h_+
		=
		(\nu_{\Gamma_+},b_+)
		\in\mathfrak H\)
		satisfying
		\begin{equation}\label{eq:strict-interpolation-critical-state}
			D_{h_+}^+
			=
			d_{\mathfrak H}^+
			=
			D_{\psi,\partial}^+(\Lambda).
		\end{equation}
		By Proposition~\ref{prop:general-measure-hull}, the state \(h_+\)
		has a realization by a potential
		\(\Phi_+\in C^1_{\mathrm{loc}}(\mathbb C^n;\mathbb R)\) satisfying
		\(m\mathrm I_n
		\leq
		H_{\Phi_+}
		\leq
		M\mathrm I_n\)
		in the sense of currents, with
		\(b_+(u)
		=
		K_{\Phi_+}(u,u)e^{-2\Phi_+(u)}.\)
		Since \(\Lambda\) is interpolating, the same proposition gives
		\(\nu_{\Gamma_+}
		=
		\nu_{\Gamma_{+,\mathrm{red}}},\)
		and shows that \(\Gamma_{+,\mathrm{red}}\) is interpolating for
		\(\mathcal F_{\Phi_+}^2\).
		We may therefore apply the interpolation assertion in
		\eqref{eq:strict-fock-theorem} to obtain
		\(D_{\Phi_+}^+(\Gamma_{+,\mathrm{red}})
		<
		1.\)
		Since
		\(\nu_{\Gamma_+}=\nu_{\Gamma_{+,\mathrm{red}}}\), the density of this
		reduced set is exactly the density of the realized state:
		\begin{equation}\label{eq:strict-final-interpolation}
			1>D_{\Phi_+}^+(\Gamma_{+,\mathrm{red}})
			=
			D_{h_+}^+.
		\end{equation}
		Combining \eqref{eq:strict-final-interpolation} with
		\eqref{eq:strict-interpolation-critical-state} gives
		\begin{equation*}
			D_{\psi,\partial}^+(\Lambda)
			=
			D_{h_+}^+
			=
			D_{\Phi_+}^+(\Gamma_{+,\mathrm{red}})
			<
			1.
		\end{equation*}
		This proves the interpolation assertion and completes the proof.
	\end{proof}

	\section{Sampling and interpolation beyond the Hilbert space case}
	\label{sec:sampling-interpolation-Lp}
	
	We retain the assumptions on \(\beta\) and \(\psi\) from
	Section~\ref{sec:strict-boundary-density}, together with the
	model balls \(B(a,R)\), kernel measure \(\lambda_\psi\), and
	boundary densities \(D_{\psi,\partial}^{\pm}\) from
	Section~\ref{sec:sampling-interpolation-density}.
	We extend the strict boundary density inequalities to the full
	Banach range \(1\leq p\leq\infty\).
	
	The proof uses the \(p\)-normalized restriction operators and
	localized restriction and projection estimates to pass sampling
	and interpolation to generalized Fock limits.
	The theorem on independence of the exponent
	\cite[Theorem~3.4]{MR4019089}, together with the critical
	extraction argument from the preceding section, then yields
	the strict density inequalities.
	At \(p=\infty\), the sampling argument also requires a reduction
	to a separated sampling subset.
	
	\subsection{Banach-space normalization and local counting estimates}
	
	Define the local volume factor
	\begin{equation}\label{eq:lp-density-local-volume}
		v_\psi(z):=\frac{e^{2\psi(z)}}{K_\psi(z,z)}.
	\end{equation}
	By \eqref{eq:dens-diagonal-estimate},
	\[
	v_\psi(z)\asymp\delta(z)^{N_\beta},
	\qquad N_\beta=n(\beta+1)+1,
	\qquad d\lambda_\psi=v_\psi^{-1}\,dV.
	\]
	For a locally finite set of distinct points
	\(\Lambda\subset\mathbb B_n\), define
	\begin{equation}\label{eq:lp-density-restriction}
		\mathcal T_{\Lambda,p}f
		:=
		\bigl(f(\xi)e^{-\psi(\xi)}v_\psi(\xi)^{1/p}\bigr)_{\xi\in\Lambda},
		\qquad 1\leq p\leq\infty,
	\end{equation}
	where \(1/\infty=0\). Thus, for \(p<\infty\),
	\[
	\|\mathcal T_{\Lambda,p}f\|_{\ell^p}^p
	=
	\sum_{\xi\in\Lambda}
	|f(\xi)|^pe^{-p\psi(\xi)}v_\psi(\xi),
	\]
	whereas
	\[
	\|\mathcal T_{\Lambda,\infty}f\|_{\ell^\infty}
	=
	\sup_{\xi\in\Lambda}|f(\xi)|e^{-\psi(\xi)}.
	\]
	The factor \(v_\psi\) is needed for the finite-\(p\) normalization. In
	particular,
	\[
	\mathcal T_{\Lambda,2}f
	=
	\bigl(f(\xi)/\sqrt{K_\psi(\xi,\xi)}\bigr)_{\xi\in\Lambda}
	=
	\mathcal T_\Lambda f,
	\]
	so this definition agrees exactly with the Hilbert space normalization.
	
	\begin{definition}\label{def:lp-density-sampling-interpolation}
		Let \(1\leq p\leq\infty\). The set \(\Lambda\) is sampling for
		\(A_\psi^p\) if there are constants \(A_p,B_p>0\) such that
		\[
		A_p\|f\|_{p,\psi}
		\leq
		\|\mathcal T_{\Lambda,p}f\|_{\ell^p}
		\leq
		B_p\|f\|_{p,\psi},
		\qquad f\in A_\psi^p.
		\]
		It is interpolating for \(A_\psi^p\) if
		\(\mathcal T_{\Lambda,p}:A_\psi^p\to\ell^p(\Lambda)\) is bounded
		and onto.
	\end{definition}
	
	By the open mapping theorem, if \(\Lambda\) is interpolating, then there
	is a constant \(C_p\) such that for every \(c\in\ell^p(\Lambda)\) there is a function \(f\in A_\psi^p\) satisfying
	\[
	\mathcal T_{\Lambda,p}f=c,
	\qquad
	\|f\|_{p,\psi}\leq C_p\|c\|_{\ell^p}.
	\]
	Replacing
	\(v_\psi(\xi)\) by \(\delta(\xi)^{N_\beta}\) gives equivalent notions,
	but \(v_\psi\) will be used because it has an exact transformation law in
	the boundary coordinates.
	
	\begin{theorem}\label{thm:lp-strict-boundary-density}
		Let \(1\leq p\leq\infty\). Then
		\begin{enumerate}
			\item[\textup{(i)}]
			If \(\Lambda\) is sampling for \(A_\psi^p\), then
			\(D_{\psi,\partial}^-(\Lambda)>1.\)
			\item[\textup{(ii)}]
			If \(\Lambda\) is interpolating for \(A_\psi^p\), then
			\(D_{\psi,\partial}^+(\Lambda)<1.\)
		\end{enumerate}
	\end{theorem}
	
	A point set \(\Lambda\subset\mathbb B_n\) is called
	\(r\)-separated if
	\[
	d_{\phi_\beta}(\xi,\eta)\geq r
	\qquad
	(\xi,\eta\in\Lambda,\ \xi\neq\eta).
	\]
	It is called separated if it is \(r\)-separated for some \(r>0\).
	We call \(\Lambda\) relatively separated if, for some
	sufficiently small \(r>0\),
	\begin{equation}\label{eq:lp-density-relative-separation}
		\sup_{z\in\mathbb B_n}\#\bigl(\Lambda\cap B_{\phi_\beta}(z,r)\bigr)
		<\infty.
	\end{equation}
	Changing \(r\) to another sufficiently small positive radius gives an
	equivalent condition.
	
	\begin{lemma}\label{lem:lp-density-counting}
		The following assertions hold.
		\begin{enumerate}
			\item[\textup{(i)}]
			For \(1\leq p<\infty\), the upper sampling inequality for
			\(A_\psi^p\) is equivalent to
			\eqref{eq:lp-density-relative-separation}. In particular, every
			set satisfying that upper inequality is kernel-Bessel.
			
			\item[\textup{(ii)}]
			Every sampling set for \(A_\psi^\infty\) contains a separated
			subset that is still sampling for \(A_\psi^\infty\).
			
			\item[\textup{(iii)}]
			Every interpolating set for \(A_\psi^\infty\) is separated and
			hence kernel-Bessel.
		\end{enumerate}
	\end{lemma}
	
	\begin{proof}
		We first prove \textup{(i)}. Suppose that the upper sampling
		inequality holds with constant \(B_p\):
		\begin{equation}\label{eq:lp-density-upper-sampling-assumption}
			\|\mathcal T_{\Lambda,p}f\|_{\ell^p}
			\leq
			B_p\|f\|_{p,\psi},
			\qquad f\in A_\psi^p.
		\end{equation}
		Fix a sufficiently small \(r>0\). For \(z\in\mathbb B_n\),
		set
		\[
		k_{p,z}
		:=
		\frac{K_\psi(\,\cdot\,,z)}
		{\|K_\psi(\,\cdot\,,z)\|_{p,\psi}}.
		\]
		Then \(\|k_{p,z}\|_{p,\psi}=1\).
		For \(\xi\in B_{\phi_\beta}(z,r)\), the near-diagonal kernel lower bound,
		Theorem~\ref{thm:kernel-Lp-estimate}, and the local comparability of
		\(\delta\) give
		\[
		|k_{p,z}(\xi)|^pe^{-p\psi(\xi)}v_\psi(\xi)
		\geq c_p>0,
		\qquad
		\xi\in B_{\phi_\beta}(z,r),
		\]
		with \(c_p\) independent of \(z\). 
		Applying \eqref{eq:lp-density-upper-sampling-assumption} to
		\(k_{p,z}\), we obtain
		\begin{align*}
			c_p\#
			\bigl(\Lambda\cap B_{\phi_\beta}(z,r)\bigr)
			\leq
			\sum_{\xi\in\Lambda}
			|k_{p,z}(\xi)|^p
			e^{-p\psi(\xi)}v_\psi(\xi)
			=
			\|\mathcal T_{\Lambda,p}k_{p,z}\|_{\ell^p}^p
			\leq
			B_p^p.
		\end{align*}
		Thus
		\[
		\sup_{z\in\mathbb B_n}
		\#
		\bigl(\Lambda\cap B_{\phi_\beta}(z,r)\bigr)
		\leq
		\frac{B_p^p}{c_p}<\infty,
		\]
		which proves relative separation.
		
		Conversely, suppose that \(\Lambda\) is relatively separated. Choose
		\(r>0\) small enough that both
		\eqref{eq:lp-density-relative-separation} and the local weighted
		submean estimate below hold. The local form of
		Proposition~\ref{bi}, together with the comparison between small
		\(d_{\phi_\beta}\)-balls and the adapted neighborhoods and with
		\eqref{eq:lp-density-local-volume}, gives
		\begin{equation}\label{eq:lp-density-local-point-bound}
			|f(\xi)|^pe^{-p\psi(\xi)}v_\psi(\xi)
			\leq
			C_p
			\int_{B_{\phi_\beta}(\xi,r)}
			|f(z)|^pe^{-p\psi(z)}\,dV(z),
			\qquad \xi\in\Lambda.
		\end{equation}
		Put
		\[
		N_\Lambda
		:=
		\sup_{z\in\mathbb B_n}
		\#
		\bigl(\Lambda\cap B_{\phi_\beta}(z,r)\bigr)
		<\infty.
		\]
		For each \(z\in\mathbb B_n\), symmetry of the metric gives
		\begin{align*}
			\sum_{\xi\in\Lambda}
			\mathbf1_{B_{\phi_\beta}(\xi,r)}(z)
			=
			\#
			\{\xi\in\Lambda:
			d_{\phi_\beta}(z,\xi)<r\}
			=
			\#
			\bigl(\Lambda\cap B_{\phi_\beta}(z,r)\bigr)
			\leq N_\Lambda.
		\end{align*}
		Thus the family of balls
		\(\{B_{\phi_\beta}(\xi,r):\xi\in\Lambda\}\) has overlap at most
		\(N_\Lambda\). Summing
		\eqref{eq:lp-density-local-point-bound} and applying Tonelli's
		theorem, we obtain
		\begin{align*}
			\|\mathcal T_{\Lambda,p}f\|_{\ell^p}^p
			&=
			\sum_{\xi\in\Lambda}
			|f(\xi)|^pe^{-p\psi(\xi)}v_\psi(\xi)\\
			&\leq
			C_p
			\sum_{\xi\in\Lambda}
			\int_{B_{\phi_\beta}(\xi,r)}
			|f(z)|^pe^{-p\psi(z)}\,dV(z)\\
			&=
			C_p
			\int_{\mathbb B_n}
			|f(z)|^pe^{-p\psi(z)}
			\left(
			\sum_{\xi\in\Lambda}
			\mathbf1_{B_{\phi_\beta}(\xi,r)}(z)
			\right)dV(z)\\
			&\leq
			C_pN_\Lambda\|f\|_{p,\psi}^p.
		\end{align*}
		This proves the upper sampling inequality.
		Applying the result
		with \(p=2\) proves the kernel-Bessel assertion, completing the proof of
		\textup{(i)}.
		
		We next establish the endpoint assertions. For
		\(f\in A_\psi^\infty\), put
		\(F_f:=|f|^2e^{-2\psi}.\)
		Applying Proposition~\ref{qf} with its auxiliary exponents
		\(p=2\) and \(\gamma=2\) gives
		\begin{equation}\label{eq:lp-density-endpoint-gradient}
			Q_{F_f}(w)
			\leq
			C\|f\|_{\infty,\psi}^4,
			\qquad w\in\mathbb B_n.
		\end{equation}
		Let \(\gamma:[0,1]\to\mathbb B_n\) be a piecewise \(C^1\) curve
		joining \(z\) to \(w\). Since \(F_f\) is real-valued, the
		Cauchy--Schwarz inequality gives
		\[
		\left|
		\frac{d}{dt}F_f(\gamma(t))
		\right|
		\leq
		2Q_{F_f}(\gamma(t))^{1/2}
		\left(
		\gamma'(t)
		H_{\phi_\beta}(\gamma(t))
		\overline{\gamma'(t)}^{\,T}
		\right)^{1/2}.
		\]
		Using \eqref{eq:lp-density-endpoint-gradient}, integrating along
		\(\gamma\) and taking the infimum over all such curves prove
		\begin{equation}\label{eq:lp-density-endpoint-oscillation}
			|F_f(z)-F_f(w)|
			\leq
			Cd_{\phi_\beta}(z,w)
			\|f\|_{\infty,\psi}^2.
		\end{equation}
		
		Suppose now that \(\Lambda\) is sampling for \(A_\psi^\infty\),
		with lower sampling bound \(A_\infty>0\). Choose \(r>0\), to be
		specified below, and let
		\(\Lambda_0\subset\Lambda\) be a maximal \(r\)-separated subset.
		Maximality means that for every \(\xi\in\Lambda\), there exists
		\(\eta\in\Lambda_0\) such that
		\(d_{\phi_\beta}(\xi,\eta)<r.\)
		Indeed, otherwise \(\xi\) could be added to \(\Lambda_0\) while
		preserving \(r\)-separation.
		By \eqref{eq:lp-density-endpoint-oscillation},
		\[
		F_f(\xi)
		\leq
		F_f(\eta)
		+
		Cr\|f\|_{\infty,\psi}^2.
		\]
		Taking the supremum over \(\xi\in\Lambda\) gives
		\[
		\sup_{\xi\in\Lambda}F_f(\xi)
		\leq
		\sup_{\eta\in\Lambda_0}F_f(\eta)
		+
		Cr\|f\|_{\infty,\psi}^2.
		\]
		On the other hand, the lower sampling inequality for \(\Lambda\)
		gives
		\[
		A_\infty^2\|f\|_{\infty,\psi}^2
		\leq
		\sup_{\xi\in\Lambda}F_f(\xi).
		\]
		Choose \(r>0\) so small that
		\(Cr\leq A_\infty^2/2.\)
		Then
		\[
		\sup_{\eta\in\Lambda_0}F_f(\eta)
		\geq
		\frac{A_\infty^2}{2}
		\|f\|_{\infty,\psi}^2.
		\]
		Equivalently,
		\[
		\sup_{\eta\in\Lambda_0}
		|f(\eta)|e^{-\psi(\eta)}
		\geq
		\frac{A_\infty}{\sqrt2}
		\|f\|_{\infty,\psi}.
		\]
		The upper sampling inequality is automatic.
		Thus \(\Lambda_0\) is a separated sampling subset of \(\Lambda\),
		proving \textup{(ii)}.
		
		Finally, suppose that \(\Lambda\) is interpolating for
		\(A_\psi^\infty\), and let \(C_I\) be an interpolation constant.
		Fix distinct points \(\xi,\eta\in\Lambda\). Interpolate the normalized
		data
		\[
		c_\xi=1,
		\qquad
		c_\zeta=0
		\quad
		(\zeta\in\Lambda\setminus\{\xi\}).
		\]
		There exists \(f\in A_\psi^\infty\) such that
		\[
		f(\xi)e^{-\psi(\xi)}=1,
		\qquad
		f(\zeta)e^{-\psi(\zeta)}=0
		\quad
		(\zeta\neq\xi),
		\qquad
		\|f\|_{\infty,\psi}\leq C_I.
		\]
		In particular,
		\[
		F_f(\xi)=1,
		\qquad
		F_f(\eta)=0.
		\]
		Using \eqref{eq:lp-density-endpoint-oscillation}, we obtain
		\[
		1
		=
		|F_f(\xi)-F_f(\eta)|
		\leq
		Cd_{\phi_\beta}(\xi,\eta)C_I^2.
		\]
		Hence
		\[
		d_{\phi_\beta}(\xi,\eta)
		\geq
		\frac{1}{CC_I^2}.
		\]
		The lower bound is independent of the distinct points
		\(\xi,\eta\), so \(\Lambda\) is separated.
		
		Choose the radius in
		\eqref{eq:lp-density-relative-separation} smaller than half the
		separation constant. By the triangle inequality, every such ball
		contains at most one point of \(\Lambda\). Thus \(\Lambda\) is
		relatively separated. Assertion \textup{(i)}, applied with \(p=2\),
		now shows that \(\Lambda\) is kernel-Bessel. This proves
		\textup{(iii)}.
	\end{proof}

	\subsection{Boundary coordinates and localized projection estimates}
	
	Let \(\Lambda\) be kernel-Bessel, and let \(\{a_j\}\subset\mathbb B_n\)
	satisfy \(|a_j|\to1\). Set
	\[
	F_j:=F_{a_j},
	\qquad
	\Omega_j:=\Omega_{a_j},
	\qquad
	J_j:=J_{a_j},
	\qquad
	\Gamma_j:=F_j^{-1}(\Lambda).
	\]
	Set
	\[
	s_j
	:=
	\frac14\operatorname{dist}_{\mathrm{Eucl}}(0,\partial\Omega_j),
	\qquad
	\widehat\nu_j
	:=
	\nu_{\Gamma_j}\big|_{\mathbb B(0,s_j)},
	\]
	where the restricted measure is extended by zero to \(\mathbb C^n\).
	After passage to a subsequence,
	Proposition~\ref{prop:general-tangent-compactness} supplies holomorphic
	polynomials \(q_j\) and a potential \(\Phi\) such that, with
	\(\Psi_j:=\psi\circ F_j-\operatorname{Re}q_j,\)
	one has \(\Psi_j\to\Phi\) in \(C^1_{\mathrm{loc}}(\mathbb C^n)\) and
	\(m\mathrm I_n\leq H_\Phi\leq M\mathrm I_n\)
	in the sense of currents. If \(K_j\) denotes the reproducing kernel of
	\(A^2(\Omega_j,e^{-2\Psi_j})\), then
	\(K_j\to K_\Phi\) locally uniformly. Passing to a further subsequence if
	necessary,
	Lemma~\ref{lem:strict-tangent-bessel-multiplicity} gives
	\(\widehat\nu_j\rightarrow\nu_\Gamma\)
	vaguely on 
	\(\mathbb C^n.\)
	We call \((\Gamma,\Phi)\) the resulting boundary limit;
	\(\Gamma\) is understood as a multiset with counting measure
	\(\nu_\Gamma\).
	
	Define
	\begin{equation}\label{eq:lp-density-chart-volumes}
		v_j(u):=\frac{e^{2\Psi_j(u)}}{K_j(u,u)},
		\qquad
		v_\Phi(u):=\frac{e^{2\Phi(u)}}{K_\Phi(u,u)}.
	\end{equation}
	The exact kernel transformation formula and the local kernel convergence
	give
	\begin{equation}\label{eq:lp-density-volume-covariance}
		v_j(u)=J_j^{-1}v_\psi(F_j(u)),
		\qquad
		v_j\longrightarrow v_\Phi
		\quad\text{locally uniformly}.
	\end{equation}
	Moreover, \eqref{eq:general-fock-diagonal} gives
	\(0<c\leq v_\Phi\leq C<\infty\) on \(\mathbb C^n\).
	
	For \(1\leq p<\infty\), set
	\[
	L_\Phi^p:=L^p(\mathbb C^n,e^{-p\Phi}dV),
	\qquad
	L_{\Psi_j}^p:=L^p(\Omega_j,e^{-p\Psi_j}dV),
	\]
	and
	\[
	\|g\|_{p,\Phi}
	:=
	\left(
	\int_{\mathbb{C}^n}|g|^pe^{-p\Phi}\,dV
	\right)^{1/p},
	\qquad
	\|g\|_{p,\Psi_j}
	:=
	\left(
	\int_{\Omega_j}|g|^pe^{-p\Psi_j}\,dV
	\right)^{1/p}.
	\]
	For \(p=\infty\), let \(L_\Phi^\infty\) and
	\(L_{\Psi_j}^\infty\) denote the corresponding weighted supremum
	spaces with norms
	\[
	\|g\|_{\infty,\Phi}
	:=
	\operatorname*{ess\,sup}_{u\in\mathbb C^n}
	|g(u)|e^{-\Phi(u)},
	\qquad
	\|g\|_{\infty,\Psi_j}
	:=
	\operatorname*{ess\,sup}_{u\in \Omega_j}
	|g(u)|e^{-\Psi_j(u)}.
	\]
	For \(1\leq p\leq\infty\), define
	\[
	\mathcal F_\Phi^p
	:=
	H(\mathbb C^n)\cap L_\Phi^p.
	\]
	
	Define
	\[
	\mathcal T_{j,p}g
	:=
	\bigl(
	g(\gamma)e^{-\Psi_j(\gamma)}v_j(\gamma)^{1/p}
	\bigr)_{\gamma\in\Gamma_j},
	\]
	and define \(\mathcal T_{\Gamma,p}^{\Phi}\) by the same formula with
	\((\Gamma,\Phi,v_\Phi)\). For the limiting multiset, finite
	\(\ell^p\)-norms count multiplicities, whereas the supremum norm is
	unchanged by repetitions.
	
	\begin{lemma}\label{lem:lp-density-coordinate-isometries}
		For every \(1\leq p\leq\infty\), the map
		\begin{equation}\label{eq:lp-density-coordinate-isometry}
			\mathcal U_{j,p}f(u)
			:=
			J_j^{1/p}e^{-q_j(u)}f(F_j(u))
		\end{equation}
		is an onto isometry from \(A_\psi^p\) to
		\(A^p(\Omega_j,e^{-p\Psi_j})\). Furthermore,
		\begin{equation}\label{eq:lp-density-restriction-covariance}
			(\mathcal T_{j,p}\mathcal U_{j,p}f)(\gamma)
			=
			e^{-i\operatorname{Im}q_j(\gamma)}
			(\mathcal T_{\Lambda,p}f)(F_j(\gamma)).
		\end{equation}
		Consequently, sampling bounds and interpolation constants are
		preserved in the boundary coordinates.
	\end{lemma}
	
	\begin{proof}
		For finite \(p\), change variables using
		\(dV(F_j(u))=J_j\,dV(u)\). The identity
		\(\Psi_j=\psi\circ F_j-\operatorname{Re}q_j\) cancels the modulus of
		the gauge factor. For \(p=\infty\), the same cancellation is pointwise
		and \(J_j^{1/p}=1\). The inverse is obtained from \(F_j^{-1}\) and
		\(e^{q_j}\), so the map is onto. Finally,
		\eqref{eq:lp-density-restriction-covariance} follows from
		\eqref{eq:lp-density-volume-covariance}; its additional factor is
		unimodular.
	\end{proof}
	
	\begin{lemma}
		\label{lem:lp-density-local-restriction}
		Fix \(1\leq p<\infty\). There are constants
		\(r_p\in(0,1/4)\) and \(C_{p,\Lambda}<\infty\), independent of
		\(j\) and \(E\subset\Omega_j\), such that
		\begin{equation}\label{eq:lp-density-local-restriction}
			\left(
			\sum_{\gamma\in\Gamma_j\cap E}
			|g(\gamma)|^pe^{-p\Psi_j(\gamma)}v_j(\gamma)
			\right)^{1/p}
			\leq
			C_{p,\Lambda}
			\left(
			\int_{E_{a_j}^{+r_p}}
			|g|^pe^{-p\Psi_j}\,dV
			\right)^{1/p}
		\end{equation}
		whenever \(g\) is holomorphic on \(E_{a_j}^{+r_p}\). The limiting
		multiset satisfies
		\begin{equation}\label{eq:lp-density-limit-upper}
			\|\mathcal T_{\Gamma,p}^{\Phi}f\|_{\ell^p}
			\leq
			C_{p,\Lambda}\|f\|_{p,\Phi},
			\qquad f\in\mathcal F_\Phi^p.
		\end{equation}
	\end{lemma}
	
	\begin{proof}
		By the local weighted submean estimate used in the proof of
		Lemma~\ref{lem:lp-density-counting}, one may choose
		\(r_p\in(0,1/4)\) so that
		\begin{equation}\label{eq:lp-density-original-local-point}
			|f(\xi)|^pe^{-p\psi(\xi)}v_\psi(\xi)
			\leq
			C_p
			\int_{B_{\phi_\beta}(\xi,r_p)}
			|f|^pe^{-p\psi}\,dV
		\end{equation}
		whenever \(f\) is holomorphic on \(B_{\phi_\beta}(\xi,r_p)\). Decrease
		\(r_p\), if necessary, so that the kernel-Bessel local counting bound
		implies that the family
		\(\{B_{\phi_\beta}(\xi,r_p):\xi\in\Lambda\}\) has uniformly bounded
		overlap.
		Fix \(j\), \(E\subset\Omega_j\), and a function \(g\) holomorphic on
		\(E_{a_j}^{+r_p}\). On \(F_j(E_{a_j}^{+r_p})\), define
		\[
		f_j(z)
		:=
		J_j^{-1/p}
		e^{q_j(F_j^{-1}(z))}
		g(F_j^{-1}(z)).
		\]
		If \(\gamma\in\Gamma_j\cap E\) and
		\(\xi=F_j(\gamma)\), then
		\(B_{\phi_\beta}(\xi,r_p)
		\subset F_j(E_{a_j}^{+r_p}).\)
		Indeed, if \(z=F_j(u)\) belongs to the ball on the left, then
		\(\mathrm d_{a_j}(u,\gamma)<r_p\), and hence
		\(u\in E_{a_j}^{+r_p}\).
		Apply \eqref{eq:lp-density-original-local-point} at the points of
		\(\Lambda\cap F_j(E)\), sum the resulting inequalities, and use the
		bounded overlap. The identities
		\[
		v_\psi(F_j(u))=J_jv_j(u),
		\qquad
		dV(F_j(u))=J_j\,dV(u)
		\]
		show that both the point terms and the integrals transform exactly into
		those in \eqref{eq:lp-density-local-restriction}. This proves the local
		estimate.
		
		To obtain the limiting estimate, apply
		Lemma~\ref{lem:strict-atomic-matching}\textup{(ii)} to the vague
		convergence
		\(\widehat\nu_j\to\nu_\Gamma\).
		Thus every finite submultiset of \(\Gamma\) can be represented, for
		all sufficiently large \(j\), by distinct points of \(\Gamma_j\)
		converging to the prescribed limiting points. Apply
		\eqref{eq:lp-density-local-restriction} with \(E\) equal to this finite
		collection and with \(g=f|_{\Omega_j}\). The selected points and their
		\(r_p\)-neighborhoods lie in a common Euclidean ball for all large
		\(j\). Local convergence of \(\Psi_j\) and \(v_j\) therefore permits
		passage to the limit and shows that the restriction norm over the
		chosen finite submultiset is at most
		\(C_{p,\Lambda}\|f\|_{p,\Phi}\). Taking the supremum over all finite
		submultisets proves
		\eqref{eq:lp-density-limit-upper}.
	\end{proof}
	
	The coordinate identities alone are not sufficient to pass the lower
	sampling inequality to the limit, because the relevant functions need
	not have compact support. We therefore establish uniform localization
	estimates for the prelimit projections and prove convergence of these
	projections when applied to compactly supported functions.
	
	Let
	\(\Phi\in C^1_{\mathrm{loc}}(\mathbb C^n;\mathbb R)\)
	satisfy
	\(m\mathrm I_n\leq H_\Phi\leq M\mathrm I_n\)
	in the sense of currents. By
	Lemma~\ref{lem:strict-current-fock-kernel-estimates}, its reproducing
	kernel satisfies
	\begin{equation}\label{eq:lp-density-fock-kernel-decay}
		|K_\Phi(u,v)|e^{-\Phi(u)-\Phi(v)}
		\leq
		Ce^{-c|u-v|},
	\end{equation}
	where the constants \(c,C\) depend only on \(m,M\), and \(n\). For \(1\leq p\leq\infty\), define
	\[
	P_\Phi h(u)
	:=
	\int_{\mathbb C^n}
	K_\Phi(u,v)h(v)e^{-2\Phi(v)}\,dV(v),\qquad h\in L^p_\Phi.
	\]
	
	\begin{lemma}\label{lem:lp-density-limit-projection}
		For every \(1\leq p\leq\infty\), the operator \(P_\Phi\) is bounded
		from \(L^p_{\Phi}\) to \(\mathcal F_\Phi^p\), and
		\(P_\Phi f=f\)
		for
		\(f\in\mathcal F_\Phi^p.\)
	\end{lemma}
	
	\begin{proof}
		Estimate \eqref{eq:lp-density-fock-kernel-decay} gives
		\[
		\sup_u\int_{\mathbb C^n}
		|K_\Phi(u,v)|e^{-\Phi(u)-\Phi(v)}\,dV(v)
		+
		\sup_v\int_{\mathbb C^n}
		|K_\Phi(u,v)|e^{-\Phi(u)-\Phi(v)}\,dV(u)
		<\infty.
		\]
		The \(L^p\)-boundedness of $P_\Phi$ follows from a similar argument as in Theorem \ref{thm:Bergman-projection-Lp}. The kernel estimate and H\"{o}lder's inequality show that the integral
		converges locally uniformly in \(u\). It therefore defines an entire
		function.
		
		It remains to justify the reproducing formula at the regularity of \(\Phi\). Let
		\(\Phi_\varepsilon=\Phi*\rho_\varepsilon\), where \(\rho\) is a
		nonnegative smooth radial mollifier of integral one. By
		Lemma~\ref{lem:strict-current-fock-kernel-continuity},
		\[
		m\mathrm I_n
		\leq H_{\Phi_\varepsilon}
		\leq M\mathrm I_n,
		\qquad
		0\leq\Phi_\varepsilon-\Phi\leq M\varepsilon^2,
		\]
		and \(K_{\Phi_\varepsilon}\to K_\Phi\) locally uniformly. In
		particular, \(f\in\mathcal F_\Phi^p\) also belongs to
		\(\mathcal F_{\Phi_\varepsilon}^p\), with norms bounded uniformly for
		small \(\varepsilon\). For the smooth weight, the proof of \cite[Theorem~12]{MR1828799} gives the reproducing identity for \(\Phi_\varepsilon\):
		\[
		f(u)
		=
		\int_{\mathbb C^n}
		K_{\Phi_\varepsilon}(u,v)f(v)
		e^{-2\Phi_\varepsilon(v)}\,dV(v).
		\]
		The kernel estimate
		\eqref{eq:lp-density-fock-kernel-decay} holds uniformly for
		\(\Phi_\varepsilon\), because the Hessian bounds for
		\(\Phi_\varepsilon\) have the same constants \(m\) and \(M\).
		Thus
		\begin{equation}\label{eq:lp-density-regularized-kernel-decay}
			|K_{\Phi_\varepsilon}(u,v)|
			e^{-\Phi_\varepsilon(u)-\Phi_\varepsilon(v)}
			\leq Ce^{-c|u-v|},
		\end{equation}
		where \(C,c>0\) are independent of sufficiently small
		\(\varepsilon\).
		Fix a compact set \(E\subset\mathbb C^n\), and put
		\(F(v):=|f(v)|e^{-\Phi(v)}.\)
		Since
		\(0\leq\Phi_\varepsilon-\Phi\leq M\varepsilon^2\), we have
		\[
		|f(v)|e^{-\Phi_\varepsilon(v)}
		\leq |f(v)|e^{-\Phi(v)}=F(v).
		\]
		Moreover, for \(0<\varepsilon\leq1\) and \(u\in E\),
		\[
		e^{\Phi_\varepsilon(u)}
		\leq e^M\sup_{w\in E}e^{\Phi(w)}.
		\]
		From this and
		\eqref{eq:lp-density-regularized-kernel-decay}, we deduce that
		\begin{align}
			\left|
			\int_{|v|>R}
			K_{\Phi_\varepsilon}(u,v)f(v)
			e^{-2\Phi_\varepsilon(v)}\,dV(v)
			\right|
			\leq
			C\int_{|v|>R}
			e^{-c|u-v|}F(v)\,dV(v).
			\label{eq:lp-density-regularized-tail}
		\end{align}
		
		Suppose first that \(1\leq p<\infty\), and let \(p'\) be the
		conjugate exponent, with \(p'=\infty\) when \(p=1\).
		H\"older's inequality gives
		\[
		\int_{|v|>R}e^{-c|u-v|}F(v)\,dV(v)
		\leq
		\|F\mathbf1_{\{|v|>R\}}\|_{L^p}
		\|e^{-c|\,\cdot\,|}\|_{L^{p'}}.
		\]
		The last exponential norm is finite and independent of \(u\), whereas
		\(\|F\mathbf1_{\{|v|>R\}}\|_{L^p}
		\rightarrow0\)
		as 
		\(R\to\infty.\)
		Hence the left-hand side of
		\eqref{eq:lp-density-regularized-tail} tends to zero uniformly for
		\(u\in E\) and for sufficiently small \(\varepsilon\).
		If \(p=\infty\), let
		\(A=\sup_{u\in E}|u|\). Then, for \(R>A\),
		\[
		\int_{|v|>R}e^{-c|u-v|}F(v)\,dV(v)
		\leq
		\|f\|_{\infty,\Phi}
		\int_{|w|>R-A}e^{-c|w|}\,dV(w),
		\qquad u\in E.
		\]
		The last integral tends to zero as \(R\to\infty\), uniformly for
		\(u\in E\). Therefore, in every case \(1\leq p\leq\infty\),
		\begin{equation}\label{eq:lp-density-regularized-tail-vanishing}
			\lim_{R\to\infty}
			\sup_{\substack{u\in E\\0<\varepsilon\leq1}}
			\left|
			\int_{|v|>R}
			K_{\Phi_\varepsilon}(u,v)f(v)
			e^{-2\Phi_\varepsilon(v)}\,dV(v)
			\right|
			=0.
		\end{equation}
		The same estimate, with \(\varepsilon=0\), gives
		\begin{equation}\label{eq:lp-density-limit-tail-vanishing}
			\lim_{R\to\infty}
			\sup_{u\in E}
			\left|
			\int_{|v|>R}
			K_\Phi(u,v)f(v)e^{-2\Phi(v)}\,dV(v)
			\right|
			=0.
		\end{equation}
		
		For each fixed \(R>0\),
		\(K_{\Phi_\varepsilon}\to K_\Phi\) uniformly on
		\(E\times\overline{\mathbb B(0,R)}\), and
		\(\Phi_\varepsilon\to\Phi\) uniformly on
		\(\overline{\mathbb B(0,R)}\). Since \(f\) is bounded on this ball,
		we obtain
		\begin{align*}
			\lim_{\varepsilon\to 0}\int_{\mathbb B(0,R)}
			K_{\Phi_\varepsilon}(u,v)f(v)
			e^{-2\Phi_\varepsilon(v)}\,dV(v)
			=
			\int_{\mathbb B(0,R)}
			K_\Phi(u,v)f(v)e^{-2\Phi(v)}\,dV(v)
		\end{align*}
		uniformly for \(u\in E\).
		Using the reproducing identity for \(\Phi_\varepsilon\), splitting
		both integrals over \(\mathbb B(0,R)\) and its complement, and then
		first letting \(\varepsilon\downarrow0\), we obtain
		\begin{align*}
			\sup_{u\in E}|f(u)-P_\Phi f(u)|
			&\leq
			\limsup_{\varepsilon\downarrow0}
			\sup_{u\in E}
			\left|
			\int_{|v|>R}
			K_{\Phi_\varepsilon}(u,v)f(v)
			e^{-2\Phi_\varepsilon(v)}\,dV(v)
			\right|\\
			&\quad+
			\sup_{u\in E}
			\left|
			\int_{|v|>R}
			K_\Phi(u,v)f(v)e^{-2\Phi(v)}\,dV(v)
			\right|.
		\end{align*}
		Finally, letting \(R\to\infty\) and using
		\eqref{eq:lp-density-regularized-tail-vanishing} and
		\eqref{eq:lp-density-limit-tail-vanishing}, we conclude that
		\(P_\Phi f=f\)
		on \(E.\)
		Since \(E\subset\mathbb C^n\) was arbitrary, the identity holds on
		all of \(\mathbb C^n\).
	\end{proof}
	
	For relatively separated ordinary point sets, sampling and
	interpolation for \(\mathcal F_\Phi^p\) are independent of
	\(p\in[1,\infty]\), by
	\cite[Theorem~3.4]{MR4019089}. The theorem applies
	under the preceding current Hessian bounds. Since
	\(v_\Phi\asymp1\), the restriction norms used there are equivalent to the
	normalization \(\mathcal T_{\Gamma,p}^{\Phi}\) used here.
	
	For the prelimit spaces, put
	\[
	P_jh(u)
	:=
	\int_{\Omega_j}
	K_j(u,v)h(v)e^{-2\Psi_j(v)}\,dV(v).
	\]
	The following uniform tail estimate is what allows sampling inequalities
	to pass to the boundary limit.
	
	\begin{lemma}
		\label{lem:lp-density-projection-tails}
		There are constants \(C,c>0\), independent of \(j\), such that,
		for every \(L\geq0\),
		\begin{equation}\label{eq:lp-density-Schur-tail}
			\sup_{u\in\Omega_j}
			\int_{\{v\in\Omega_j:
				\mathrm d_{a_j}(u,v)\geq L\}}
			|K_j(u,v)|e^{-\Psi_j(u)-\Psi_j(v)}\,dV(v)
			\leq Ce^{-cL}.
		\end{equation}
		By symmetry, the same estimate holds after interchanging
		\(u\) and \(v\).
		Consequently, if \(E,G\subset\Omega_j\) are Borel sets and
		\(\inf_{u\in E,\,v\in G}
		\mathrm d_{a_j}(u,v)\geq L,\)
		then, for every \(1\leq p\leq\infty\) and every
		\(h\in L^p_{\Psi_j}\),
		\begin{equation}\label{eq:lp-density-offsupport-projection}
			\|\mathbf1_E P_j(\mathbf1_Gh)\|_{p,\Psi_j}
			\leq
			Ce^{-cL}\|\mathbf1_Gh\|_{p,\Psi_j}.
		\end{equation}
		In particular,
		\[
		\|P_jh\|_{p,\Psi_j}
		\leq C\|h\|_{p,\Psi_j},
		\qquad
		h\in L^p_{\Psi_j},
		\]
		where \(C\) is independent of \(j\), \(p\), and \(h\).
	\end{lemma}
	
	\begin{proof}
		Write
		\[
		\mathscr L_\psi(z,w)
		:=
		|K_\psi(z,w)|e^{-\psi(z)-\psi(w)}.
		\]
		The off-diagonal kernel estimate gives
		\[
		\mathscr L_\psi(z,w)
		\leq
		C\delta(z)^{-N_\beta/2}
		\delta(w)^{-N_\beta/2}
		e^{-c_0d_{\phi_\beta}(z,w)}.
		\]
		If \(d_{\phi_\beta}(z,w)\geq L\), then
		\[
		e^{-c_0d_{\phi_\beta}(z,w)}
		\leq
		e^{-c_0L/2}
		e^{-c_0d_{\phi_\beta}(z,w)/2}.
		\]
		Lemma~\ref{lem:exponential-weighted-integral}, applied with
		\(s=-N_\beta/2\)
		and
		\(\tau=c_0/2,\)
		therefore gives
		\begin{align*}
			&\int_{\{w\in\mathbb B_n:
				d_{\phi_\beta}(z,w)\geq L\}}
			\mathscr L_\psi(z,w)\,dV(w)\\
			&\quad\leq
			Ce^{-c_0L/2}
			\delta(z)^{-N_\beta/2}
			\int_{\mathbb B_n}
			\delta(w)^{-N_\beta/2}
			e^{-c_0d_{\phi_\beta}(z,w)/2}\,dV(w)\\
			&\quad\leq
			Ce^{-c_0L/2}
			\delta(z)^{-N_\beta/2}
			\delta(z)^{N_\beta/2}
			=
			Ce^{-c_0L/2}.
		\end{align*}
		This estimate is uniform in \(z\). Since
		\(\mathscr L_\psi(z,w)=\mathscr L_\psi(w,z)\)
		and \(d_{\phi_\beta}\) is symmetric, the corresponding estimate
		with \(z\) and \(w\) interchanged follows automatically.
		The kernel transformation formula gives
		\[
		|K_j(u,v)|e^{-\Psi_j(u)-\Psi_j(v)}
		=
		J_j\mathscr L_\psi(F_j(u),F_j(v)),
		\]
		while
		\[
		\mathrm d_{a_j}(u,v)
		=
		d_{\phi_\beta}(F_j(u),F_j(v)),
		\qquad
		dV(F_j(v))=J_j\,dV(v).
		\]
		Changing variables \(w=F_j(v)\) proves
		\eqref{eq:lp-density-Schur-tail}. Symmetry gives
		\begin{equation}\label{eq:lp-density-Schur-tail-reversed}
			\sup_{v\in\Omega_j}
			\int_{\{u\in\Omega_j:
				\mathrm d_{a_j}(u,v)\geq L\}}
			|K_j(u,v)|e^{-\Psi_j(u)-\Psi_j(v)}\,dV(u)
			\leq Ce^{-cL}.
		\end{equation}
		
		We now prove \eqref{eq:lp-density-offsupport-projection}.
		Put
		\(g(v):=h(v)e^{-\Psi_j(v)}.\)
		Multiplication by \(e^{-\Psi_j}\) is an isometry from
		\(L_{\Psi_j}^p\) onto \(L^p(\Omega_j,dV)\).
		Moreover,
		\begin{align*}
			e^{-\Psi_j(u)}
			\mathbf1_E(u)P_j(\mathbf1_Gh)(u)
			=
			\mathbf1_E(u)
			\int_G
			K_j(u,v)e^{-\Psi_j(u)-\Psi_j(v)}
			g(v)\,dV(v).
		\end{align*}
		If \(u\in E\) and \(v\in G\), then
		\(\mathrm d_{a_j}(u,v)\geq L\). Hence
		\eqref{eq:lp-density-Schur-tail} gives
		\begin{align*}
			\|
			e^{-\Psi_j}
			\mathbf1_E P_j(\mathbf1_Gh)
			\|_{L^\infty}
			\leq
			Ce^{-cL}
			\|\mathbf1_Gg\|_{L^\infty}.
		\end{align*}
		On the other hand, Tonelli's theorem and
		\eqref{eq:lp-density-Schur-tail-reversed} give
		\begin{align*}
			\|
			e^{-\Psi_j}
			\mathbf1_E P_j(\mathbf1_Gh)
			\|_{L^1}
			\leq
			\int_G|g(v)|
			\left(
			\int_E
			|K_j(u,v)|e^{-\Psi_j(u)-\Psi_j(v)}
			\,dV(u)
			\right)dV(v)
			\leq
			Ce^{-cL}\|\mathbf1_Gg\|_{L^1}.
		\end{align*}
		The Riesz--Thorin interpolation theorem now yields the same estimate
		on \(L^p(\Omega_j,dV)\) for every \(1<p<\infty\). Conjugating back
		by multiplication with \(e^{\Psi_j}\) proves
		\eqref{eq:lp-density-offsupport-projection}, including the two
		endpoints.
		
		Finally, taking
		\(E=G=\Omega_j,
		L=0,\)
		in \eqref{eq:lp-density-offsupport-projection} gives the uniform
		boundedness of \(P_j\) on every corresponding weighted
		\(L^p\)-space.
	\end{proof}
	
	\begin{lemma}
		\label{lem:lp-density-compact-input}
		Let \(h\) be a bounded measurable function with compact support in
		\(\mathbb C^n\). For all sufficiently large \(j\), set
		\(g_j=P_jh\), and set \(g=P_\Phi h\). Then, for every
		\(1\leq p\leq\infty\),
		\(g_j\rightarrow g\)
		locally uniformly,
		\(\|g_j\|_{p,\Psi_j}
		\rightarrow
		\|g\|_{p,\Phi},
		\|\mathcal T_{j,p}g_j\|_{\ell^p}
		\rightarrow
		\|\mathcal T_{\Gamma,p}^{\Phi}g\|_{\ell^p}.\)
	\end{lemma}
	
	\begin{proof}
		Choose \(R_0>0\) such that
		\(S:=\operatorname{supp}h
		\subset\mathbb B(0,R_0).\)
		Since the domains \(\Omega_j\) eventually contain every compact
		subset of \(\mathbb C^n\), one has
		\(\overline{\mathbb B(0,R_0)}
		\subset\Omega_j\)
		for all sufficiently large \(j\).
		Let \(E\subset\mathbb C^n\) be compact. For all sufficiently large
		\(j\), both \(E\) and \(S\) are contained in \(\Omega_j\). The local
		uniform convergences
		\(K_j\rightarrow K_\Phi\)
		on 
		\(\mathbb C^n\times\mathbb C^n\)
		and
		\(\Psi_j\rightarrow\Phi\)
		on 
		\(\mathbb C^n\)
		imply that
		\begin{equation}\label{eq:lp-density-compact-integrand-convergence}
			\sup_{\substack{u\in E\\v\in S}}
			\left|
			K_j(u,v)e^{-2\Psi_j(v)}
			-
			K_\Phi(u,v)e^{-2\Phi(v)}
			\right|
			\longrightarrow0.
		\end{equation}
		Indeed, \(K_j\to K_\Phi\) uniformly on \(E\times S\), while
		\(e^{-2\Psi_j}\to e^{-2\Phi}\) uniformly on \(S\); all these
		functions are therefore uniformly bounded on the corresponding
		compact sets.
		Since \(h\) is bounded and \(S\) has finite Euclidean volume,
		\eqref{eq:lp-density-compact-integrand-convergence} gives
		\begin{align*}
			\sup_{u\in E}|g_j(u)-g(u)|
			&\leq
			\int_{S} |h(v)|
			\sup_{u\in E}
			\left|
			K_j(u,v)e^{-2\Psi_j(v)}
			-
			K_\Phi(u,v)e^{-2\Phi(v)}
			\right|dV(v)\\
			&\leq
			\|h\|_{L^\infty}
			|S|
			\sup_{\substack{u\in E\\v\in S}}
			\left|
			K_j(u,v)e^{-2\Psi_j(v)}
			-
			K_\Phi(u,v)e^{-2\Phi(v)}
			\right|\\
			&\longrightarrow0.
		\end{align*}
		Because \(E\) was arbitrary, this proves
		that \(g_j\rightarrow g\)
		locally uniformly.
		
		We next verify the convergence of the norms of the input function.
		Suppose first that \(1\leq p<\infty\).
		The uniform convergence of \(\Psi_j\) to \(\Phi\) on \(S\) implies
		\[
		\sup_{u\in S}
		\left|
		e^{-p\Psi_j(u)}-e^{-p\Phi(u)}
		\right|
		\longrightarrow0.
		\]
		Consequently,
		\begin{align*}
			\left|
			\|h\|_{p,\Psi_j}^p-\|h\|_{p,\Phi}^p
			\right|
			&\leq
			\int_S|h(u)|^p
			\left|
			e^{-p\Psi_j(u)}-e^{-p\Phi(u)}
			\right|dV(u)\\
			&\leq
			\|h\|_{L^\infty}^p|S|
			\sup_{u\in S}
			\left|
			e^{-p\Psi_j(u)}-e^{-p\Phi(u)}
			\right|\\
			&\longrightarrow0.
		\end{align*}
		Taking \(p\)-th roots yields
		\(\|h\|_{p,\Psi_j}
		\rightarrow
		\|h\|_{p,\Phi}.\)
		For \(p=\infty\), one has
		\begin{align*}
			\left|
			\|h\|_{\infty,\Psi_j}
			-
			\|h\|_{\infty,\Phi}
			\right|
			&\leq
			\operatorname*{ess\,sup}_{u\in S}
			|h(u)|
			\left|
			e^{-\Psi_j(u)}-e^{-\Phi(u)}
			\right|\\
			&\leq
			\|h\|_{L^\infty}
			\sup_{u\in S}
			\left|
			e^{-\Psi_j(u)}-e^{-\Phi(u)}
			\right|\\
			&\longrightarrow0.
		\end{align*}
		Thus, for every \(1\leq p\leq\infty\),
		\(\|h\|_{p,\Psi_j}
		\rightarrow
		\|h\|_{p,\Phi}.\)
		
		Fix \(1\leq p\leq\infty\) and \(R>R_0+2\). Since
		\(\Omega_j\) eventually contains every compact subset of
		\(\mathbb C^n\), one has
		\(\overline{\mathbb B(0,R)}\subset\Omega_j\)
		for all sufficiently large \(j\). By the local convergence of the
		pullback metric to the Euclidean metric, for all sufficiently large
		\(j\), every piecewise \(C^1\) curve
		\(\gamma\) contained in \(\overline{\mathbb B(0,R)}\) satisfies
		\begin{equation}\label{eq:lp-density-local-length-lower}
			\ell_{\phi_\beta}(F_j\circ \gamma)
			\geq
			\frac12\int|\gamma'(t)|\,dt.
		\end{equation}
		Fix
		\(u\in\Omega_j\setminus\mathbb B(0,R),\)
		\(v\in S,\)
		and let \(\gamma:[0,1]\to\Omega_j\) be any piecewise \(C^1\)
		curve joining \(v\) to \(u\). Since \(|v|<R_0<R\leq|u|\), continuity of \(\gamma\)
		gives a first time \(t_R\in(0,1]\) such that
		\(|\gamma(t_R)|=R\).
		By the definition of \(t_R\), the curve segment
		\(\gamma|_{[0,t_R]}\) is contained in
		\(\overline{\mathbb B(0,R)}\). Hence
		\eqref{eq:lp-density-local-length-lower} gives
		\begin{align*}
			\ell_{\phi_\beta}(F_j\circ\gamma)
			&\geq
			\ell_{\phi_\beta}
			(F_j\circ\gamma|_{[0,t_R]})\\
			&\geq
			\frac12\int_0^{t_R}|\gamma'(t)|\,dt\\
			&\geq
			\frac12|\gamma(t_R)-v|\\
			&\geq
			\frac12\bigl(|\gamma(t_R)|-|v|\bigr)\\
			&\geq
			\frac12(R-R_0).
		\end{align*}
		Taking the infimum over all curves joining \(v\) to \(u\), and
		then over \(u\) and \(v\), yields
		\begin{equation}\label{eq:lp-density-support-distance}
			\inf_{\substack{
					u\in\Omega_j\setminus\mathbb B(0,R)\\
					v\in S}}
			\mathrm d_{a_j}(u,v)
			\geq
			\frac12(R-R_0).
		\end{equation}
		Since \(h=\mathbf1_Sh\) and \(g_j=P_jh\), we may apply
		\eqref{eq:lp-density-offsupport-projection} with
		\[
		E=\Omega_j\setminus\mathbb B(0,R),
		\qquad
		G=S,
		\qquad
		L=\frac12(R-R_0).
		\]
		After absorbing the factor \(1/2\) into the exponential constant,
		we obtain
		\[
		\|\mathbf1_{\Omega_j\setminus\mathbb B(0,R)}
		g_j\|_{p,\Psi_j}
		\leq
		Ce^{-c(R-R_0)}\|h\|_{p,\Psi_j}.
		\]
		Using
		\(\|h\|_{p,\Psi_j}
		\rightarrow
		\|h\|_{p,\Phi}\) and taking the upper limit
		as \(j\to\infty\), we get
		\begin{equation}\label{eq:lp-density-compact-norm-tail}
			\limsup_{j\to\infty}
			\|\mathbf1_{\Omega_j\setminus\mathbb B(0,R)}
			g_j\|_{p,\Psi_j}
			\leq
			Ce^{-c(R-R_0)}\|h\|_{p,\Phi}.
		\end{equation}
		
		We next establish the analogous estimate for
		\(g=P_\Phi h\). The kernel estimate
		\eqref{eq:lp-density-fock-kernel-decay} gives
		\[
		|K_\Phi(u,v)|e^{-\Phi(u)-\Phi(v)}
		\leq Ce^{-c_0|u-v|}.
		\]
		If \(u\notin\mathbb B(0,R)\) and \(v\in S\), then
		\(|u-v|\geq R-R_0.\)
		Splitting the exponential as
		\[
		e^{-c_0|u-v|}
		\leq
		e^{-c_0(R-R_0)/2}
		e^{-c_0|u-v|/2},
		\]
		and integrating first in \(v\) or first in \(u\), we obtain
		\begin{align*}
			\sup_{u\notin\mathbb B(0,R)}
			\int_S
			|K_\Phi(u,v)|e^{-\Phi(u)-\Phi(v)}\,dV(v)
			&\leq Ce^{-c(R-R_0)},\\
			\sup_{v\in S}
			\int_{\mathbb C^n\setminus\mathbb B(0,R)}
			|K_\Phi(u,v)|e^{-\Phi(u)-\Phi(v)}\,dV(u)
			&\leq Ce^{-c(R-R_0)}.
		\end{align*}
		The same \(L^1\)--\(L^\infty\) interpolation argument used in
		Lemma~\ref{lem:lp-density-projection-tails} therefore gives
		\begin{equation}\label{eq:lp-density-limit-norm-tail}
			\|\mathbf1_{\mathbb C^n\setminus\mathbb B(0,R)}
			g\|_{p,\Phi}
			\leq
			Ce^{-c(R-R_0)}\|h\|_{p,\Phi}.
		\end{equation}
		
		On the fixed ball \(\overline{\mathbb B(0,R)}\), the local uniform
		convergences \(g_j\to g\) and \(\Psi_j\to\Phi\) imply
		\(g_je^{-\Psi_j}
		\rightarrow
		ge^{-\Phi}\)
		uniformly on 
		\(\overline{\mathbb B(0,R)}.\)
		Indeed,
		\begin{align*}
			|g_je^{-\Psi_j}-ge^{-\Phi}|
			&\leq
			|g_j-g|e^{-\Psi_j}
			+
			|g|\,|e^{-\Psi_j}-e^{-\Phi}|,
		\end{align*}
		and both terms tend uniformly to zero there. Consequently,
		\begin{equation}\label{eq:lp-density-compact-inner-norm}
			\|\mathbf1_{\mathbb B(0,R)}g_j\|_{p,\Psi_j}
			\longrightarrow
			\|\mathbf1_{\mathbb B(0,R)}g\|_{p,\Phi}.
		\end{equation}
		For \(p<\infty\), this follows by integration over the fixed
		finite-volume ball; for \(p=\infty\), it follows directly from
		uniform convergence.
		
		By the reverse triangle inequality,
		\begin{align*}
			\left|
			\|g_j\|_{p,\Psi_j}-\|g\|_{p,\Phi}
			\right|
			&\leq
			\|\mathbf1_{\Omega_j\setminus\mathbb B(0,R)}
			g_j\|_{p,\Psi_j}\\
			&\quad+
			\left|
			\|\mathbf1_{\mathbb B(0,R)}g_j\|_{p,\Psi_j}
			-
			\|\mathbf1_{\mathbb B(0,R)}g\|_{p,\Phi}
			\right|\\
			&\quad+
			\|\mathbf1_{\mathbb C^n\setminus\mathbb B(0,R)}
			g\|_{p,\Phi}.
		\end{align*}
		This inequality is valid also for \(p=\infty\). Taking first
		\(j\to\infty\), using
		\eqref{eq:lp-density-compact-norm-tail},
		\eqref{eq:lp-density-limit-norm-tail}, and
		\eqref{eq:lp-density-compact-inner-norm}, and then letting
		\(R\to\infty\), proves
		\(\|g_j\|_{p,\Psi_j}
		\rightarrow
		\|g\|_{p,\Phi}.\)
		
		We now prove convergence of the discrete restriction norms. Suppose
		first that \(1\leq p<\infty\), and decrease \(r_p\), if necessary,
		so that Lemma~\ref{lem:strict-chart-consequences}\textup{(ii)}
		applies. For every fixed \(R>R_0+3\) and all sufficiently large
		\(j\),
		\begin{equation}\label{eq:lp-density-exterior-neighborhood}
			(\Omega_j\setminus\mathbb B(0,R))_{a_j}^{+r_p}
			\subset
			\Omega_j\setminus
			\overline{\mathbb B(0,R-1)}.
		\end{equation}
		Apply \eqref{eq:lp-density-local-restriction} with
		\(E=\Omega_j\setminus\mathbb B(0,R).\)
		Since \(g_j\) is holomorphic on all of \(\Omega_j\),
		\eqref{eq:lp-density-exterior-neighborhood} gives
		\begin{align*}
			&\left(
			\sum_{\gamma\in
				\Gamma_j\setminus\mathbb B(0,R)}
			|g_j(\gamma)|^pe^{-p\Psi_j(\gamma)}v_j(\gamma)
			\right)^{1/p}\\
			&\leq
			C_{p,\Lambda}
			\left(
			\int_{
				(\Omega_j\setminus\mathbb B(0,R))_{a_j}^{+r_p}}
			|g_j(u)|^pe^{-p\Psi_j(u)}\,dV(u)
			\right)^{1/p}\\
			&\leq
			C_{p,\Lambda}
			\|\mathbf1_{\Omega_j\setminus\mathbb B(0,R-1)}
			g_j\|_{p,\Psi_j}.
		\end{align*}
		Apply \eqref{eq:lp-density-compact-norm-tail} with \(R-1\) in
		place of \(R\). Since
		\[
		e^{-c((R-1)-R_0)}
		\leq
		Ce^{-c(R-R_0)},
		\]
		after enlarging the constant we obtain
		\begin{equation}\label{eq:lp-density-compact-discrete-tail}
			\limsup_{j\to\infty}
			\left(
			\sum_{\gamma\in
				\Gamma_j\setminus\mathbb B(0,R)}
			|g_j(\gamma)|^pe^{-p\Psi_j(\gamma)}v_j(\gamma)
			\right)^{1/p}
			\leq
			C_{p,\Lambda}e^{-c(R-R_0)}
			\|h\|_{p,\Phi}.
		\end{equation}
		When \(p=\infty\), no local restriction estimate is needed. Directly,
		\begin{align}
			\sup_{\gamma\in
				\Gamma_j\setminus\mathbb B(0,R)}
			|g_j(\gamma)|e^{-\Psi_j(\gamma)}
			&\leq
			\|\mathbf1_{\Omega_j\setminus\mathbb B(0,R)}
			g_j\|_{\infty,\Psi_j}.
			\label{eq:lp-density-compact-discrete-tail-infinity}
		\end{align}
		Thus \eqref{eq:lp-density-compact-norm-tail} also controls the
		prelimit discrete tail at the endpoint.
		
		We next compare the discrete norms on a fixed ball. Choose
		arbitrarily large radii \(R\) satisfying
		\(\nu_\Gamma(\partial\mathbb B(0,R))=0.\)
		Such radii exist because a locally finite measure can assign
		positive mass to at most countably many spheres centered at the
		origin. Since \(s_j\to\infty\), for every fixed \(R>0\) and all
		sufficiently large \(j\), the truncated measure
		\(\widehat\nu_j\) agrees on
		\(\overline{\mathbb B(0,R)}\)  with the full counting measure
		\(\nu_{\Gamma_j}\).
		For \(p<\infty\), put
		\[
		\varphi_j(u)
		=
		|g_j(u)|^pe^{-p\Psi_j(u)}v_j(u),
		\qquad
		\varphi(u)
		=
		|g(u)|^pe^{-p\Phi(u)}v_\Phi(u).
		\]
		The local uniform convergences of \(g_j\), \(\Psi_j\), and \(v_j\)
		imply
		\(\varphi_j\rightarrow\varphi\)
		uniformly on a fixed neighborhood of
		\(\overline{\mathbb B(0,R)}\). Hence
		Lemma~\ref{lem:strict-atomic-matching}\textup{(iv)}, applied with
		\(U=\mathbb B(0,R)\), gives
		\begin{align}
			\sum_{\gamma\in\Gamma_j\cap\mathbb B(0,R)}
			|g_j(\gamma)|^pe^{-p\Psi_j(\gamma)}v_j(\gamma)
			\longrightarrow
			\sum_{\gamma\in\Gamma\cap\mathbb B(0,R)}
			|g(\gamma)|^pe^{-p\Phi(\gamma)}v_\Phi(\gamma).
			\label{eq:lp-density-compact-inner-samples}
		\end{align}
		Taking \(p\)-th roots gives convergence of the corresponding
		interior \(\ell^p\)-norms.
		For \(p=\infty\), Lemma~
		\ref{lem:strict-atomic-matching}\textup{(iii)} labels all points of
		\(\Gamma_j\cap\mathbb B(0,R)\), counting multiplicities, as
		\[
		\gamma_{1,j},\ldots,\gamma_{N,j},
		\qquad
		\gamma_{t,j}\longrightarrow\gamma_t,
		\]
		where
		\(\gamma_1,\ldots,\gamma_N\) list the points of
		\(\Gamma\cap\mathbb B(0,R)\). The local uniform convergence
		\(g_je^{-\Psi_j}\rightarrow ge^{-\Phi}\)
		then gives, for each \(t\),
		\[
		g_j(\gamma_{t,j})e^{-\Psi_j(\gamma_{t,j})}
		\longrightarrow
		g(\gamma_t)e^{-\Phi(\gamma_t)}.
		\]
		Because only finitely many points occur in the ball,
		\begin{align}
			\max_{\gamma\in\Gamma_j\cap\mathbb B(0,R)}
			|g_j(\gamma)|e^{-\Psi_j(\gamma)}
			\longrightarrow
			\max_{\gamma\in\Gamma\cap\mathbb B(0,R)}
			|g(\gamma)|e^{-\Phi(\gamma)}.
			\label{eq:lp-density-compact-inner-samples-infinity}
		\end{align}
		The maximum over an empty set is understood to be zero.
		
		It remains to show that the limiting discrete tails vanish. If
		\(p<\infty\), then
		\eqref{eq:lp-density-limit-upper} gives
		\(\mathcal T_{\Gamma,p}^{\Phi}g\in\ell^p(\Gamma).\)
		Therefore
		\begin{equation}\label{eq:lp-density-limit-discrete-tail}
			\left(
			\sum_{\gamma\in
				\Gamma\setminus\mathbb B(0,R)}
			|g(\gamma)|^pe^{-p\Phi(\gamma)}v_\Phi(\gamma)
			\right)^{1/p}
			\longrightarrow0
			\qquad (R\to\infty).
		\end{equation}
		If \(p=\infty\), then for \(|u|>R\) and \(v\in S\),
		\(|u-v|\geq R-R_0\). Hence
		\eqref{eq:lp-density-fock-kernel-decay} gives
		\begin{align*}
			|g(u)|e^{-\Phi(u)}
			\leq
			C\int_S
			e^{-c|u-v|}
			|h(v)|e^{-\Phi(v)}\,dV(v)
			\leq
			Ce^{-c(R-R_0)}
			\int_S|h(v)|e^{-\Phi(v)}\,dV(v).
		\end{align*}
		Consequently,
		\begin{equation}\label{eq:lp-density-limit-discrete-tail-infinity}
			\sup_{\gamma\in
				\Gamma\setminus\mathbb B(0,R)}
			|g(\gamma)|e^{-\Phi(\gamma)}
			\longrightarrow0\qquad (R\to\infty).
		\end{equation}
		
		Finally, for every continuity radius \(R\), the reverse triangle
		inequality gives
		\begin{align*}
			\left|
			\|\mathcal T_{j,p}g_j\|_{\ell^p}
			-
			\|\mathcal T_{\Gamma,p}^{\Phi}g\|_{\ell^p}
			\right|
			&\leq
			\|
			\mathbf1_{\Gamma_j\setminus\mathbb B(0,R)}
			\mathcal T_{j,p}g_j
			\|_{\ell^p}\\
			&\quad+
			\left|
			\|
			\mathbf1_{\Gamma_j\cap\mathbb B(0,R)}
			\mathcal T_{j,p}g_j
			\|_{\ell^p}
			-
			\|
			\mathbf1_{\Gamma\cap\mathbb B(0,R)}
			\mathcal T_{\Gamma,p}^{\Phi}g
			\|_{\ell^p}
			\right|\\
			&\quad+
			\|
			\mathbf1_{\Gamma\setminus\mathbb B(0,R)}
			\mathcal T_{\Gamma,p}^{\Phi}g
			\|_{\ell^p}.
		\end{align*}
		Here the same notation is used for \(p=\infty\), with
		\(\ell^\infty\)-norms. Letting first \(j\to\infty\), the middle
		term tends to zero by
		\eqref{eq:lp-density-compact-inner-samples} or
		\eqref{eq:lp-density-compact-inner-samples-infinity}. The first
		term is controlled by
		\eqref{eq:lp-density-compact-discrete-tail} or
		\eqref{eq:lp-density-compact-discrete-tail-infinity}, while the
		last term tends to zero by
		\eqref{eq:lp-density-limit-discrete-tail} or
		\eqref{eq:lp-density-limit-discrete-tail-infinity}. Letting
		\(R\to\infty\) through continuity radii therefore proves
		\(\|\mathcal T_{j,p}g_j\|_{\ell^p}
		\rightarrow
		\|\mathcal T_{\Gamma,p}^{\Phi}g\|_{\ell^p}.\)
	\end{proof}
	
	\subsection{Sampling and interpolation under boundary limits}
	We now show that sampling and interpolation pass to the limiting
	generalized Fock spaces obtained by boundary rescaling. For sampling,
	the preceding convergence result for compactly supported inputs allows
	us to pass both the function norms and the discrete restriction norms
	to the limit. For interpolation, we use normal-family compactness and
	the matching of finite interpolation data. Multiplicities must be
	retained in the sampling limit, whereas interpolation forces the
	limiting counting measure to be simple.
	\begin{proposition}
		\label{prop:lp-density-sampling-tangents}
		Let \(1\leq p\leq\infty\), and suppose that \(\Lambda\) is
		sampling for \(A_\psi^p\). If \(p=\infty\), assume in addition
		that \(\Lambda\) is kernel-Bessel. Then every boundary limit
		\((\Gamma,\Phi)\) is sampling for \(\mathcal F_\Phi^p\), with
		multiplicities counted. Its reduced set
		\(\Gamma_{\mathrm{red}}\) is also sampling for
		\(\mathcal F_\Phi^p\).
	\end{proposition}
	
	\begin{proof}
		When \(1\leq p<\infty\), the kernel-Bessel property follows from
		the upper sampling inequality by
		Lemma~\ref{lem:lp-density-counting}\textup{(i)}. For
		\(p=\infty\), it is part of the assumptions.
		Let \(A_p>0\) be a lower sampling bound for \(\Lambda\). If \(h\) is
		bounded and compactly supported, apply the transported sampling
		inequality to \(g_j=P_jh\). By
		Lemmas~\ref{lem:lp-density-coordinate-isometries} and
		\ref{lem:lp-density-compact-input}, passage to the limit gives
		\begin{equation}\label{eq:lp-density-sampling-projected-input}
			A_p\|P_\Phi h\|_{p,\Phi}
			\leq
			\|\mathcal T_{\Gamma,p}^{\Phi}P_\Phi h\|_{\ell^p}.
		\end{equation}
		
		Suppose first that \(p<\infty\). Choose
		\(\chi\in C_c^\infty(\mathbb C^n)\) with
		\(0\leq\chi\leq1\), \(\chi=1\) on \(\mathbb B(0,1)\), and
		\(\operatorname{supp}\chi\subset\mathbb B(0,2)\), and put
		\(\chi_R(u)=\chi(u/R)\). For \(f\in\mathcal F_\Phi^p\), the function
		\(h_R=\chi_Rf\) is bounded and compactly supported. Since
		\(P_\Phi f=f\) and \(P_\Phi\) is bounded on the weighted
		\(L^p\)-space,
		\[
		\|P_\Phi h_R-f\|_{p,\Phi}
		\leq
		C_p\|(1-\chi_R)f\|_{p,\Phi}
		\longrightarrow0\qquad (R\to\infty).
		\]
		The upper restriction estimate
		\eqref{eq:lp-density-limit-upper} permits passage to the limit in
		\eqref{eq:lp-density-sampling-projected-input}. This proves the lower
		sampling inequality for every \(f\in\mathcal F_\Phi^p\); the upper
		one is \eqref{eq:lp-density-limit-upper}.
		
		For \(p=\infty\), norm approximation by the cutoffs \(\chi_Rf\) need
		not hold. Instead, the reproducing formula gives
		\[
		P_\Phi(\chi_Rf)(u)-\chi_R(u)f(u)
		=
		\int_{\mathbb C^n}
		K_\Phi(u,v)
		\bigl(\chi_R(v)-\chi_R(u)\bigr)
		f(v)e^{-2\Phi(v)}\,dV(v).
		\]
		The integral is absolutely convergent. Since
		\(|\chi_R(v)-\chi_R(u)|\leq C|u-v|/R\),
		\eqref{eq:lp-density-fock-kernel-decay} gives
		\begin{equation}\label{eq:lp-density-endpoint-commutator}
			\|P_\Phi(\chi_Rf)-\chi_Rf\|_{\infty,\Phi}
			\leq
			\frac{C}{R}\|f\|_{\infty,\Phi}.
		\end{equation}
		Applying \eqref{eq:lp-density-sampling-projected-input} to
		\(h_R=\chi_Rf\) and using
		\eqref{eq:lp-density-endpoint-commutator} yields
		\[
		A_\infty
		\left(
		\|\chi_Rf\|_{\infty,\Phi}
		-\frac{C}{R}\|f\|_{\infty,\Phi}
		\right)
		\leq
		\sup_{\gamma\in\Gamma}|f(\gamma)|e^{-\Phi(\gamma)}
		+\frac{C}{R}\|f\|_{\infty,\Phi}.
		\]
		Now \(\|\chi_Rf\|_{\infty,\Phi}\to\|f\|_{\infty,\Phi}\): the
		upper bound is immediate, while any fixed point belongs to the region
		where \(\chi_R=1\) for all large \(R\). Letting \(R\to\infty\)
		proves the endpoint lower inequality. The endpoint upper inequality is
		automatic from the definition of the weighted supremum norm.
		
		Finally, Lemma~\ref{lem:strict-tangent-bessel-multiplicity} gives a
		uniform integer \(M_0\) such that
		\(\nu_\Gamma\leq M_0\nu_{\Gamma_{\mathrm{red}}}.\)
		For finite \(p\), this inequality shows that the lower sampling bound
		for the multiset yields a lower bound for the reduced set, diminished
		by at most the factor \(M_0^{1/p}\); its upper bound follows by
		discarding repetitions. For \(p=\infty\), repetitions do not change
		the restriction norm. Hence \(\Gamma_{\mathrm{red}}\) is sampling.
	\end{proof}
	
	\begin{proposition}
		\label{prop:lp-density-interpolation-tangents}
		Let \(1\leq p\leq\infty\), and suppose that \(\Lambda\) is
		interpolating for \(A_\psi^p\). Then every boundary limit
		\((\Gamma,\Phi)\) is simple and interpolating for
		\(\mathcal F_\Phi^p\).
	\end{proposition}
	
	\begin{proof}
		Lemma~\ref{lem:lp-density-counting} implies that \(\Lambda\) is
		kernel-Bessel, so the boundary limits described above are available. By
		Lemma~\ref{lem:lp-density-coordinate-isometries}, the maps
		\(\mathcal T_{j,p}\) have a common interpolation constant \(C_I\).
		
		We first record the normal-family step. If
		\(\|f_j\|_{p,\Psi_j}\leq C\), then \(\{f_j\}\) is locally uniformly
		bounded for all large \(j\). For finite \(p\), this follows from the
		ordinary submean inequality and the local uniform boundedness of
		\(\Psi_j\); for \(p=\infty\), it follows directly from the norm
		bound. Montel's theorem and a diagonal extraction over Euclidean balls
		give a subsequence converging locally uniformly to an entire function
		\(f\). Fatou's lemma on fixed balls, followed by exhaustion, gives
		\begin{equation*}
			\|f\|_{p,\Phi}
			\leq
			\liminf_{j\to\infty}\|f_j\|_{p,\Psi_j}\leq C
		\end{equation*}
		for finite \(p\); for \(p=\infty\), the same conclusion follows
		pointwise and then by taking the supremum.
		
		The limiting counting measure has no multiple atoms. Otherwise,
		Lemma~\ref{lem:strict-atomic-matching}\textup{(ii)} would give distinct
		points \(\gamma_j,\gamma_j'\in\Gamma_j\) such that
		\(\gamma_j,\gamma_j'\to u\). Interpolate normalized data equal to one
		at \(\gamma_j\) and zero at every other point of \(\Gamma_j\), with
		\(\|f_j\|_{p,\Psi_j}\leq C_I\). Passing to a normal-family
		subsequence, \eqref{eq:lp-density-volume-covariance} gives
		\[
		f_j(\gamma_j)
		=
		e^{\Psi_j(\gamma_j)}v_j(\gamma_j)^{-1/p}
		\longrightarrow
		e^{\Phi(u)}v_\Phi(u)^{-1/p}\neq0,
		\qquad
		f_j(\gamma_j')=0,
		\]
		contradicting local uniform convergence. Thus \(\Gamma\) is simple.
		
		Let \(c\) be supported on the finite subset
		\(\{\gamma_1,\ldots,\gamma_N\}\subset\Gamma\). By
		Lemma~\ref{lem:strict-atomic-matching}\textup{(ii)}, choose distinct
		\(\gamma_{1,j},\ldots,\gamma_{N,j}\in\Gamma_j\) with
		\(\gamma_{k,j}\to\gamma_k\). Prescribe the normalized data
		\(c(\gamma_k)\) at \(\gamma_{k,j}\) and zero at all other points of
		\(\Gamma_j\). The resulting interpolants satisfy
		\(\|f_j\|_{p,\Psi_j}
		\leq
		C_I\|c\|_{\ell^p(\Gamma)}.\)
		A normal-family subsequence, still denoted by \(\{f_j\}\),
		converges locally uniformly to an entire function \(f\) such that
		\[
		\|f\|_{p,\Phi}
		\leq
		C_I\|c\|_{\ell^p(\Gamma)}.
		\]
		For each \(1\leq k\leq N\), the prescribed data give
		\[
		f_j(\gamma_{k,j})
		e^{-\Psi_j(\gamma_{k,j})}
		v_j(\gamma_{k,j})^{1/p}
		=
		c(\gamma_k),
		\]
		where \(v_j^{1/\infty}=1\) when \(p=\infty\).
		Since \(\gamma_{k,j}\to\gamma_k\), while
		\(f_j\to f\), \(\Psi_j\to\Phi\), and \(v_j\to v_\Phi\)
		locally uniformly, it follows that
		\[
		f(\gamma_k)e^{-\Phi(\gamma_k)}
		v_\Phi(\gamma_k)^{1/p}
		=
		c(\gamma_k),
		\qquad 1\leq k\leq N.
		\]
		It remains to verify that the normalized values of \(f\) vanish at
		every point of
		\(\Gamma\setminus\{\gamma_1,\ldots,\gamma_N\}\). Fix such a point
		\(\eta\). Applying
		Lemma~\ref{lem:strict-atomic-matching}\textup{(ii)} along the
		subsequence under consideration, choose
		\(\eta_j\in\Gamma_j\) such that
		\(\eta_j\rightarrow\eta.\)
		Because
		\(\eta\neq\gamma_k\) for \(1\leq k\leq N\), while
		\(\eta_j\to\eta\) and
		\(\gamma_{k,j}\to\gamma_k\), one has
		\[
		\eta_j\notin
		\{\gamma_{1,j},\ldots,\gamma_{N,j}\}
		\]
		for all sufficiently large \(j\). The interpolation data prescribed
		on \(\Gamma_j\) therefore give
		\[
		f_j(\eta_j)e^{-\Psi_j(\eta_j)}
		v_j(\eta_j)^{1/p}
		=0.
		\]
		Passing to the limit yields
		\[
		f(\eta)e^{-\Phi(\eta)}
		v_\Phi(\eta)^{1/p}
		=0.
		\]
		Since \(e^{-\Phi(\eta)}v_\Phi(\eta)^{1/p}>0\), this is equivalent to
		\(f(\eta)=0\). As \(\eta\) was arbitrary, \(f\) has normalized value
		zero at every point of
		\(\Gamma\setminus\{\gamma_1,\ldots,\gamma_N\}\). Consequently,
		\[
		\mathcal T_{\Gamma,p}^{\Phi}f=c,
		\qquad
		\|f\|_{p,\Phi}
		\leq
		C_I\|c\|_{\ell^p(\Gamma)}.
		\]
		
		It remains to treat general data. If \(\Gamma\) is finite, the preceding
		argument already completes the proof. Otherwise, enumerate the locally
		finite set as
		\(\Gamma=\{\gamma_1,\gamma_2,\ldots\}\), and let \(c^{(N)}\) agree
		with \(c\) on \(\{\gamma_1,\ldots,\gamma_N\}\) and vanish elsewhere.
		The finite-data construction gives \(f_N\in\mathcal F_\Phi^p\) with
		\[
		\mathcal T_{\Gamma,p}^{\Phi}f_N=c^{(N)},
		\qquad
		\|f_N\|_{p,\Phi}
		\leq
		C_I\|c\|_{\ell^p}.
		\]
		A normal-family subsequence converges locally uniformly to some
		\(f\in\mathcal F_\Phi^p\) with the same norm bound. For each fixed
		\(k\), the normalized value of \(f_N\) at \(\gamma_k\) equals
		\(c(\gamma_k)\) whenever \(N\geq k\); hence
		\(\mathcal T_{\Gamma,p}^{\Phi}f=c\). This argument is also valid for
		\(p=\infty\): the finite truncations need not converge to \(c\) in
		\(\ell^\infty\), because only their uniform boundedness and eventual
		stabilization at each fixed point are used.
		
		The restriction operator is bounded by
		\eqref{eq:lp-density-limit-upper} for finite \(p\), and is contractive
		for \(p=\infty\). It is therefore bounded and onto.
	\end{proof}
	
	\subsection{Proof of the strict density theorem}
	
	\begin{proof}[Proof of Theorem~\ref{thm:lp-strict-boundary-density}]
		Suppose first that \(\Lambda\) is sampling and kernel-Bessel. This
		includes every finite-\(p\) sampling set, by
		Lemma~\ref{lem:lp-density-counting}\textup{(i)}. Form the hull
		\(\mathfrak H\) associated with \(\Lambda\). By
		Lemmas~\ref{lem:general-density-identification} and
		\ref{lem:general-critical-extraction}, there is a state
		\(h_-=(\nu_\Gamma,b)\in\mathfrak H\)
		such that
		\[
		D_{h_-}^-
		=d_{\mathfrak H}^-
		=D_{\psi,\partial}^-(\Lambda).
		\]
		Proposition~\ref{prop:general-measure-hull} supplies a realizing
		potential \(\Phi\) and a realizing boundary sequence. Thus
		\((\Gamma,\Phi)\) is a boundary limit,
		\[
		b(u)=K_\Phi(u,u)e^{-2\Phi(u)},
		\qquad
		D_\Phi^-(\Gamma)=D_{h_-}^-.
		\]
		By Proposition~\ref{prop:lp-density-sampling-tangents}, the ordinary
		point set \(\Gamma_{\mathrm{red}}\) is sampling for
		\(\mathcal F_\Phi^p\). By Lemma~\ref{lem:strict-tangent-bessel-multiplicity},
		the reduced set \(\Gamma_{\mathrm{red}}\) is relatively separated. The universality theorem
		\cite[Theorem~3.4]{MR4019089} makes it sampling for
		\(\mathcal F_\Phi^2\), so \eqref{eq:strict-fock-theorem} gives
		\[
		1
		<D_\Phi^-(\Gamma_{\mathrm{red}})
		\leq D_\Phi^-(\Gamma)
		=D_{h_-}^-
		=D_{\psi,\partial}^-(\Lambda).
		\]
		
		If \(p=\infty\) and \(\Lambda\) is not kernel-Bessel,
		Lemma~\ref{lem:lp-density-counting}\textup{(ii)} supplies a separated
		sampling subset \(\Lambda_0\subset\Lambda\). The set \(\Lambda_0\)
		is kernel-Bessel, so the preceding argument gives
		\(D_{\psi,\partial}^-(\Lambda_0)>1\). Monotonicity of the point counts
		then yields
		\[
		D_{\psi,\partial}^-(\Lambda)
		\geq
		D_{\psi,\partial}^-(\Lambda_0)
		>1.
		\]
		This proves \textup{(i)}.
		
		Suppose now that \(\Lambda\) is interpolating for \(A_\psi^p\). It is
		kernel-Bessel by Lemma~\ref{lem:lp-density-counting}. For the hull
		associated with \(\Lambda\), choose, by
		Lemmas~\ref{lem:general-density-identification} and
		\ref{lem:general-critical-extraction}, a state
		\(h_+=(\nu_\Gamma,b)\in\mathfrak H\)
		satisfying
		\[
		D_{h_+}^+
		=d_{\mathfrak H}^+
		=D_{\psi,\partial}^+(\Lambda).
		\]
		Choose a realizing potential \(\Phi\) and a realizing boundary
		sequence. Then \((\Gamma,\Phi)\) is a boundary limit and
		\[
		D_\Phi^+(\Gamma)=D_{h_+}^+.
		\]
		Proposition~\ref{prop:lp-density-interpolation-tangents} shows that
		\(\Gamma\) is simple and interpolating for \(\mathcal F_\Phi^p\).
		By the universality theorem \cite[Theorem~3.4]{MR4019089} it is interpolating for
		\(\mathcal F_\Phi^2\), and \eqref{eq:strict-fock-theorem} gives
		\[
		D_{\psi,\partial}^+(\Lambda)
		=D_{h_+}^+
		=D_\Phi^+(\Gamma)
		<1.
		\]
		This proves \textup{(ii)}.
	\end{proof}
	
	\begin{corollary}\label{cor:lp-density-no-common-sequence}
		For any \(p,q\in[1,\infty]\), no point set is simultaneously
		sampling for \(A_\psi^p\) and interpolating for \(A_\psi^q\).
	\end{corollary}
	
	\begin{proof}
		The two assumptions would imply
		\(D_{\psi,\partial}^-(\Lambda)>1\) and
		\(D_{\psi,\partial}^+(\Lambda)<1\), contradicting
		\(D_{\psi,\partial}^-(\Lambda)\leq D_{\psi,\partial}^+(\Lambda)\).
	\end{proof}

	\section{Near-critical sampling and interpolation sets}
	\label{sec:near-critical-density}
	
	We prove that the threshold in the strict necessary density inequalities is
	optimal. The construction uses a single Fekete set for balanced perturbations
	of a base potential and works simultaneously throughout the Banach range.
	We keep the metric \(d_{\phi_\beta}\), the balls \(B(a,R)\), and the
	order of limits in the boundary densities fixed when the potential varies.
	
	\begin{theorem}\label{thm:near-critical-density}
		Suppose that \(\psi\) satisfies
		\eqref{eq:intro-Hessian-comparison}.
		For every \(0<\varepsilon<1\), there exist sets
		\(S_\varepsilon,I_\varepsilon\subset\mathbb B_n\),
		separated and relatively dense with respect to
		\(d_{\phi_\beta}\), such that \(S_\varepsilon\) is sampling
		and \(I_\varepsilon\) is interpolating for \(A_\psi^p\),
		simultaneously for all \(1\leq p\leq\infty\), and
		\begin{align}
			1&<D_{\psi,\partial}^-(S_\varepsilon)
			\leq D_{\psi,\partial}^+(S_\varepsilon)
			<1+\varepsilon,
			\label{eq:nc-main-sampling}\\
			1-\varepsilon
			&<D_{\psi,\partial}^-(I_\varepsilon)
			\leq D_{\psi,\partial}^+(I_\varepsilon)<1.
			\label{eq:nc-main-interpolation}
		\end{align}
		In particular, for each \(1\leq p\leq\infty\),
		\[
		\inf_{S\text{ sampling for }A_\psi^p}
		D_{\psi,\partial}^+(S)
		=
		\sup_{I\text{ interpolating for }A_\psi^p}
		D_{\psi,\partial}^-(I)
		=1,
		\]
		and neither the infimum nor the supremum is attained.
	\end{theorem}
	
	\subsection{Intrinsic measure and a Fekete construction}
	
	Recall \(N_\beta=n(\beta+1)+1\) and the model measure
	\(d\nu_\beta\) from \eqref{eq:dens-model-measure}. Put
	\[
	\mathfrak v_\beta(z):=\delta(z)^{N_\beta}.
	\]
	Then \(d\nu_\beta(z)=\mathfrak v_\beta(z)^{-1}\,dV(z)\).
	We call a potential \(\eta\in C^2(\mathbb B_n;\mathbb R)\)
	admissible if
	\begin{equation}\label{eq:nc-admissible}
		m_\eta H_{\phi_\beta}\leq H_\eta\leq M_\eta H_{\phi_\beta},
		\qquad 0<m_\eta\leq M_\eta<\infty.
	\end{equation}
	We retain the definitions of \(v_\eta\) and \(\lambda_\eta\), with
	\(\eta\) in place of \(\psi\), and write
	\(b_\eta(z):=v_\eta(z)^{-1}=K_\eta(z,z)e^{-2\eta(z)}\).
	We use \(\mathcal T_{\Lambda,p}^{\eta}\) for the restriction map
	\eqref{eq:lp-density-restriction} with \(\eta\) in place of \(\psi\).
	Thus \(v_\eta\asymp \mathfrak v_\beta\), for each admissible \(\eta\).
	
	Here are the geometric and analytic facts used in the construction.
	For every sufficiently small fixed \(r>0\), the local comparisons in
	Section~\ref{sec2} give
	\begin{equation}\label{eq:nc-small-volume}
		|B(z,r)|\asymp_r \mathfrak v_\beta(z),\qquad
		\mathfrak v_\beta(\zeta)\asymp_r \mathfrak v_\beta(z)\quad(\zeta\in B(z,r)),\qquad
		\nu_\beta(B(z,r))\asymp_r1.
	\end{equation}
	Lemma~\ref{lem:radial-x-control}, with \(x(z)=\delta(z)^{-\beta/2}\), implies
	properness of \((\mathbb B_n,d_{\phi_\beta})\) and the global comparison
	\begin{equation}\label{eq:nc-volume-ratio}
		(1+d_{\phi_\beta}(z,\zeta))^{-2N_\beta/\beta}
		\leq\frac{\mathfrak v_\beta(z)}{\mathfrak v_\beta(\zeta)}
		\leq(1+d_{\phi_\beta}(z,\zeta))^{2N_\beta/\beta},\qquad z,\zeta\in\mathbb B_n.
	\end{equation}
	Indeed, \(x\geq1\), \(|x(z)-x(\zeta)|\leq d_{\phi_\beta}(z,\zeta)\), and
	\(\mathfrak v_\beta=x^{-2N_\beta/\beta}\). The same radial estimate places every closed metric ball
	inside a compact Euclidean subset of \(\mathbb B_n\).
	Since \(d_{\phi_\beta}\) induces the Euclidean topology,
	these closed balls are compact.
	
	For each \(a>0\),
	Lemma~\ref{lem:exponential-weighted-integral}, applied with
	\(s=-N_\beta\) and \(\tau=a\), gives
	\begin{equation}\label{eq:nc-x-control}
		\sup_{z\in\mathbb B_n}
		\int_{\mathbb B_n}
		e^{-a d_{\phi_\beta}(z,\zeta)}\,d\nu_\beta(\zeta)
		\leq C_a<\infty.
	\end{equation}
	Here \(C_a\) depends only on \(a,\beta\), and \(n\).
	Let \(\Sigma\subset\mathbb B_n\) be separated with respect to
	\(d_{\phi_\beta}\). Choose a sufficiently small \(r>0\) such that
	the balls \(B(\lambda,r)\), \(\lambda\in\Sigma\),
	are pairwise disjoint. By \eqref{eq:nc-small-volume}, there is
	\(c_r>0\) such that
	\[
	\nu_\beta(B(\lambda,r))\geq c_r,
	\qquad \lambda\in\Sigma.
	\]
	The triangle inequality therefore gives, for every \(z\in\mathbb B_n\),
	\begin{align*}
		\sum_{\lambda\in\Sigma}
		e^{-a d_{\phi_\beta}(z,\lambda)}
		\leq
		\frac{e^{ar}}{c_r}
		\sum_{\lambda\in\Sigma}
		\int_{B(\lambda,r)}
		e^{-a d_{\phi_\beta}(z,\zeta)}\,d\nu_\beta(\zeta)
		\leq
		\frac{e^{ar}}{c_r}
		\int_{\mathbb B_n}
		e^{-a d_{\phi_\beta}(z,\zeta)}\,d\nu_\beta(\zeta).
	\end{align*}
	Consequently,
	\begin{equation}\label{eq:nc-discrete-moment}
		\sup_{z\in\mathbb B_n}
		\sum_{\lambda\in\Sigma}
		e^{-a d_{\phi_\beta}(z,\lambda)}
		\leq C_{a,\Sigma}<\infty,
		\qquad a>0.
	\end{equation}
	The constant \(C_{a,\Sigma}\) depends only on \(a,\beta,n\),
	and a positive lower bound for the separation of \(\Sigma\).
	For each \(a>0\), applying
	\eqref{eq:nc-x-control} and \eqref{eq:nc-discrete-moment}
	with \(a/2\) gives exponential tail bounds
	\(O(e^{-aR/2})\) outside \(B(z,R)\),
	uniformly in \(z\in\mathbb B_n\).
	
	For every admissible \(\eta\),
	Lemma~\ref{lem:kernel-near-diagonal-upper} and
	Corollary~\ref{cor:kernel-diagonal-lower}, applied with
	\(\eta\) in place of \(\psi\), give
	\begin{equation}\label{eq:nc-diagonal}
		K_\eta(z,z)e^{-2\eta(z)}
		\asymp \mathfrak v_\beta(z)^{-1},
		\qquad z\in\mathbb B_n.
	\end{equation}
	Moreover, taking square roots in
	Theorem~\ref{thm:kernel-off-diagonal-upper} yields constants
	\(C,a>0\) such that
	\begin{equation}\label{eq:nc-kernel-decay}
		|K_\eta(z,\zeta)|e^{-\eta(z)-\eta(\zeta)}
		\leq
		\frac{Ce^{-a d_{\phi_\beta}(z,\zeta)}}
		{\sqrt{\mathfrak v_\beta(z)\mathfrak v_\beta(\zeta)}},
		\qquad z,\zeta\in\mathbb B_n.
	\end{equation}
	The constants depend only on \(\beta,n\), and the Hessian
	comparison constants for \(\eta\).
	
	For every admissible \(\eta\) and every sufficiently small
	fixed \(r>0\), Proposition~\ref{bi} and the local geometry give
	\begin{equation}\label{eq:nc-local-submean}
		|F(z)e^{-\eta(z)}|
		\leq
		\frac{C_r}{\mathfrak v_\beta(z)}
		\int_{B(z,r)}
		|F(\zeta)e^{-\eta(\zeta)}|\,dV(\zeta),
		\qquad z\in\mathbb B_n,
	\end{equation}
	for every \(F\in H(\mathbb B_n)\).
	
	Moreover, Proposition~\ref{qf}, with its parameters
	\(p=\gamma=2\), followed by integration along metric curves,
	shows that every \(u=Fe^{-\eta}\), with
	\(F\in H(\mathbb B_n)\) and \(\|u\|_\infty<\infty\),
	satisfies
	\begin{equation}\label{eq:nc-oscillation}
		\bigl||u(z)|^2-|u(\zeta)|^2\bigr|
		\leq
		C d_{\phi_\beta}(z,\zeta)\|u\|_\infty^2,
		\qquad z,\zeta\in\mathbb B_n.
	\end{equation}
	The constants are independent of \(F,z\), and \(\zeta\);
	they may depend on \(\beta,n\), the Hessian comparison
	constants for \(\eta\), and, where applicable, \(r\).

	Fix an admissible base potential \(\eta\), and define
	\begin{equation}\label{eq:nc-chi}
		\begin{aligned}
			\chi_\eta
			&:=\eta-\tfrac12\log\mathfrak v_\beta,\\
			\mathcal V_\eta^r
			&:=
			\left\{
			Fe^{-\chi_\eta}:
			F\in H(\mathbb B_n),\
			Fe^{-\chi_\eta}\in L^r(\nu_\beta)
			\right\},
			\qquad r\in\{1,2,\infty\}.
		\end{aligned}
	\end{equation}
	Equip \(\mathcal V_\eta^r\) with the inherited
	\(L^r(\nu_\beta)\)-norm.
	The map \(F\mapsto Fe^{-\chi_\eta}\) is a unitary isomorphism
	from \(A_\eta^2\) onto \(\mathcal V_\eta^2\), since
	\[
	\|Fe^{-\chi_\eta}\|_{L^2(\nu_\beta)}^2
	=
	\int_{\mathbb B_n}|F|^2e^{-2\eta}\,dV.
	\]
	The construction below adapts the Fekete-point argument
	in the proof of \cite[Theorem~7.6]{MR4019089}
	to the metric \(d_{\phi_\beta}\) and the measure \(\nu_\beta\).
	
	\begin{lemma}\label{lem:nc-aux-space}
		The space \(\mathcal V_\eta^1\) is a closed subspace of
		\(L^1(\nu_\beta)\), and
		\(\mathcal V_\eta^1\subset C_0(\mathbb B_n,d_{\phi_\beta})\)
		continuously.
		The kernel
		\begin{equation}\label{eq:nc-P}
			\mathfrak K_\eta(z,\zeta)
			=
			K_\eta(z,\zeta)
			e^{-\chi_\eta(z)-\chi_\eta(\zeta)}
		\end{equation}
		defines a bounded projection on \(L^1(\nu_\beta)\)
		with range \(\mathcal V_\eta^1\).
		Finite linear combinations of its columns are dense in
		\(\mathcal V_\eta^1\) in the \(L^1(\nu_\beta)\)-norm.
	\end{lemma}
	
	\begin{proof}
		A direct Hessian computation gives
		\begin{equation}\label{eq:nc-log-hessian}
			0\leq-\tfrac12 H_{\log\mathfrak v_\beta}
			\leq
			\frac{N_\beta}{2\beta}\delta^\beta H_{\phi_\beta}.
		\end{equation}
		Indeed,
		\[
		-H_{\log\delta}
		=
		\delta^{-1}\mathrm I_n+
		\delta^{-2}(\overline z_jz_k)_{j,k},
		\]
		and comparison with
		\[
		H_{\phi_\beta}
		=
		\beta\delta^{-\beta-1}\mathrm I_n+
		\beta(\beta+1)\delta^{-\beta-2}
		(\overline z_jz_k)_{j,k}
		\]
		proves the inequality.
		Since \(0<\delta\leq1\), it follows that
		\[
		m_\eta H_{\phi_\beta}
		\leq H_{\chi_\eta}
		\leq
		\left(M_\eta+\frac{N_\beta}{2\beta}\right)H_{\phi_\beta}.
		\]
		Thus \(\chi_\eta\) is admissible.
		
		Fix a sufficiently small \(r>0\).
		Applying \eqref{eq:nc-local-submean} with potential
		\(\chi_\eta\), and using the local comparison of
		\(\mathfrak v_\beta\), gives
		\begin{equation}\label{eq:nc-aux-submean}
			|u(z)|
			\leq
			C_r\int_{B(z,r)}|u|\,d\nu_\beta,
			\qquad
			z\in\mathbb B_n,\quad u\in\mathcal V_\eta^1.
		\end{equation}
		In particular,
		\(\|u\|_\infty
		\leq C_r\|u\|_{L^1(\nu_\beta)}.\)
		If \(d_{\phi_\beta}(0,z)>R+r\), the right-hand side of
		\eqref{eq:nc-aux-submean} is bounded by
		\[
		C_r
		\int_{\mathbb B_n\setminus\overline{B(0,R)}}
		|u|\,d\nu_\beta,
		\]
		which tends to zero as \(R\to\infty\).
		This proves the continuous embedding into \(C_0\).
		
		Let \(\{u_j\}\subset\mathcal V_\eta^1\) converge in
		\(L^1(\nu_\beta)\).
		By \eqref{eq:nc-aux-submean}, this sequence is also
		uniformly Cauchy and hence converges uniformly to a continuous
		function \(u\), which represents its \(L^1\) limit.
		The holomorphic functions \(e^{\chi_\eta}u_j\) converge locally
		uniformly to \(e^{\chi_\eta}u\).
		Thus \(e^{\chi_\eta}u\) is holomorphic, so
		\(u\in\mathcal V_\eta^1\).
		This proves closedness.
		
		By \eqref{eq:nc-diagonal} and \eqref{eq:nc-kernel-decay},
		\begin{equation}\label{eq:nc-P-bounds}
			\mathfrak K_\eta(z,z)\asymp1,\qquad
			|\mathfrak K_\eta(z,\zeta)|
			\leq Ce^{-a d_{\phi_\beta}(z,\zeta)},
			\qquad z,\zeta\in\mathbb B_n,
		\end{equation}
		for some \(C,a>0\).
		For \(g\in L^1(\nu_\beta)\), define
		\[
		(\Pi_\eta g)(z)
		:=
		\int_{\mathbb B_n}
		\mathfrak K_\eta(z,\zeta)g(\zeta)\,d\nu_\beta(\zeta).
		\]
		This integral is absolutely convergent for every \(z\).
		Equations \eqref{eq:nc-P-bounds} and
		\eqref{eq:nc-x-control}, together with Fubini's theorem, give
		\(\|\Pi_\eta g\|_{L^1(\nu_\beta)}
		\leq C\|g\|_{L^1(\nu_\beta)}.\)
		For each compact subset of \(\mathbb B_n\), the functions
		\[
		z\longmapsto
		e^{\chi_\eta(z)}\mathfrak K_\eta(z,\zeta)
		=
		K_\eta(z,\zeta)e^{-\chi_\eta(\zeta)}
		\]
		are holomorphic and uniformly bounded there as
		\(\zeta\) varies over \(\mathbb B_n\).
		Morera's theorem applied to the integral therefore shows that
		\(e^{\chi_\eta}\Pi_\eta g\) is holomorphic.
		Hence \(\Pi_\eta g\in\mathcal V_\eta^1\).
		
		If \(u=Fe^{-\chi_\eta}\in\mathcal V_\eta^1\), then,
		since \(0<\mathfrak v_\beta\leq1\),
		\[
		\int_{\mathbb B_n}|F|e^{-\eta}\,dV
		=
		\int_{\mathbb B_n}|u|\sqrt{\mathfrak v_\beta}\,d\nu_\beta
		\leq
		\|u\|_{L^1(\nu_\beta)}.
		\]
		Thus \(F\in A_\eta^1\).
		Using
		\(e^{-2\chi_\eta}\,d\nu_\beta=e^{-2\eta}\,dV\)
		and Theorem~\ref{thm:reproducing-finite-p} with exponent one,
		we obtain
		\(\Pi_\eta u=u\).
		This identifies the range and proves that \(\Pi_\eta\)
		is a bounded projection.
		
		Each kernel column belongs to \(\mathcal V_\eta^1\)
		by \eqref{eq:nc-P-bounds} and \eqref{eq:nc-x-control}.
		We next verify that
		\(\zeta\longmapsto\mathfrak K_\eta(\cdot,\zeta)\)
		is continuous into \(L^1(\nu_\beta)\).
		Joint continuity and local finiteness of \(\nu_\beta\)
		give \(L^1\) convergence on compact subsets of the first variable.
		For \(\zeta\in\overline{B(0,S)}\), the triangle inequality
		and the continuous exponential moment with parameter \(a/2\)
		give the uniform tail bound
		\[
		\int_{\mathbb B_n\setminus\overline{B(0,R)}}
		|\mathfrak K_\eta(z,\zeta)|\,d\nu_\beta(z)
		\leq Ce^{-a(R-S)/2},
		\qquad R>S.
		\]
		Together, these facts prove the claimed \(L^1\) continuity.
		
		Finally, for \(u\in\mathcal V_\eta^1\), boundedness of
		\(\Pi_\eta\) gives
		\[
		\Pi_\eta\bigl(u\mathbf1_{\overline{B(0,R)}}\bigr)
		\longrightarrow \Pi_\eta u=u
		\quad\text{in }L^1(\nu_\beta).
		\]
		On the compact set \(\overline{B(0,R)}\), finite Borel
		partitions and the \(L^1\) continuity of the columns
		approximate this truncated integral by finite linear
		combinations of columns.
		These combinations belong to \(\mathcal V_\eta^1\),
		proving the asserted density.
	\end{proof}
	
	\begin{proposition}[Metric Fekete set]\label{prop:nc-fekete}
		There exist a set \(\Lambda_\eta\subset\mathbb B_n\),
		separated and relatively dense with respect to
		\(d_{\phi_\beta}\), and functions
		\(l_\lambda=F_\lambda e^{-\chi_\eta}\in\mathcal V_\eta^\infty\),
		\(\lambda\in\Lambda_\eta\), such that
		\begin{equation}\label{eq:nc-cardinal}
			\|l_\lambda\|_\infty=1,\qquad
			l_\lambda(\mu)=\delta_{\lambda\mu},
			\qquad \lambda,\mu\in\Lambda_\eta,
		\end{equation}
		and
		\begin{equation}\label{eq:nc-fekete-sampling}
			\|u\|_\infty
			\leq
			\sum_{\lambda\in\Lambda_\eta}|u(\lambda)|
			\leq
			C\|u\|_{L^1(\nu_\beta)},
			\qquad u\in\mathcal V_\eta^1.
		\end{equation}
		The set can be chosen independently of the perturbation
		parameter used below.
	\end{proposition}
	
	\begin{proof}
		Choose a countable dense set of points in \(\mathbb B_n\).
		By the column continuity and density in
		Lemma~\ref{lem:nc-aux-space}, the corresponding kernel
		columns have dense linear span in \(\mathcal V_\eta^1\).
		
		The space \(\mathcal V_\eta^1\) is infinite-dimensional:
		multiplying a nonzero kernel column by
		\(1,z_1,z_1^2,\ldots\) gives linearly independent elements
		of \(\mathcal V_\eta^1\).
		Since the kernel columns have dense linear span,
		their span is also infinite-dimensional.
		We may therefore choose linearly independent columns
		\(p_1,p_2,\ldots\) such that, with
		\[
		\mathscr E_N:=\operatorname{span}\{p_1,\ldots,p_N\},
		\]
		one has
		\[
		\overline{\bigcup_{N\geq1}\mathscr E_N}^{\,L^1(\nu_\beta)}
		=
		\mathcal V_\eta^1.
		\]
		
		For each \(N\), maximize
		\[
		\left|\det(p_i(z_j))_{i,j=1}^N\right|
		\quad\text{over }(z_1,\ldots,z_N)\in\mathbb B_n^N.
		\]
		The maximum is positive because the functions are linearly
		independent.
		It is attained: each \(p_i\) is bounded and vanishes at infinity,
		so the determinant tends uniformly to zero when any coordinate
		leaves compact sets, while the other coordinates are unrestricted.
		Let \(\Lambda_N\) be a maximizing configuration.
		Its nodes are distinct.
		
		Replacing the column corresponding to \(\lambda\in\Lambda_N\)
		by the variable evaluation column and dividing by the
		maximizing determinant gives a Lagrange function
		\(l_{\lambda,N}\in\mathscr E_N\).
		Maximality and the cardinal values imply
		\begin{equation}\label{eq:nc-finite-cardinal}
			l_{\lambda,N}(\mu)=\delta_{\lambda\mu},
			\qquad \lambda,\mu\in\Lambda_N,
			\qquad
			\|l_{\lambda,N}\|_\infty=1.
		\end{equation}
		Applying \eqref{eq:nc-oscillation} with potential
		\(\chi_\eta\), we obtain, for distinct
		\(\lambda,\mu\in\Lambda_N\),
		\[
		1
		=
		\bigl||l_{\lambda,N}(\lambda)|^2
		-|l_{\lambda,N}(\mu)|^2\bigr|
		\leq
		Cd_{\phi_\beta}(\lambda,\mu).
		\]
		Thus all \(\Lambda_N\) are \(h\)-separated for some
		\(h>0\) independent of \(N\).
		
		Properness and uniform separation give a uniform bound
		on the number of nodes in each compact set.
		After passing to a subsequence, the counting measures
		therefore converge vaguely to the counting measure of an
		\(h\)-separated set \(\Lambda_\eta\), possibly empty at this stage.
		Uniform separation also gives finite matching of nodes
		on compact sets whose boundaries contain no limiting nodes.
		All subsequent limits in \(N\) are taken along this subsequence.
		
		Fix \(\lambda\in\Lambda_\eta\), and choose matched nodes
		\(\lambda_N\in\Lambda_N\) tending to \(\lambda\).
		The holomorphic functions
		\(e^{\chi_\eta}l_{\lambda_N,N}\) are locally uniformly bounded,
		since
		\(|e^{\chi_\eta(z)}l_{\lambda_N,N}(z)|
		\leq e^{\chi_\eta(z)}.\)
		By Montel's theorem, a further subsequence converges locally
		uniformly to a holomorphic function \(F_\lambda\).
		Set \(l_\lambda=F_\lambda e^{-\chi_\eta}\).
		Then \(\|l_\lambda\|_\infty\leq1\).
		Matching each fixed \(\mu\in\Lambda_\eta\) with nodes
		\(\mu_N\in\Lambda_N\) and using
		\eqref{eq:nc-finite-cardinal} gives
		\(l_\lambda(\mu)=\delta_{\lambda\mu}.\)
		In particular, \(l_\lambda(\lambda)=1\), so
		\(\|l_\lambda\|_\infty=1\).
		This further extraction may be made separately for each
		\(\lambda\), without changing the limiting point set.
		
		To pass the finite interpolation identities to the limit,
		we first establish a uniform tail estimate.
		For any \(h\)-separated set \(\Sigma\), choose \(r>0\)
		sufficiently small for \eqref{eq:nc-aux-submean} and with
		\(r<h/3\).
		Disjointness of the balls \(B(\lambda,r)\),
		\(\lambda\in\Sigma\), gives
		\begin{align}
			\sum_{\lambda\in\Sigma}|u(\lambda)|
			&\leq
			C\|u\|_{L^1(\nu_\beta)},
			\label{eq:nc-discrete-L1}\\
			\sum_{\substack{\lambda\in\Sigma\\
					d_{\phi_\beta}(0,\lambda)>R}}
			|u(\lambda)|
			&\leq
			C\int_{\mathbb B_n\setminus\overline{B(0,R-r)}}
			|u|\,d\nu_\beta,
			\qquad R>r.
			\label{eq:nc-discrete-tail-u}
		\end{align}
		These estimates hold for every \(u\in\mathcal V_\eta^1\),
		with \(C\) independent of \(u,\Sigma\), and \(R\).
		
		For fixed \(u\in\mathcal V_\eta^1\), compactly supported
		continuous cutoffs and vague convergence give convergence
		of the corresponding local sums of \(|u|\).
		The uniform tail estimate
		\eqref{eq:nc-discrete-tail-u}, applied to \(\Lambda_N\)
		and \(\Lambda_\eta\), then yields
		\begin{equation}\label{eq:nc-sum-limit}
			\sum_{\lambda\in\Lambda_N}|u(\lambda)|
			\longrightarrow
			\sum_{\lambda\in\Lambda_\eta}|u(\lambda)|.
		\end{equation}
		
		If \(u\in\mathscr E_M\) and \(N\geq M\), finite Lagrange
		interpolation gives
		\(u
		=
		\sum_{\lambda\in\Lambda_N}
		u(\lambda)l_{\lambda,N}.\)
		Hence
		\[
		\|u\|_\infty
		\leq
		\sum_{\lambda\in\Lambda_N}|u(\lambda)|.
		\]
		Passing to the limit by \eqref{eq:nc-sum-limit} proves
		the lower inequality in \eqref{eq:nc-fekete-sampling}
		for \(u\in\bigcup_M\mathscr E_M\).
		Density in \(\mathcal V_\eta^1\), its continuous embedding
		into \(C_0\), and \eqref{eq:nc-discrete-L1} extend this
		inequality to every \(u\in\mathcal V_\eta^1\).
		The upper inequality follows directly from
		\eqref{eq:nc-discrete-L1}.
		Since \(\mathcal V_\eta^1\) contains nonzero functions,
		this also shows that \(\Lambda_\eta\) is nonempty.
		
		Finally, apply \eqref{eq:nc-fekete-sampling} to
		\(u=\mathfrak K_\eta(\cdot,z)\).
		Its supremum norm is at least
		\(\mathfrak K_\eta(z,z)\geq c>0\).
		If \(d_{\phi_\beta}(z,\Lambda_\eta)>R\),
		\eqref{eq:nc-P-bounds} and the discrete exponential
		tail estimate following \eqref{eq:nc-discrete-moment}
		give
		\[
		c
		\leq
		\sum_{\lambda\in\Lambda_\eta}
		|\mathfrak K_\eta(\lambda,z)|
		\leq Ce^{-aR/2}.
		\]
		The constants are independent of \(z\) and \(R\).
		A sufficiently large fixed \(R\) makes this impossible.
		Thus \(\Lambda_\eta\) is relatively dense.
	\end{proof}

	\subsection{Kernel multiplication and the Banach range}
	
	\begin{lemma}\label{lem:nc-repair}
		For each \(t>0\), there is \(\mathfrak c_t\geq0\) such that,
		with
		\begin{equation}\label{eq:nc-theta-omega}
			\vartheta_t
			=t\phi_\beta+\mathfrak c_t|z|^2
			+\tfrac12\log\mathfrak v_\beta,
		\end{equation}
		one has
		\begin{equation}\label{eq:nc-omega-H}
			\tfrac t2 H_{\phi_\beta}
			\leq H_{\vartheta_t}
			\leq C_t' H_{\phi_\beta}
		\end{equation}
		for a finite \(C_t'>0\). The kernel
		\begin{equation}\label{eq:nc-B}
			\mathfrak K_{\vartheta_t}(z,\zeta)
			=
			K_{\vartheta_t}(z,\zeta)
			e^{-\chi_{\vartheta_t}(z)-\chi_{\vartheta_t}(\zeta)}
		\end{equation}
		satisfies
		\begin{equation}\label{eq:nc-B-bounds}
			\mathfrak K_{\vartheta_t}(z,z)\asymp_t1,
			\qquad
			|\mathfrak K_{\vartheta_t}(z,\zeta)|
			\leq C_t''e^{-a_t d_{\phi_\beta}(z,\zeta)},
			\qquad z,\zeta\in\mathbb B_n,
		\end{equation}
		for some \(C_t'',a_t>0\).
		It is the kernel of the orthogonal projection from
		\(L^2(\nu_\beta)\) onto \(\mathcal V_{\vartheta_t}^2\), and
		\begin{equation}\label{eq:nc-B-column}
			\int_{\mathbb B_n}
			|\mathfrak K_{\vartheta_t}(\zeta,z)|^2
			\,d\nu_\beta(\zeta)
			=
			\mathfrak K_{\vartheta_t}(z,z),
			\qquad z\in\mathbb B_n.
		\end{equation}
	\end{lemma}
	
	\begin{proof}
		By \eqref{eq:nc-log-hessian},
		\[
		0\leq-\tfrac12 H_{\log\mathfrak v_\beta}
		\leq
		\frac{N_\beta}{2\beta}\delta^\beta H_{\phi_\beta}.
		\]
		Since \(\beta>0\), the right side is at most
		\((t/2)H_{\phi_\beta}\) near the boundary.
		On the remaining compact set, choose \(\mathfrak c_t\geq0\)
		so large that
		\[
		\mathfrak c_t \mathrm I_n
		\geq-\tfrac12 H_{\log\mathfrak v_\beta}.
		\]
		This proves the lower bound in \eqref{eq:nc-omega-H}.
		Since \(H_{\phi_\beta}\geq\beta \mathrm I_n\) and
		\(\tfrac12 H_{\log\mathfrak v_\beta}\leq0\),
		\[
		H_{\vartheta_t}
		\leq tH_{\phi_\beta}+\mathfrak c_t \mathrm I_n
		\leq
		\left(t+\frac{\mathfrak c_t}{\beta}\right)
		H_{\phi_\beta},
		\]
		which proves the upper bound.
		
		The measure identity
		\begin{equation}\label{eq:nc-omega-measure}
			e^{-2\chi_{\vartheta_t}}\,d\nu_\beta
			=
			e^{-2\vartheta_t}\,dV
		\end{equation}
		shows that
		\(G\mapsto Ge^{-\chi_{\vartheta_t}}\)
		is a unitary map from \(A_{\vartheta_t}^2\) onto
		\(\mathcal V_{\vartheta_t}^2\).
		The latter is therefore a closed subspace of
		\(L^2(\nu_\beta)\), and its orthogonal projection has
		kernel \eqref{eq:nc-B}.
		The reproducing identity gives \eqref{eq:nc-B-column}.
		
		Finally,
		\[
		\mathfrak K_{\vartheta_t}(z,\zeta)
		=
		\sqrt{\mathfrak v_\beta(z)\mathfrak v_\beta(\zeta)}
		K_{\vartheta_t}(z,\zeta)
		e^{-\vartheta_t(z)-\vartheta_t(\zeta)}.
		\]
		Applying \eqref{eq:nc-diagonal} and
		\eqref{eq:nc-kernel-decay} to the admissible potential
		\(\vartheta_t\) gives \eqref{eq:nc-B-bounds}.
	\end{proof}
	
	\begin{lemma}[A weighted Schur estimate]\label{lem:nc-weighted-schur}
		Let \(\Sigma\subset\mathbb B_n\) be separated with respect to
		\(d_{\phi_\beta}\), and suppose that
		\(\mathcal Q(\cdot,\lambda)\) is measurable for every
		\(\lambda\in\Sigma\). Assume that there are constants
		\(C,\sigma>0\) such that
		\[
		|\mathcal Q(z,\lambda)|
		\leq
		\frac{Ce^{-\sigma d_{\phi_\beta}(z,\lambda)}}
		{\sqrt{\mathfrak v_\beta(z)\mathfrak v_\beta(\lambda)}},
		\qquad z\in\mathbb B_n,\quad\lambda\in\Sigma.
		\]
		Initially, for finitely supported sequences, define
		\[
		(\mathcal S a)(z)
		=
		\sum_{\lambda\in\Sigma}
		a_\lambda\mathcal Q(z,\lambda)\mathfrak v_\beta(\lambda).
		\]
		For every \(1\leq p<\infty\), this operator extends to a
		bounded operator from
		\(\ell^p(\Sigma,\mathfrak v_\beta)\) to \(L^p(dV)\), where
		\[
		\|a\|_{\ell^p(\Sigma,\mathfrak v_\beta)}^p
		=
		\sum_{\lambda\in\Sigma}
		|a_\lambda|^p\mathfrak v_\beta(\lambda).
		\]
		For \(p=\infty\), the same series converges absolutely at
		every \(z\in\mathbb B_n\) and defines a bounded operator
		from \(\ell^\infty(\Sigma,\mathfrak v_\beta)\) to
		\(L^\infty(dV)\), with
		\[
		\|a\|_{\ell^\infty(\Sigma,\mathfrak v_\beta)}
		=
		\sup_{\lambda\in\Sigma}|a_\lambda|.
		\]
	\end{lemma}
	
	\begin{proof}
		By \eqref{eq:nc-volume-ratio}, the polynomial factors
		arising from the ratios of the local volumes can be
		absorbed into the exponential. More precisely,
		\[
		\begin{aligned}
			|\mathcal Q(z,\lambda)|\mathfrak v_\beta(\lambda)
			&\leq
			C_\sigma e^{-(\sigma/2)d_{\phi_\beta}(z,\lambda)},\\
			|\mathcal Q(z,\lambda)|\mathfrak v_\beta(z)
			&\leq
			C_\sigma e^{-(\sigma/2)d_{\phi_\beta}(z,\lambda)}.
		\end{aligned}
		\]
		Equations \eqref{eq:nc-x-control} and
		\eqref{eq:nc-discrete-moment}, together with
		\(dV=\mathfrak v_\beta\,d\nu_\beta\), therefore give
		\[
		\begin{aligned}
			A
			&:=
			\sup_{z\in\mathbb B_n}
			\sum_{\lambda\in\Sigma}
			|\mathcal Q(z,\lambda)|\mathfrak v_\beta(\lambda)
			<\infty,\\
			B
			&:=
			\sup_{\lambda\in\Sigma}
			\int_{\mathbb B_n}
			|\mathcal Q(z,\lambda)|\,dV(z)
			<\infty.
		\end{aligned}
		\]
		
		For finitely supported \(a\), the triangle inequality gives
		\[
		\|\mathcal S a\|_{L^1(dV)}
		\leq B\|a\|_{\ell^1(\Sigma,\mathfrak v_\beta)}.
		\]
		For \(1<p<\infty\), the weighted H\"older inequality gives
		\[
		|(\mathcal S a)(z)|^p
		\leq
		A^{p-1}
		\sum_{\lambda\in\Sigma}
		|a_\lambda|^p
		|\mathcal Q(z,\lambda)|\mathfrak v_\beta(\lambda).
		\]
		Integration yields
		\[
		\|\mathcal S a\|_{L^p(dV)}
		\leq
		A^{1-1/p}B^{1/p}
		\|a\|_{\ell^p(\Sigma,\mathfrak v_\beta)}.
		\]
		Density of finitely supported sequences gives the bounded
		extension for \(1\leq p<\infty\).
		Applying the same estimates to the nonnegative kernel
		\(|\mathcal Q|\) and using monotone convergence shows that,
		for every such input, the defining series converges
		absolutely almost everywhere and represents this extension.
		
		For \(p=\infty\), the row bound gives, at every
		\(z\in\mathbb B_n\),
		\[
		\sum_{\lambda\in\Sigma}
		|a_\lambda\mathcal Q(z,\lambda)|
		\mathfrak v_\beta(\lambda)
		\leq
		A\|a\|_{\ell^\infty(\Sigma,\mathfrak v_\beta)}.
		\]
		This proves absolute convergence and the required endpoint
		estimate.
	\end{proof}
	
	\begin{proposition}[Balanced perturbations]\label{prop:nc-balanced}
		Let \(\eta\) satisfy \eqref{eq:nc-admissible}, and let
		\(\Lambda_\eta\) be the set constructed in
		Proposition~\ref{prop:nc-fekete}.
		For every \(0<t<m_\eta/2\), this same set is sampling for
		\(A_{\eta-t\phi_\beta}^p\) and interpolating for
		\(A_{\eta+t\phi_\beta}^p\), simultaneously for all
		\(1\leq p\leq\infty\).
	\end{proposition}
	
	\begin{proof}
		Put \(\eta_\pm=\eta\pm t\phi_\beta\).
		Both potentials are admissible, since
		\[
		\frac{m_\eta}{2}H_{\phi_\beta}
		\leq H_{\eta_\pm}
		\leq (M_\eta+t)H_{\phi_\beta}.
		\]
		Use \(\vartheta_t\) from Lemma~\ref{lem:nc-repair}, so that
		\(\chi_{\vartheta_t}
		=
		t\phi_\beta+\mathfrak c_t|z|^2.\)
		Throughout the proof, \(\eta\) and \(t\) are fixed;
		constants may depend on them, as well as on \(\beta\) and \(n\).
		For both potentials, separation gives the upper restriction
		estimate for every finite \(p\) by
		Lemma~\ref{lem:lp-density-counting}\textup{(i)}.
		For \(p=\infty\), that estimate is immediate.
		
		For interpolation, take
		\(l_\lambda=F_\lambda e^{-\chi_\eta}\) from
		Proposition~\ref{prop:nc-fekete}, and define
		\begin{equation}\label{eq:nc-localized-cardinal}
			g_{\lambda,t}(z)
			=
			e^{t\phi_\beta(\lambda)}
			\sqrt{\mathfrak v_\beta(\lambda)}F_\lambda(z)
			\frac{K_{\vartheta_t}(z,\lambda)}
			{K_{\vartheta_t}(\lambda,\lambda)}.
		\end{equation}
		These functions are holomorphic, and direct cancellation
		of the weights gives
		\begin{equation}\label{eq:nc-cardinal-identity}
			g_{\lambda,t}(z)e^{-\eta_+(z)}
			=
			e^{\mathfrak c_t(|z|^2-|\lambda|^2)}
			\sqrt{\frac{\mathfrak v_\beta(\lambda)}
				{\mathfrak v_\beta(z)}}\,
			l_\lambda(z)
			\frac{\mathfrak K_{\vartheta_t}(z,\lambda)}
			{\mathfrak K_{\vartheta_t}(\lambda,\lambda)}.
		\end{equation}
		Consequently,
		\begin{gather}
			g_{\lambda,t}(\mu)e^{-\eta_+(\mu)}
			=
			\delta_{\lambda\mu},
			\qquad \lambda,\mu\in\Lambda_\eta,
			\label{eq:nc-physical-cardinal}\\
			|g_{\lambda,t}(z)|e^{-\eta_+(z)}
			\leq
			C_t
			\sqrt{\frac{\mathfrak v_\beta(\lambda)}
				{\mathfrak v_\beta(z)}}
			e^{-a_t d_{\phi_\beta}(z,\lambda)},
			\qquad z\in\mathbb B_n,\quad\lambda\in\Lambda_\eta.
			\label{eq:nc-localized-synthesis}
		\end{gather}
		
		Apply Lemma~\ref{lem:nc-weighted-schur} with
		\[
		\mathcal Q(z,\lambda)
		=
		\frac{g_{\lambda,t}(z)e^{-\eta_+(z)}}
		{\mathfrak v_\beta(\lambda)}.
		\]
		For prescribed normalized data
		\(c\in\ell^p(\Lambda_\eta)\), put
		\begin{equation}\label{eq:nc-interpolation-operator}
			f_c
			=
			\sum_{\lambda\in\Lambda_\eta}
			c_\lambda v_{\eta_+}(\lambda)^{-1/p}g_{\lambda,t},
			\qquad 1/\infty=0.
		\end{equation}
		Since \(v_{\eta_+}\asymp_t\mathfrak v_\beta\), the coefficient
		sequence
		\(\bigl(c_\lambda
		v_{\eta_+}(\lambda)^{-1/p}\bigr)_{\lambda\in\Lambda_\eta}\)
		belongs to \(\ell^p(\Lambda_\eta,\mathfrak v_\beta)\),
		with norm bounded by \(C_{t,p}\|c\|_{\ell^p}\).
		For finite \(p\), the Schur estimate and the local submean
		estimate show that the series converges in
		\(A_{\eta_+}^p\) and locally uniformly.
		
		For \(p=\infty\), the coefficients \(c_\lambda\) are bounded.
		For every compact set \(K\subset\mathbb B_n\),
		\eqref{eq:nc-localized-synthesis}, the triangle inequality,
		and \(\mathfrak v_\beta(\lambda)\leq1\) give
		\[
		\sup_{z\in K}|g_{\lambda,t}(z)|
		\leq
		C_{t,K}e^{-a_t d_{\phi_\beta}(0,\lambda)}.
		\]
		Equation~\eqref{eq:nc-discrete-moment} therefore shows that
		the series converges absolutely and uniformly on compact
		subsets of \(\mathbb B_n\).
		The Schur estimate also bounds the weighted supremum of
		its limit.
		
		Thus \(f_c\) is holomorphic for every \(p\) in the stated
		range, and \eqref{eq:nc-physical-cardinal} gives
		\[
		\mathcal T_{\Lambda_\eta,p}^{\eta_+}f_c=c,
		\qquad
		\|f_c\|_{p,\eta_+}
		\leq C_{t,p}\|c\|_{\ell^p}.
		\]
		This proves interpolation.
		
		For sampling, take \(f\in A_{\eta_-}^p\) and set
		\[
		u
		=
		f e^{-(\chi_\eta-\chi_{\vartheta_t})}
		=
		f e^{-\eta_-}
		e^{\mathfrak c_t|z|^2}\sqrt{\mathfrak v_\beta}.
		\]
		For each fixed \(z\in\mathbb B_n\), define
		\begin{equation}\label{eq:nc-sampling-test}
			G_z(\zeta)
			=
			u(\zeta)
			\frac{\mathfrak K_{\vartheta_t}(\zeta,z)}
			{\mathfrak K_{\vartheta_t}(z,z)}.
		\end{equation}
		The identity
		\[
		G_z(\zeta)
		=
		\frac{e^{-\chi_{\vartheta_t}(z)}}
		{\mathfrak K_{\vartheta_t}(z,z)}
		f(\zeta)K_{\vartheta_t}(\zeta,z)
		e^{-\chi_\eta(\zeta)}
		\]
		shows that \(G_z\) has a holomorphic factor times
		\(e^{-\chi_\eta}\).
		
		To verify that \(G_z\in\mathcal V_\eta^1\), let \(p'\) be
		conjugate to \(p\), with the usual endpoint conventions.
		The volume ratio and continuous exponential moments imply
		\[
		\left\|
		\mathfrak v_\beta^{1/2-1/p}
		e^{-a_t d_{\phi_\beta}(\cdot,z)}
		\right\|_{L^{p'}(\nu_\beta)}
		\leq
		C_{t,p}\mathfrak v_\beta(z)^{1/2-1/p}.
		\]
		Here the case \(p'=\infty\) follows directly from the
		volume ratio and exponential decay.
		Since
		\[
		\left\|
		f e^{-\eta_-}\mathfrak v_\beta^{1/p}
		\right\|_{L^p(\nu_\beta)}
		=
		\|f\|_{p,\eta_-},
		\]
		H\"older's inequality and \eqref{eq:nc-B-bounds} give
		\[
		\|G_z\|_{L^1(\nu_\beta)}
		\leq
		C_{t,p}\mathfrak v_\beta(z)^{1/2-1/p}
		\|f\|_{p,\eta_-}
		<\infty.
		\]
		This includes \(p=1\) and \(p=\infty\).
		
		Apply \eqref{eq:nc-fekete-sampling} to \(G_z\).
		Since \(G_z(z)=u(z)\), evaluation at \(z\), followed by
		cancellation of
		\(e^{\mathfrak c_t|z|^2}\sqrt{\mathfrak v_\beta(z)}\),
		gives
		\begin{equation}\label{eq:nc-sampling-pointwise}
			|f(z)|e^{-\eta_-(z)}
			\leq
			C_t\sum_{\lambda\in\Lambda_\eta}
			|f(\lambda)|e^{-\eta_-(\lambda)}
			\sqrt{\frac{\mathfrak v_\beta(\lambda)}
				{\mathfrak v_\beta(z)}}
			e^{-a_t d_{\phi_\beta}(z,\lambda)},
			\qquad z\in\mathbb B_n.
		\end{equation}
		The upper restriction estimate and
		\(v_{\eta_-}\asymp_t\mathfrak v_\beta\) give
		\[
		\left\|
		\bigl(f(\lambda)e^{-\eta_-(\lambda)}\bigr)_
		{\lambda\in\Lambda_\eta}
		\right\|_{\ell^p(\Lambda_\eta,\mathfrak v_\beta)}
		\asymp_t
		\|\mathcal T_{\Lambda_\eta,p}^{\eta_-}f\|_{\ell^p}
		<\infty,
		\]
		with the usual interpretation when \(p=\infty\).
		Apply Lemma~\ref{lem:nc-weighted-schur} to the right side
		of \eqref{eq:nc-sampling-pointwise}, using
		\[
		\mathcal Q(z,\lambda)
		=
		\frac{e^{-a_t d_{\phi_\beta}(z,\lambda)}}
		{\sqrt{\mathfrak v_\beta(z)\mathfrak v_\beta(\lambda)}}.
		\]
		This yields
		\[
		\|f\|_{p,\eta_-}
		\leq
		C_{t,p}
		\|\mathcal T_{\Lambda_\eta,p}^{\eta_-}f\|_{\ell^p},
		\]
		including both endpoints.
		This is the lower sampling inequality.
	\end{proof}
	
	\begin{remark}
		The auxiliary spaces \(\mathcal V_\eta^r\),
		\(r\in\{1,2,\infty\}\), use \(d\nu_\beta\), whereas the
		original spaces \(A_\eta^p\) use \(dV\).
		The factors of \(\mathfrak v_\beta\) in
		\eqref{eq:nc-cardinal-identity} and in the Schur estimate
		account for this difference at every exponent.
		The repair constant \(\mathfrak c_t\) and the sampling and
		interpolation bounds may deteriorate as \(t\downarrow0\).
		Only their finiteness for each fixed
		\(0<t<m_\eta/2\) is required.
	\end{remark}
	
	\subsection{Continuity of the boundary kernel measure}
	
	A related uniform continuity result for weighted Fock kernels
	was proved in \cite[Proposition 4.2]{MR4019089}.
	Here we use the affine boundary charts and
	Lemma~\ref{lem:strict-varying-domain-kernels}
	from Section~\ref{sec:strict-boundary-density}.
	
	\begin{lemma}\label{lem:nc-joint-continuity}
		Suppose that \(\psi\in C^2(\mathbb B_n;\mathbb R)\) satisfies
		\[
		mH_{\phi_\beta}\leq H_\psi\leq MH_{\phi_\beta},
		\qquad 0<m\leq M<\infty,
		\]
		and set \(\psi_t=\psi+t\phi_\beta\) for
		\(t\in(-m/2,m/2)\).
		For every pair of sequences
		\(t_j\in(-m/2,m/2)\) and \(a_j\in\mathbb B_n\)
		satisfying \(t_j\to0\) and \(|a_j|\to1^{-}\),
		\begin{equation}\label{eq:nc-joint-continuity}
			\frac{b_{\psi_{t_j}}(a_j)}{b_\psi(a_j)}
			\longrightarrow1.
		\end{equation}
		Equivalently, for every \(0<\epsilon<1\), there exist
		\(0<\tau_\epsilon<m/2\) and \(0<r_\epsilon<1\) such that
		\begin{equation}\label{eq:nc-uniform-collar}
			(1-\epsilon)b_\psi(z)
			\leq b_{\psi_t}(z)
			\leq(1+\epsilon)b_\psi(z)
		\end{equation}
		whenever \(|t|<\tau_\epsilon\) and
		\(z\in\mathbb B_n\) satisfies \(|z|>r_\epsilon\).
	\end{lemma}
	
	\begin{proof}
		Fix sequences \(t_j\) and \(a_j\) as in the statement, and write
		\(F_j=F_{a_j}\) and \(\Omega_j=\Omega_{a_j}\).
		By Lemma~\ref{lem:dens-boundary-flattening}, the convex domains
		\(\Omega_j\) eventually contain every compact subset of
		\(\mathbb C^n\).
		Equation~\eqref{eq:strict-chart-Hessian-bounds} supplies the
		Hessian bounds required by
		Lemma~\ref{lem:general-expanding-gauge}.
		After passing to a subsequence, that lemma gives holomorphic
		polynomials \(q_j\) such that
		\[
		\Psi_j
		=
		\psi\circ F_j-\operatorname{Re}q_j
		\longrightarrow\Phi
		\quad\text{in }C^1_{\mathrm{loc}}(\mathbb C^n).
		\]
		Moreover,
		\(m\mathrm I_n\leq H_\Phi\leq M\mathrm I_n\)
		in the sense of currents.
		
		Apply the same lemma to \(\phi_\beta\circ F_j\), using
		\eqref{eq:dens-metric-flattening}.
		After passing to a further subsequence, there are holomorphic
		polynomials \(q_j^{\mathrm{mod}}\) such that
		\[
		\Theta_j
		=
		\phi_\beta\circ F_j-\operatorname{Re}q_j^{\mathrm{mod}}
		\longrightarrow\Theta
		\quad\text{in }C^1_{\mathrm{loc}}(\mathbb C^n).
		\]
		In particular, for every compact set \(K\subset\mathbb C^n\),
		the sequence \(\Theta_j\) is uniformly bounded in \(C^1(K)\)
		for all sufficiently large \(j\). Hence
		\[
		\|t_j\Theta_j\|_{C^1(K)}
		\leq |t_j|\|\Theta_j\|_{C^1(K)}
		\longrightarrow0.
		\]
		The matched gauges for the perturbed potentials therefore give
		\begin{equation}\label{eq:nc-matched-gauge}
			\widetilde\Psi_j
			=
			\psi_{t_j}\circ F_j
			-\operatorname{Re}(q_j+t_jq_j^{\mathrm{mod}})
			=
			\Psi_j+t_j\Theta_j
			\longrightarrow\Phi
			\quad\text{in }C^1_{\mathrm{loc}}(\mathbb C^n).
		\end{equation}
		
		Both \(\Psi_j\) and \(\widetilde\Psi_j\) are strictly
		plurisubharmonic on \(\Omega_j\).
		On every fixed compact ball, their complex Hessians are at least
		\((m/4)\mathrm I_n\) for all sufficiently large \(j\), by
		\eqref{eq:dens-metric-flattening} and
		\(H_{\psi_{t_j}}
		\geq(m-|t_j|)H_{\phi_\beta}.\)
		Let \(K_j\) and \(\widetilde K_j\) denote the weighted Bergman
		kernels on \(\Omega_j\) for the weights \(e^{-2\Psi_j}\) and
		\(e^{-2\widetilde\Psi_j}\), respectively.
		Lemma~\ref{lem:strict-varying-domain-kernels} applies to both
		sequences, and gives
		\(K_j\rightarrow K_\Phi\)
		and
		\(\widetilde K_j\longrightarrow K_\Phi\)
		locally uniformly on
		\(\mathbb C^n\times\mathbb C^n\).
		
		For \(u\in\Omega_j\), the affine change of variables and
		holomorphic gauge identities give
		\begin{align*}
			K_j(u,u)e^{-2\Psi_j(u)}
			&=
			J_{a_j}b_\psi(F_j(u)),\\
			\widetilde K_j(u,u)e^{-2\widetilde\Psi_j(u)}
			&=
			J_{a_j}b_{\psi_{t_j}}(F_j(u)).
		\end{align*}
		At \(u=0\), both quantities tend to \(b_\Phi(0)\).
		This limit is positive: \eqref{eq:nc-diagonal} and
		\eqref{eq:strict-chart-Jacobian} give
		\[
		J_{a_j}b_\psi(a_j)\geq c>0.
		\]
		Taking the ratio proves \eqref{eq:nc-joint-continuity}
		along the extracted subsequence.
		If the full sequence of ratios failed to converge to one,
		a subsequence uniformly separated from one would admit the
		same extraction, giving a contradiction.
		
		Finally, failure of \eqref{eq:nc-uniform-collar} for some
		\(0<\epsilon<1\) would give sequences satisfying
		\[
		|t_j|<\min\{m/4,1/j\},
		\qquad
		|a_j|>1-\frac1{j+1},
		\]
		for which
		\[
		\left|
		\frac{b_{\psi_{t_j}}(a_j)}{b_\psi(a_j)}-1
		\right|>\epsilon.
		\]
		This contradicts the joint convergence just proved.
	\end{proof}
	
	\begin{remark}
		The normalization in \eqref{eq:nc-matched-gauge} controls
		the perturbation \(t_j\Theta_j\) on fixed coordinate windows.
		The unnormalized numbers \(t_j\phi_\beta(a_j)\) need not
		tend to zero.
		The argument proves joint continuity as \(t\to0\) and
		\(|z|\to1^{-}\), but provides no quantitative convergence rate.
	\end{remark}
	
	\begin{corollary}[Comparison of boundary densities]
		\label{cor:nc-density-comparison}
		Under the hypotheses of Lemma~\ref{lem:nc-joint-continuity},
		for every \(0<\epsilon<1\), there exists
		\(0<\tau_\epsilon<m/2\) such that
		\begin{equation}\label{eq:nc-density-comparison}
			(1-\epsilon)D_{\psi_t,\partial}^{\pm}(\Lambda)
			\leq D_{\psi,\partial}^{\pm}(\Lambda)
			\leq(1+\epsilon)D_{\psi_t,\partial}^{\pm}(\Lambda)
		\end{equation}
		for every \(|t|<\tau_\epsilon\) and every locally finite set
		\(\Lambda\subset\mathbb B_n\).
		The permitted range of \(t\) is independent of \(\Lambda\).
	\end{corollary}
	
	\begin{proof}
		Use \(\tau_\epsilon\) and \(r_\epsilon\) from
		Lemma~\ref{lem:nc-joint-continuity}.
		Fix \(R>0\) and \(|t|<\tau_\epsilon\).
		By Lemma~\ref{lem:radial-x-control}, with
		\(x(z)=\delta(z)^{-\beta/2}\), one has
		\[
		x(z)\geq x(a)-R,
		\qquad z\in B(a,R).
		\]
		Consequently, \(B(a,R)\) is contained in the collar
		\(\{z\in\mathbb B_n:|z|>r_\epsilon\}\)
		for all centers sufficiently close to the boundary.
		Integrating \eqref{eq:nc-uniform-collar} gives
		\[
		(1-\epsilon)\lambda_\psi(B(a,R))
		\leq\lambda_{\psi_t}(B(a,R))
		\leq(1+\epsilon)\lambda_\psi(B(a,R)).
		\]
		For \(N=\#(\Lambda\cap B(a,R))\), the equivalent count
		comparison is
		\[
		(1-\epsilon)
		\frac{N}{\lambda_{\psi_t}(B(a,R))}
		\leq
		\frac{N}{\lambda_\psi(B(a,R))}
		\leq
		(1+\epsilon)
		\frac{N}{\lambda_{\psi_t}(B(a,R))}.
		\]
		For the lower density, first take
		\(\liminf_{|a|\to1^{-}}\), and then
		\(\liminf_{R\to\infty}\).
		For the upper density, take the corresponding two upper limits.
		The required proximity of the centers to the boundary may
		depend on the fixed \(R\), whereas \(\tau_\epsilon\) does not.
		This agrees with the prescribed order of the boundary density
		limits.
	\end{proof}
	
	\subsection{Proof of the near-critical existence theorem}
	
	\begin{proof}[Proof of Theorem~\ref{thm:near-critical-density}]
		Write
		\(mH_{\phi_\beta}\leq H_\psi\leq MH_{\phi_\beta}\).
		Choose \(t>0\) so small that \(t<m/4\) and
		Corollary~\ref{cor:nc-density-comparison}, with
		\(\epsilon=\varepsilon\), applies to both perturbation
		parameters \(2t\) and \(-2t\).
		The base potentials \(\psi+t\phi_\beta\) and
		\(\psi-t\phi_\beta\) are admissible, with lower Hessian
		constants \(m+t\) and \(m-t\), respectively.
		Since \(t<m/4\),
		\[
		t<\frac{m+t}{2},
		\qquad
		t<\frac{m-t}{2}.
		\]
		
		For the base potential \(\eta=\psi+t\phi_\beta\),
		Proposition~\ref{prop:nc-balanced} shows that
		\(S_\varepsilon=\Lambda_{\psi+t\phi_\beta}\)
		is sampling for \(A_\psi^p\) and interpolating for
		\(A_{\psi+2t\phi_\beta}^p\), simultaneously for all
		\(1\leq p\leq\infty\).
		Theorem~\ref{thm:lp-strict-boundary-density} gives
		\[
		D_{\psi,\partial}^-(S_\varepsilon)>1,
		\qquad
		D_{\psi+2t\phi_\beta,\partial}^+(S_\varepsilon)<1.
		\]
		The density comparison therefore yields
		\[
		D_{\psi,\partial}^+(S_\varepsilon)
		\leq
		(1+\varepsilon)
		D_{\psi+2t\phi_\beta,\partial}^+(S_\varepsilon)
		<1+\varepsilon.
		\]
		
		For the base potential \(\eta=\psi-t\phi_\beta\),
		the same proposition gives
		\(I_\varepsilon=\Lambda_{\psi-t\phi_\beta}\),
		interpolating for \(A_\psi^p\) and sampling for
		\(A_{\psi-2t\phi_\beta}^p\), simultaneously for all
		\(1\leq p\leq\infty\).
		Hence
		\[
		D_{\psi,\partial}^+(I_\varepsilon)<1,
		\qquad
		D_{\psi,\partial}^-(I_\varepsilon)
		\geq
		(1-\varepsilon)
		D_{\psi-2t\phi_\beta,\partial}^-(I_\varepsilon)
		>1-\varepsilon.
		\]
		Together with \(D^-\leq D^+\), these inequalities prove
		\eqref{eq:nc-main-sampling} and
		\eqref{eq:nc-main-interpolation}.
		Separation and relative density follow from
		Proposition~\ref{prop:nc-fekete}.
		The extremal identities and their nonattainment follow by
		letting \(\varepsilon\downarrow0\) and applying
		Theorem~\ref{thm:lp-strict-boundary-density}.
	\end{proof}
	
	\begin{corollary}\label{cor:nc-critical-set}
		For every admissible \(\psi\), the fixed Fekete set
		\(\Lambda_\psi\) satisfies
		\[
		D_{\psi,\partial}^-(\Lambda_\psi)
		=
		D_{\psi,\partial}^+(\Lambda_\psi)
		=1.
		\]
		It is neither sampling nor interpolating for \(A_\psi^p\),
		for any \(1\leq p\leq\infty\).
	\end{corollary}
	
	\begin{proof}
		For every sufficiently small \(t>0\),
		Proposition~\ref{prop:nc-balanced} makes this same set
		sampling for \(A_{\psi-t\phi_\beta}^p\) and interpolating
		for \(A_{\psi+t\phi_\beta}^p\), simultaneously for all
		\(1\leq p\leq\infty\).
		Given \(0<\epsilon<1\), choose \(t>0\) small enough for
		Corollary~\ref{cor:nc-density-comparison} to apply to both
		perturbation parameters \(t\) and \(-t\).
		Theorem~\ref{thm:lp-strict-boundary-density} and the density
		comparison give
		\[
		D_{\psi,\partial}^-(\Lambda_\psi)>1-\epsilon,
		\qquad
		D_{\psi,\partial}^+(\Lambda_\psi)<1+\epsilon.
		\]
		Letting \(\epsilon\downarrow0\) and using \(D^-\leq D^+\)
		proves the density identities.
		The last assertion follows again from
		Theorem~\ref{thm:lp-strict-boundary-density}.
	\end{proof}
	
	\section{Insufficiency of strict boundary density conditions in higher dimensions}
	\label{sec:density-counterexamples}
	
	The optimality of the numerical threshold does not give a characterization
	by density. We show this explicitly for the model potential
	\(\psi=\phi_\beta\) in dimension \(n\geq2\), even for separated and
	relatively dense sets. Separation and relative density are understood
	with respect to \(d_{\phi_\beta}\).
	All densities in this section use the full ambient kernel measure
	on \(\mathbb B_n\).
	
	\begin{theorem}\label{thm:model-density-insufficiency}
		Let \(n\geq2\) and \(\beta>0\).
		\begin{enumerate}
			\item[\textup{(i)}]
			For every \(0<q<1\), there exists a separated, relatively dense
			set \(\Lambda\subset\mathbb B_n\) satisfying
			\[
			D_{\phi_\beta,\partial}^-(\Lambda)
			=
			D_{\phi_\beta,\partial}^+(\Lambda)
			=q
			\]
			that is not interpolating for \(A_{\phi_\beta}^p\)
			for any \(1\leq p\leq\infty\).
			
			\item[\textup{(ii)}]
			For every \(A>1\), there exists a separated, relatively dense
			set \(\Lambda\subset\mathbb B_n\) satisfying
			\[
			A<D_{\phi_\beta,\partial}^-(\Lambda)
			\leq D_{\phi_\beta,\partial}^+(\Lambda)<\infty
			\]
			that is not sampling for \(A_{\phi_\beta}^p\)
			for any \(1\leq p\leq\infty\).
		\end{enumerate}
	\end{theorem}
	
	\subsection{The Gaussian normalization of the model limits}
	
	\begin{lemma}\label{lem:model-scaled-kernel-density}
		For every fixed \(c>0\), every sequence
		\(a_j\in\mathbb B_n\) with \(|a_j|\to1^{-}\)
		admits a subsequence and holomorphic gauges for which
		the normalized potentials of \(c\phi_\beta\) converge to
		a function of the form
		\[
		\Phi(u)=c|u|^2+\operatorname{Re}h(u),
		\]
		with \(h\) entire. Put
		\[
		b_{\mathrm G}:=\left(\frac2\pi\right)^n.
		\]
		The diagonal kernel density of the limiting space is
		\(c^n b_{\mathrm G}\).
		In particular,
		\begin{equation}\label{eq:model-scaled-diagonal}
			\frac{K_{c\phi_\beta}(z,z)e^{-2c\phi_\beta(z)}}
			{K_{\phi_\beta}(z,z)e^{-2\phi_\beta(z)}}
			\longrightarrow c^n
			\qquad (|z|\to1^-),
		\end{equation}
		and, for every fixed \(R>0\),
		\begin{equation}\label{eq:model-fixed-ball-mass}
			\lambda_{c\phi_\beta}(B(a,R))
			\longrightarrow c^n b_{\mathrm G}V_R
			\qquad (|a|\to1^-).
		\end{equation}
		Consequently, for every locally finite set
		\(\Lambda\subset\mathbb B_n\),
		\begin{equation}\label{eq:model-density-scaling}
			D_{\phi_\beta,\partial}^{\pm}(\Lambda)
			=
			c^n D_{c\phi_\beta,\partial}^{\pm}(\Lambda).
		\end{equation}
	\end{lemma}
	
	\begin{proof}
		Boundary flattening gives
		\(H_{c\phi_\beta\circ F_a}\longrightarrow c\mathrm I_n\)
		uniformly on compact sets.
		Proposition~\ref{prop:general-tangent-compactness}
		therefore produces limiting potentials \(\Phi\) with
		\(H_\Phi=c\mathrm I_n\) in the sense of currents.
		The function \(\Phi-c|u|^2\) is pluriharmonic on
		\(\mathbb C^n\), and hence is the real part of an entire
		function \(h\).
		
		For every \(1\leq p\leq\infty\), the map
		\(F\mapsto Fe^{-h}\) is an isometric isomorphism from
		\(\mathcal F_\Phi^p\) onto
		\(\mathcal F_{c|\cdot|^2}^p\).
		The Gaussian kernel is
		\[
		K_{c|\cdot|^2}(u,v)
		=
		\left(\frac{2c}{\pi}\right)^n
		e^{2c\langle u,v\rangle},
		\]
		and the kernel transformation is
		\[
		K_\Phi(u,v)
		=
		e^{h(u)+\overline{h(v)}}K_{c|\cdot|^2}(u,v).
		\]
		Thus
		\[
		K_\Phi(u,u)e^{-2\Phi(u)}
		=
		\left(\frac{2c}{\pi}\right)^n
		=
		c^n b_{\mathrm G}.
		\]
		
		The exact rescaling identity
		\eqref{eq:general-measure-rescaling} and kernel convergence
		now imply
		\[
		J_a K_{c\phi_\beta}(F_a(u),F_a(u))
		e^{-2c\phi_\beta(F_a(u))}
		\longrightarrow c^n b_{\mathrm G}
		\]
		locally uniformly in \(u\), along the full boundary limit.
		Indeed, every boundary sequence has a subsequence with this
		same constant limit.
		Taking the ratio at \(u=0\) for \(c\) and for \(1\) proves
		\eqref{eq:model-scaled-diagonal}.
		The ball sandwich in
		Lemma~\ref{lem:strict-chart-consequences}\textup{(i)}
		then proves \eqref{eq:model-fixed-ball-mass}.
		
		For each fixed \(R>0\),
		\eqref{eq:model-fixed-ball-mass} gives
		\[
		\frac{\lambda_{c\phi_\beta}(B(a,R))}
		{\lambda_{\phi_\beta}(B(a,R))}
		\longrightarrow c^n
		\qquad (|a|\to1^-).
		\]
		Taking the lower or upper boundary limits of the corresponding
		count ratios, followed by the respective radius limits,
		proves \eqref{eq:model-density-scaling}.
	\end{proof}
	
	\subsection{A low-density obstruction to interpolation}
	
	Let \(e_1=(1,0,\ldots,0)\), and for \(k\geq2\) put
	\begin{equation}\label{eq:model-axis-set}
		\begin{aligned}
			r_k&=\sqrt{1-k^{-2/\beta}},\\
			M_k&=\left\lceil8(\beta+1)k^{1+2/\beta}\right\rceil,\\
			\Lambda_{\mathrm{ax}}
			&=
			\left\{
			r_ke^{2\pi i\ell/M_k}e_1:
			k\geq2,\ 0\leq\ell<M_k
			\right\}.
		\end{aligned}
	\end{equation}
	
	\begin{lemma}\label{lem:model-axis-obstruction}
		The set \(\Lambda_{\mathrm{ax}}\) is separated,
		\[
		D_{\phi_\beta,\partial}^+(\Lambda_{\mathrm{ax}})=0,
		\]
		and it is not interpolating for any \(A_{\phi_\beta}^p\),
		\(1\leq p\leq\infty\).
	\end{lemma}
	
	\begin{proof}
		The model normal scale at \(r_ke_1\) is comparable to
		\(k^{-1-2/\beta}\).
		Both the radial difference \(r_{k+1}-r_k\) and the least
		angular chord on the \(k\)-th circle are bounded below by
		positive constants times this scale.
		More explicitly, points on different circles are at Euclidean
		distance at least \(r_{k+1}-r_k\), with \(k\) the smaller
		index, whereas points on the same circle have distance at
		least \(2r_k\sin(\pi/M_k)\).
		The local ball--polycylinder comparison therefore shows that
		a sufficiently small metric ball about any node contains
		no other node, with the radius independent of the node.
		This proves uniform separation.
		
		For each fixed \(R>0\), boundary charts place
		\(\Lambda_{\mathrm{ax}}\cap B(a,R)\) in a Euclidean ball of
		radius \(R+1\), in an affine complex line.
		The distance comparison in
		Lemma~\ref{lem:strict-chart-consequences}\textup{(i)}
		gives a common positive Euclidean separation constant once
		the centers are sufficiently close to the boundary.
		This separation constant is independent of \(R\), although
		the required proximity of the centers to the boundary may
		depend on \(R\).
		Packing in the affine line gives
		\[
		\limsup_{|a|\to1^-}
		\#(\Lambda_{\mathrm{ax}}\cap B(a,R))
		\leq C(1+R)^2,
		\]
		where \(C\) is independent of \(R\).
		Equation~\eqref{eq:model-fixed-ball-mass} gives
		\(\lambda_{\phi_\beta}(B(a,R))
		\rightarrow b_{\mathrm G}V_R.\)
		Since \(n\geq2\), division and then \(R\to\infty\)
		prove zero upper ambient density.
		
		To prove the interpolation obstruction, use centers
		\(a_j=r_je_1\).
		Direct expansion for each fixed pair
		\(s,\ell\in\mathbb Z\) gives
		\[
		\frac{r_{j+s}e^{2\pi i\ell/M_{j+s}}-r_j}
		{A_{a_j}^{-1/2}}
		\longrightarrow
		s a_\beta+i\ell b_\beta,
		\]
		where
		\begin{equation}\label{eq:model-axis-lattice}
			a_\beta=\sqrt{\frac{\beta+1}{\beta}},
			\qquad
			b_\beta=\frac\pi4\sqrt{\frac{\beta}{\beta+1}},
			\qquad
			a_\beta b_\beta=\frac\pi4.
		\end{equation}
		Here negative angular indices are interpreted modulo
		\(M_{j+s}\).
		
		There are no additional points in a fixed coordinate window.
		Indeed, the radial control of \(x\), with
		\(x(r_ke_1)=k\), bounds \(k-j\), and the angular coordinate
		bounds the signed angular index.
		Thus the counting measures of the rescaled sets converge
		vaguely to the counting measure of
		\[
		\Gamma_{\mathrm{ax}}
		=
		(a_\beta\mathbb Z+i b_\beta\mathbb Z)e_1.
		\]
		By Lemma~\ref{lem:model-scaled-kernel-density}, the limiting
		space is equivalent by a holomorphic gauge to the Gaussian
		Fock space of potential \(|u|^2\).
		
		If \(\Lambda_{\mathrm{ax}}\) were interpolating for any of
		the stated Bergman spaces,
		Proposition~\ref{prop:lp-density-interpolation-tangents}
		would make \(\Gamma_{\mathrm{ax}}\) interpolating in that
		limiting Fock space.
		Restriction to \(\mathbb C e_1\) is bounded from the
		\(n\)-dimensional Gaussian Fock space to the one-dimensional
		one at every such exponent.
		For finite \(p\), apply the submean inequality in the
		remaining variables and integrate in \(u_1\); the supremum
		case is immediate.
		The normalizations of the restriction data differ only by
		constant factors.
		It would follow that
		\(a_\beta\mathbb Z+i b_\beta\mathbb Z\) is interpolating
		for the one-dimensional Gaussian Fock space with potential
		\(|u_1|^2\).
		Its normalized upper density is
		\[
		\frac{1/(a_\beta b_\beta)}{2/\pi}=2,
		\]
		contradicting the necessary Fock density inequality
		\cite[Theorem~1.2]{MR4019089}.
	\end{proof}
	
	\begin{proof}[Proof of Theorem~\ref{thm:model-density-insufficiency}\textup{(i)}]
		Choose \(c=q^{1/n}\), and take the separated, relatively dense
		critical set \(\Sigma=\Lambda_{c\phi_\beta}\) from
		Corollary~\ref{cor:nc-critical-set}.
		By \eqref{eq:model-density-scaling},
		\[
		D_{\phi_\beta,\partial}^-(\Sigma)
		=
		D_{\phi_\beta,\partial}^+(\Sigma)
		=q.
		\]
		Choose \(\gamma>0\) so small that \(\Sigma\) is
		\(3\gamma\)-separated and \(\Lambda_{\mathrm{ax}}\) is
		\(\gamma\)-separated, and define
		\[
		\Lambda
		=
		\Lambda_{\mathrm{ax}}\cup
		\left\{
		\sigma\in\Sigma:
		d_{\phi_\beta}(\sigma,\Lambda_{\mathrm{ax}})\geq\gamma
		\right\}.
		\]
		This set is separated.
		Each removed point of \(\Sigma\) is within \(\gamma\) of an
		axis point, so relative density is preserved.
		
		At most one point of \(\Sigma\) is within \(\gamma\) of a
		given axis point.
		Hence the number of removed background points in \(B(a,R)\)
		is at most
		\(\#(\Lambda_{\mathrm{ax}}\cap B(a,R+\gamma)).\)
		Consequently,
		\[
		\left|
		\#(\Lambda\cap B(a,R))
		-\#(\Sigma\cap B(a,R))
		\right|
		\leq
		2\#(\Lambda_{\mathrm{ax}}\cap B(a,R+\gamma)).
		\]
		The packing estimate in
		Lemma~\ref{lem:model-axis-obstruction} and
		\eqref{eq:model-fixed-ball-mass} therefore give, for \(R\geq1\),
		\[
		\limsup_{|a|\to1^-}
		\frac{
			\left|
			\#(\Lambda\cap B(a,R))
			-\#(\Sigma\cap B(a,R))
			\right|}
		{\lambda_{\phi_\beta}(B(a,R))}
		\leq
		C_\gamma\frac{(1+R)^2}{V_R}.
		\]
		The right side tends to zero as \(R\to\infty\), because
		\(n\geq2\).
		Thus both boundary densities of \(\Lambda\) remain equal
		to \(q\).
		
		Interpolation on \(\Lambda\) would imply interpolation on
		its subset \(\Lambda_{\mathrm{ax}}\), by extending prescribed
		data by zero.
		This contradicts Lemma~\ref{lem:model-axis-obstruction}.
	\end{proof}
	
	\subsection{A high-density obstruction to sampling}
	
	We first record a geometric insertion argument.
	For a lattice \(\Gamma\subset\mathbb C^n\) of real rank \(2n\),
	let \(\rho_\Gamma\) denote its ordinary Euclidean point density,
	equivalently the reciprocal of the Euclidean volume of a
	fundamental cell.
	We retain \(V_R=|\mathbb B(0,R)|\).
	
	\begin{lemma}\label{lem:model-lattice-insertion}
		Let \(\Gamma\subset\mathbb C^n\) be a lattice of real rank
		\(2n\), and let \(0<h<1\).
		There is a separated, relatively dense set
		\(\Lambda\subset\mathbb B_n\) having \(\Gamma\) as a boundary
		limit and satisfying
		\begin{equation}\label{eq:model-insertion-density}
			D_{\phi_\beta,\partial}^-(\Lambda)
			\geq
			\frac{\min\{\rho_\Gamma,V_h^{-1}\}}{b_{\mathrm G}}.
		\end{equation}
		Its upper boundary density is finite.
	\end{lemma}
	
	\begin{proof}
		Let \(D\) exceed the diameter of a fundamental
		parallelepiped of \(\Gamma\), and start the construction at
		integers \(j\geq j_0>4D+4\).
		Choose centers \(a_j=s_je_1\), tending sufficiently rapidly
		to the boundary, so that the following hold.
		\begin{enumerate}
			\item[\textup{(a)}]
			One has
			\(\overline{\mathbb B(0,4j)}\subset\Omega_{a_j}\).
			On \(\mathbb B(0,4j)\), the pulled-back distances are
			between \((1-1/j)|u-v|\) and \((1+1/j)|u-v|\), and
			\[
			B(a_j,3j)
			\subset F_{a_j}(\mathbb B(0,4j)).
			\]
			
			\item[\textup{(b)}]
			Uniformly for \(|u|\leq4j\),
			\[
			\left\|
			\mathcal L_{a_j}^{-1}
			\mathcal L_{F_{a_j}(u)}-\mathrm I_n
			\right\|<1/j.
			\]
			
			\item[\textup{(c)}]
			The sets \(B(a_j,3j)\) have pairwise distances greater
			than \(j+k\) for distinct indices \(j,k\).
		\end{enumerate}
		The first two requirements follow from
		Lemma~\ref{lem:strict-chart-consequences}\textup{(i), (iii)},
		using a fixed radius at each stage.
		The last follows inductively from
		\[
		d_{\phi_\beta}(a_j,a_k)
		\geq |x(a_j)-x(a_k)|,
		\]
		since \(x(a_j)\) can be made arbitrarily large.
		
		Put
		\[
		\mathscr U_j=F_{a_j}(\mathbb B(0,j)),
		\qquad
		E_j=F_{a_j}(\Gamma\cap\mathbb B(0,j)),
		\qquad
		E=\bigcup_{j\geq j_0}E_j.
		\]
		The set \(E\) is uniformly separated by \textup{(a)} and
		\textup{(c)}.
		Choose a maximal \(h\)-separated set \(\Sigma\) in
		\((\mathbb B_n,d_{\phi_\beta})\).
		It is an \(h\)-net.
		Choose \(0<\gamma<h/4\) so small that \(E\) is
		\(4\gamma\)-separated, and define
		\begin{equation}\label{eq:model-inserted-set}
			\Lambda
			=
			E\cup
			\left\{
			\sigma\in\Sigma:
			\sigma\notin\bigcup_j\mathscr U_j,\quad
			d_{\phi_\beta}(\sigma,E)\geq\gamma
			\right\}.
		\end{equation}
		This set is separated.
		
		A fixed-radius neighborhood of \(E_j\) covers
		\(\mathscr U_j\).
		Indeed, in coordinates, move a point inward by at most
		\(2D\), if necessary, so that its distance from the
		boundary sphere is at least \(2D\).
		A lattice point can then be chosen within distance \(D\)
		of the moved point and still inside \(\mathbb B(0,j)\).
		Condition \textup{(a)} shows that every point of
		\(\mathscr U_j\) is within a fixed metric distance of \(E_j\),
		independently of \(j\).
		A deleted point of the background \(h\)-net either lies
		in such a patch or is within \(\gamma\) of \(E\).
		This proves relative density of \(\Lambda\).
		
		At the centers \(a_j\), the coordinate sets converge to
		\(\Gamma\): the patch radii tend to infinity, and all
		other points escape each fixed coordinate window.
		Thus \(\Gamma\) is a boundary limit of \(\Lambda\).
		
		We next verify the uniform density lower bound, including
		windows crossing a patch boundary.
		Since \(\Lambda\) is separated, it is kernel-Bessel.
		Let \(\mathfrak H\) be its hull from
		\eqref{eq:general-measure-hull}.
		Consider any state in \(\mathfrak H\), realized along
		boundary centers \(z_\ell\).
		Uniform separation makes its limiting counting measure
		simple; write its point set as \(\Gamma'\).
		By Lemma~\ref{lem:model-scaled-kernel-density}, its kernel
		density is identically \(b_{\mathrm G}\).
		
		Condition \textup{(c)} ensures that each fixed coordinate
		window meets at most one patch for all sufficiently large
		\(\ell\).
		If the patch boundaries escape every fixed window, then,
		after a further subsequence, the limit is either a translate
		of \(\Gamma\) or an \(h\)-net.
		In the first case, the windows lie inside patches, and
		\textup{(b)}, together with reduction of the lattice phase
		modulo \(\Gamma\), gives a translate of \(\Gamma\).
		In the second case, the windows lie outside the patches;
		background net points in these windows are eventually
		retained, so the limiting set is an \(h\)-net.
		
		Suppose instead that a patch boundary remains in a bounded
		window.
		After passing to a further subsequence, let \(j_\ell\)
		be the relevant patch indices.
		Then \(j_\ell\to\infty\), since each fixed patch is
		relatively compact in \(\mathbb B_n\).
		Write
		\(u_\ell=F_{a_{j_\ell}}^{-1}(z_\ell).\)
		The metric distance from \(z_\ell\) to
		\(\partial\mathscr U_{j_\ell}\) is bounded.
		By \textup{(a)}, this implies, for all sufficiently large
		\(\ell\),
		\[
		z_\ell\in B(a_{j_\ell},3j_\ell),
		\qquad
		|u_\ell|<4j_\ell,
		\qquad
		\bigl||u_\ell|-j_\ell\bigr|=O(1).
		\]
		Condition \textup{(b)} therefore gives
		\(C_{a_{j_\ell},u_\ell}\rightarrow \mathrm I_n.\)
		By \eqref{eq:strict-recentering-identities}, the patch in
		the coordinates centered at \(z_\ell\) is
		\[
		\left\{
		v:
		|u_\ell+C_{a_{j_\ell},u_\ell}v|<j_\ell
		\right\}.
		\]
		After a further subsequence, there are
		\(\xi\in\mathbb C^n\) and \(\alpha\in\mathbb R\) such that
		\[
		\frac{u_\ell}{j_\ell}\longrightarrow\xi,
		\qquad |\xi|=1,
		\qquad
		\frac{j_\ell^2-|u_\ell|^2}{2j_\ell}
		\longrightarrow\alpha.
		\]
		Dividing the squared defining inequality by \(2j_\ell\)
		shows that the patches converge locally, away from their
		boundaries, to the open real half-space
		\(H
		=
		\left\{
		v\in\mathbb C^n:
		\operatorname{Re}\langle v,\xi\rangle<\alpha
		\right\}.\)
		The corresponding lattices are
		\(C_{a_{j_\ell},u_\ell}^{-1}(\Gamma-u_\ell).\)
		After reducing \(-u_\ell\) modulo \(\Gamma\) and taking
		a further subsequence, these converge locally to
		\(\Gamma+v_0\) for some \(v_0\in\mathbb C^n\).
		Consequently, \(\Gamma'\) contains
		\((\Gamma+v_0)\cap H.\)
		
		Fix \(b>2(h+\gamma)+1\).
		Every point of \(H^c\) at distance greater than \(b\)
		from \(\partial H\) is within Euclidean distance at most
		\(h\) of a point of \(\Gamma'\cap H^c\).
		Indeed, corresponding background net points are eventually
		outside the patch and, by the local metric comparison and
		\textup{(c)}, farther than \(\gamma\) from every inserted
		point.
		They were therefore retained in \(\Lambda\).
		Passing to the limit gives the asserted covering property.
		
		The same description applies in the two cases where the
		interface escapes, with \(H=\mathbb C^n\) for a lattice
		limit and \(H=\varnothing\) for an \(h\)-net limit.
		We now derive a count estimate uniform over all these
		limiting states.
		
		Fundamental cells of diameter at most \(D\) give, for
		\(R\geq1\),
		\[
		\#\bigl((\Gamma+v_0)\cap H\cap\mathbb B(0,R)\bigr)
		\geq
		\rho_\Gamma|H\cap\mathbb B(0,R)|
		-CR^{2n-1}.
		\]
		Only cells meeting the spherical boundary or a strip of
		fixed width about \(\partial H\) contribute to the error.
		Their total volume is \(O(R^{2n-1})\), uniformly in the
		lattice phase and in the position and direction of the
		half-space.
		
		Consider the part of
		\(H^c\cap\mathbb B(0,R-h)\) whose distance from the
		interface is greater than \(b\).
		It is covered by closed Euclidean balls of radius \(h\)
		centered at points of
		\(\Gamma'\cap H^c\cap\mathbb B(0,R)\).
		Since each such ball has volume \(V_h\), the covering
		property gives
		\[
		\#\bigl(\Gamma'\cap H^c\cap\mathbb B(0,R)\bigr)
		\geq
		\frac{|H^c\cap\mathbb B(0,R)|}{V_h}
		-CR^{2n-1}.
		\]
		Here the omitted strip and spherical layer have volume
		\(O(R^{2n-1})\), with constants independent of the
		limiting state.
		In the cases \(H=\varnothing\) or \(H=\mathbb C^n\),
		the corresponding empty term is omitted.
		
		Adding the two estimates gives
		\begin{equation}\label{eq:model-uniform-limit-count}
			\#(\Gamma'\cap\mathbb B(0,R))
			\geq
			\min\{\rho_\Gamma,V_h^{-1}\}V_R
			-CR^{2n-1},
			\qquad R\geq1.
		\end{equation}
		The constant is independent of \(R\), the lattice phase,
		the half-space, and the limiting state.
		Thus
		\[
		\inf_{(\nu_{\Gamma'},b_{\mathrm G})\in\mathfrak H}
		\frac{\#(\Gamma'\cap\mathbb B(0,R))}
		{b_{\mathrm G}V_R}
		\geq
		\frac{\min\{\rho_\Gamma,V_h^{-1}\}}{b_{\mathrm G}}
		-\frac{C}{R}.
		\]
		Lemma~\ref{lem:general-density-identification}, followed
		by \(R\to\infty\), proves
		\eqref{eq:model-insertion-density}.
		
		Finally, uniform separation of the Euclidean limiting
		sets gives
		\[
		\#(\Gamma'\cap\mathbb B(0,R))
		\leq C(1+R)^{2n}
		\]
		with a constant independent of the state.
		The same density identification lemma therefore gives
		finite upper boundary density.
	\end{proof}
	
	\begin{proof}[Proof of Theorem~\ref{thm:model-density-insufficiency}\textup{(ii)}]
		Choose \(0<a<1\) and a planar lattice
		\(\Gamma_1\subset\mathbb C\) of ordinary density
		\(\rho_1<2a/\pi\).
		The one-dimensional Fock interpolation theorem
		\cite[Theorem~1.2]{SeipWallsten1992FockII},
		applied with \(\alpha=2a\), gives a nonzero entire function
		\(g\) in the Hilbert Fock space of potential
		\(a|u_1|^2\) vanishing on \(\Gamma_1\).
		To obtain such a function, add one point outside
		\(\Gamma_1\), and interpolate zero at all lattice points
		and a nonzero value at the additional point.
		The augmented set remains separated and has the same
		upper density.
		The Fock point-evaluation estimate gives
		\(|g(u_1)|\leq Ce^{a|u_1|^2}.\)
		
		Choose planar lattices \(\Gamma_2,\ldots,\Gamma_n\)
		so dense that the product lattice
		\(\Gamma
		=
		\Gamma_1\times\cdots\times\Gamma_n\)
		has \(\rho_\Gamma>A b_{\mathrm G}\).
		This is possible because \(n\geq2\).
		The nonzero entire function \(G(u)=g(u_1)\) vanishes on
		\(\Gamma\), and
		\[
		|G(u)|e^{-|u|^2}
		\leq
		C\exp\!\left(
		-(1-a)|u_1|^2-\sum_{k=2}^n|u_k|^2
		\right).
		\]
		Hence \(G\in\mathcal F_{|\cdot|^2}^p\) for every
		\(1\leq p\leq\infty\).
		Since \(G\not\equiv0\) and \(G|_\Gamma=0\), the lower
		sampling inequality fails at every such exponent.
		
		Take \(0<h<1\) so small that
		\(V_h^{-1}>A b_{\mathrm G},\)
		and apply Lemma~\ref{lem:model-lattice-insertion}.
		The resulting set \(\Lambda\) has lower boundary density
		greater than \(A\) and finite upper boundary density.
		If it were sampling for any \(A_{\phi_\beta}^p\),
		Proposition~\ref{prop:lp-density-sampling-tangents}
		would make its boundary limit \(\Gamma\) sampling in
		the corresponding Fock space.
		For \(p=\infty\), the additional kernel-Bessel hypothesis
		of that proposition holds by separation.
		The limiting potential differs from \(|u|^2\) by the real
		part of an entire function, and the resulting holomorphic
		gauge preserves the sampling property.
		This contradicts the function \(G\) constructed above.
	\end{proof}
	
	\section*{Acknowledgments}
	Zhangjian Hu was supported in part by the National Natural Science
	Foundation of China under Grant No.~12671152.
	Xiaofeng Wang was supported in part by the National Natural Science
	Foundation of China under Grant Nos.~12471119 and 11971125.

	\providecommand{\bysame}{\leavevmode\hbox to3em{\hrulefill}\thinspace}
	\providecommand{\href}[2]{#2}


\begin{thebibliography}{99}
		
		\bibitem{MR4916275}
		H.~Arroussi, \emph{Function and operator theory on large {B}ergman
			spaces}, ProQuest LLC, Ann Arbor, MI, 2016, Thesis (Ph.D.)--Universitat de
		Barcelona (Spain). 
		
		\bibitem{MR4535415}
		H.~Arroussi, H.~Gissy, and J.~A.~Virtanen, \emph{Generalized {V}olterra type
			integral operators on large {B}ergman spaces}, Bull. Sci. Math. \textbf{182}
		(2023), Paper No. 103226, 45 pp. 
		
		\bibitem{MR3427125}
		H.~Arroussi and J.~Pau, \emph{Reproducing kernel estimates, bounded
			projections and duality on large weighted {B}ergman spaces}, J. Geom. Anal.
		\textbf{25} (2015), no.~4, 2284--2312. 
		
		\bibitem{MR3150760}
		S.~Asserda and A.~Hichame, \emph{Pointwise estimate for the {B}ergman
			kernel of the weighted {B}ergman spaces with exponential type weights}, C. R.
		Math. Acad. Sci. Paris \textbf{352} (2014), no.~1, 13--16. 
		
		\bibitem{MR2280987}
		D.~Azagra, J.~Ferrera, F.~L\'opez-Mesas, and Y.~Rangel, \emph{Smooth
			approximation of {L}ipschitz functions on {R}iemannian manifolds}, J. Math.
		Anal. Appl. \textbf{326} (2007), no.~2, 1370--1378. 
		
		\bibitem{MR4170198}
		F.~Berger, G.~M.~Dall'Ara, and N.~S.~Duong,
		\emph{Exponential decay of {B}ergman kernels on complete
			{H}ermitian manifolds with {R}icci curvature bounded from below},
		Complex Var. Elliptic Equ. \textbf{65} (2020), no.~12,
		2086--2111. 
		
		\bibitem{MR2274822}
		A.~Borichev, R.~Dhuez, and K.~Kellay, \emph{Sampling and
			interpolation in large {B}ergman and {F}ock spaces}, J. Funct. Anal.
		\textbf{242} (2007), no.~2, 563--606. 
		
		\bibitem{MR4413302}
		M.~Bourass, O.~El-Fallah, I.~Marrhich, and H.~Naqos, \emph{On singular values
			of {H}ankel operators on {B}ergman spaces}, J. Funct. Anal. \textbf{283}
		(2022), no.~3, Paper No. 109521, 41 pp. 
		
		\bibitem{MR4773599}
		H.~R.~Cho, H.-W.~Lee, and S.~Park, \emph{Toeplitz operators and
			{H}ankel operators on a {B}ergman space with an exponential weight on the
			unit ball}, Anal. Math. Phys. \textbf{14} (2024), no.~4, Paper No. 88, 27 pp.
		
		\bibitem{MR3632468}
		H.~R.~Cho and I.~Park, \emph{Ces\`aro operators in the {B}ergman spaces
			with exponential weight on the unit ball}, Bull. Korean Math. Soc.
		\textbf{54} (2017), no.~2, 705--714. 
		
		\bibitem{cho2024}
		H.~R.~Cho and S.~Park, \emph{Pointwise estimates of the {B}ergman kernel
			with an exponential weight on the unit ball}, arXiv preprint
		\href{https://arxiv.org/abs/2407.00988}{arXiv:2407.00988} (2024).
		
		\bibitem{MR1656004}
		H.~Delin, \emph{Pointwise estimates for the weighted {B}ergman projection
			kernel in {$\mathbb C^n$}, using a weighted {$L^2$} estimate for the
			{$\overline\partial$} equation}, Ann. Inst. Fourier (Grenoble) \textbf{48}
		(1998), no.~4, 967--997. 
		
		\bibitem{MR690650}
		J.-P.~Demailly, \emph{Estimations {$L^2$} pour l'op\'erateur {$\bar
				\partial $}\ d'un fibr\'e{} vectoriel holomorphe semi-positif au-dessus d'une
			vari\'et\'e{} k\"ahl\'erienne compl\`ete}, Ann. Sci. \'Ecole Norm. Sup. (4)
		\textbf{15} (1982), no.~3, 457--511. 
		
		\bibitem{MR2371433}
		M.~R.~Dostani\'c, \emph{Integration operators on {B}ergman spaces with
			exponential weight}, Rev. Mat. Iberoam. \textbf{23} (2007), no.~2, 421--436.
		
		\bibitem{MR2033762}
		P.~L.~Duren and A.~P.~Schuster, \emph{Bergman spaces}, Mathematical Surveys
		and Monographs, vol. 100, American Mathematical Society, Providence, RI,
		2004. 
		
		\bibitem{MR4516170}
		O.~El-Fallah and M.~El~Ibbaoui, \emph{Trace estimates of {T}oeplitz
			operators on {B}ergman spaces and applications to composition operators},
		Rev. Mat. Iberoam. \textbf{38} (2022), no.~6, 1723--1762. 
		
		\bibitem{MR5088306}
		Z.~Fan, X.~Wang, and Z.~Zeng, \emph{I{DA} function and
			asymptotic behavior of singular values of {H}ankel operators on weighted
			{B}ergman spaces}, Adv. Math. \textbf{501} (2026), Paper No. 111113, 50 pp.
		
		\bibitem{MR3742438}
		H.~F\"uhr, K.~Gr\"ochenig, A.~Haimi, A.~Klotz, and J.~L.~Romero,
		\emph{Density of sampling and interpolation in reproducing kernel {H}ilbert
			spaces}, J. Lond. Math. Soc. (2) \textbf{96} (2017), no.~3, 663--686.
		
		\bibitem{MR2806481}
		K.~Gr\"ochenig,
		\emph{Multivariate {G}abor frames and sampling of entire functions
			of several variables},
		Appl. Comput. Harmon. Anal. \textbf{31} (2011), no.~2,
		218--227. 
		
		\bibitem{MR4019089}
		K.~Gr\"ochenig, A.~Haimi, J.~Ortega-Cerd\`a, and J.~L.~Romero,
		\emph{Strict density inequalities for sampling and interpolation in
			weighted spaces of holomorphic functions}, J. Funct. Anal. \textbf{277}
		(2019), no.~12, Paper No. 108282, 34 pp. 
		
		\bibitem{MR3912780}
		Z.~Hu, X.~Lv, and A.~P.~Schuster, \emph{Bergman spaces with
			exponential weights}, J. Funct. Anal. \textbf{276} (2019), no.~5, 1402--1429.
		
		\bibitem{MR4372927}
		Z.~Hu and J.~Pau, \emph{Hankel operators on exponential {B}ergman
			spaces}, Sci. China Math. \textbf{65} (2022), no.~2, 421--442. 
		
		\bibitem{RadialExponentialBergman}
		Z.~Hu, X.~Wang, and Z.~Zeng,
		\emph{Exponential {B}ergman spaces on the unit ball},
		manuscript, submitted.
		
		\bibitem{Kallenberg2017RandomMeasures}
		O.~Kallenberg, \emph{Random measures, theory and applications}, Probability
		Theory and Stochastic Modelling, vol.~77, Springer, Cham, 2017. 
		
		\bibitem{MR3459956}
		N.~Lev and J.~Ortega-Cerd\`a,
		\emph{Equidistribution estimates for {F}ekete points on complex manifolds},
		J. Eur. Math. Soc. (JEMS) \textbf{18} (2016), no.~2,
		425--464. 
		
		\bibitem{MR1321696}
		P.~Lin and R.~Rochberg, \emph{Hankel operators on the weighted {B}ergman
			spaces with exponential type weights}, Integral Equations Operator Theory
		\textbf{21} (1995), no.~4, 460--483. 
		
		\bibitem{MR1387794}
		P.~Lin and R.~Rochberg, \emph{Trace ideal criteria for {T}oeplitz and {H}ankel operators on
			the weighted {B}ergman spaces with exponential type weights}, Pacific J.
		Math. \textbf{173} (1996), no.~1, 127--146. 
		
		\bibitem{MR1828799}
		N.~Lindholm, \emph{Sampling in weighted {$L^p$} spaces of entire functions
			in {$\mathbb C^n$} and estimates of the {B}ergman kernel}, J. Funct. Anal.
		\textbf{182} (2001), no.~2, 390--426. 
		
		\bibitem{MarcoMassaneda2003Ball}
		N.~Marco and X.~Massaneda, \emph{On density conditions for
			interpolation in the ball}, Canad. Math. Bull. \textbf{46} (2003), no.~4,
		559--574. 
		
		\bibitem{MarcoMassanedaOrtegaCerda2003}
		N.~Marco, X.~Massaneda, and J.~Ortega-Cerd\`a, \emph{Interpolating and sampling
			sequences for entire functions}, Geom. Funct. Anal. \textbf{13} (2003),
		no.~4, 862--914. 
		
		\bibitem{MR1655834}
		J.~Ortega-Cerd\`a and K.~Seip, \emph{Beurling-type density theorems
			for weighted {$L^p$} spaces of entire functions}, J. Anal. Math. \textbf{75}
		(1998), 247--266. 
		
		\bibitem{MR2679024}
		J.~Pau and J.~A.~Pel\'aez, \emph{Embedding theorems and
			integration operators on {B}ergman spaces with rapidly decreasing weights},
		J. Funct. Anal. \textbf{259} (2010), no.~10, 2727--2756. 
		
		\bibitem{MR1334766}
		T.~Ransford, \emph{Potential theory in the complex plane}, London
		Mathematical Society Student Texts, vol.~28, Cambridge University Press,
		Cambridge, 1995. 
		
		\bibitem{MR2891634}
		A.~P.~Schuster and D.~Varolin, \emph{Toeplitz operators and {C}arleson
			measures on generalized {B}argmann-{F}ock spaces}, Integral Equations
		Operator Theory \textbf{72} (2012), no.~3, 363--392. 
		
		\bibitem{MR3213550}
		A.~P.~Schuster and D.~Varolin, \emph{New estimates for the minimal {$L^2$} solution of
			{$\overline\partial$} and applications to geometric function theory in
			weighted {B}ergman spaces}, J. reine angew. Math. \textbf{691} (2014),
		173--201. 
		
		\bibitem{Seip1991DoubleOrthogonality}
		K.~Seip, \emph{Reproducing formulas and double orthogonality in
			{B}argmann and {B}ergman spaces}, SIAM J. Math. Anal. \textbf{22} (1991),
		no.~3, 856--876. 
		
		\bibitem{Seip1992FockI}
		K.~Seip, \emph{Density theorems for sampling and interpolation in the
			{B}argmann-{F}ock space. {I}}, J. reine angew. Math. \textbf{429} (1992),
		91--106. 
		
		\bibitem{Seip1993Disk}
		K.~Seip, \emph{Beurling type density theorems in the unit disk}, Invent. Math.
		\textbf{113} (1993), no.~1, 21--39. 
		
		\bibitem{MR2040080}
		K.~Seip, \emph{Interpolation and sampling in spaces of analytic functions},
		University Lecture Series, vol.~33, American Mathematical Society,
		Providence, RI, 2004. 
		
		\bibitem{SeipWallsten1992FockII}
		K.~Seip and R.~Wallst\'en, \emph{Density theorems for sampling and
			interpolation in the {B}argmann-{F}ock space. {II}}, J. reine angew. Math.
		\textbf{429} (1992), 107--113. 
		
		\bibitem{MR3010276}
		K.~Seip and E.~H.~Youssfi, \emph{Hankel operators on {F}ock spaces
			and related {B}ergman kernel estimates}, J. Geom. Anal. \textbf{23} (2013),
		no.~1, 170--201. 
		
		\bibitem{MR4390471}
		P.~T.~Thuc, \emph{A {$L^2$} estimate for the minimal solution of
			{$\overline{\partial}$} on the unit ball}, J. Math. Anal. Appl. \textbf{512}
		(2022), no.~1, Paper No. 126136, 13 pp. 
		
		\bibitem{MR4514504}
		Z.~Zeng, X.~Wang, and Z.~Hu, \emph{Schatten class {H}ankel
			operators on exponential {B}ergman spaces}, Rev. R. Acad. Cienc. Exactas
		F\'is. Nat. Ser. A Mat. RACSAM \textbf{117} (2023), no.~1, Paper No. 23, 19 pp.
		
		\bibitem{MR2537698}
		R.~Zhao and K.~Zhu, \emph{Theory of {B}ergman spaces in the unit ball of
			{$\mathbb C^n$}}, M\'em. Soc. Math. Fr. (N.S.) (2008), no.~115, vi+103 pp.
		
		\bibitem{MR2115155}
		K.~Zhu, \emph{Spaces of holomorphic functions in the unit ball}, Graduate
		Texts in Mathematics, vol. 226, Springer-Verlag, New York, 2005. 
		
		\bibitem{MR2311536}
		K.~Zhu, \emph{Operator theory in function spaces}, second ed., Mathematical
		Surveys and Monographs, vol. 138, American Mathematical Society, Providence,
		RI, 2007. 
		
	\end{thebibliography}
\end{document}